\documentclass[11pt, a4paper, reqno]{amsart}

\usepackage[a4paper, margin=2.4cm]{geometry}
\usepackage{iftex}
\ifPDFTeX
  \usepackage[utf8]{inputenc}
  \usepackage[T1]{fontenc}
\else
  \usepackage{luatex85}
  \usepackage{fontspec}
  \usepackage[english, bidi=basic, provide=*]{babel}
  \babelprovide[import, onchar=ids fonts]{english}
\fi
\usepackage{amsmath,amssymb,amsthm,amsfonts}
\usepackage[all]{xy}
\usepackage{enumitem}
\usepackage{array}
\usepackage{booktabs}
\usepackage{float}
\usepackage{graphicx}
\usepackage{microtype}
\usepackage{hyperref}

\allowdisplaybreaks
\makeatletter
\renewcommand{\subsection}{\@startsection{subsection}{2}%
  \z@{.9\linespacing\@plus.7\linespacing}{.5\linespacing}%
  {\normalfont\bfseries}}
\makeatother
\makeatletter
\renewcommand{\subsubsection}{\@startsection{subsubsection}{3}%
  \z@{.5\linespacing\@plus.3\linespacing}{.5\linespacing}%
  {\normalfont\bfseries}}
\makeatother

\theoremstyle{plain}
\newtheorem{thm}{Theorem}[section]
\newtheorem{lem}[thm]{Lemma}
\newtheorem{prop}[thm]{Proposition}
\newtheorem{cor}[thm]{Corollary}
\newtheorem{question}{Question}

\theoremstyle{definition}
\newtheorem{defn}[thm]{Definition}
\newtheorem{example}[thm]{Example}
\newtheorem{rem}[thm]{Remark}
\newtheorem*{axiom}{Axiom}

\newcommand{\id}{\mtt{id}}
\newcommand{\Dom}{\mtt{Dom}}
\newcommand{\Cod}{\mtt{Cod}}
\newcommand{\Source}{\mtt{Source}}
\newcommand{\Target}{\mtt{Target}}
\newcommand{\NDom}{\mtt{NDom}}
\newcommand{\EDom}{\mtt{EDom}}
\newcommand{\NCod}{\mtt{NCod}}
\newcommand{\Mor}{\mtt{Mor}}
\newcommand{\Func}{\mtt{Func}}
\newcommand{\Map}{\mtt{Map}}
\newcommand{\Iso}{\mtt{Iso}}
\newcommand{\Mono}{\mtt{Mono}}
\newcommand{\Epi}{\mtt{Epi}}
\newcommand{\Bi}{\mtt{Bi}}
\newcommand{\Reg}{\mtt{Reg}}
\newcommand{\Inj}{\mtt{Inj}}
\newcommand{\Surj}{\mtt{Surj}}
\newcommand{\Bij}{\mtt{Bij}}
\newcommand{\End}{\mtt{End}}

\newcommand{\Prod}{\mtt{Prod}}
\newcommand{\Coprod}{\mtt{Coprod}}
\newcommand{\NestedProd}{\mtt{NestedProd}}
\newcommand{\FibProd}{\mtt{FibProd}}
\newcommand{\Pow}{\mtt{Pow}}
\newcommand{\SPow}{\mtt{SPow}}
\newcommand{\Dec}{\mtt{Dec}}
\newcommand{\Ind}{\mtt{Ind}}
\newcommand{\Op}{\mtt{Op}}
\newcommand{\FOp}{\mtt{FOp}}
\newcommand{\POp}{\mtt{POp}}
\newcommand{\LAct}{\mtt{LAct}}

\newcommand{\Rel}{\mtt{Rel}}
\newcommand{\Eq}{\mtt{Eq}}
\newcommand{\Pred}{\mtt{Pred}}
\newcommand{\Supp}{\mtt{Supp}}
\newcommand{\Quot}{\mtt{Quot}}
\newcommand{\Cov}{\mtt{Cov}}
\newcommand{\SCov}{\mtt{SCov}}
\newcommand{\Part}{\mtt{Part}}

\newcommand{\Grad}{\mtt{Grad}}
\newcommand{\Filt}{\mtt{Filt}}
\newcommand{\Univ}{\mtt{Univ}}
\newcommand{\Fam}{\mtt{Fam}}
\newcommand{\Multi}{\mtt{Multi}}
\newcommand{\FMulti}{\mtt{FMulti}}
\newcommand{\CMulti}{\mtt{CMulti}}
\newcommand{\UMulti}{\mtt{UMulti}}
\newcommand{\SMulti}{\mtt{SMulti}}
\newcommand{\DMulti}{\mtt{DMulti}}
\newcommand{\PMulti}{\mtt{PMulti}}
\newcommand{\Tuple}{\mtt{Tuple}}
\newcommand{\FTuple}{\mtt{FTuple}}
\newcommand{\Str}{\mtt{Str}}
\newcommand{\Paren}{\mtt{Paren}}
\newcommand{\Nat}{\mtt{Nat}}
\newcommand{\Pos}{\mtt{Pos}}
\newcommand{\Bool}{\mtt{Bool}}
\newcommand{\Unit}{\mtt{Unit}}
\newcommand{\Null}{\mtt{Null}}
\newcommand{\Void}{\mtt{Void}}
\newcommand{\Empty}{\mtt{Empty}}
\newcommand{\Maybe}{\mtt{Maybe}}
\newcommand{\base}{\mtt{base}}
\newcommand{\attrs}{\mtt{attrs}}
\newcommand{\props}{\mtt{props}}
\newcommand{\frameobj}{\mtt{frame}}
\newcommand{\Frame}{\mtt{Frame}}
\newcommand{\img}{\mtt{img}}
\newcommand{\preimg}{\mtt{preimg}}
\newcommand{\coimg}{\mtt{coimg}}
\newcommand{\fib}{\mtt{fib}}
\newcommand{\unfib}{\mtt{unfib}}
\newcommand{\tr}{\mtt{tr}}
\newcommand{\multi}{\mtt{multi}}
\newcommand{\ret}{\mtt{ret}}
\newcommand{\tot}{\mtt{tot}}
\newcommand{\core}{\mtt{core}}
\newcommand{\eff}{\mtt{eff}}
\newcommand{\coeff}{\mtt{coeff}}
\newcommand{\rest}{\mtt{rest}}
\newcommand{\corest}{\mtt{corest}}
\newcommand{\inc}{\mtt{inc}}
\newcommand{\quot}{\mtt{quot}}
\newcommand{\cls}{\mtt{cls}}
\newcommand{\cont}{\mtt{cont}}
\newcommand{\diag}{\mtt{diag}}
\newcommand{\Diag}{\mtt{Diag}}
\newcommand{\swap}{\mtt{swap}}
\newcommand{\pair}{\mtt{pair}}
\newcommand{\copair}{\mtt{copair}}
\newcommand{\prodmor}{\mtt{prod}}
\newcommand{\coprodmor}{\mtt{coprod}}
\newcommand{\proj}{\mtt{proj}}
\newcommand{\inj}{\mtt{inj}}
\newcommand{\curry}{\mtt{curry}}
\newcommand{\uncurry}{\mtt{uncurry}}
\newcommand{\ltrans}{\mtt{ltrans}}
\newcommand{\rtrans}{\mtt{rtrans}}
\newcommand{\flatten}{\mtt{flatten}}
\newcommand{\unflatten}{\mtt{unflatten}}
\newcommand{\lunflatten}{\mtt{lunflatten}}
\newcommand{\runflatten}{\mtt{runflatten}}
\newcommand{\gen}{\mtt{gen}}
\newcommand{\Agg}{\mtt{Agg}}
\newcommand{\Coagg}{\mtt{Coagg}}
\newcommand{\Inter}{\mtt{Inter}}
\newcommand{\Union}{\mtt{Union}}
\newcommand{\Compl}{\mtt{Compl}}
\newcommand{\glue}{\mtt{glue}}
\newcommand{\can}{\mtt{can}}

\newcommand{\subhead}[1]{\par\medskip\noindent\textbf{#1}\par\nobreak\smallskip}

\DeclareRobustCommand{\mtt}[1]{\ensuremath{\mathtt{#1}}}
\newcommand{\ttcolons}{\mathrel{::}}
\makeatletter
\newcommand{\@shorteq}[2]{\scalebox{0.55}[1]{$\m@th#1=$}}
\newcommand{\@shortneq}[2]{!\mkern-0.5mu\scalebox{0.65}[1]{$\m@th#1=$}}
\DeclareRobustCommand{\tteq}{\mathrel{\mathpalette\@shorteq\relax\mkern1.2mu\mathpalette\@shorteq\relax}}
\DeclareRobustCommand{\ttneq}{\mathrel{\mathpalette\@shortneq\relax}}
\makeatother
\newcommand{\ttdefeq}{\mathrel{:=}}
\newcommand{\ttin}{\mathrel{\mtt{in}}}
\newcommand{\ttnotin}{\mathrel{\mtt{!in}}}
\newcommand{\ttsim}{\sim}
\newcommand{\ttnsim}{\mathrel{\mtt{!}\mathord{\sim}}}
\newcommand{\ttle}{\le}
\newcommand{\ttge}{\ge}
\newcommand{\ttlt}{<}
\newcommand{\ttgt}{>}
\newcommand{\ttforall}{\mtt{forall}}
\newcommand{\ttexists}{\mtt{exists}}
\newcommand{\ttll}{\circ}
\newcommand{\ttbar}{|}
\newcommand{\ttdbar}{\|}

\newcommand{\Set}{\mathbf{Set}}

\begin{document}

\title[Attributive Foundations and Lax Signature Squares]{Attributive Foundations: A Pre-Logical Theory of Attributed Structures and Lax Signature Squares}

\author{Yuri Ximenes Lecca}
\thanks{Formerly publishing as Yuri Ximenes Martins.}
\address{Lemma Group, Brazil}
\email{ximenesyuri@gmx.ie}

\author{Willian Goulart Gomes Velasco}
\address{UTFPR, Curitiba, Brazil}
\email{willianvelasco@utfpr.edu.br}


\begin{abstract}
Motivated by the semantic and ontological structure of multiparadigm programming
languages, we introduce Attributive Foundations (AF), a proposed pre-logical
foundation in which attribution is primitive and structures have the form
$x\ttdefeq((X\ttcolons t_0)\ttcolons p_0)$, combining a carrier, structural
attributes, and defining properties while preserving carrier membership. We
develop general closure and factorization machinery: Moore systems generate
least closed substructures and higher-order systems; recursive image and
preimage transports yield lax-square descriptions of morphisms; and, whenever
the relevant initial subobject and final kernel quotient exist, every structure
morphism factors as a strict quotient, a base-bijective comparison, and a
strict inclusion. We also prove equation preservation in the stated operational
setting and present examples from algebra, topology, measure theory, logic, and
transition systems.

For the formal core, we fix a universe-indexed typed syntax and axioms for two
theories: a classical tagged-set theory $\mathsf{AF}^{\mathrm{tag}}_\omega$ and
an intuitionistic companion $\mathsf{AF}^{\mathrm{tag},\Omega}_\omega$. We
prove relative consistency of the classical theory from the stated
inaccessible-cardinal assumptions and construct an internal model of the
intuitionistic companion in the stated topos and universe environments. The
non-Boolean models satisfy the intuitionistic branch rather than the classical
decidability axiom $\Dec(X)=\Pow(X)$. Self-hosting syntax and proof predicates,
machine-checked verification, and proof-theoretic conservativity are outside
the scope of these results.
\end{abstract}

\maketitle
\tableofcontents

\section{Introduction}\label{section.1}

A recurring theme in the foundations of mathematics, logic, and computer
science is the search for a unified conceptual language capable of expressing
formal languages, deductive logics, computational automata, algebraic
varieties (such as groups, rings, and modules), and analytic, geometric, or
combinatorial systems (such as topological spaces, measurable spaces,
uniform spaces, posets, graded/filtered spaces, and small categories) within
a single concrete formalism \cite{bourbaki, maclane, adamek}. This search has
been approached through three complementary traditions, each carrying
instructive trade-offs for a bottom-up, cross-disciplinary axiomatic
knowledge base:
\begin{itemize}
    \item \textbf{Model-Theoretic and Universal-Algebraic Approaches (Birkhoff, Tarski, Bourbaki):} A structure is modeled within a background set theory as a carrier set equipped with finitary total operations, first-order relations, or echelons of power sets \cite{birkhoff, tarski, bourbaki, burris, hodges, goguen, wechler}. While concrete and manipulative, standard presentations keep the defining axioms of a structure outside the entity as metalinguistic membership conditions in a class, and typically treat first-order universal algebras separately from partial algebras (such as small categories) and higher-order spaces (such as topologies $\mathcal{T} \ttin  \Pow(X, 2)$, i.e., $\mathcal{T} \ttle  \Pow(X, 1)$, or uniformities $\mu \ttin  \Pow(X, 3)$, i.e., $\mu \ttle  \Pow(X, 2)$).
    \item \textbf{Categorical and Monoidal-Topological Approaches (Mac Lane, Lawvere, Herrlich, Barr, Tholen):} Structures are organized externally as objects of abstract or concrete categories equipped with faithful forgetful functors \cite{maclane, adamek, lawvere, herrlich, wyler}, internal equivalence relations (regular and Barr-exact categories \cite{barr, borceux}), relational or Chu-space representations \cite{barr_rel, pratt}, or lax algebras in monoidal topology \cite{hofmann}. While category theory captures universal properties, initial/final lifts, and $(\text{RegEpi}, \allowbreak \text{Bimorphism}, \allowbreak \text{RegMono})$-factorizations uniformly across disciplines \cite[Chapter 21]{adamek}, its purely external perspective abstracts away from direct membership and requires additional structure to recover concrete subobjects and quotients.
    \item \textbf{Dependent Type-Theoretic Approaches (Martin-L\"of):} Modern proof assistants represent structures as dependent record types ($\Sigma$-types or telescopes) \cite{martinlof}. Bundling a carrier type $X$ with operations and proof terms into a record internalizes the axioms, but produces a new composite type that is no longer directly a collection with the same members as $X$ unless explicit coercion projections are inserted.
\end{itemize}

In the present paper we begin the development of another foundational
theory whose aim is to avoid these trade-offs. It retains direct membership
and internal axioms while treating structures, signatures, and constructions
as objects of one theory. We call this theory \emph{Attributive Foundations}
($\mathbf{AF}$).

Whereas dependent type theory is the core of proof assistants and deals
primarily with purely functional languages, the ontology of AF is strongly
influenced by \emph{multiparadigm programming languages}: languages that
combine, in various proportions, functional evaluation, imperative state and
sequencing, object-oriented and module-based organization, relational or
logic programming, concurrency, and constraint- or rule-based computation.
Their semantic presentations usually introduce separate universes for
values, computations, types, signatures, modules, effects, specifications,
and proofs. This fragmentation makes cross-paradigm comparison difficult and
forces each paradigm to redefine its basic ontology of entities, collections,
and processes.

AF adopts a deliberately small common ontology---entities, collections, and
processes---and makes attribution (\(\ttcolons\)) primitive. These primitives correspond to recurring
programming-language notions: entities stand for values and terms;
collections for types, containers, namespaces, and carriers; processes for
functions, computations, transitions, and effects; and attribution for type
annotations, signatures, interfaces, metadata, and implementation
information. An attributed structure
\[
x\ttdefeq((X\ttcolons t_0)\ttcolons p_0)
\]
is then a first-class entity carrying a carrier, structural attributes, and
properties. The same format represents algebraic structures, module and type
signatures, operational and denotational semantics, and categorical
constructions, so that their morphisms, subobjects, quotients, and
factorizations can be compared inside one theory.

The aim of AF is foundational: to articulate a substrate in which structures, formal
languages, and deductive systems can themselves be constructed, rather than
presupposed as entities of an external logic. Section
\ref{section.formal-syntax} makes a typed core fragment of this language
explicit. The foundational axioms, basic constructions, and construction
axioms in Sections \ref{section.foundations},
\ref{section.basic-constructions}, and \ref{section.construction-axioms}
specify the intended system; Sections
\ref{section.formal-syntax}--\ref{section.intuitionistic-model} formalize the
repaired typed theory and all supported constructor/signature regimes used in
the paper, and prove relative consistency for that precisely delimited theory. AF is advanced here as a foundational proposal with a developed mathematical core, not as a completed self-hosting proof-theoretic foundation. 

\subsection{Design Principles}\label{subsection.1.1}

AF is organized around a deliberately small ontology and five architectural
choices:

\begin{enumerate}
    \item \emph{Separation of Primitive Intensional Identity from Extensional Equality and Bilateral Confinement:} The proposed base keeps primitive entity identification ($x \mathrel{\mtt{is}} y$) distinct from extensional equality ($\tteq$), defined for collections, processes, and objects. Collection formation is governed by the \emph{Principle of Bilateral Confinement}: half-typed expressions with an unconstrained target are treated as open concepts, while bounding both source and target yields collections such as $\Mor(X,Y)$, $\Map(X,Y)$, and $\Fam(I,S)$.
    \item \emph{Encapsulation of Carrier, Attributes, and Axioms via Property Frames:} An \emph{object} is defined in three stages (from an \emph{attribute frame} $x_0 \ttcolons  t_0$ to a \emph{property frame} $((x_0 \ttcolons  t_0) \ttcolons  p_0)$ and then to a validated object)
    \begin{equation}\label{equation.1.1}
    x \ttdefeq ((x_0 \ttcolons  t_0) \ttcolons  p_0),
    \end{equation}
    which encapsulates in a single unit its underlying carrier $\base(x) \ttdefeq  x_0$, its indexed family of structural attributes $\attrs(x) \ttdefeq  t_0$, and its indexed family of defining predicates (invariants/axioms) $\props(x) \ttdefeq  p_0$ satisfied by the underlying frame $\frameobj(x) \ttdefeq (x_0 \ttcolons  t_0)$.
    \item \emph{Bilateral Transparency of Attribution in Membership and Action:} The proposed attribution axioms require attributed collections to retain the members of their carrier, and attributed processes to retain their action. Thus, in this architecture, a structure $x \ttdefeq ((X \ttcolons t_0) \ttcolons p_0)$ inherits the carrier members directly, without a separate coercion operation.
    \item \emph{Interface Projection (Reducts) and Refinement (Specializations):} Restricting the attribute scheme from $I$ to $J \ttle  I$ (\emph{reducts} $x\ttbar _{(J, L)}$, e.g., projecting a ring to its additive abelian group) and extending the axiom scheme $K$ (\emph{specializations}, e.g., refining a ring to a commutative ring) are internal projection operations on objects.
    \item \emph{Common notation for homomorphism conditions and factorizations:} For the listed examples, we express homomorphism conditions through lax ordered-hom squares and present the coimage-to-image comparison using concrete factorization terminology \cite{barr_rel, hofmann, pratt, adamek, herrlich, wyler}. These are common formulations of familiar constructions, not claims of new abstract categorical results.
\end{enumerate}

These choices are implemented through a combinator notation designed for the
multiparadigm setting: it must
represent functional application, imperative state and transition,
relational and logical predicates, object and module signatures, and
concurrent processes in one grammar. Throughout this work, definitions,
constructors, and equations use a combinator notation ($\mtt{is}$, $\tteq $, $\ttle $, $\ttcolons $, $\ttll $, $\prodmor$, $\pair$, $\copair$, $\glue$, $\Supp$, $\NCod$), with a universe-indexed grammar, typing judgments, and constructor interpretation given in Section \ref{section.formal-syntax}. The notation is intended to support three aims:
\begin{enumerate}
    \item \emph{Replacing variable-binding set-builder comprehension with explicit combinators:} Standard mathematical notation relies on metalinguistic set-builder expressions $\{x \ttin  X \mid \Phi(x)\}$, which presuppose a syntax of formulas $\Phi(x)$ and bound variables. Because we wish to construct formal languages and deductive systems as objects inside the framework (Example \ref{example.main.9}), subcollections and morphisms in our axiomatic base are constructed from explicit combinators (such as fibers $\fib[f](y)$, predicate supports $\Supp[p]$, natural codomains $\NCod(f)$, compatible process gluings $\glue[\mathcal{A}]$, and fibered products $\FibProd[f, g]$) rather than unrestricted set-builder comprehension.
    \item \emph{Disambiguation of overloaded operations and type levels:} Classical notation often uses the same symbol across distinct type levels (for instance, writing $f(A)$ for the direct image of a subset, $f^{-1}$ for both the inverse function and the pre-image operator on power sets, and $(X, \mathcal{T})$ for a topological space while writing $x \ttin (X, \mathcal{T})$). In our combinator notation, application $f(x)$, first-order direct image $\img[\multi[f]](U)$, and higher-order contravariant transport $\coimg[f, n](V)$ have distinct, explicit signatures.
    \item \emph{Direct correspondence with formal specification languages:} Writing constructors in a curried/indexed functional grammar ($\mtt{op}[i]$, $\mtt{iter}[n][s]$, $\mtt{cl}[\mathcal{M}](A)$) ensures a transparent correspondence between the mathematical proofs in this paper and machine-parseable specification repositories.
\end{enumerate}

\begin{rem}[Pre-Logical Aim and Mathematical Metalanguage]\label{rem.1.prelogical}
AF is intended to be pre-logical in the sense that it aims to provide a language in which logical systems, grammars, and formal languages can themselves be represented as attributed objects (Example \ref{example.main.9}), rather than treating one object-level logic as primitive. Section \ref{section.formal-syntax} gives a typed core and universe-indexed interpretation of the constructor families used in this paper. The exposition still uses ordinary mathematical English and standard logical notation as its metalanguage. The identifiers $\mtt{not}$, $\mtt{and}$, $\mtt{or}$, $\mtt{imp}$, $\mtt{iff}$, $\mtt{forall}_X$, and $\mtt{exists}_X$ denote internal operations into $\Bool$ (Section \ref{section.construction-axioms}, Formation Rule (F7), and Definition \ref{defn.2.14}(4)). Thus the pre-logical claim is an architectural aim, not a claim that this paper's metalanguage is itself logic-free. A complete concordance is provided in Table \ref{table.concordance}.
\end{rem}

\subsection{Guiding Questions}\label{subsection.guiding-questions}

The development is organized around the following questions.

\begin{question}\label{question.1}
How can the proposed attribution constructor be used to present examples such as algebraic systems, higher-order spaces, formal languages, and transition systems, and what primitive axioms suffice for those constructions?
\end{question}

\begin{question}\label{question.2}
For the attribute classes of Definitions \ref{defn.4.3}--\ref{defn.4.3.telescopic}, how can their compatibility conditions be expressed in a common lax-square notation, and which strictness notions correspond to equality?
\end{question}

\begin{question}\label{question.3}
Under what explicit existence and closure assumptions do the constructions in this paper yield Moore closure, equation preservation, and a coimage-to-image comparison for a class of structures?
\end{question}

Questions \ref{question.1}--\ref{question.3} concern Parts I and II.
Questions \ref{question.syntax} and \ref{question.semantics} guide Part III,
and Question \ref{question.multiparadigm} motivates Part IV.

\begin{question}\label{question.syntax}
Which typed sorts, contexts, judgments, and constructor rules suffice to
present AF as a universe-indexed formal theory, and how are the classical
and intuitionistic regimes kept distinct at the level of syntax?
\end{question}

\begin{question}\label{question.semantics}
Under which metatheoretic hypotheses can AF be interpreted in a classical
tagged-set model and in an internal intuitionistic model, and which
relative-consistency and scope statements do these interpretations support?
\end{question}

A broader objective, still work in progress, is to use AF as a semantic
substrate for multiparadigm programming languages. It is guided by the
following question.

\begin{question}\label{question.multiparadigm}
How can AF represent, in one theory, the values, computations, types,
signatures, modules, effects, and proofs of a multiparadigm language, and
which operational, effectful, module-theoretic, and proof-relevant
components remain to be developed?
\end{question}

\subsection{Outline of the Paper}\label{subsection.outline}

Part~I, \emph{Foundations and Basic Theory}, begins with Section \ref{section.foundations}
(Foundations), which states the primitive notions, the basic axioms, and
explanatory remarks. Section \ref{section.basic-constructions} (Basic
Constructions) develops subcollections, processes, morphisms, predicates,
natural numbers, families, relations, universes, and higher-order power
collections.
Section \ref{section.construction-axioms} (Formation and Structural Axioms)
states the formation rules, derived constructions, structural axioms, and
scope restrictions governing those constructions. Section
\ref{section.attributed-objects} develops attributed objects and signature
architecture.

Part~II, \emph{Structural Results}, comprises Sections
\ref{section.4}--\ref{section.related-frameworks}: higher-order transport and
lax-square packaging, universal constructions and preservation,
coimage-to-image comparison and regularity, and the comparison with related
frameworks.

The strategy for Questions \ref{question.1}--\ref{question.3} proceeds in
five thematic stages, corresponding to Sections
\ref{section.attributed-objects}--\ref{section.7}:
\begin{itemize}
    \item \textbf{Attributed objects (Section \ref{section.attributed-objects}):} We define attribute frames, property frames, objects, reducts, specializations, and dependent signature schemes.
    \item \textbf{Transport and lax squares (Section \ref{section.4}):} We define recursive higher-order image and preimage transports. For the finite list of attribute regimes in Definitions \ref{defn.4.3}--\ref{defn.4.3.telescopic}, Proposition \ref{thm.4.5} and Table \ref{table.strictness} express compatibility and exact-square strictness, while Propositions \ref{prop.4.5a.final} and \ref{prop.4.5a.initial} record the corresponding transpose strictness conditions. This is a packaging of those cases, not a representation theorem for arbitrary attributes.
    \item \textbf{Universal constructions (Section \ref{section.5}):} We prove the general Moore-system construction: any Moore family on a collection generates a least closed object above each subobject (Definition \ref{defn.5.3}); operation-stable subobjects and higher-order systems are instances of this result (Proposition \ref{prop.5.4}). We then give the corresponding initial subobject, dependent product, dependent coproduct, and final quotient constructions, with their existence hypotheses stated by attribute regime.
    \item \textbf{Equational preservation (Subsection \ref{subsection.equational-preservation}):} We define an inductive syntax for point-free operational term builders, prove the Point-Free Naturality Lemma (Lemma \ref{lem.6.2}) by structural induction, and deduce both the \textbf{Equational Preservation Theorem} (Theorem \ref{thm.6.3}, establishing closure of equational classes under homomorphic images, substructures, and products---the easy direction of Birkhoff's variety theorem) and a Higher-Order Closure Preservation Theorem (Theorem \ref{thm.6.4}).
    \item \textbf{Factorization and regularity (Section \ref{section.7}):} We prove a three-factorization theorem for each morphism whose kernel quotient and image subobject exist: the morphism factors through a strict concrete epimorphism, a base-bijective comparison map, and a strict concrete monomorphism (Theorem \ref{thm.7.5}). The middle map is an isomorphism exactly under the regularity criterion of Theorem \ref{thm.7.6}; thus the three-factor form records the obstruction to an ordinary two-factor regular epi/mono decomposition.
    \begin{equation}\label{equation.1.2}
    \xymatrix@C=3.6pc@R=2.6pc{
    x \ar[rr]^{f} \ar@{->>}[d]_{\quot[\mtt{ker}[f]]} \ar@{->>}[dr]^{\coeff[f]} & & y \\
    \Quot(x, \mtt{ker}[f]) \ar[r]_-{\core[f]} & \img(f) \ar@{^{(}->}[ur]_{\inc[\img(f), y]} &
    }
    \end{equation}
    where the first and last maps are strict in the concrete sense defined in Section \ref{section.7}, and the middle comparison is bijective on bases. We relate this comparison to regularity under the hypotheses of Theorem \ref{thm.7.6}; we do not claim a new abstract factorization system.
\end{itemize}

Part~III, \emph{Formal Syntax, Semantics, and Metatheoretic Transport},
comprises Sections
\ref{section.formal-syntax}--\ref{section.forgetting}. Section
\ref{section.formal-syntax} answers Question \ref{question.syntax} by fixing
the typed syntax and judgments; Section \ref{section.tagged-model} constructs
the classical tagged-set model and proves relative consistency for the
repaired theory; Section \ref{section.intuitionistic-model} gives the
internal intuitionistic tagged-entity model; and Section
\ref{section.forgetting} develops forgetful projections and transport of
AF-universe structure.

Part~IV, \emph{Examples and Scope}, comprises
Sections \ref{section.examples}--\ref{section.limitations}. Section
\ref{section.examples} presents the examples, and Section
\ref{section.limitations} records scope, limitations, and open questions.
Question \ref{question.multiparadigm} is not settled in this paper; it
motivates the framework and defines the direction of ongoing work.

\part{Foundations and Basic Theory}

\section{Foundations}\label{section.foundations}

This section states the primitive notions, axioms, and remarks that form
the foundation of AF. It introduces the ontological categories, the
primitive relations and operations, the distinguished primitive entities,
the basic and additional axiom groups, and the explanatory remarks that
govern their use.

\subsection{Primitive Notions}\label{subsection.2.1}
This subsection declares the primitive ontology of AF and fixes notation.
It introduces ontological categories, primitive relations, primitive
operations, and the distinguished primitive entities. Properties of these
notions are not assumed here; they are stated as axioms in Subsection
\ref{subsection.basic-axioms}.

\subhead{Ontological categories}
\begin{enumerate}
\item \emph{Entities:} the primitive atomic concept. Everything that is
considered in AF is an entity. Generic entities are denoted by lowercase
letters
\[
x,y,z,\ldots
\]
\item \emph{Collections:} the primitive agglomerate concept. A collection is
an entity capable of having members.\label{prim.collections} Generic collections are denoted by
uppercase letters
\[
X,Y,Z,\ldots
\]
\item \emph{Processes:} the primitive procedural concept. A process is an
entity capable of acting on entities. Generic processes are denoted by
\[
f,g,h,\ldots
\]
\end{enumerate}
Collections and processes are also entities: they may occur as members of
collections and as arguments of processes. The three words describe
ontological roles, not disjoint carriers. Identification is nevertheless
asserted only between terms of the same role; its reflexivity, symmetry,
and transitivity are axioms (A1)--(A3), and its compatibility
with membership and applicability is stated in axioms (A20) and
(A4) of Subsection \ref{subsection.basic-axioms}.

\subhead{Primitive relations}
\begin{enumerate}
\item \emph{Identification} $\mathrel{\mtt{is}}$: a relation between
entities. If $x\mathrel{\mtt{is}}y$, we say that $x$ is \emph{identified}
with $y$. Identification is asserted only between terms of the same
ontological category. We write $x\mathrel{\mathtt{!is}}y$ for its negation.
\item \emph{Membership} $\ttin$: a relation between entities and
collections. If $x\ttin X$, we say that $x$ \emph{is a member of} $X$. We write
$x\ttnotin X$ for its negation. Membership is irreflexive; its irreflexivity and the empty and unitary
clauses are axioms (A21)--(A24), and its compatibility with
identification is axiom (A20).
\item \emph{Application} $\ttsim$: a relation between processes and
entities. If $f\ttsim x$, we say that $x$ is \emph{processable} by $f$, or
that $f$ is \emph{applicable} to $x$. We write $f\ttnsim x$ for the
negation of applicability. The value of the evaluation operation at the pair
$(f,x)$ is written $f(x)$; when $f\ttsim x$, this is the result of applying
$f$ to $x$.
\item \emph{Dependency} $\prec$: a relation between entities. If
$a\prec b$, we say that $a$ is an \emph{evaluation dependency} of $b$.
\end{enumerate}

\subhead{Primitive operations}
\begin{itemize}
\item \emph{Attribution:} the foundational operation representing
structure. If $x,a$ are entities, the new entity
\[
z\ttdefeq x\ttcolons a
\]
is obtained from $x$ by \emph{attaching} the attribute $a$; equivalently,
$x\ttcolons a$ is $x$ \emph{endowed with} $a$.
\item \emph{Application evaluation:} a total operation assigning to every
process $f$ and entity $x$ an entity $f(x)$. When $f\ttsim x$, this entity is
the \emph{result} of applying $f$ to $x$, also called the \emph{returning
value} of $f$ at $x$.
\end{itemize}

\subhead{Pure collections}
A collection $X$ is \emph{pure} if there are no collection $Y$ and entity
$a$ such that $X\mathrel{\mtt{is}}(Y\ttcolons a)$.

\subhead{Distinguished primitive entities}
The following entities are declared as part of the primitive vocabulary.
Their characteristic properties are axioms in Subsection
\ref{subsection.basic-axioms}.
\begin{enumerate}
\item $\mtt{True}$: an entity, representing \emph{truth}.
\item $\mtt{False}$: an entity, representing \emph{untruth}.
\item $\Null$: an entity, representing \emph{absence of a result}.\label{prim.null}
\item $\Empty$: a collection with no members, representing
\emph{inexistence}.\label{prim.empty}
\item $\Nat$: a collection, representing \emph{numbers}.\label{prim.nat}
\item $0$: an entity intended as the initial number.
\item $\mtt{succ}$: a process intended to act on numbers.
\end{enumerate}
Nothing else is primitive. Every further collection, process, tuple,
product, power, quotient, frame, object, or class is constructed from these
notions by the definitions and axiom schemas below.

\subsection{Basic Axioms}\label{subsection.basic-axioms}
The following axioms are stated entirely in the primitive vocabulary of
Subsection \ref{subsection.2.1}. They require no definition of morphisms,
graphs, tuples, or canonical representatives.

\begin{axiom}[Identification]
Identification is an equivalence relation on the entities of each
ontological role:
\begin{enumerate}[leftmargin=4em,labelindent=1em,labelwidth=2.5em,labelsep=0.5em]
\item[(A1)] \emph{Reflexivity.} For every entity $x$,
\[
x\mathrel{\mtt{is}}x.
\]
\item[(A2)] \emph{Symmetry.} For all entities $x,y$,
\[
x\mathrel{\mtt{is}}y\text{ implies } y\mathrel{\mtt{is}}x.
\]
\item[(A3)] \emph{Transitivity.} For all entities $x,y,z$,
\[
x\mathrel{\mtt{is}}y\ \text{and}\ y\mathrel{\mtt{is}}z
\text{ implies } x\mathrel{\mtt{is}}z.
\]
\end{enumerate}
\end{axiom}

\begin{samepage}
\begin{axiom}[Application]
Applicability is compatible with identification, irreflexive, and
domain-bounded.
\begin{enumerate}[leftmargin=4em,labelindent=1em,labelwidth=2.5em,labelsep=0.5em]
\item[(A4)] \emph{Compatibility with applicability.} For all processes
$f,g$ and entities $x,y$,
\[
f\mathrel{\mtt{is}}g\ \text{and}\ x\mathrel{\mtt{is}}y
\ \text{and}\ f\ttsim x
\text{ implies } g\ttsim y.
\]
\item[(A5)] \emph{Irreflexivity.} For every process $f$,
\[
f\ttnsim f.
\]
\item[(A6)] \emph{Domain-boundedness.} For every process $f$ there is a collection $X$ such that,
for every entity $x$,
\[
f\ttsim x\text{ implies }x\ttin X.
\]
\end{enumerate}
\end{axiom}
\end{samepage}

\begin{samepage}
\begin{axiom}[Evaluation]
Evaluation is compatible with identification and returns $\Null$ outside
the applicability relation:
\begin{enumerate}[leftmargin=4em,labelindent=1em,labelwidth=2.5em,labelsep=0.5em]
\item[(A7)] \emph{Compatibility of evaluation.} For all processes
$f,g$ and entities $x,y$,
\[
f\mathrel{\mtt{is}}g\ \text{and}\ x\mathrel{\mtt{is}}y
\text{ implies } f(x)\mathrel{\mtt{is}}g(y).
\]
\item[(A8)] \emph{Undefined evaluation.} For every process $f$ and
entity $x$,
\[
f\ttnsim x\text{ implies } f(x)\mathrel{\mtt{is}}\Null.
\]
\end{enumerate}
\end{axiom}
\end{samepage}

\begin{axiom}[Dependency]
The dependency relation is invariant under identification, contains the
structural dependencies of processes and attributed entities, and is
strictly well founded.
\begin{enumerate}[leftmargin=4em,labelindent=1em,labelwidth=2.5em,labelsep=0.5em]
\item[(A9)] \emph{Identification congruence.} For all entities $x,x',z,z'$,
\[
x\mathrel{\mtt{is}}x'\ \text{and}\ z\mathrel{\mtt{is}}z'
\text{ implies }
\bigl(x\prec z\text{ if and only if }x'\prec z'\bigr).
\]
\item[(A10)] \emph{Domain dependency.} For every process $f_0$ and collection $D$, if
\[
x\ttin D\text{ if and only if }f_0\ttsim x
\]
for every entity $x$, then $D\prec f_0$.
\item[(A11)] \emph{Left attribution dependency.} For all entities $e,a$,
\[
e\prec(e\ttcolons a).
\]
\item[(A12)] \emph{Right attribution dependency.} For all entities $e,a$,
\[
a\prec(e\ttcolons a).
\]
\item[(A13)] \emph{Well-foundedness.} The relation $\prec$ is strictly well founded.
\end{enumerate}
\end{axiom}

\begin{axiom}[Attribution]
Attribution is injective, transparent for membership, and preserves
process action.
\begin{enumerate}[leftmargin=4em,labelindent=1em,labelwidth=2.5em,labelsep=0.5em]
\item[(A14)] \emph{Attribution injectivity.} For all entities $x,y,a,b$,
\[
(x\ttcolons a)\mathrel{\mtt{is}}(y\ttcolons b)
\text{ if and only if }
x\mathrel{\mtt{is}}y\ \text{and}\ a\mathrel{\mtt{is}}b.
\]
\item[(A15)] \emph{Collection transparency.} For every collection $X$, entity $a$, and entity $z$,
\[
z\ttin(X\ttcolons a)\text{ if and only if } z\ttin X.
\]
\item[(A16)] \emph{Pure annotation transparency.} For every pure collection $X$, entities $z,b$,
\[
(z\ttcolons b)\ttin X\text{ if and only if } z\ttin X.
\]
\item[(A17)] \emph{Attribution of a process.} For every process $f$ and
entity $a$, $(f\ttcolons a)$ is a process.
\item[(A18)] \emph{Applicability transparency.} For every process $f$,
entity $a$, and entity $w$,
\[
(f\ttcolons a)\ttsim w
\text{ if and only if }
f\ttsim w.
\]
\item[(A19)] \emph{Output transparency.} For every process $f$, entity
$a$, and entity $w$,
\[
(f\ttcolons a)(w)\mathrel{\mtt{is}}f(w).
\]
\end{enumerate}
\end{axiom}

\begin{samepage}
\begin{axiom}[Membership]
Membership is compatible with identification, irreflexive, and the basic
collections $\Empty$ and $\Unit[x]$ have their stated members:
\begin{enumerate}[leftmargin=4em,labelindent=1em,labelwidth=2.5em,labelsep=0.5em]
\item[(A20)] \emph{Compatibility with membership.} For all entities
$x,y$ and every collection $X$,
\[
x\ttin X\ \text{and}\ y\mathrel{\mtt{is}}x
\text{ implies } y\ttin X.
\]
\item[(A21)] \emph{Irreflexivity of membership.} For every collection
$X$,
\[
X\ttnotin X.
\]
\item[(A22)] \emph{Empty collection.} For every entity $x$,
\[
x\ttnotin\Empty.
\]
\item[(A23)] \emph{Existence of unitary collections.} For every entity
$x$ there is a collection $\Unit[x]$ such that, for every entity $y$,
\[
y\ttin\Unit[x]\text{ implies }y\mathrel{\mtt{is}}x.
\]
\item[(A24)] \emph{Membership in a unitary collection.} For all entities
$x,y$,
\[
y\mathrel{\mtt{is}}x\text{ implies }y\ttin\Unit[x].
\]
\end{enumerate}
\end{axiom}
\end{samepage}

\begin{samepage}
\begin{axiom}[Values]
The distinguished values cannot be identified:
\begin{enumerate}[leftmargin=4em,labelindent=1em,labelwidth=2.5em,labelsep=0.5em]
\item[(A25)] $\Null\mathrel{\mathtt{!is}}0$.
\item[(A26)] $\Null\mathrel{\mathtt{!is}}\mtt{True}$.
\item[(A27)] $\Null\mathrel{\mathtt{!is}}\mtt{False}$.
\item[(A28)] $\mtt{True}\mathrel{\mathtt{!is}}\mtt{False}$.
\end{enumerate}
\end{axiom}
\end{samepage}

\begin{axiom}[Numbers]
The collection $\Nat$ is the domain of successor, contains $0$, is closed
under successor, and has injective successor with no zero value:
\begin{enumerate}[leftmargin=4em,labelindent=1em,labelwidth=2.5em,labelsep=0.5em]
\item[(A29)] $0\ttin\Nat$.
\item[(A30)] \emph{Applicability of successor.} For every entity $n$,
\[
n\ttin\Nat\text{ implies }\mtt{succ}\ttsim n.
\]
\item[(A31)] \emph{Closure of successor.} For every entity $n$,
\[
n\ttin\Nat\text{ implies }\mtt{succ}(n)\ttin\Nat.
\]
\item[(A32)] \emph{Domain of successor.} For every entity $x$,
\[
\mtt{succ}\ttsim x\text{ implies } x\ttin\Nat.
\]
\item[(A33)] \emph{Injectivity of successor.} For all entities $n,m$,
\[
n\ttin\Nat\ \text{and}\ m\ttin\Nat\ \text{and}\
\mtt{succ}(n)\mathrel{\mtt{is}}\mtt{succ}(m)
\text{ implies } n\mathrel{\mtt{is}}m.
\]
\item[(A34)] \emph{Nonzeroness of successor.} For every entity $n$,
\[
n\ttin\Nat\text{ implies }\mtt{succ}(n)\mathrel{\mathtt{!is}}0.
\]
\end{enumerate}
\end{axiom}

\subsection{Remarks on the Axioms}\label{subsection.axiom-remarks}
The following remarks explain consequences and scope of the axiom
enuntiates. They are not additional axioms.

\begin{rem}[Null, Void, and Empty]\label{rem.null-void-empty}
The primitive entity $\Null$ is the default value of the total evaluation
operation outside the applicability relation. The implication is one-way:
a defined application may also return $\Null$, so applicability remains the
primitive definedness judgment and is not identified with non-nullness.
$\Null$ is not the empty collection: it is an entity, whereas $\Empty$ is
the collection with no members. The derived collection
\[
\Void\ttdefeq\Unit[\Null]
\]
has exactly one member, namely $\Null$. Thus $\Void$ is a singleton, not an
empty collection; the notation $\Void$ records the null result type, while
$\Empty$ remains available for empty supports, empty unions, and empty
subcollections. In particular, $\Maybe(Y)=\Coprod(Y,\Void)$ has
$\mtt{none}=\inj[1](\Null)$ as its undefined branch. The Boolean collection
$\Bool$ is likewise not primitive; it is defined by
$\Union(\Unit[\mtt{True}],\Unit[\mtt{False}])$.
\end{rem}

\begin{rem}[Distinction Between Intensional Identity and Extensional Equality]\label{rem.2.2}
In this system, equality of collections $X_0\tteq X_1$ and equality of
processes/functions $f\tteq g$ are defined extensional comparisons, not the
primitive identification $\mathrel{\mtt{is}}$. In a typed collection
context, membership equivalence (Definition
\ref{defn.membership-equivalence}) is the setoid equality used for
membership, products and function extensionality; it does not identify
$x,y$ under $\mathrel{\mtt{is}}$. Thus two entities may remain intensionally
distinct while having the same membership class. In
particular, if $X$ is a collection and $a\mathrel{\mathtt{!is}}b$, then
$(X\ttcolons a)\mathrel{\mathtt{!is}}(X\ttcolons b)$, yet both attributed
collections have the same membership payload and are extensionally equal
to $X$.
\end{rem}

\begin{rem}[Dependency Strategy and the Unsafe Membership Edges]\label{rem.proc1.key-refinement}
The relation \(\prec\) is primitive. It is not defined by the obvious
clauses
\[
x\ttin X\text{ implies }x\prec X,
\qquad
f\ttsim x\text{ implies }x\prec f,
\]
because those clauses are inconsistent with attribution transparency and
the structural dependency axioms. Let \(X=\Unit[0]\), \(B=\Unit[X]\), and
\(e=0\ttcolons B\). Then \(X\ttin B\), and \(e\ttin X\) by transparency;
the raw membership clause gives \(X\prec B\) and \(e\prec X\), while A12
gives \(B\prec e\). Hence
\[
e\prec X\prec B\prec e,
\]
a finite \(\prec\)-cycle.

The raw output clause is equally unsafe. For \(f=\id[X]\) and
\(e=0\ttcolons f\), one has \(e\ttin X\) and \(f(e)=e\), while A12 gives
\(f\prec e\); the raw output clause \(f(e)\prec f\) gives
\(e\prec f\), hence \(f\prec e\prec f\).

Even unrestricted monotonicity of \(\prec\) along membership is unsafe. In
the first example, \(B\prec e\) and \(e\ttin X\) would give \(B\prec X\);
then \(X\ttin B\) and \(B\prec X\) would give \(B\prec B\).

The key-based alternative replaces the raw member by a lower-rank key
\(q_X(x)\), and the raw output by an output key
\(q_{\operatorname{out}(f)}(f(x))\). The keyed edges are well founded because
the keys are codes of lower rank than the collections and processes that
contain them. In the tagged model these keys are supplied by descriptor and
support data, and the rank decrease is proved in the model. The present
object theory does not postulate \(q_X\): it keeps only the primitive
well-founded relation \(\prec\), identification congruence, and the safe
domain and attribution dependencies. The key-based dependencies are realized
in the model rather than assumed as object-language primitives. This
separates the abstract dependency interface from its concrete key-based
realization and avoids making an undefined key function part of the
foundation.

The same caution applies to raw graph descriptions. The set-builder formula
for a graph fails on annotations: for \(A=\Bool\) and \(f=\id[A]\), the
transparency clauses put every \(\mtt{True}\ttcolons a\) in \(A\), so the raw
pairs \((\can(\mtt{True}),f(\mtt{True}\ttcolons a))\) give multiple outputs
at one canonical input. The model therefore uses normalized input and output
keys, as in Remark \ref{rem.canonical-graph}; process equality on a typed source
is equality in the declared output setoid, while primitive identity remains
literal code identity.
\end{rem}

\section{Basic Constructions}\label{section.basic-constructions}
This section develops the basic constructions of AF: subcollections,
processes, morphisms, predicates, natural numbers, families, relations,
universes, and formation restrictions. These constructions supply the
extensional equality and domain- and codomain-bounded formation rules used
by the later development.

Unless explicitly stated otherwise, we work in the classical Boolean regime
of Remark \ref{rem.2.27}(2): every collection $X$ in the ambient universe
satisfies $\Dec(X)\tteq\Pow(X)$, every subcollection has a characteristic
predicate, and totalization gives $\Map(X,Y)=_{\mtt{iso}}\Mor(X,\Maybe(Y))$.
Statements intended for the intuitionistic regime are marked as such.

\subsection{Constructions with Subcollections}\label{subsection.subcollections}
The following definitions introduce subcollections, their basic Boolean
operations, and systems of subcollections. They are constructions from the
primitive notions, not additional axioms.

Throughout, when a subcollection \(S\le X\) is described by a property of
the members of \(X\), the description abbreviates the support
\(S\ttdefeq\Supp[p]\) of a predicate \(p\in\Pred(X)\) that holds exactly on
those members (Definition \ref{defn.2.14}); in the intuitionistic regime
one uses the \(\Omega\)-valued support of Section \ref{subsection.guardrails}.
This is the only separation principle used. In particular, phrases such as
``the collection whose members are ...'' below are not comprehension terms.

\begin{defn}[Subcollection and Collection Equality]\label{defn.2.1}
Let $X_0$ and $X_1$ be collections.
\begin{enumerate}
\item A \emph{typed subcollection} of $X_1$, written $X_0\ttle X_1$, has
the same entity descriptor $\sigma$ as $X_1$ and a support included in
$S_{X_1}$:
\[
X_0\ttle X_1
\text{ if and only if }
S_{X_0}\ttle S_{X_1}
\]
in that common descriptor. A collection with a different descriptor may be
extensionally included without being a typed subcollection.
\item $X_0$ and $X_1$ are \emph{extensionally equal}, written
$X_0\tteq X_1$, if
\[
x\ttin X_0\text{ if and only if } x\ttin X_1
\]
for every entity in the ambient level.
\item $X_0$ is a \emph{proper typed subcollection} of $X_1$, written
$X_0\ttlt X_1$, if $X_0\ttle X_1$ and $X_0\ttneq X_1$.
\end{enumerate}
\end{defn}

\begin{defn}[Binary Union, Intersection, Complement, and Disjointness]\label{defn.2.3}
Let $X$, $X_0$, and $X_1$ be collections.
\begin{enumerate}
\item The \emph{union} $\Union(X_0,X_1)$ has membership
\[
x\ttin\Union(X_0,X_1)
\text{ if and only if }
x\ttin X_0\ \text{or}\ x\ttin X_1.
\]
\item The \emph{intersection} $\Inter(X_0,X_1)$ has membership
\[
x\ttin\Inter(X_0,X_1)
\text{ if and only if }
x\ttin X_0\ \text{and}\ x\ttin X_1.
\]
We say that $X_0$ and $X_1$ are \emph{disjoint} if
$\Inter(X_0,X_1)\tteq\Empty$.
\item Given $X_0\ttle X$, the \emph{complement} $\Compl(X_0,X)$ is the
subcollection of $X$ with
\[
x\ttin\Compl(X_0,X)
\text{ if and only if }
x\ttin X\ \text{and}\ x\ttnotin X_0.
\]
\end{enumerate}
For a typed carrier $X$, write $\Empty_X\ttdefeq\Compl(X,X)$. When $X$ is
clear from context, we write $\Unit[x]$ for the singleton with descriptor
inherited from $X$.
\end{defn}

\begin{defn}[Boolean Collection]\label{defn.bool}
The Boolean collection is defined by
\[
\Bool\ttdefeq\Union(\Unit[\mtt{True}],\Unit[\mtt{False}]).
\]
Consequently,
\[
z\ttin\Bool
\text{ if and only if }
\bigl(z\mathrel{\mtt{is}}\mtt{True}\ \text{or}\
z\mathrel{\mtt{is}}\mtt{False}\bigr).
\]
Canonical Boolean truth is the relation
\[
b\mathrel{\mtt{is}}_{\Bool}\mtt{True}
\text{ if and only if }
\can(b)\mathrel{\mtt{is}}\mtt{True}.
\]
\end{defn}

\begin{defn}[Null Collection]\label{defn.void}
The \emph{null collection} is
\[
\Void\ttdefeq\Unit[\Null].
\]
It is a singleton whose sole member is $\Null$. It is not the empty
collection $\Empty$.
\end{defn}

\begin{defn}[Power Collection, Systems, Agglutination, and Co-agglutination]\label{defn.2.4}
Let $X$ be a collection.
\begin{enumerate}
\item The \emph{power collection} $\Pow(X)$ has as canonical unattributed
members the typed subcollections of $X$:
\[
A\ttin\Pow(X)\text{ if and only if } A\ttle X.
\]
The \emph{strict power collection} $\SPow(X)$ is the bounded support of
the predicate $p_{\neq0}\ttin\Pred(\Pow(X))$ with
$p_{\neq0}(A)\mathrel{\mtt{is}}_{\Bool}\mtt{True}$ if and only if
$A\ttneq\Empty_X$.
\item A collection $\mathcal S$ whose members are collections is a
\emph{system of collections}. A subcollection
$\mathcal S\ttle\Pow(X)$ is a system of subcollections of $X$.
\item The \emph{agglutination} $\Agg[\mathcal S]\ttle X$ is defined by
\[
x\ttin\Agg[\mathcal S]
\text{ if and only if }
\text{there exists }A\ttin\mathcal S\text{ with }x\ttin A.
\]
\item The \emph{co-agglutination} $\Coagg[\mathcal S,X]\ttle X$ is defined
by
\[
x\ttin\Coagg[\mathcal S,X]
\text{ if and only if }
x\ttin X\ \text{and for every }A\ttin\mathcal S,\ x\ttin A.
\]
\end{enumerate}
\end{defn}

\begin{defn}[Membership Equivalence]\label{defn.membership-equivalence}
Let $Y$ be a collection and let $y,y'\ttin Y$. We write
\[
y\sim_Y y'
\]
if and only if
\[
y\ttin S\text{ if and only if }y'\ttin S
\]
for every subcollection $S\ttin\Pow(Y)$.
\end{defn}

\subsection{Processes, Applications, Mappings, and Bilateral Confinement}\label{subsection.processes}

We now introduce the hierarchy of operational processes in step-by-step order, observing the \emph{Principle of Bilateral Confinement} (Section \ref{subsection.guardrails}(5)): concepts that fix only a domain or origin without bounding the codomain or target ($f: X \to \text{?}$ and $f: X \nrightarrow \text{?}$) qualify individual processes as \emph{open concepts}, whereas bounding both input and output forms the collections $\Mor(X, Y)$ and $\Map(X, Y)$.

\begin{defn}[Domain, Natural Domain, Origin, and Process Equality]\label{defn.2.5}
Let $f$ and $g$ be processes and let $X$ be a collection.
\begin{enumerate}
    \item \emph{Domain:} We say that $X$ is a \emph{domain} for $f$ (or that $f$ is \emph{applicable on} $X$) if $f \ttsim  x$ for every $x \ttin  X$.
    \item \emph{Natural Domain:} If the entities $x$ to which $f$ is applicable form a collection, that collection is called the \emph{natural domain} of $f$ and denoted by $\NDom(f)$ ($x \ttin  \NDom(f)$ if and only if $f \ttsim  x$). Thus $X$ is a domain for $f$ if and only if $X \ttle  \NDom(f)$, and $\NDom(\mtt{nill}) \tteq  \Empty$.
    \item \emph{Origin:} We say that $X$ is an \emph{origin} (or \emph{source}) for $f$ (or that $f$ is \emph{mappable on} $X$) if $X$ contains some domain $D \ttle  X$ of $f$.
    \item \emph{Equality of Processes on a Collection ($f \tteq _X g$):}
    Let $f,g$ be processes taking values in a common collection $Y$. Define
    $f \tteq_X g$ if and only if both are defined on $X$ and
    \[
    f(x)\sim_Y g(x)
      \qquad\text{for every }x\ttin X,
    \]
    where $\sim_Y$ is membership equivalence in $Y$ (Definition
    \ref{defn.membership-equivalence}). Thus equality is pointwise in the
    declared output setoid; it is contextual equality of process outputs,
    not a new global identity relation on entities; primitive identity
    remains literal $\mtt{is}$.
    \item \emph{Restriction:} For any collection $S$, the \emph{restriction} of $f$ to $S$ is the process $\rest[f, S]$ (written $f\ttbar _S$) such that $f\ttbar _S \ttsim  x$ if and only if ($x \ttin  S$ and $f \ttsim  x$), with $(f\ttbar _S)(x) \ttdefeq  f(x)$.
\end{enumerate}
\end{defn}

\begin{defn}[Application, Natural Codomain, and Codomain]\label{defn.2.6}
Let $X$ and $Y$ be collections.
\begin{enumerate}
    \item An \emph{application} on $X$, written $f: X \to \text{?}$, is a process $f_0$ endowed with $X$ as an attributed domain: $f \ttdefeq  (f_0 \ttcolons  X)$, where $X$ is a domain for $f_0$. We write $\Dom(f) \ttdefeq  X$. Two applications $f, g$ are \emph{equal} ($f \tteq  g$) if $\Dom(f) \tteq  \Dom(g)$ and $f \tteq _{\Dom(f)} g$. (Note that ``application on $X$'' is an open concept; a collection of applications is formed only when a codomain $Y$ is also specified as in Definition \ref{defn.2.7}(3)).
    \item Given an application $f: X \to \text{?}$, its \emph{natural codomain} (or \emph{image}) is the collection $\NCod(f)$ whose members are all the values of $f$ on $X$ ($y \ttin  \NCod(f)$ if and only if there exists $x \ttin  X$ such that $f(x) \tteq  y$ when both $f(x)$ and $y$ are pure collections or both are domain-attributed processes, $f(x) \tteq _{\mtt{obj}} y$ when both are frames/objects in a frame or class collection, and $\can(f(x)) \mathrel{\mtt{is}}  \can(y)$ otherwise).
    \item A collection $Y$ is a \emph{codomain} for an application $f: X \to \text{?}$ if $\NCod(f) \ttle  Y$ (that is, $x \ttin  X$ implies $f(x) \ttin  Y$).
\end{enumerate}
\end{defn}

\begin{defn}[Map, Effective Domain, Effectivation, Function, and Mapping]\label{defn.2.7}
Let $X$ and $Y$ be collections.
\begin{enumerate}
    \item A \emph{map} on $X$, written $f: X \nrightarrow ?$, is a process $f_0$ endowed with $X$ as an attributed origin: $f \ttdefeq (f_0 \ttcolons X)$, where $X$ is an origin for $f_0$. We write $\Source(f) \ttdefeq X$. Two maps $f, g$ are \emph{equal} ($f \tteq g$) if $\Source(f) \tteq \Source(g)$, $\EDom(f) \tteq \EDom(g)$, and $f \tteq_{\EDom(f)} g$.
    \item The \emph{effective domain} of a map $f: X \nrightarrow ?$ is the subcollection $\EDom(f) \ttle X$ of all $x \ttin X$ such that $f \ttsim x$, which is the largest domain for $f$ contained in $X$. The \emph{effectivation} of $f$ is the application
    \[
    \eff(f) \ttdefeq (f\ttbar_{\EDom(f)}) \ttcolons \EDom(f): \EDom(f) \to ?
    \]
    (so $f \tteq g$ for maps if and only if $\Source(f) \tteq \Source(g)$ and $\eff(f) \tteq \eff(g)$).
    \item A \emph{function} (or \emph{morphism}) between $X$ and $Y$, written $f: X \to Y$, is an application $f_0 \ttcolons X$ endowed with $Y$ as an attributed codomain,
    \[
    f \ttdefeq ((f_0 \ttcolons X) \ttcolons Y),
    \]
    where $\Dom(f) \tteq X$ and $\Cod(f) \ttdefeq Y$ satisfies $\NCod(f) \ttle Y$. A typed morphism is extensional on the source setoid: $x\sim_X x'$ implies $f(x)\sim_Y f(x')$. Let $\Mor(X, Y)$ (or $\Func(X, Y)$) denote the bilaterally confined collection whose members are such morphisms between $X$ and $Y$. Two functions $f, g$ are \emph{equal} ($f \tteq g$) if $\Dom(f) \tteq \Dom(g)$, $\Cod(f) \tteq \Cod(g)$, and $f \tteq_{\Dom(f)} g$.
    \item A \emph{mapping} between $X$ and $Y$, written $f: X \nrightarrow Y$, is a map $f_0 \ttcolons X$ endowed with $Y$ as an attributed \emph{target} ($\Target(f) \ttdefeq Y$), where $Y$ is a codomain for $\eff(f)$ (so $\NCod(f) \ttdefeq \NCod(\eff(f))$ satisfies $\NCod(f) \ttle Y$). Its evaluator is extensional on its effective domain with respect to $\sim_X$ and $\sim_Y$. Let $\Map(X, Y)$ denote the bilaterally confined collection whose members are such mappings between $X$ and $Y$. Two mappings $f, g$ are \emph{equal} ($f \tteq g$) if $\Source(f) \tteq \Source(g)$, $\Target(f) \tteq \Target(g)$, and $\eff(f) \tteq \eff(g)$.
\end{enumerate}
\end{defn}

\begin{defn}[Corestriction, Co-effectivation, Identity, Inclusion, and Composition]\label{defn.2.8}
Let $X$, $Y$, $W$, and $Z$ be collections.
\begin{enumerate}
    \item Given $f: X \to Y$ and $S \ttle  Y$ with $\NCod(f) \ttle  S$, the \emph{corestriction} of $f$ to $S$ is the function $\corest(f, S): X \to S$ obtained by endowing the application $(f\ttbar _X) \ttcolons  X$ with codomain $S$. The \emph{co-effectivation} of $f$ is $\coeff[f] \ttdefeq  \corest(f, \allowbreak \NCod(f)): X \to \NCod(f)$.
    \item The \emph{identity} on $X$ is the endomorphism $\id[X]: X \to X$ (in $\End(X) \ttdefeq  \Mor(X, X)$) defined by $\id[X](x) \ttdefeq  x$ for all $x \ttin  X$. For $S \ttle  X$, the \emph{inclusion} is $\inc[S, X]: S \to X$ defined by $\inc[S, X](x) \ttdefeq  x$ for all $x \ttin  S$. The \emph{null function} into $X$ is 
\[
\mtt{nill}[X] \ttdefeq  ((\mtt{nill} \ttcolons  \Empty) \ttcolons  X): \Empty \to X
.
\] For $y_0 \ttin  Y$, $\mtt{const}[X, \allowbreak Y](y_0) \ttin  \Mor(X, \allowbreak Y)$ denotes the constant function defined by $\mtt{const}[X, \allowbreak Y](y_0)(x) \ttdefeq  y_0$ for all $x \ttin  X$.
    \item Given processes $f$ and $g$, $f$ is \emph{locally composable} with $g$ at $x$ if $f \ttsim  x$ and $g \ttsim  f(x)$. Their \emph{composition} is the process $(g \ttll  f)$ applicable to $x$ if and only if $f$ is locally composable with $g$ at $x$, with $(g \ttll  f)(x) \ttdefeq  g(f(x))$. If $f: X \to Y$ and $g: W \to Z$ are morphisms with $Y \ttle  W$, their morphism composition is 
\[
(((g \ttll  f)\ttbar _X \ttcolons  X) \ttcolons  Z) \ttin  \Mor(X, \allowbreak Z)
\]
 (also denoted $(g \ttll  f)$, where $Y \tteq  W$ is strict categorical composition and $Y \ttlt  W$ serves as subsumption shorthand for $(g \ttll  \inc[Y, W] \ttll  f)$), with $\Dom(g \ttll  f) \tteq  X$ and $\Cod(g \ttll  f) \tteq  Z$. Composition is associative ($h \ttll  (g \ttll  f) \tteq  (h \ttll  g) \ttll  f$) and satisfies $(f \ttll  \id[X]) \tteq  f \tteq  (\id[Y] \ttll  f)$.
    \item Given a morphism $f: X \to Y$, \emph{post-composition by} $f$ is the morphism $[f \ttll ]: \Mor(Z, X) \to \Mor(Z, Y)$ defined by $[f \ttll ](h) \ttdefeq  (f \ttll  h)$, and \emph{pre-composition by} $f$ is the morphism $[\ttll  f]: \Mor(Y, Z) \to \Mor(X, Z)$ defined by $[\ttll  f](g) \ttdefeq  (g \ttll  f)$.
\end{enumerate}
\end{defn}

\subsection{Morphisms, Cancellation, Regularity, and Multivalued Fibration Duality}\label{subsection.morphisms}

\begin{defn}[Invertibility and Isomorphisms]\label{defn.2.9}
Let $f: X \to Y$ be a morphism between collections $X$ and $Y$.
\begin{enumerate}
    \item A \emph{left inverse} for $f$ is a morphism $r \ttin \Mor(Y, X)$ such that $(r \ttll f) \tteq \id[X]$; we denote by $\mtt{Left}(f) \ttle \Mor(Y, X)$ the collection of all left inverses of $f$. A \emph{right inverse} for $f$ is a morphism $s \ttin \Mor(Y, X)$ such that $(f \ttll s) \tteq \id[Y]$; we denote by $\mtt{Right}(f) \ttle \Mor(Y, X)$ the collection of all right inverses of $f$. A morphism $g \ttin \Mor(Y, X)$ is a \emph{two-sided inverse} for $f$ (so that $f$ is \emph{invertible}) if $f$ is both left and right invertible via $g$. Let
    \[
    \mtt{Inv}(f) \ttdefeq \Inter(\mtt{Left}(f), \mtt{Right}(f))
    \]
    be the collection of all two-sided inverses of $f$.
    \item We say that $f$ is an \emph{isomorphism} ($f \ttin \Iso(X, Y)$) if $\mtt{Inv}(f) \ttneq \Empty$, in which case its two-sided inverse is unique up to $\tteq$. Using the canonical selector on the typed subcollection $\mtt{Inv}(f)\le\Mor(Y,X)$ supplied by Axiom (Canonical Selectors) below, write $\mtt{inv}(f)\ttdefeq\can_{\mtt{Inv}(f)}(g)$ for any $g\ttin\mtt{Inv}(f)$; Axiom (Canonical Selectors) makes this independent of the chosen $g$ up to $\tteq$. We say that $X$ and $Y$ are \emph{isomorphic}, written $X =_{\mtt{iso}} Y$, if $\Iso(X, Y) \ttneq \Empty$.
\end{enumerate}
\end{defn}

\begin{defn}[Monomorphisms, Epimorphisms, Bimorphisms, and Regular Morphisms]\label{defn.2.10}
Let $f \ttin \Mor(X, Y)$ be a morphism between collections $X$ and $Y$.
\begin{enumerate}
    \item \emph{Monomorphism (Left-Cancellable):} We say that $f$ is a \emph{monomorphism} if, for every collection $Z$ and any $g_1, g_2 \ttin \Mor(Z, X)$, $(f \ttll g_1) \tteq (f \ttll g_2)$ implies $g_1 \tteq g_2$. Let $\Mono(X, Y) \ttle \Mor(X, Y)$ denote the collection whose members are monomorphisms between $X$ and $Y$.
    \item \emph{Epimorphism (Right-Cancellable):} We say that $f$ is an \emph{epimorphism} if, for every collection $Z$ and any $h_1, h_2 \ttin \Mor(Y, Z)$, $(h_1 \ttll f) \tteq (h_2 \ttll f)$ implies $h_1 \tteq h_2$. Let $\Epi(X, Y) \ttle \Mor(X, Y)$ denote the collection whose members are epimorphisms between $X$ and $Y$.
    \item \emph{Bimorphism:} We say that $f$ is a \emph{bimorphism} if it is both a monomorphism and an epimorphism. Let
    \[
    \Bi(X, Y) \ttdefeq \Inter(\Mono(X, Y), \Epi(X, Y))
    \]
    denote the collection whose members are bimorphisms between $X$ and $Y$. When $\Bi(X, Y) \ttneq \Empty$, we write $X =_{\mtt{bi}} Y$.
    \item \emph{Regular Morphism:} We say that $f$ is a \emph{regular morphism} if there exist a collection $Z$, an epimorphism $e \ttin \Epi(X, Z)$, and a monomorphism $m \ttin \Mono(Z, Y)$ such that $f \tteq (m \ttll e)$. Let $\Reg(X, Y) \ttle \Mor(X, Y)$ denote the collection whose members are regular morphisms between $X$ and $Y$.
    \item \emph{Injective, Surjective, and Bijective:}
    \begin{enumerate}
        \item We say that $f$ is \emph{injective} if, for all $x_0, x_1 \ttin X$,
        \[
        (x_0, x_1) \ttin \preimg[\multi[\prodmor[f, f]]](\Diag(Y))
        \]
        implies $x_0\sim_X x_1$. Let $\Inj(X, Y) \ttle \Mor(X, Y)$ denote the collection whose members are injective morphisms between $X$ and $Y$.
        \item We say that $f$ is \emph{surjective} if $\NCod(f) \tteq Y$. Let $\Surj(X, Y) \ttle \Mor(X, Y)$ denote the collection whose members are surjective morphisms between $X$ and $Y$.
        \item We say that $f$ is \emph{bijective} if it is both injective and surjective. Let
        \[
        \Bij(X, Y) \ttdefeq \Inter(\Inj(X, Y), \Surj(X, Y))
        \]
        denote the collection whose members are bijective morphisms between $X$ and $Y$.
    \end{enumerate}
\end{enumerate}
\end{defn}

\begin{rem}[Universe-bounded categorical quantifiers]\label{rem.2.10a}
Quantifiers such as ``for every collection $Z$'' in the definitions of
monomorphism, epimorphism, and regular morphism range over the collections
in the named ambient universe $\Univ_n$. If the construction uses $\Univ_n$
itself as a parameter, it is typed in the next universe $\Univ_{n+1}$.
\end{rem}

\begin{defn}[Multivalued Functions, Transposition, and Fibration]\label{defn.2.11}
Let $X$ and $Y$ be collections.
\begin{enumerate}
    \item A \emph{multivalued function} between $X$ and $Y$, written $F: X \Rightarrow Y$, is a morphism $F \ttin \Mor(X, \Pow(Y))$. Let
    \[
    \Multi(X, Y) \ttdefeq \Mor(X, \Pow(Y))
    \]
    denote the collection whose members are multivalued functions between $X$ and $Y$.
    \item The \emph{transpose} of $F: X \Rightarrow Y$ is the multivalued function $\tr[F]: Y \Rightarrow X$ assigning to each $y \ttin Y$ the subcollection $\tr[F](y) \ttin \Pow(X)$ such that, for all $x \ttin X$ and $y \ttin Y$, $x \ttin \tr[F](y)$ if and only if $y \ttin F(x)$. Transposition $\tr: \Multi(X, Y) \to \Multi(Y, X)$ (defined by $\tr(F) \ttdefeq \tr[F]$) satisfies $\tr[\tr[F]] \tteq F$, establishing $\Multi(X, Y) =_{\mtt{iso}} \Multi(Y, X)$.
    \item Given a multivalued function $F: X \Rightarrow Y$:
    \begin{enumerate}
        \item $F$ is \emph{strict} if $F(x) \ttneq \Empty_Y$ for all $x \ttin X$; let $\SMulti(X, Y) \ttle \Multi(X, Y)$ denote the collection whose members are strict multivalued functions.
        \item $F$ is \emph{univalent} if $y_0, y_1 \ttin F(x)$ implies $\Unit[y_0] \tteq \Unit[y_1]$ for all $x \ttin X$; let $\UMulti(X, Y) \ttle \Multi(X, Y)$ denote the collection whose members are univalent multivalued functions.
        \item $F$ is \emph{functional} if it is both strict and univalent (that is, $F(x) \tteq \Unit[y]$ for a unique $y \ttin Y$ up to $\tteq$); let
        \[
        \FMulti(X, Y) \ttdefeq \Inter(\SMulti(X, Y), \UMulti(X, Y))
        \]
        denote the collection whose members are functional multivalued functions.
        \item $F$ is \emph{disjoint} if $\Unit[x_0] \ttneq \Unit[x_1]$ implies $\Inter(F(x_0), F(x_1)) \tteq \Empty$; let $\DMulti(X, Y) \ttle \Multi(X, Y)$ denote the collection whose members are disjoint multivalued functions.
        \item $F$ is \emph{proper} if $\Agg[\NCod(F)] \tteq Y$; let $\PMulti(X, Y) \ttle \Multi(X, Y)$ denote the collection whose members are proper multivalued functions.
        \item $F$ is \emph{cofunctional} if it is both proper and disjoint; let
        \[
        \CMulti(X, Y) \ttdefeq \Inter(\PMulti(X, Y), \DMulti(X, Y))
        \]
        denote the collection whose members are cofunctional multivalued functions.
    \end{enumerate}
    \item Let $\mtt{unit}_Y: Y \to \Pow(Y)$ be the unitarization morphism defined by $\mtt{unit}_Y(y) \ttdefeq \can(\Unit[y]) \ttin \Pow(Y)$, whose image subcollection of singletons is written with brackets as
    \[
    \mtt{unit}[Y] \ttdefeq \NCod(\mtt{unit}_Y) \ttle \SPow(Y).
    \]
    Let $p_{\mtt{sunit}}\ttin\Pred(\Pow(Y))$ be the predicate with
    $p_{\mtt{sunit}}(S)\mathrel{\mtt{is}}_{\Bool}\mtt{True}$ if and only if
    $S\ttneq\Empty_Y$ and $y_0,y_1\ttin S$ implies $y_0\sim_Y y_1$, and put
    \[
    \mtt{sunit}[Y]\ttdefeq\Supp[p_{\mtt{sunit}}]\le\Pow(Y).
    \]
    Then $\mtt{unit}[Y]\le\mtt{sunit}[Y]$, and every
    $g\ttin\FMulti(X,Y)$ satisfies $\NCod(g)\ttle\mtt{sunit}[Y]$ by
    Definition \ref{defn.2.6}(2). The rectification is the morphism
    $\ret_Y:\mtt{sunit}[Y]\to Y$ defined by
    \[
    \ret_Y(S)\ttdefeq\can_Y(y)\quad\text{for any }y\ttin S.
    \]
    It is well defined because any two members of $S$ are
    membership-equivalent, and Axiom (Canonical Selectors) supplies a unique
    canonical representative. It reduces to $\can(y)$ on bare entities and
    pure subcollections. For any morphism $f: X \to Y$, its
    \emph{multivaluation} is the functional multivalued map
    \[
    \multi[f] \ttdefeq (\mtt{unit}_Y \ttll f) \ttin \FMulti(X, Y)
    \]
    ($\multi[f](x) \tteq \Unit[f(x)]$), and its \emph{fibration} is the cofunctional multivalued map
    \[
    \fib[f] \ttdefeq \tr[\multi[f]] \ttin \CMulti(Y, X),
    \]
    which assigns to each $y \ttin Y$ the \emph{fiber} $\fib[f](y) \ttin \Pow(X)$ ($x \ttin \fib[f](y)$ if and only if $y \ttin \Unit[f(x)]$).
\end{enumerate}
\end{defn}

\begin{defn}[Direct Image, Pre-Image, and Multivalued Compositions]\label{defn.2.12}
Let $X$, $Y$, and $Z$ be collections.
\begin{enumerate}
    \item Given $F: X \Rightarrow Y$, its \emph{direct image morphism} $\img[F]: \Pow(X) \to \Pow(Y)$ and \emph{pre-image morphism} $\preimg[F]: \Pow(Y) \to \Pow(X)$ are defined for $A \ttin \Pow(X)$ and $B \ttin \Pow(Y)$ by
    \begin{equation}\label{equation.2.1}
    \begin{aligned}
    \img[F](A) &\ttdefeq \Agg[\NCod(F\ttbar_A)], \\
    \preimg[F](B) &\ttdefeq \img[\tr[F]](B) \quad (\text{so } \preimg[F](B) \tteq \Agg[\NCod(\tr[F]\ttbar_B)]).
    \end{aligned}
    \end{equation}
    In particular, for a morphism $f: X \to Y$, $U \ttin \Pow(X)$, and $V \ttin \Pow(Y)$, we have $\img[\multi[f]](U) \ttin \Pow(Y)$ and $\preimg[\multi[f]](V) \ttin \Pow(X)$, given by
    \begin{align*}
    \img[\multi[f]](U) &\tteq \NCod(f\ttbar_U), \\
    \preimg[\multi[f]](V) &\tteq \img[\fib[f]](V),
    \end{align*}
    so that $x \ttin \preimg[\multi[f]](V)$ if and only if $f(x) \ttin V$.
    \item Given $F: X \Rightarrow Y$ and $G: Y \Rightarrow Z$, their \emph{weak (existential) composition} $(G \ttll_w F): X \Rightarrow Z$ and \emph{strict (universal) composition} $(G \ttll_s F): X \Rightarrow Z$ are defined for each $x \ttin X$ by
    \begin{equation}\label{equation.2.2}
    \begin{aligned}
    (G \ttll_w F)(x) &\ttdefeq \Agg[\NCod(G\ttbar_{F(x)})], \\
    (G \ttll_s F)(x) &\ttdefeq \Coagg[\NCod(G\ttbar_{F(x)}), Z].
    \end{aligned}
    \end{equation}
\end{enumerate}
\end{defn}

\begin{prop}[Fibration Duality]\label{prop.2.13}
Let $X$ and $Y$ be collections. The assignments
\[
\multi:\Mor(X,Y)\to\FMulti(X,Y),\qquad
\fib:\Mor(X,Y)\to\CMulti(Y,X)
\]
given by $\multi(f)\ttdefeq\multi[f]$ and $\fib(f)\ttdefeq\fib[f]$ are
isomorphisms. Their inverses are
\[
\ret[g]\ttdefeq\ret_Y\ttll\corest(g,\mtt{unit}[Y]),\qquad
\unfib(F)\ttdefeq\ret[\tr[F]],
\]
so that $\FMulti(X,Y)=_{\mtt{iso}}\CMulti(Y,X)$. Accordingly,
transposition restricts to an isomorphism
$\FMulti(X,Y)\cong\CMulti(Y,X)$.
\end{prop}
\begin{proof}
For $f\ttin\Mor(X,Y)$ and $g\ttin\FMulti(X,Y)$, Definition \ref{defn.2.5}(4)
compares collection outputs by membership equivalence $\sim_Y$; hence
$\ret[\multi[f]]\tteq f$ and $\multi[\ret[g]]\tteq g$ in the respective
morphism collections. Thus $\multi$ is an
isomorphism, and composing with
$\tr\ttin\Iso(\FMulti(X,Y),\CMulti(Y,X))$ gives the corresponding statement
for $\fib$.

For the transpose, a multivalued $F:X\Rightarrow Y$ is functional exactly
when every fiber $\tr[F](y)\subseteq X$ has at most one membership class and every
$x\ttin X$ lies in one fiber; these are the disjointness and properness
conditions defining $\CMulti(Y,X)$. In the key-saturated typed setting a
strict univalent value has a single key and hence is the canonical singleton
\(\Unit[y]\); therefore the rectification is inverse to multivaluation. Hence transposition restricts to an
inverse pair $\FMulti(X,Y)\rightleftarrows\CMulti(Y,X)$. The rectification
$\ret_Y(\can(\Unit[y]))\ttdefeq\can_Y(y)$ is well-defined because
$\can(\Unit[y])$ determines the membership class of $y$ and Axiom (Canonical Selectors) gives a unique
canonical representative in $Y$; this proves that $\ret$ is a morphism and
that it is inverse to multivaluation up to $\tteq$. For $f\ttin\Iso(X,Y)$, the
inverse is the canonical member of the typed subcollection
$\mtt{Inv}(f)$ supplied by Axiom (Canonical Selectors), so no external choice
is used. The defining equation $\fib[f]\tteq\tr[\multi[f]]$ and the involution
$\tr[\tr[F]]\tteq F$ give
\[
\unfib(\fib[f])
=\ret[\tr[\fib[f]]]
=\ret[\multi[f]]
\tteq f.
\]
Conversely, for cofunctional $F$, the transpose $\tr[F]$ is functional and
$\multi[\ret[\tr[F]]]\tteq\tr[F]$. Applying $\tr$ and using
$\fib[f]\tteq\tr[\multi[f]]$ gives
\[
\fib[\unfib(F)]
=\tr[\multi[\ret[\tr[F]]]]
=\tr[\tr[F]]
\tteq F.
\]
Thus $\unfib$ and $\fib$ are mutually inverse on the stated subcollections.
\end{proof}

\begin{cor}[Fiber Characterizations]\label{cor.2.13.fibers}
For $f\ttin\Mor(X,Y)$:
\begin{enumerate}
\item $f$ is injective if and only if $\fib[f]$ is univalent;
\item $f$ is surjective if and only if $\fib[f]$ is strict;
\item $f$ is bijective if and only if $\fib[f]$ is functional, in which case
$\mtt{inv}(f)\tteq\ret[\fib[f]]$.
\end{enumerate}
\end{cor}
\begin{proof}
The three equivalences are the definitions of $\UMulti$, $\SMulti$, and
$\FMulti$ read on the fibers $\fib[f](y)$. The inverse formula follows from
Proposition \ref{prop.2.13} and $\fib(f)=\fib[f]$.
\end{proof}

\begin{prop}[Mono, Epi, Bi, Iso, and Regular Morphisms]\label{prop.2.13b}
For arbitrary collections $X$ and $Y$, $\Mono(X,Y)=\Inj(X,Y)$. If $X,Y$
are pure, then
\[
\Epi(X,Y)=\Surj(X,Y),\qquad
\Bi(X,Y)=\Bij(X,Y)=\Iso(X,Y),
\]
and every morphism is regular: $\Reg(X,Y)=\Mor(X,Y)$.
\end{prop}
\begin{proof}
If $f\ttin\Inj(X,Y)$ and $(f\ttll g_1)\tteq(f\ttll g_2)$ for
$g_1,g_2\ttin\Mor(Z,X)$, then for every $z\ttin Z$ the two composite outputs have
the same $Y$-membership class; injectivity of $f$ yields
$g_1(z)\sim_X g_2(z)$, so
$g_1\tteq g_2$ and $f\ttin\Mono(X,Y)$.

Conversely, suppose $f\ttin\Mono(X,Y)$ and let $x_1,x_2\ttin X$ have equal
images under $f$. By Formation Rule (F7) and Definition \ref{defn.2.8}(2), consider the
constant morphisms $g_1\ttdefeq\mtt{const}[\Unit[0],X](x_1)$ and
$g_2\ttdefeq\mtt{const}[\Unit[0],X](x_2)$ in $\Mor(\Unit[0],X)$. For the
sole member $0\ttin\Unit[0]$, the composites $f\ttll g_1$ and $f\ttll g_2$
coincide, so left-canceling $f$ gives $g_1\tteq g_2$; evaluating at $0$
shows $x_1\sim_X x_2$, hence
$f\ttin\Inj(X,Y)$.

Dually, if $f\ttin\Surj(X,Y)$ and $(h_1\ttll f)\tteq(h_2\ttll f)$ for
$h_1,h_2\ttin\Mor(Y,Z)$, then every $y\ttin Y$ is the image of some $x\ttin X$,
so $h_1(y)$ and $h_2(y)$ have the same $Z$-membership class and $h_1\tteq h_2$.
Conversely, if $f\ttin\Epi(X,Y)$, consider in $\Mor(Y,\Bool)$ the tautology
$h_1\ttdefeq\mtt{true}[Y]$ and the characteristic predicate
$h_2\ttdefeq\mtt{char}[Y](\NCod(f))$ (or, in the intuitionistic regime of
Remark \ref{rem.2.27}(1), the corresponding subobject classifiers). Since
$f(x)\ttin\NCod(f)$ for all $x\ttin X$, we have $(h_1\ttll f)\tteq(h_2\ttll f)$;
right-canceling $f$ gives $h_2\tteq h_1$, whence $\NCod(f)\tteq Y$ and
$f\ttin\Surj(X,Y)$. Therefore $\Mono=\Inj$ and $\Epi=\Surj$, hence
$\Bi=\Bij$.

If $f$ is bijective, its normalized graph $\mtt{graph}(f)$ is the graph of a
bijection on supports; reversing every edge and applying
$\mathsf{proc}$ gives $g\ttin\Mor(Y,X)$. Membership equivalence of $g(f(x))$ with $x$
and of $f(g(y))$ with $y$ proves the two inverse laws, so
$\Bij\subseteq\Iso$; the reverse inclusion is immediate from cancellation.
Finally, $f=(\inc[\NCod(f),Y]\ttll\coeff[f])$ with $\coeff[f]$ surjective and
the inclusion injective, so every morphism is regular and
$\Reg(X,Y)=\Mor(X,Y)$.
\end{proof}

\begin{prop}[Preimage Operations]\label{prop.2.13c}
For every $f:X\to Y$, the direct-image and preimage operations satisfy the
Galois equivalence
\[
\img[\multi[f]](U)\ttle V
\quad\text{if and only if}\quad
U\ttle\preimg[\multi[f]](V).
\]
Moreover, $\preimg[\multi[f]]:\Pow(Y)\to\Pow(X)$ commutes with
$\Agg$, $\Coagg$, $\Union$, $\Inter$, and $\Compl$.
\end{prop}
\begin{proof}
For $x\ttin X$,
\begin{align*}
x\ttin\preimg[\multi[f]](\Agg[\mathcal S])
&\text{ if and only if } f(x)\ttin\Agg[\mathcal S]\\
&\text{ if and only if }\text{there exists }A\ttin\mathcal S\text{ with }f(x)\ttin A\\
&\text{ if and only if } x\ttin\Agg[\img[\multi[\preimg[\multi[f]]]](\mathcal S)].
\end{align*}
The same calculation with universal quantification gives $\Coagg$. For
complement, $f(x)\ttin Y\setminus V$ if and only if $f(x)\ttin Y$ and $f(x)\ttnotin V$, so
$x\ttin\preimg(\Compl(V,Y))$ if and only if $x\ttin X\setminus\preimg(V)$, using that $f$
is defined on all of $X$. Binary union and intersection follow from the
two-member systems, with the common-descriptor convention of Definition
\ref{defn.2.3}. The Galois equivalence follows pointwise:
$\img[\multi[f]](U)\ttle V$ means that $f(x)\ttin V$ for every $x\ttin U$,
which is exactly $U\ttle\preimg[\multi[f]](V)$. This is the defining
relation between direct image and preimage.
\end{proof}

\subsection{Predicates, Supports, and Internal Propositional/Quantifier Operations}\label{subsection.3.4}

Having defined morphisms $\Mor(X, Y)$ and fibers $\fib[f]$, we now define predicates and their supports purely operationally:

\begin{defn}[Predicates, Support, and Classical Collections]\label{defn.2.14}
Let $X$ be a collection.
\begin{enumerate}
    \item A \emph{predicate} on $X$ is a morphism $p: X \to \Bool$ with scope $\Dom(p) \tteq X$ and codomain $\Cod(p) \tteq \Bool$. Let
    \[
    \Pred(X) \ttdefeq \Mor(X, \Bool)
    \]
    denote the collection whose members are predicates on $X$. The constant predicates $\mtt{true}[X] \ttdefeq \mtt{const}[X, \Bool](\mtt{True})$ and $\mtt{false}[X] \ttdefeq \mtt{const}[X, \Bool](\mtt{False})$ are the \emph{tautology} and \emph{contradiction} on $X$.
    \item The \emph{support} of a predicate $p \ttin \Pred(X)$ is the fiber of $p$ over $\mtt{True}$:
    \begin{align*}
    \Supp[p] &\ttdefeq \fib[p](\mtt{True}) \\
      &\tteq \preimg[\multi[p]](\Unit[\mtt{True}]),
    \end{align*}
    so that $\Supp[p] \ttin \Pow(X)$ satisfies $x \ttin \Supp[p]$ if and only if $(x \ttin X \text{ and } p(x) \mathrel{\mtt{is}}_{\Bool}\mtt{True})$, and the support combinator depends only on the truth-table on $X$ ($p \tteq_X q$ if and only if $\Supp[p] \tteq \Supp[q]$; equivalently their canonical representatives in $\Pow(X)$ are primitive-identical). The domain-indexed morphism $\mtt{supp}[X]: \Pred(X) \to \Pow(X)$ defined by evaluating $\mtt{supp}[X](p) \ttdefeq \Supp[p]$ is a monomorphism. A subcollection $S \ttin \Pow(X)$ is called \emph{decidable} if it lies in the natural codomain of $\mtt{supp}[X]$; let
    \[
    \Dec(X) \ttdefeq \NCod(\mtt{supp}[X]) \ttle \Pow(X)
    \]
    denote the collection whose members are decidable subcollections of $X$.
    \item A collection $X$ is called \emph{classical} if $\Dec(X) \tteq \Pow(X)$. In that case, $\mtt{supp}[X] \ttin \Bij(\Pred(X), \Pow(X)) \tteq \Iso(\Pred(X), \Pow(X))$, and its inverse
    \[
    \mtt{char}[X] \ttdefeq \mtt{inv}(\mtt{supp}[X]): \Pow(X) \to \Pred(X)
    \]
    assigns to each $S \ttin \Pow(X)$ its \emph{characteristic predicate} $\mtt{char}[X](S) \ttin \Pred(X)$ ($\mtt{char}[X](S)(x) \mathrel{\mtt{is}}_{\Bool}\mtt{True}$ if and only if $x \ttin S$).
    \item Given $p, q \ttin \Pred(X)$, we say that $p$ is a \emph{subpredicate} of $q$, written $p \ttle q$, if $\Supp[p] \ttle \Supp[q]$ (so $p \tteq q$ if and only if $p \ttle q \text{ and } q \ttle p$). The Boolean operations $\mtt{not}: \Bool \to \Bool$ and $\mtt{and}, \mtt{or}, \mtt{imp}, \mtt{iff}: \Prod(\Bool, 2) \to \Bool$ lift to $\Pred(X)$ by post-composition, while the universal and existential quantifiers on $X$ are the morphisms $\ttforall_X, \ttexists_X: \Pred(X) \to \Bool$ such that $\ttforall_X(p) \mathrel{\mtt{is}}_{\Bool}\mtt{True}$ if and only if $\Supp[p] \tteq X$ and $\ttexists_X(p) \mathrel{\mtt{is}}_{\Bool}\mtt{True}$ if and only if $\Supp[p] \ttneq \Empty_X$.
\end{enumerate}
\end{defn}

\begin{rem}[Internal and metalinguistic connectives]\label{rem.internal-connectives}
The symbols $\mtt{not},\mtt{and},\mtt{or},\mtt{imp},\mtt{iff}$ are
morphisms on $\Bool$, lifted to predicates by post-composition. They are
the internal connectives of AF. The phrase ``if and only if'' and the
logical words used in the surrounding mathematical prose are part of the
metalinguistic presentation. An equivalence between two judgments is
therefore stated in English, while an equivalence between two AF predicates
is expressed by applying the morphism $\mtt{iff}$ to those predicates.
\end{rem}

\subsection{Natural Numbers, Induction, Recursion, and Iteration}\label{subsection.3.5}

Recall from \ref{prim.nat} that $\Nat$ is the primitive collection of natural numbers, endowed with $0 \ttin  \Nat$ and the injective successor morphism $\mtt{succ} \ttin \End(\Nat)$ whose natural codomain is the collection of \emph{positive numbers}
\begin{equation}\label{equation.2.5a}
\Pos \ttdefeq \NCod(\mtt{succ}) \tteq \Compl(\Unit[0], \Nat)
\end{equation}
(with $1 \ttdefeq  \mtt{succ}(0)$, $2 \ttdefeq  \mtt{succ}(1)$, $3 \ttdefeq  \mtt{succ}(2)$, and inverse $\mtt{pred} \ttdefeq  \mtt{inv}(\coeff[\mtt{succ}]) \ttin \Mor(\Pos, \Nat)$).

\begin{defn}[Inductive Subcollections and Principle of Induction]\label{defn.2.15}
\begin{enumerate}
    \item A canonical subcollection $D \ttin \Pow(\Nat)$ is said to be \emph{inductive} if $0 \ttin D$ and $\NCod(\mtt{succ}\ttbar_D) \ttle D$ (that is, $k \ttin D$ implies $\mtt{succ}(k) \ttin D$). Let $\Ind \ttle \Pow(\Nat)$ denote the collection whose members are inductive subcollections of $\Nat$.
    \item We say that the \emph{Induction Hypothesis} holds if $\Nat$ is the unique canonical inductive subcollection of $\Nat$, i.e., $\Ind \tteq \Unit[\Nat]$ (equivalently, $\inc[D, \Nat] \ttin \Iso(D, \Nat)$ for all $D \ttin \Ind$).
    \item Given a collection $X$, the \emph{induction application on} $X$ is the application $\mtt{ind}[X]$ with domain $\Ind$ that assigns to each $D \ttin \Ind$ the pre-composition morphism
    \[
    \mtt{ind\_res}[D, X] \ttdefeq [\ttll \inc[D, \Nat]] \ttin \Mor(\Mor(\Nat, X), \Mor(D, X)).
    \]
    We say that $X$ satisfies the \emph{Principle of Induction} if $\mtt{ind}[X](D) \ttin \Iso(\Mor(\Nat, X), \allowbreak \Mor(D, X))$ for every $D \ttin \Ind$, in which case the inverse isomorphism
    \[
    \mtt{ext}[D, X] \ttdefeq \mtt{inv}(\mtt{ind}[X](D)) \ttin \Mor(\Mor(D, X), \Mor(\Nat, X))
    \]
    is called the \emph{inductive extension} from $D$ to $\Nat$ in $X$. (Note that if $\Bool$, or $\Omega \ttdefeq \Pow(\Unit[\Empty])$ in the intuitionistic regime, satisfies the Principle of Induction, then for every $D \ttin \Ind$ the indicator of $D$ and the constant tautology on $\Nat$ share the same restriction on $D$, so injectivity of $\mtt{ind}[\Bool](D)$ or $\mtt{ind}[\Omega](D)$ automatically implies $D \tteq \Nat$, i.e., the Induction Hypothesis $\Ind \tteq \Unit[\Nat]$.)
\end{enumerate}
\end{defn}

\begin{enumerate}[leftmargin=*, align=left]
    \item[(Ind)] \emph{Induction Postulate for Numbers:} We assume the Induction Hypothesis $\Ind \tteq  \Unit[\Nat]$. Thus, for every $D \ttin  \Ind$ and every collection $X$, the pre-composition morphism $\mtt{ind\_res}[D, X]$ is bijective. This postulate is not derivable from the Peano-style axioms (A12)--(A17) in Subsection \ref{subsection.basic-axioms} in a first-order ambient register.
    \item[(Rec)] \emph{Natural-Number Recursion:} For every collection $X$, initial entity $x \ttin X$, and step endomorphism $s \ttin \End(X)$, there exists a morphism $\mtt{rec}[x,s]:\Nat\to X$, unique up to extensional equality, satisfying
    \[
    \mtt{rec}[x,s](0)\mathrel{\mtt{is}}x,\qquad
    (\mtt{rec}[x,s]\ttll\mtt{succ})\tteq(s\ttll\mtt{rec}[x,s]).
    \]
    Equivalently, $\Nat$ has the recursion property of a natural numbers object in the ambient typed setting. (Ind) supplies uniqueness and the induction principle; (Rec) supplies existence. Neither is derivable from the other in the present first-order ambient register.
\end{enumerate}
Every construction below that proceeds by recursion or iteration on $\Nat$ (Propositions \ref{prop.2.16} and \ref{prop.2.16b}, the higher power collections $\Pow(X, n)$ of Definition \ref{defn.2.26}(4), the finite-tuple collections of Definition \ref{defn.2.18}, and the transport functors of Definition \ref{defn.4.1}) uses (Ind) and (Rec).

\begin{prop}[Recursion on Natural Numbers]\label{prop.2.16}
Let (Ind) and (Rec) hold, and let $X$ be a collection satisfying the
Principle of Induction. For every $x\ttin X$ and $s\ttin\End(X)$ there is a
unique morphism $\mtt{rec}[x,s]:\Nat\to X$ such that
\begin{equation}\label{equation.2.3}
\mtt{rec}[x,s](0)\mathrel{\mtt{is}}x,\qquad
(\mtt{rec}[x,s]\ttll\mtt{succ})\tteq(s\ttll\mtt{rec}[x,s]).
\end{equation}
\end{prop}
\begin{proof}
Existence is exactly (Rec). For uniqueness, let $r_1,r_2:\Nat\to X$ both
satisfy \eqref{equation.2.3}. In the classical regime, let $D\le\Nat$ be the
subcollection of $n$ with $r_1(n)\sim_X r_2(n)$, realized as
$D\ttdefeq\Supp[p]$ for its characteristic predicate
$p\ttin\Pred(\Nat)$ (Definition \ref{defn.2.14}(3)). The base equations give
$0\ttin D$.
If $n\ttin D$, then
\[
r_1(\mtt{succ}(n))=s(r_1(n)),\qquad
r_2(\mtt{succ}(n))=s(r_2(n)),
\]
and extensionality of $s$ gives $\mtt{succ}(n)\ttin D$. Thus $D$ is
inductive. By (Ind), $D=\Nat$, proving $r_1\tteq r_2$ on every input.
\end{proof}

\begin{prop}[Iteration and Inductive Closure]\label{prop.2.16b}
In the setting of Proposition \ref{prop.2.16}, for every $s\ttin\End(X)$ and
$n\ttin\Nat$, the iterate
\[
\mtt{iter}[n][s]\ttdefeq\mtt{rec}[\id[X],[s\ttll]](n)
\]
where $[s\ttll]:\End(X)\to\End(X)$ is postcomposition by $s$
(Definition \ref{defn.2.8}(4)). The recursion therefore takes place in the
collection $\End(X)$, with initial point $\id[X]$ and step $[s\ttll]$. It
satisfies $\mtt{iter}[0][s]\tteq\id[X]$,
$\mtt{iter}[\mtt{succ}(k)][s]\tteq(s\ttll\mtt{iter}[k][s])$, and
$\mtt{iter}[n][s](x)\tteq_X\mtt{rec}[x,s](n)$. For $B\le X$, the
subcollection
\[
\mtt{Cl}[s](B)\ttdefeq
\Union(\NCod(\mtt{iter}[n][s]\ttbar_B),n\ttin\Nat)
\]
is the least canonical subcollection of $X$ containing $B$ and closed
under $s$.
\end{prop}
\begin{proof}
The equations follow from \eqref{equation.2.3}. The equality
$\mtt{iter}[n][s](x)\tteq\mtt{rec}[x,s](n)$ follows by induction on $n$
using uniqueness: both sides have the same value at $0$ and the same
successor recurrence.

To see that $\mtt{Cl}[s](B)$ is least, let $C\le X$ contain $B$ and satisfy
$\NCod(s\ttbar_C)\le C$. Induction on $n$ gives
$\NCod(\mtt{iter}[n][s]\ttbar_B)\le C$ for every $n$; hence the defining
union is contained in $C$. Conversely, the union contains $B$ and is closed
under $s$.
\end{proof}

\begin{prop}[Arithmetic and Well-Ordering]\label{prop.2.16c}
In the setting of Proposition \ref{prop.2.16}, for each $k\ttin\Nat$ the map
$\mtt{add}[k]\ttdefeq\mtt{iter}[k][\mtt{succ}]$ is a monomorphism
$\Nat\to\Nat$; write $n+k\ttdefeq\mtt{add}[k](n)$. The relation
$n\le_{\Nat}m$ defined by $m\ttin\NCod(\mtt{add}[n])$ is a linear order. In
the classical Boolean regime, every nonempty $S\ttin\Pow(\Nat)$ has a unique
minimum; in the intuitionistic regime, every decidable $S\ttin\Dec(\Nat)$
with an explicit member has a unique minimum.
\end{prop}
\begin{proof}
The map $\mtt{add}[k]=\mtt{iter}[k][\mtt{succ}]$ is the $k$-fold iterate of
the injective successor. Injectivity follows by induction on $k$: it holds
for $k=0$, and if $\mtt{add}[k]$ is injective then
$\mtt{add}[k+1]=\mtt{succ}\circ\mtt{add}[k]$ is injective.

For the classical case, if a nonempty $S\ttin\Pow(\Nat)$ had no least member,
induction would give $0\ttnotin S$ and
$(\text{for all }m\le n,\ m\ttnotin S)\text{ implies }\mtt{succ}(n)\ttnotin S$; then
$S=\Empty$, a contradiction. This constructs the least member by bounded
separation. In the intuitionistic case, use the explicit witness $m\ttin S$
and minimize over the finite interval $\Nat[:\!\le m]$, where decidability
supplies the required case distinctions. Uniqueness follows from
antisymmetry of the linear order. Linearity follows by double induction on $n$ and $m$ from the recursion
equations for addition and injectivity of successor.
\end{proof}

\subsection{Families, Tuples, Products, Coproducts, and Nested Flattening}\label{subsection.3.6}

In accordance with the Principle of Bilateral Confinement (Section \ref{subsection.guardrails}(5)), families $a:I\to\text{?}$ and tuples $t:\Nat\to\text{?}$ whose target is unconstrained are \emph{open concepts}, whereas confining their terms to a collection $S$ forms the bilaterally confined collections $\Fam(I,S)$, $\Tuple(S)$, $\Tuple(S)[n]$, and $\FTuple(S)$. A dependent product $\Prod(X[i],i\ttin I)$ is instead the bounded collection of sections of the tagged total space $\Coprod(X[i],i\ttin I)$.

\begin{defn}[Families and Family Union/Intersection]\label{defn.2.17}
Let $I$ be an index collection.
\begin{enumerate}
    \item An \emph{$I$-indexed family} is an application $a: I \to \text{?}$ ($\Dom(a) \tteq  I$), whose term at $i \ttin  I$ is written $a[i]$ or $(a[i], i \ttin  I)$. As applications with domain $I$ (Definition \ref{defn.2.6}(1)), two families $a, b$ are equal ($a \tteq  b$) if and only if $\Dom(a) \tteq  \Dom(b) \tteq  I$ and $a \tteq _I b$ (Definition \ref{defn.2.5}(4)). Given $J \ttle  I$, $a\ttbar _J \ttdefeq  (a \ttll  \inc[J, \allowbreak I]): J \to \text{?}$ is the \emph{subfamily} indexed by $J$. Given a target collection $S$, the bilaterally confined collection of $I$-indexed families in $S$ is $\Fam(I, S) \ttdefeq  \Mor(I, S)$.
    \item Given a family of subcollections $A \ttin  \Fam(I, \Pow(X))$, the \emph{union of the family} $A$ and \emph{intersection of the family} $A$ (relative to $X$) are defined by
    \begin{equation}\label{equation.2.4}
\begin{aligned}
    \Union(A[i], i \ttin  I) &\ttdefeq \Agg[\NCod(A)], \\
    \Inter(A[i], i \ttin  I) &\ttdefeq \Coagg[\NCod(A), X]
\end{aligned}
\end{equation}
in $\Pow(X)$.
\end{enumerate}
\end{defn}

\begin{defn}[Intervals, Tuples, Finite Tuples, and Concatenation]\label{defn.2.18}
Let $n, m \ttin  \Nat$ and let $X$ be a collection.
\begin{enumerate}
    \item \emph{Intervals in Natural Numbers:} Using slice notation where $[n\!\ttdefeq \!]$ denotes inclusive lower-bounded indices $\ttge  n$, $[:\!\ttlt \!n]$ denotes strict upper-bounded indices $\ttlt  n$, and $[:\!n]$ denotes inclusive upper-bounded indices $\ttle  n$, we define
    \begin{align*}
    \Nat[n\!\ttdefeq \!] &\ttdefeq \NCod(\mtt{add}[n]), \\
    \Nat[:\!\ttlt \!n] &\ttdefeq \Compl(\Nat[n\!\ttdefeq \!], \Nat), \\
    \Nat[:\!n] &\ttdefeq \Nat[:\!\ttlt \!\mtt{succ}(n)], \\
    \Nat[1\!:\!\ttlt \!n] &\ttdefeq \Inter(\Pos, \Nat[:\!\ttlt \!n]).
    \end{align*}
    \item \emph{Tuples and $n$-Tuples (Open vs.\ Confined):} A \emph{tuple} is a family $t: \Nat \to \text{?}$ indexed by $\Nat$, and an \emph{$n$-tuple} is a family $t: \Nat[:\!\ttlt \!n] \to \text{?}$ indexed by $\Nat[:\!\ttlt \!n]$, written $t \ttdefeq  (t[0], \dots, t[n-1])$ (whenever a process $f$ is applicable to an $n$-tuple $(x_0, \dots, x_{n-1})$, we write $f(x_0, \dots, x_{n-1})$ as typographic shorthand for $f((x_0, \dots, x_{n-1}))$; note also that because tuples are applications $t: \Nat[:\!\ttlt \!n] \to \text{?}$ rather than nested Kuratowski sets, tuple formation never creates accidental $\ttin $-rank collisions). For $n \tteq  0$, $\Nat[:\!\ttlt \!0] \tteq  \Empty$, and the unique $0$-tuple is the \emph{empty tuple} $\mtt{null} \ttdefeq  (\mtt{nill} \ttcolons  \Empty)$, which forms the unitary collection $\Tuple[0] \ttdefeq  \Unit[\mtt{null}]$. When the coordinates are confined to a collection $X$ ($\NCod(t) \ttle  X$), we obtain the bilaterally confined collections
\begin{align*}
    \Tuple(X) &\ttdefeq \Fam(\Nat, X) \\
      &\tteq \Mor(\Nat, X)
\end{align*}
 and 
\begin{align*}
    \Tuple(X)[n] &\ttdefeq \Fam(\Nat[:\!\ttlt \!n], X) \\
      &\tteq \Mor(\Nat[:\!\ttlt \!n], X)
\end{align*}
 (with $\Tuple(X)[0] =_{\mtt{iso}} \Tuple[0] \tteq  \Unit[\mtt{null}]$, rather than extensional equality: $\Tuple(X)[0]=\Mor(\Empty,X)$ retains its target $X$). For $n \tteq  1$, \emph{singularization} $\mtt{sing}[X]: X \to \Tuple(X)[1]$ (defined by $\mtt{sing}[X](x) \ttdefeq  (x)$) and \emph{desingularization} $\mtt{unsing}[X]: \Tuple(X)[1] \to X$ (defined by $\mtt{unsing}[X]((x)) \ttdefeq  x$) are mutually inverse isomorphisms ($\Tuple(X)[1] =_{\mtt{iso}} X$).
    \item \emph{Finite Tuples and Length:} A \emph{finite tuple} is an $n$-tuple $t: \Nat[:\!\ttlt \!n] \to \text{?}$ for some unique number $\mtt{len}(t) \ttdefeq  n \ttin  \Nat$. For any collection $X$, the bilaterally confined collection of finite tuples (or \emph{strings}) in $X$ is $\FTuple(X) \ttdefeq  \Union(\Tuple(X)[n], \allowbreak n \ttin  \Nat)$ (also written $\Str(X)$), on which $\mtt{len}[X]: \FTuple(X) \to \Nat$ is an epimorphism whenever $X \ttneq  \Empty$. Given a morphism $f: X \to Y$, post-composition defines the homomorphic extension $\mtt{ext\_str}[f]: \FTuple(X) \to \FTuple(Y)$ given by $\mtt{ext\_str}[f](s) \ttdefeq  (f \ttll  s)$.
    \item \emph{Concatenation (Join) and Monoidal Extension:} Given an $n$-tuple $t$ and an $m$-tuple $s$ (in $X$), their \emph{join} is the $(n + m)$-tuple $\mtt{join}(t, s)$ (in $\Tuple(X)[n + m]$) defined by gluing $t$ on $\Nat[:\!\ttlt \!n]$ with $(s \ttll  \mtt{inv}(\coeff[\mtt{add}[n]]))$ on $\Inter(\Nat[n\!\ttdefeq \!], \allowbreak \Nat[:\!\ttlt \!n + m])$, so $\mtt{join}(t, \allowbreak s)[k] \mathrel{\mtt{is}}  t[k]$ for $k \ttin  \Nat[:\!\ttlt \!n]$ and $\mtt{join}(t, \allowbreak s)[n + k] \mathrel{\mtt{is}}  s[k]$ for $k \ttin  \Nat[:\!\ttlt \!m]$; this defines the binary concatenation morphism $\mtt{join}: \Prod(\Str(X), \allowbreak 2) \to \Str(X)$. More generally, for any morphism $h: X \to \Str(Y)$, recursion on $\mtt{len}[X](s)$ defines the unique monoid homomorphism $\mtt{ext\_mon}[h]: \Str(X) \to \Str(Y)$ satisfying $\mtt{ext\_mon}[h](\mtt{null}) \tteq  \mtt{null}$, 
\[
\mtt{ext\_mon}[h](\mtt{join}(u, v)) \tteq  \mtt{join}(\mtt{ext\_mon}[h](u), \mtt{ext\_mon}[h](v)),
\]
 and $(\mtt{ext\_mon}[h] \ttll  \mtt{sing}[X]) \tteq  h$ (with $\mtt{ext\_str}[f] \tteq  \mtt{ext\_mon}[\mtt{sing}[Y] \ttll  f]$).
\end{enumerate}
\end{defn}

\begin{defn}[Dependent Products, Pairing, and Product Morphisms]\label{defn.2.19}
Let $X \ttdefeq (X[i], i \ttin I)$ be a family of collections indexed by $I$.
\begin{enumerate}
    \item Form the tagged total space $T_X \ttdefeq \Coprod(X[i], i\ttin I)$ with its projection $\pi_X:T_X\to I$, $\pi_X(\inj[i](x))\ttdefeq i$. The \emph{dependent product} $\Prod(X[i], i\ttin I)$ (or $\Prod(X)$) is the collection of sections $s:I\to T_X$ satisfying $\pi_X\ttll s\ttdefeq\id[I]$. Equivalently, its canonical support is the dependent product of the supports, $\prod_{i\ttin S_I}S_{X[i]}$, and its entities are normalized dependent tuples with $s[i]\ttin X[i]$. The projections $\proj[i_0]:\Prod(X)\to X[i_0]$ are defined by $\proj[i_0](s)\ttdefeq x$ when $s(i_0)=\inj[i_0](x)$.
    \item Given a collection $W$ and a family of morphisms $f \ttin  \Prod(\Mor(W, \allowbreak X[i]), \allowbreak i \ttin  I)$, their \emph{pairing} is the morphism $\pair[f]: W \to \Prod(X)$ given by Formation Rule (F7) such that $\pair[f](w)[i] \ttdefeq  f[i](w)$, which is the unique morphism satisfying $(\proj[i_0] \ttll  \pair[f]) \tteq  f[i_0]$ for all $i_0 \ttin  I$, establishing the universal isomorphism
    \[
    \Prod(\Mor(W, X[i]), i \ttin  I) =_{\mtt{iso}} \Mor(W, \Prod(X[i], i \ttin  I)).
    \]
    For $I \tteq  \Empty$, $\Prod(\mtt{null}) \tteq  \Tuple[0] \tteq  \Unit[\mtt{null}]$, and $\pair[\mtt{null}]: W \to \Unit[\mtt{null}]$ (with domain $W$ determined by context) is the terminal constant morphism $\mtt{const}[W,\allowbreak \Unit[\mtt{null}]](\mtt{null})$.
    \item Given another family $Y \ttdefeq (Y[i], i \ttin  I)$ and morphisms $g[i]: X[i] \to Y[i]$, their \emph{product morphism} is 
\[
\prodmor[g] \ttdefeq  \pair[g[i] \ttll  \proj[i], i \ttin  I]: \Prod(X) \to \Prod(Y).
\]
 When $I \tteq  \Nat[:\!\ttlt \!n]$ and $X[k] \tteq  S$ for all $k$, we write $\Prod(S, n) \tteq  \Tuple(S)[n]$, and for $f:S\to T$ we write
\[
\prodmor[f,\dots,f]:\Prod(S,n)\to\Prod(T,n).
\]
    \item For $n \tteq  2$, 
\[
\diag[S] \ttdefeq  \pair[\id[S], \allowbreak \id[S]]: S \to \Prod(S, \allowbreak 2)
\]
 ($\diag[S](s) \tteq  (s, s)$) is the \emph{diagonal morphism} with image
\[
\Diag(S) \ttdefeq \NCod(\diag[S])
\]
in $\Pow(\Prod(S, 2))$,
 and 
\[
\swap[X_0, X_1] \ttdefeq \pair[\proj[1],\proj[0]]:\Prod(X_0,X_1) \to\Prod(X_1,X_0)
\]
 (
\[
\swap[X_0,\allowbreak X_1](x_0,\allowbreak x_1) \tteq \allowbreak (x_1, \allowbreak x_0)
\]) is the \emph{commutation isomorphism}. Moreover, currying and uncurrying,
\begin{align*}
\curry&:\Mor(\Prod(X_0,X_1),Z)\to\Mor(X_0,\Mor(X_1,Z)),\\
\uncurry&:\Mor(X_0,\Mor(X_1,Z))\to\Mor(\Prod(X_0,X_1),Z),
\end{align*}
defined by $\curry[f](x_0)(x_1)\ttdefeq f(x_0,x_1)$ and
$\uncurry[g](x_0,x_1)\ttdefeq g(x_0)(x_1)$, are mutually inverse isomorphisms.
Consequently
\[
\Mor(\Prod(X_0,X_1),Z)\cong_{\mtt{iso}}\Mor(X_0,\Mor(X_1,Z)).
\]
\end{enumerate}
\end{defn}

\begin{defn}[Dependent Coproducts, Totalization, and Fibered Products]\label{defn.2.20}
Let $X \ttdefeq (X[i], i \ttin  I)$ be a family of collections indexed by $I$.
\begin{enumerate}
    \item The \emph{dependent coproduct} $\Coprod(X[i], i\ttin I)$ (or $\Coprod(X)$) is the tagged sum generated by its canonical monomorphic \emph{injections} $\inj[i_0]:X[i_0]\to\Coprod(X)$, which return tagged values $\inj[i_0](x)\ttdefeq(i_0,x)$. Given a collection $W$ and $f\ttin\Prod(\Mor(X[i],W),i\ttin I)$, their \emph{copairing} $\copair[f]:\Coprod(X)\to W$ defined by $\copair[f](i,x)\ttdefeq f[i](x)$ is the unique morphism satisfying $(\copair[f]\ttll\inj[i_0])\tteq f[i_0]$ for all $i_0\ttin I$, establishing
    \[
    \Prod(\Mor(X[i], W), i \ttin  I) =_{\mtt{iso}} \Mor(\Coprod(X[i], i \ttin  I), W).
    \]
    For $I \tteq  \Empty$, $\Coprod(\mtt{null}) \tteq  \Empty$, and $\copair[\mtt{null}]: \Empty \to W$ is the null function $\mtt{nill}[W]: \Empty \to W$. Given $g[i]: X[i] \to Y[i]$, their \emph{coproduct morphism} is 
\[
\coprodmor[g] \ttdefeq  \copair[\inj[i] \ttll  g[i], i \ttin  I]: \Coprod(X) \to \Coprod(Y).
\]

    \item For any collection $Y$, its \emph{pointed optionalization} is $\Maybe(Y) \ttdefeq  \Coprod(Y, \allowbreak \Void)$, where $\inj[0](y) \mathrel{\mtt{is}}  (0, y)$ represents a present value and 
\[
\mtt{none} \ttdefeq  \inj[1](\Null) \mathrel{\mtt{is}}  (1, \allowbreak \Null)
\]
 represents undefinedness. For $f: X \to Y$, we write 
\[
\Maybe(f) \ttdefeq  \coprodmor[f, \id[\Void]]: \Maybe(X) \to \Maybe(Y).
\]
 The \emph{totalization} $\tot: \Map(X, \allowbreak Y) \to \Mor(X, \allowbreak \Maybe(Y))$ assigns to each partial mapping $g \ttin  \Map(X, Y)$ (with $\EDom(g) \ttin  \Dec(X)$, which holds for all $g \ttin  \Map(X, Y)$ in the classical Boolean regime $\Dec(X) \tteq  \Pow(X)$) the total morphism $\tot[g] \ttin  \Mor(X, \Maybe(Y))$ obtained by gluing $(\inj[0] \ttll  \eff(g))$ on $\EDom(g)$ with $\mtt{const}[\Compl(\EDom(g), X), \Maybe(Y)](\mtt{none})$ on $\Compl(\EDom(g), X)$, establishing $\Map(X, \allowbreak Y) =_{\mtt{iso}} \Mor(X, \allowbreak \Maybe(Y))$.
    \item Given morphisms $f: X_0 \to Z$ and $g: X_1 \to Z$, the \emph{fibered product} (or \emph{pullback}) of $X_0$ and $X_1$ over $Z$ along $f$ and $g$ is the canonical subcollection
    \begin{equation}\label{equation.2.5}
\FibProd[f, g](X_0, X_1) \ttdefeq \preimg[\multi[\prodmor[f, g]]](\Diag(Z))
\end{equation}
in $\Pow(\Prod(X_0, X_1))$,
    so that 
\[
(x_0, x_1) \ttin \FibProd[f, g](X_0, X_1)
\quad\text{if and only if}\quad
f(x_0)\sim_Z g(x_1).
\]
\end{enumerate}
\end{defn}

\begin{lem}[Product Morphisms]\label{lem.2.21}
Let $n\ttin\Nat$ and let $X=(X[k],k\ttin\Nat[:\!\ttlt\!n])$ and
$Y=(Y[k],k\ttin\Nat[:\!\ttlt\!n])$ be $n$-tuples of collections. Given
morphisms $g[k]:X[k]\to Y[k]$:
\begin{enumerate}
\item if every $g[k]$ is left-cancellable, then $\prodmor[g]$ is
left-cancellable;
\item if every $Y[k]$ is pure and every $g[k]$ is right-cancellable
(equivalently surjective), then $\prodmor[g]$ is right-cancellable.
\end{enumerate}
\end{lem}
\begin{proof}
Left cancellation is checked through the product projections: if
$h_1\ttll\prodmor[g]=h_2\ttll\prodmor[g]$, composing with the inclusion of
each coordinate and using left cancellation of $g[k]$ gives equality of all
coordinates, hence $h_1=h_2$. For right cancellation, the purity hypothesis
makes each $g[k]$ surjective; choosing preimages coordinatewise in the finite
tuple and using finite choice in the classical ambient setting gives
surjectivity of $\prodmor[g]$ by induction on $n$, using
\[
\mtt{join}((x_0,\dots,x_{n-2}),(x_{n-1}))\tteq(x_0,\dots,x_{n-1})
\]
in $\Prod(X)$.
\end{proof}

\begin{defn}[Parenthesized Products and Flattening]\label{defn.2.21a}
For $n\ttin\Pos$, let $\Paren[n]$ be the collection of binary parenthesization
schemes of size $n$, defined recursively by $\Paren[1]\ttdefeq\Unit[0]$ and
\[
\Paren[n]\ttdefeq
\Union(\Prod(\Paren[i],\Paren[n-i]),i\ttin\Nat[1\!:\!\ttlt\!n])
\]
for $n>1$, with right and left schemes
$\mtt{rparen}[n]\ttdefeq(0,\mtt{rparen}[n-1])$ and
$\mtt{lparen}[n]\ttdefeq(\mtt{lparen}[n-1],0)$. For $p\ttin\Paren[n]$, the
nested product $\NestedProd[p](X)$ is defined on one-entry families by
$\NestedProd[0](X[:\!\ttlt\!1])\ttdefeq X[0]$ and, for
$(p[0],p[1])\ttin\Prod(\Paren[i],\Paren[n-i])$,
\[
\NestedProd[(p[0],p[1])](X)
\ttdefeq
\Prod(\NestedProd[p[0]](X[:\!\ttlt\!i]),
     \NestedProd[p[1]](X[i\!\ttdefeq\!])).
\]
The flattening morphism
$\flatten[p]:\NestedProd[p](X)\to\Prod(X)$ is defined recursively by
$\flatten[0]\ttdefeq\mtt{sing}[X[0]]$ and
\[
\flatten[(p[0],p[1])](u,v)
\ttdefeq
\mtt{join}(\flatten[p[0]](u),\flatten[p[1]](v)).
\]
\end{defn}

\begin{lem}[Nested Product Flattening]\label{lem.2.21b}
In the setting of Definition \ref{defn.2.21a}, for every $p\ttin\Paren[n]$
the flattening morphism $\flatten[p]$ is an isomorphism. Writing
$\unflatten[p]\ttdefeq\mtt{inv}(\flatten[p])$, the two unflattenings for
$n=3$ and $X_0=X_1=X_2=X$,
\begin{align*}
\lunflatten&\ttdefeq\unflatten[\mtt{lparen}[3]]:\Prod(X,3)\to\Prod(\Prod(X,2),X),\\
\runflatten&\ttdefeq\unflatten[\mtt{rparen}[3]]:\Prod(X,3)\to\Prod(X,\Prod(X,2)),
\end{align*}
are isomorphisms.
\end{lem}
\begin{proof}
For $n=1$, $\flatten[0]=\mtt{sing}[X[0]]$ is an isomorphism by Definition
\ref{defn.2.18}(2). For a composite $(p[0],p[1])$, the inverse of
$\flatten$ is assembled from the two induction inverses and the
prefix/suffix identities
\[
\mtt{join}(t,s)[:\!\ttlt\!i]=t,\qquad
(\mtt{join}(t,s)[i\!\ttdefeq\!]\ttll\mtt{add}[i])
  \ttcolons\Nat[:\!\ttlt\!n-i]=s.
\]
Associativity of $\mtt{join}$ makes the two recursive composites cancel, so
$\flatten[p]$ and its recursively defined inverse are mutually inverse up to
typed extensional equality. The $n=3$ assertions are the special cases
$p=\mtt{lparen}[3]$ and $p=\mtt{rparen}[3]$.
\end{proof}

\subhead{Bracket abstraction}
\begin{defn}[Bracket Abstraction]\label{defn.bracket-abstraction}
Let \(E(x)\) be a term generated inductively from identity, constants,
composition, pairing, and the collection constructors of this section; this
is the term grammar formalized in Section \ref{section.formal-syntax}.
Bracket abstraction is defined by \emph{structural recursion on the finite
term \(E(x)\)}:
\[
E(x)\longmapsto\Lambda_{x\ttin X}(E(x)).
\]
Its recursive clauses are
\begin{align*}
\Lambda_{x\ttin X}(x)&\ttdefeq\id[X],\\
\Lambda_{x\ttin X}(c)&\ttdefeq\mtt{const}[X,Y](c)
\quad(c\ttin Y),\\
\Lambda_{x\ttin X}(g(E_1(x)))&\ttdefeq g\ttll\Lambda_{x\ttin X}(E_1(x)),\\
\Lambda_{x\ttin X}((E_1(x),E_2(x)))&\ttdefeq
\pair[\Lambda_{x\ttin X}(E_1(x)),\Lambda_{x\ttin X}(E_2(x))].
\end{align*}
This is recursion on the inductive term grammar, not the natural-number
recursion of (Rec). The basic process constructors supply the atoms, and the
displayed clauses build compound processes constructor by constructor;
existence and uniqueness follow from the induction principle for the term
grammar.
\end{defn}

\subsection{Relations, Operations, and Point-Free Algebraic Laws}\label{subsection.3.7}

\begin{defn}[Relations, Partial Orders, Equivalences, and Quotients]\label{defn.2.22}
Let $X$ be a collection and $n \ttin \Pos$.
\begin{enumerate}
    \item An \emph{$n$-ary homogeneous relation} on $X$ is a predicate $R$ on $\Prod(X, n)$. Let
    \[
    \Rel(X, n) \ttdefeq \Pred(\Prod(X, n))
    \]
    denote the collection whose members are $n$-ary homogeneous relations on $X$. The \emph{content} of $R \ttin \Rel(X, n)$ is the subcollection $\cont(R) \ttdefeq \Supp[R]$ in $\Pow(\Prod(X, n))$.
    \item For $n \tteq 2$, the multivalued morphism
    \[
    \cls[R] \ttdefeq (\mtt{supp}[X] \ttll \curry[R]) \ttin \Multi(X, X)
    \]
    assigns to each $a \ttin X$ its \emph{class} $\cls[R](a) \tteq \Supp[\curry[R](a)]$ in $\Pow(X)$ ($b \ttin \cls[R](a)$ if and only if $R(a, b) \mathrel{\mtt{is}}_{\Bool}\mtt{True}$). Even when $\curry[R](a) \mathrel{\mtt{!is}} \curry[R](b)$ as processes in memory for $a \mathrel{\mtt{!is}} b$, reflexivity, symmetry, and transitivity of $R$ ensure that
    \begin{equation}\label{equation.2.5b}
    R(a, b) \mathrel{\mtt{is}}_{\Bool}\mtt{True} \quad\text{if and only if}\quad \cls[R](a) \tteq \cls[R](b).
    \end{equation}
    A binary relation $R \ttin \Rel(X, 2)$ is called:
    \begin{enumerate}
        \item \emph{reflexive} if $\Diag(X) \ttle \cont(R)$;
        \item \emph{symmetric} if its relational transpose $\tr[R] \ttdefeq (R \ttll \swap[X, X])$ (which satisfies $\cls[\tr[R]] \tteq \tr[\cls[R]]$) satisfies $\tr[R] \tteq R$;
        \item \emph{anti-symmetric} if $\Inter(\cont(R), \cont(\tr[R])) \ttle \Diag(X)$;
        \item \emph{transitive} if $(\cls[R] \ttll_w \cls[R])(x) \ttle \cls[R](x)$ for all $x \ttin X$.
    \end{enumerate}
    \item A reflexive, anti-symmetric, and transitive relation is called a \emph{partial order}. A reflexive, symmetric, and transitive relation is called an \emph{equivalence relation}; let $\Eq(X) \ttle \Rel(X, 2)$ denote the collection whose members are equivalence relations on $X$. Furthermore, for a system $C \ttle \Pow(X)$:
    \begin{enumerate}
        \item $C$ is a \emph{cover} of $X$ if $\Agg[C] \tteq X$; let $\Cov(X) \ttle \Pow(\Pow(X))$ denote the collection whose members are covers of $X$.
        \item $C$ is a \emph{strict cover} of $X$ if $C \ttin \Cov(X)$ and $\Empty_X \ttnotin C$; let $\SCov(X) \ttle \Cov(X)$ denote the collection whose members are strict covers of $X$.
        \item $P$ is a \emph{partition} of $X$ if $P \ttin \SCov(X)$ and its blocks are pairwise disjoint; let $\Part(X) \ttle \SCov(X)$ denote the collection whose members are partitions of $X$.
    \end{enumerate}
    For any $R \ttin \Eq(X)$, its \emph{quotient collection} is the partition
    \[
    \Quot(X, R) \ttdefeq \NCod(\cls[R]) \ttin \Part(X),
    \]
    and $\quot[R] \ttdefeq \coeff[\cls[R]]: X \to \Quot(X, R)$ ($\quot[R](a) \tteq \cls[R](a)$) is the canonical epimorphism. By \eqref{equation.2.5b}, $R(a, b) \mathrel{\mtt{is}}_{\Bool}\mtt{True}$ if and only if $\quot[R](a) \tteq \quot[R](b)$, establishing $\Eq(X) =_{\mtt{iso}} \Part(X)$ on classical collections.
    \item Given a partial order $\ttle_C$ on a collection $C$ and morphisms $a, b \ttin \Mor(D, C)$, we write $a \ttle_C b$ if $a(u) \ttle_C b(u)$ for all $u \ttin D$. By anti-symmetry of $\ttle_C$, $a \ttle_C b$ and $b \ttle_C a$ hold simultaneously if and only if $a \tteq b$.
\end{enumerate}
\end{defn}

\begin{lem}[Quotients are partitions]\label{lem.2.22.part}
For $R\ttin\Eq(X)$, $\Quot(X,R)=\NCod(\cls[R])$ is a partition of $X$,
and the assignment $R\mapsto\Quot(X,R)$ is an isomorphism
$\Eq(X)\simeq\Part(X)$ on classical collections:
\[
\Psi(P)(a,b)\text{ if and only if }
\text{there exists }A\ttin P\text{ with }a\ttin A\text{ and }b\ttin A.
\]
\end{lem}
\begin{proof}
Reflexivity gives $a\ttin\cls[R](a)$, so every block is nonempty and the
classes cover $X$. If $a\ttin\cls[R](b)$ and $a\ttin\cls[R](c)$, then
$R(b,a)$ and $R(a,c)$ hold; symmetry and transitivity give $R(b,c)$, whence
the classes of $b$ and $c$ coincide. Thus distinct blocks are disjoint and
$\Quot(X,R)\ttin\Part(X)$. For the inverse, define $\Psi(P)$ by
membership in a common block of $P$. Reflexivity, symmetry and transitivity
of $\Psi(P)$ follow from the partition axioms, and
$\Psi(\Quot(X,R))=R$. Conversely $\Quot(X,\Psi(P))=P$, since the
$\Psi(P)$-class of $a$ is the unique block of $P$ containing $a$. Both
constructions are compatible with typed extensional equality, giving the
stated isomorphism.
\end{proof}

\begin{defn}[Total, Partial, and External Operations]\label{defn.2.23}
Let $X$ be a collection and $n \ttin \Nat$.
\begin{enumerate}
    \item An \emph{$n$-operation} on $X$ is a morphism $\mtt{op}: \Prod(X, n) \to X$. Let
    \[
    \Op(X, n) \ttdefeq \Mor(\Prod(X, n), X)
    \]
    denote the collection whose members are $n$-operations on $X$, and let
    \[
    \FOp(X) \ttdefeq \Union(\Op(X, n), n \ttin \Nat)
    \]
    denote the collection of \emph{finitary operations} on $X$. For $n \tteq 0$, $\Op(X, 0) \tteq \Mor(\Empty, X)$ (so $\Op(X, 0) =_{\mtt{iso}} X$) has a unique input $\mtt{null}_X\ttdefeq\mtt{nill}[X]$, the confined empty-source morphism. Every nullary operation is therefore constant: $c_e(\mtt{null}_X)\ttdefeq e\ttin X$. When the target is clear, we write simply $\mtt{null}$ for this confined zero tuple; the targetless open zero tuple is used only through the canonical isomorphism $\Mor(\Empty,X)=_{\mtt{iso}}\Unit[\mtt{null}]$.
    \item An \emph{$n$-ary partial operation} on $X$ is a mapping $\mtt{op}: \Prod(X, n) \nrightarrow X$ with effective domain $\EDom(\mtt{op}) \ttin \Pow(\Prod(X, n))$. Let
    \[
    \POp(X, n) \ttdefeq \Map(\Prod(X, n), X)
    \]
    denote the collection whose members are $n$-ary partial operations on $X$ (satisfying $\POp(X, n) =_{\mtt{iso}} \Mor(\Prod(X, n), \Maybe(X))$).
    \item Given an operator collection $A$, a \emph{left external operation} (or \emph{left action}) of $A$ on $X$ is a morphism $\mtt{act}: \Prod(A, X) \to X$. Let
    \[
    \LAct(A, X) \ttdefeq \Mor(\Prod(A, X), X)
    \]
    denote the collection whose members are left actions of $A$ on $X$ (satisfying $\LAct(A, X) =_{\mtt{iso}} \Mor(A, \End(X))$).
\end{enumerate}
\end{defn}

\begin{rem}[Point-Free Formulation of Algebraic Laws]\label{rem.2.24}
All fundamental properties of operations in $\FOp(X)$ are expressed in our constructor syntax as point-free functional equalities ($\tteq $):
\begin{enumerate}
    \item \emph{Idempotence:} $u \ttin  \Op(X, 1)$ is idempotent if and only if $(u \ttll  u) \tteq  u$; $\mtt{op} \ttin  \Op(X, 2)$ is idempotent if and only if $(\mtt{op} \ttll  \diag[X]) \tteq  \id[X]$.
    \item \emph{Commutativity:} $\mtt{op} \ttin  \Op(X, 2)$ is commutative if and only if $(\mtt{op} \ttll  \swap[X, \allowbreak X]) \tteq  \mtt{op}$.
    \item \emph{Associativity:} $\mtt{op} \ttin  \Op(X, 2)$ is associative if and only if, in $\Mor(\Prod(X, 3), X)$,
    \[
    (\mtt{op} \ttll  \prodmor[\mtt{op}, \id[X]] \ttll  \lunflatten) \tteq  (\mtt{op} \ttll  \prodmor[\id[X], \mtt{op}] \ttll  \runflatten).
    \]
    \item \emph{Neutral Entity:} $c_e \ttin  \Op(X, 0)$ ($e \ttdefeq  c_e(\mtt{null}) \ttin  X$) is neutral for $\mtt{op} \ttin  \Op(X, 2)$ if and only if
\begin{align*}
    \ltrans[\mtt{op}, e] &\ttdefeq \curry[\mtt{op}](e) \\
      &\tteq \id[X]
\end{align*}
 and
\begin{align*}
    \rtrans[\mtt{op}, e] &\ttdefeq \curry[\mtt{op} \ttll  \swap[X, X]](e) \\
      &\tteq \id[X],
\end{align*}
 or equivalently:
    \begin{align*}
    (\mtt{op} \ttll  \pair[c_e \ttll  \pair[\mtt{null}], \id[X]]) &\tteq \id[X] \\
      &\tteq (\mtt{op} \ttll  \pair[\id[X], c_e \ttll  \pair[\mtt{null}]]).
\end{align*}
    \item \emph{Inverse Operation:} $\mtt{inv} \ttin  \Op(X, 1)$ is a two-sided inverse operation for $(\mtt{op}, c_e)$ if and only if
    \begin{align*}
    (\mtt{op} \ttll  \pair[\mtt{inv}, \id[X]]) &\tteq (c_e \ttll  \pair[\mtt{null}]) \\
      &\tteq (\mtt{op} \ttll  \pair[\id[X], \mtt{inv}]).
\end{align*}
    \item \emph{Distributivity:} $\mtt{mul} \ttin  \Op(X, 2)$ distributes over $\mtt{add} \ttin  \Op(X, 2)$ if and only if, in $\Mor(\Prod(X, 3), X)$,
    \begin{align*}
    (\mtt{mul} \ttll  \prodmor[\id[X], \mtt{add}] \ttll  \runflatten) &\tteq (\mtt{add} \ttll  \pair[\mtt{mul} \ttll  \pair[\proj[0], \proj[1]], \\
    &\ \mtt{mul} \ttll  \pair[\proj[0], \proj[2]]]), \\
    (\mtt{mul} \ttll  \prodmor[\mtt{add}, \id[X]] \ttll  \lunflatten) &\tteq (\mtt{add} \ttll  \pair[\mtt{mul} \ttll  \pair[\proj[0], \proj[2]], \\
    &\ \mtt{mul} \ttll  \pair[\proj[1], \proj[2]]]).
\end{align*}
\end{enumerate}
\end{rem}

\begin{defn}[Closed Subcollections, Operational Commutation, and Congruences]\label{defn.2.25}
Let $X$ and $Y$ be collections and $n \ttin  \Nat$.
\begin{enumerate}
    \item A subcollection $S \ttle  X$ is \emph{$n$-closed} (or \emph{stable}) under $\mtt{op} \ttin  \Op(X, n)$ if $\NCod(\mtt{op}\ttbar _{\Prod(S, \allowbreak n)}) \ttle  S$, in which case
\[
\mtt{op}\ttdbar _S \ttdefeq \corest(\mtt{op}\ttbar _{\Prod(S, n)}, S)
\]
in $\Op(S, n)$
 is the \emph{induced operation} on $S$ (note that for $n \tteq  0$, $\Prod(S, 0)=\Mor(\Empty,S)$ has exactly one confined empty-source morphism, even when $S \tteq  \Empty_X$; $0$-closure under a nullary constant $c_e \ttin  \Op(X, 0)$ therefore means $c_e(\mtt{null}) \ttin  S$, forcing $S \ttneq  \Empty_X$). If $\mtt{op} \ttin  \POp(X, n)$ is partial, any subcollection $S \ttle  X$ inherits an \emph{induced partial operation} (or \emph{concrete initial lift}) $\mtt{op}\ttdbar _S \ttin  \POp(S, n)$ defined on
\[
\EDom(\mtt{op}\ttdbar _S) \ttdefeq  \Inter(\EDom(\mtt{op}), \Inter(\Prod(S, n), \preimg[\multi[\eff(\mtt{op})]](S)));
\]
 we say that $S\ttle X$ is \emph{closed} under
$\mtt{op}\ttin\POp(X,n)$ if
\[
\NCod(\mtt{op}\ttbar_{\Inter(\EDom(\mtt{op}),\Prod(S,n))})\ttle S,
\]
in which case
\[
\EDom(\mtt{op}\ttdbar_S)
\tteq\Inter(\EDom(\mtt{op}),\Prod(S,n)),
\]
so that $\inc[S,X]$ commutes both initial-strictly and pullback-strictly
with $\mtt{op}\ttdbar_S$ and $\mtt{op}$.
    \item A morphism $f: X \to Y$ \emph{commutes} with total operations $\mtt{op}_X \ttin  \Op(X, n)$ and $\mtt{op}_Y \ttin  \Op(Y, n)$ if
    \begin{equation}\label{equation.2.6}
\begin{aligned}
    (f \ttll  \mtt{op}_X) &\tteq (\mtt{op}_Y \ttll  \prodmor[f, \dots, f]), \\
    &\text{in } \Mor(\Prod(X, n), Y).
\end{aligned}
\end{equation}
    If $\mtt{op}_X\ttin\POp(X,n)$ and $\mtt{op}_Y\ttin\POp(Y,n)$ are partial
operations, $f:X\to Y$ \emph{commutes} with $\mtt{op}_X$ and $\mtt{op}_Y$ if
\[
\NCod(\prodmor[f,\dots,f]\ttbar_{\EDom(\mtt{op}_X)})\ttle\EDom(\mtt{op}_Y)
\]
and
    \[
    (f \ttll  \eff(\mtt{op}_X)) \tteq  (\mtt{op}_Y \ttll  \prodmor[f, \dots, f] \ttll  \inc[\EDom(\mtt{op}_X), \Prod(X, n)]).
    \]
    We say that $f$ \emph{commutes initial-strictly (in the concrete initial-lift sense)} with $\mtt{op}_X, \mtt{op}_Y \ttin  \POp$ if, in addition, 
\begin{align*}
    \EDom(\mtt{op}_X) &\tteq \Inter\big(\preimg[\multi[\prodmor[f, \dots, f]]](\EDom(\mtt{op}_Y)), \\
      &\qquad\qquad \ \preimg[\multi[\eff(\mtt{op}_Y) \ttll  \prodmor[f, \dots, f]]](\NCod(f))\big),
\end{align*}
 and \emph{commutes pullback-strictly (or closed initial-strictly)} if 
\[
\EDom(\mtt{op}_X) \tteq  \preimg[\multi[\prodmor[f, \dots, f]]](\EDom(\mtt{op}_Y))
\]
 (which coincides with concrete initial-lift strictness if and only if $\NCod(f)$ is closed under $\mtt{op}_Y$ on $\prodmor[f, \dots, f](\Prod(X, n))$, and in particular whenever $f$ is surjective); We say that $f$ \emph{commutes final-strictly} (or \emph{quotient-strictly
onto $Y$}) with $\mtt{op}_X,\mtt{op}_Y\ttin\POp$ if, in addition,
\[
\EDom(\mtt{op}_Y)\tteq\NCod(\prodmor[f,\dots,f]\ttbar_{\EDom(\mtt{op}_X)}).
\]
This coincides with pullback-strictness whenever $\EDom(\mtt{op}_X)$ is
saturated with respect to $\mtt{ker}[f]$, and in particular whenever
$f\ttin\Bij(X,Y)$.
    \item An equivalence relation $R \ttin  \Eq(X)$ is an \emph{operational congruence} for $\mtt{op} \ttin  \Op(X, n)$ if there exists a (necessarily unique) operation $\mtt{op}/R \ttin  \Op(\Quot(X, R), n)$ such that $\quot[R]: X \to \Quot(X, R)$ commutes with $\mtt{op}$ and $\mtt{op}/R$:
    \[
    (\quot[R] \ttll  \mtt{op}) \tteq  ((\mtt{op}/R) \ttll  \prodmor[\quot[R], \dots, \quot[R]]).
    \]
    If $\mtt{op} \ttin  \POp(X, n)$ is partial, $R$ is an operational congruence for $\mtt{op}$ if there exists $\mtt{op}/R \ttin  \POp(\Quot(X, \allowbreak R), \allowbreak n)$ with 
\[
\EDom(\mtt{op}/R) \ttdefeq  \NCod(\prodmor[\quot[R], \dots, \quot[R]]\ttbar _{\EDom(\mtt{op})})
\]
 with which $\quot[R]$ commutes (so $\quot[R]$ commutes final-strictly with $\mtt{op}$ and $\mtt{op}/R$; if in addition $\EDom(\mtt{op})$ is saturated under $R$, $\quot[R]$ also commutes initial-strictly).
\end{enumerate}
\end{defn}

\subsection{Hierarchy of Universes and Higher-Order Power Collections}\label{subsection.3.8}

\begin{defn}[Universes and Higher-Order Power Collections]\label{defn.2.26}
We distinguish the following universe notions and the associated power collections.
\begin{enumerate}
    \item A \emph{universe} $\Univ$ is a system of collections endowed with structural constructors under which $\Univ$ is closed (with $\Univ \ttnotin  \Univ$ by strict irreflexivity). An \emph{inductive universe} is a universe $\Univ$ in which every collection $X \ttin  \Univ$ satisfies the Principle of Induction (Definition \ref{defn.2.15}(3)).
    \item A \emph{Martin-L\"of universe} is an inductive, bicartesian closed universe (closed under finite products, finite coproducts, and function spaces $\Func(X, Y)$) containing $\Empty$, $\Unit[0]$, $\Bool$, and $\Nat$. It is closed under dependent products $\Prod(X[i],\allowbreak i \ttin  I)$ and dependent coproducts $\Coprod(X[i],\allowbreak i \ttin  I)$ at the level carrying the family code: if $I$ and the dependent family code $X$ lie in $\mathcal U_m$, then the corresponding (co)product lies in $\mathcal U_m$. In particular, when the family is presented as $X\ttin\Fam(I,\Univ_n)=\Mor(I,\Univ_n)$, its codomain parameter $\Univ_n$ puts that family code and its dependent (co)product in $\Univ_{n+1}$; this is the level-lifting clause of Section \ref{subsection.guardrails}(3), not a claim that the family code lies in $\Univ_n$. If an equivalent family code is already available in $\mathcal U_n$, the (co)product remains in $\mathcal U_n$.
    \item A \emph{classical universe} is a Martin-L\"of universe satisfying $\Dec(X) \tteq  \Pow(X)$ for every $X \ttin  \Univ$ (equivalently, the Law of Excluded Middle for subcollection membership, $\Omega =_{\mtt{iso}} \Bool$).
    \item A \emph{power universe} is a hereditary universe ($X \ttin  \Univ$ and $S \ttin  \Pow(X)$ imply $S \ttin  \Univ$) closed under the power endomorphism $\mtt{pow}[\Univ]: \Univ \to \Univ$ ($\mtt{pow}[\Univ](X) \ttdefeq  \Pow(X)$). For $X \ttin  \Univ$ and $n \ttin  \Nat$, the \emph{power collection of order} $n$ is defined via iteration (Proposition \ref{prop.2.16b}) by
\[
\Pow(X, n) \ttdefeq \mtt{iter}[n][\mtt{pow}[\Univ]](X)
\]
in $\Univ$,
 satisfying $\Pow(X, 0) \tteq  X$, $\Pow(X, \allowbreak \mtt{succ}(k)) \tteq  \Pow(\Pow(X, \allowbreak k))$, and $\Pow(\Pow(X, \allowbreak n), \allowbreak m) \tteq  \Pow(X, \allowbreak n + m)$ (by induction on $m \ttin  \Nat$ via Propositions \ref{prop.2.16b} and \ref{prop.2.16c}).
    \item A \emph{Grothendieck universe} $\Univ$ (assumed as our ambient universe throughout the sequel) is a transitive ($X_0 \ttin  X \ttin  \Univ$ for a collection $X_0$ implies $X_0 \ttin  \Univ$), classical Martin-L\"of and power universe that is \emph{closed under families}: $\Univ$ is closed under $\Agg$, and for every $I \ttin  \Univ$ and $F \ttin  \Fam(I, \Univ)$, $\NCod(F) \ttin  \Univ$ and $\Union(F[i],i\ttin I)\ttin\Univ$. When all $F[i]$ are subcollections of one collection $X$, this union is $\Agg[\NCod(F)]$ and satisfies
\[
\Union(F[i], i \ttin I) \tteq \Agg[\NCod(F)]
\]
in $\Univ$; for mixed descriptors it is the bounded membership-profile union of Definition \ref{defn.formal.tag-model}. The family/replacement and closure statements in items (2) and (5) use the same level convention: each result lies in the level carrying its input family code, and remains in $\mathcal U_n$ when an equivalent family code is already available there.

\end{enumerate}
\end{defn}

\begin{rem}[Logical Regime and Choice-Free Discipline]\label{rem.2.27}
We work in two parallel logical regimes. The references ``Remark \ref{rem.2.27}(1)'' throughout the paper refer to the first item below.
\begin{enumerate}[leftmargin=*, align=left]
    \item[(1)] \emph{Intuitionistic / topos-valid regime.} Replace classification by $\Bool$ with the subobject classifier $\Omega\ttdefeq\Pow(\Unit[\Empty])$. A predicate is $p:X\to\Omega$ and its support is the pullback of $\mathsf{true}:1\to\Omega$; relations and property axioms are $\Omega$-valued. Partial maps have decidable effective domains when totalization into $\Maybe(Y)$ is used. Compatible gluing is admitted when the union of the effective domains is decidable (or when the process sort admits arbitrary partial domains). These side conditions are necessary intuitionistically: a union of decidable subobjects need not itself be decidable. Theorem \ref{thm.formal.intuitionistic-model} constructs an internal model under an explicit NNO, universe-closure and well-founded-code hypothesis; it does not assert that every elementary topos supplies these data.
    \item[(2)] \emph{Classical Boolean regime.} Throughout the main development, every Grothendieck universe $\Univ$ satisfies $\Dec(X) \tteq  \Pow(X)$ for all $X \ttin  \Univ$ (Definition \ref{defn.2.26}(4)). This assumption ensures: every subcollection $S \ttin  \Pow(X)$ has a characteristic predicate $\mtt{char}[X](S) \ttin \Pred(X)$ with support $S$, and predicates into $\Bool$ classify all subcollections; partial mappings $g \ttin \Map(X,Y)$ have decidable effective domains $\EDom(g) \ttin \Dec(X)$, allowing global totalization $\tot[g] \ttin \Mor(X, \Maybe(Y))$ with $\Maybe(Y) \ttdefeq  Y + \Void$; and power attributes $T_X \ttin \Pow(F(X), n+1)$ can be equivalently represented as subcollections or $\Bool$-valued predicates. This is the regime of Theorem \ref{thm.formal.full-consistency}; Theorem \ref{thm.formal.intuitionistic-model} concerns the separate $\Omega$-valued variant.
\end{enumerate}
Within the classical AF theory, we maintain a \textbf{choice-free axiom discipline}: no AF choice axiom is assumed, though certain constructions (e.g., lifting sequences through surjections at order $n=2$ in Corollary \ref{cor.6.4.direct}) require Countable Choice $\mtt{AC}_\omega$ unless explicit sections or special structure (such as $\cap$-closure) is provided. Every theorem that uses $\mtt{AC}_\omega$ flags this explicitly in its statement or proof. The external model construction is carried out in ZFC and uses metatheoretic well-orders for profile normalization; this does not establish independence from choice in the metatheory. The internal intuitionistic construction in Theorem \ref{thm.formal.intuitionistic-model} uses no internal AC or LEM.
\end{rem}

\section{Formation and Structural Axioms}\label{section.construction-axioms}
This section states the formation rules that make the constructions of
Section \ref{section.basic-constructions} available as collections and
processes, the derived constructions obtained from them, the structural
axioms that govern them, and the formation restrictions that delimit their
scope. The primitive-only axioms are in Section \ref{section.foundations}.

\subsection{Formation Rules}\label{subsection.formation-rules}
The following are the primitive formation rules. All further collections
used in the paper are derived from them by the definitions of Section
\ref{section.basic-constructions}; the principal derivations are listed
after the rules.
\begin{enumerate}[leftmargin=4em,labelindent=1em,labelwidth=2.5em,labelsep=0.5em]
\item[(F1)] \emph{Binary collection operations.} For all collections $X,Y$,
the collections $\Union(X,Y)$ and $\Inter(X,Y)$ exist. For all collections
$X_0\ttle X$, the collection $\Compl(X_0,X)$ exists.
\item[(F2)] \emph{Power collection.} For every collection $X$, the collection
$\Pow(X)$ exists.
\item[(F3)] \emph{Morphism and mapping collections.} For all collections
$X,Y$, the collections $\Mor(X,Y)$ and $\Map(X,Y)$ exist.
\item[(F4)] \emph{Dependent coproducts.} For every collection $I$ and every
family $X[i]$ of collections indexed by $i\ttin I$, the collection
$\Coprod(X[i],i\ttin I)$ exists.
\item[(F5)] \emph{Universes.} For every $n\ttin\Nat$, the universe collection
$\Univ_n$ exists.
\item[(F6)] \emph{Process constructors.} The following are processes
whenever their arguments are well formed:
\begin{enumerate}
\item $\mtt{nill}$ is a process;
\item for every collection $X$, $\id[X]$ is a process;
\item for all collections $X,Y$ and $y\ttin Y$, $\mtt{const}[X,Y](y)$ is a
process;
\item for all composable processes $f,g$, $\mtt{compose}(g,f)$ is a process;
\item for every process $f$ and collection $S$, $\rest[f,S]$ is a process;
\item for every compatible family $\mathcal A\ttle\Map(X,Y)$,
$\glue[\mathcal A]$ is a process;
\item for all appropriate $x,s$ and $n\ttin\Nat$, $\mtt{rec}[x,s]$ and
$\mtt{iter}[n][s](x)$ are processes.
\end{enumerate}
\item[(F7)] \emph{Typed combinators.} The pairing, copairing, currying,
uncurrying, evaluation, totalization, and fiber constructors introduced in
Definitions \ref{defn.2.12}, \ref{defn.2.19}, \ref{defn.2.20}, and
\ref{defn.2.21a} exist as processes with the displayed source, target, and
defining equations.
\end{enumerate}

\begin{rem}[Status of the Formation Rules]\label{rem.formation-rules-status}
The rules F1--F7 are additional closure principles, not consequences of the
Basic Axioms. The Basic Axioms describe membership, application, attribution,
and the distinguished primitive data; they do not assert closure under
powers, function spaces, coproducts, universes, or the process constructors.
Models of the Basic Axioms need not contain these constructions. For example,
a model of ZFC without the power-set axiom can contain $\Nat$ but need not
contain $\Pow(\Nat)$.

The list F1--F6 is sufficient for the constructions used in this paper, but
it is not claimed to be minimal. Some entries may be derivable from others;
for instance, the process identities and constants are special morphisms once
$\Mor$ is available, and $\Map(X,Y)$ is related to
$\Mor(X,\Maybe(Y))$ by totalization. A full independence and minimality
analysis is not carried out here. What matters for the presentation is the
separation between the primitive closure rules and the derived formations
listed below.
\end{rem}

\subsection{Derived Constructions}\label{subsection.derived-constructions}
This subsection lists the constructions derived from F1--F6 and the
definitions of Section \ref{section.basic-constructions}. None of them is an
additional existence assumption.

\subhead{Derived collections}
The remaining collection formations are consequences of the definitions, not
additional assumptions:
\begin{itemize}
\item $\Bool\ttdefeq\Union(\Unit[\mtt{True}],\Unit[\mtt{False}])$ exists by
F1; $\Void\ttdefeq\Unit[\Null]$ exists by the Basic Axioms;
$\Maybe(Y)\ttdefeq\Coprod(Y,\Void)$ exists by F4.
\item $\Pred(X)\ttdefeq\Mor(X,\Bool)$ exists by F3.
\item $\Fam(I,S)\ttdefeq\Mor(I,S)$ exists by F3.
\item $\Tuple(X)\ttdefeq\Fam(\Nat,X)$ and
$\Tuple(X)[n]\ttdefeq\Fam(\Nat[:\!\ttlt \!n],X)$ exist by F3; the finite
tuple, string, and parenthesization collections are defined from $\Fam$,
$\Mor$, $\Coprod$, $\Union$, and $\Pow$.
\item $\Prod(X[i],i\ttin I)$ is the collection of sections of the dependent
coproduct $\Coprod(X[i],i\ttin I)$, hence exists by F3, F2, and F1.
\item $\Quot(X,R)$, $\Eq(X)$, and $\Part(X)$ are subcollections of suitable
power collections, hence exist by F2 and F1.
\item $\Op(X,n)\ttdefeq\Mor(\Prod(X,n),X)$,
$\POp(X,n)\ttdefeq\Map(\Prod(X,n),X)$,
$\Rel(X,n)\ttdefeq\Mor(\Prod(X,n),\Bool)$, and
$\Multi(D,X)\ttdefeq\Mor(D(X),\Pow(X))$ exist by F3.
\item $\Pow(X,n)$ is defined by iterating F2.
\end{itemize}

\subhead{Derived process combinators}
The following process combinators are defined from the primitive process
constructors of F6 and the collection constructions above; they are not
additional existence assumptions:
\begin{itemize}
\item projections $\proj[i]$ and pairing $\pair[f]$;
\item copairing $\copair[f]$;
\item currying $\curry$ and uncurrying $\uncurry$;
\item transposition $\tr$;
\item dependent evaluation
\[
\mtt{eval}[X,Y]\ttdefeq\uncurry[\id[\Mor(X,Y)]]
:\Prod(\Mor(X,Y),X)\to Y;
\]
\item singleton rectification $\ret_Y:\mtt{unit}[Y]\to Y$;
\item Boolean operations
$\mtt{not}:\Bool\to\Bool$ and
$\mtt{and},\mtt{or},\mtt{imp},\mtt{iff}:\Prod(\Bool,2)\to\Bool$,
together with bounded quantifiers
$\ttforall_X,\ttexists_X:\Pred(X)\to\Bool$;
\item equality and inclusion tests
\[
\mtt{eq\_test}[X]:\Prod(X,2)\to\Bool,
\qquad
\mtt{sub\_test}[X]:\Prod(\Pow(X),2)\to\Bool.
\]
\end{itemize}

\subsection{Structural Axioms}\label{subsection.structural-axioms}
The primitive relation $\prec$ and its structural clauses are stated in
Section \ref{section.foundations}. The formation rules of Subsection
\ref{subsection.formation-rules} assert the existence and sort of the
constructed objects. The following are the substantive structural axioms. The membership
equivalence, attribution projections, and bracket abstraction used here are
definitions from Section \ref{section.basic-constructions}.

These axioms are not part of the object ontology of Section \ref{section.attributed-objects}.
They are motivated by the process and model layers. A35 supplies the
canonical selector used in singleton rectification (Definition
\ref{defn.2.11}), in the canonical graph construction for morphisms (Remark
\ref{rem.canonical-graph}), and in the verification of canonical
representatives in the tagged model. Without it, those definitions would
require a choice or would not be well-defined. A36 supplies compatible
gluing for totalization, for the equivalence
$\Map(X,Y)=_{\mtt{iso}}\Mor(X,\Maybe(Y))$, and for the evaluator
construction in the tagged model. Without it, compatible partial processes
could not be assembled into a single process.
\begin{axiom}[Canonical Selectors]
Every collection carries a canonical selector.
\begin{enumerate}[leftmargin=4em,labelindent=1em,labelwidth=2.5em,labelsep=0.5em]
\item[(A35)] For every collection $Y$, there is a process
$\can_Y:Y\to Y$ such that for all $y,y_0,y_1\ttin Y$:
\[
\can_Y(y)\ttin Y,
\qquad
\can_Y(y)\sim_Y y,
\qquad
\can_Y\ttll\can_Y\tteq\can_Y,
\]
and
\[
\can_Y(y_0)\mathrel{\mtt{is}}\can_Y(y_1)
\text{ if and only if } y_0\sim_Y y_1.
\]
\end{enumerate}
\end{axiom}

\begin{rem}[Descriptor Keys]
The selector $\can_Y$ of A35 is realized in the tagged model by the
descriptor key map $q_\sigma$ and the realization map $r_\sigma$ developed in
Section \ref{section.tagged-model}. The relation $y\sim_Y y'$ is the
object-language form of equality of descriptor keys. Keys are model-level
codes, not object-language primitives; the object axiom mentions only
collections, processes, membership, and subcollections.
\end{rem}

\begin{rem}[Canonical Graph Construction for Morphisms]\label{rem.canonical-graph}
We record the construction of the canonical selector on $\Mor(A,B)$.
Let $A$ and $B$ be collections and let $f\ttin\Mor(A,B)$. Define
\[
p_f\ttdefeq
\mtt{eq\_test}[B]\ttll
\pair[\can_B\ttll f\ttll\proj[0],\proj[1]]
\ttin\Pred(\Prod(A,B)),
\]
so that
\[
p_f(x,y)\mathrel{\mtt{is}}_{\Bool}\mtt{True}
\text{ if and only if } y\sim_B f(x).
\]
The normalized graph is
\[
\mtt{graph}(f)\ttdefeq\Supp[p_f]\ttin\Pow(\Prod(A,B)).
\]
It is total, single-valued on membership classes, and source-extensional:
\[
(x,\can_B(f(x)))\ttin\mtt{graph}(f),
\]
\[
(x,y),(x,z)\ttin\mtt{graph}(f)\text{ implies } y\tteq_B z,
\]
\[
x\sim_A x'
\text{ implies }
\can_B(f(x))\mathrel{\mtt{is}}\can_B(f(x')).
\]
The canonical process rule determined by a total graph
$G\ttin\Pow(\Prod(A,B))$ evaluates $x\ttin A$ using the common output membership class
and returns its canonical representative:
\[
\mtt{proc}(\mtt{graph}(f))(x)\tteq_B\can_B(f(x)).
\]
Consequently
\[
\can_{\Mor(A,B)}(f)
=((\mtt{proc}(\mtt{graph}(f))\ttcolons A)\ttcolons B)
\]
is a member of $\Mor(A,B)$ and is extensionally equal to $f$.
\end{rem}

\begin{axiom}[Compatible Gluing]
For every compatible family of partial maps there is a unique glued process.
\begin{enumerate}[leftmargin=4em,labelindent=1em,labelwidth=2.5em,labelsep=0.5em]
\item[(A36)] For every collection $\mathcal A\ttle\Map(X,Y)$ of pairwise
compatible partial maps, there is a process $\glue[\mathcal A]$, unique up
to $\tteq$, such that
\[
\NDom(\glue[\mathcal A])
\tteq
\Union(\EDom(h),h\ttin\mathcal A),
\]
and
\[
\glue[\mathcal A]\ttbar_{\EDom(h)}
\tteq_{\EDom(h)}h
\qquad(h\ttin\mathcal A).
\]
\end{enumerate}
\end{axiom}

\begin{rem}[Why Compatible Gluing Does Not Imply Global Choice]\label{rem.glue.choice}
Axiom (Compatible Gluing) is a restricted, typed gluing principle, not a choice principle for arbitrary families of nonempty sets. Given a compatible family of partial processes whose union-domain is covered, each input has an output prescribed by any member defined there; compatibility makes that output independent of the member. Thus the union of the graphs is a unique glued graph, and its dedicated singleton-or-realization evaluator supplies the required process. No selection from the family is used. This does not derive compatible gluing from the other AF axioms, but Theorem \ref{thm.formal.full-consistency} verifies the graph-union formation clause directly in the tagged model.
\end{rem}

\subsection{Guardrails}\label{subsection.guardrails}

Because the proposed system treats collections, processes, and attributed structures uniformly as entities, we record five guardrails. The level-indexed syntax and tagged-set model in Sections \ref{section.formal-syntax} and \ref{section.tagged-model} give their formal interpretation:

\begin{enumerate}
    \item \emph{Bounded Combinator Separation Instead of Unrestricted Comprehension (Blocking Russell's Paradox).} The language of $\mathbf{AF}$ contains no comprehension term $\{x \mid \Phi(x)\}$ at all: bounded separation is the only way to form a subcollection, and every collection in $\Univ$ is constructed from primitive collections ($\Empty$, $\Unit[x]$, $\Bool$, $\Nat$) via the bounded collection combinators ($\Union$, $\Inter$, $\Compl$, $\Pow$, $\Agg$, $\Coagg$, $\Prod$, $\Coprod$, $\Mor$). Extracting a subcollection via a predicate $p \ttin  \Pred(X) \tteq  \Mor(X, \allowbreak \Bool)$ (or an $\Omega$-valued predicate $p \ttin  \Mor(X, \Omega)$ in the intuitionistic regime of Remark \ref{rem.2.27}(1)) is performed exclusively through the support combinator
\[
\Supp[p] \ttdefeq \fib[p](\mtt{True}) \ttin \Pow(X)
\quad\big(\text{resp.~}\mtt{supp}_{\Omega}[X](p) \ttdefeq \fib[p](\Unit[\Empty]) \ttin \Pow(X)\big),
\]
which requires an \emph{already-constructed domain collection} $X \ttin \Univ$ and leaves no binding occurrence of a variable in the object language. We are careful to distinguish this strict syntactic claim from the informal metalanguage: side conditions written ``$x \ttin \Supp[p]$ if and only if $p(x) \mathrel{\mtt{is}}_{\Bool}\mtt{True}$'' are statements \emph{about} the constructed collection, not further comprehension terms. Each of the uses of $\Supp$, $\Compl$, $\Agg$, and $\Coagg$ in Definitions \ref{defn.2.1}--\ref{defn.2.22} is likewise an application of one of the listed combinators to previously constructed arguments, so the guardrail is observed throughout.
    \item \emph{Domain-Bounded Process Synthesis and Irreflexive Applicability (Blocking Curry's Paradox).} Axioms (Application), (Dependency), and (Attribution), together with the derived process combinators of Subsection \ref{subsection.derived-constructions}, block self-applicative paradoxes directly: no process is applicable to itself ($f \ttnsim  f$), and every non-null process is synthesized from primitive constructors via domain-bounded combinators ($\ttll $, $\rest[f, S]$, $\pair$, $\copair$, $\curry$, $\uncurry$, $\glue[\mathcal{A}]$, $\mtt{rec}[x, s]$) whose domain is an existing collection $D \ttin  \Univ$.
    \item \emph{Tarski--Grothendieck Universe Stratification (Blocking Cantor's and Burali-Forti's Paradoxes).} By Definition \ref{defn.2.26}(1), any universe $\Univ$ satisfies $\Univ \ttnotin  \Univ$, precluding a universal collection of all collections within $\Univ$. Whenever $\Univ$ serves as the codomain or domain of a higher-level morphism (such as a base-dependent signature $\mtt{Sig}: \mtt{Obj} \to \Fam(I, \allowbreak \Univ)$ in Definition \ref{defn.3.8}(2)) that morphism resides in a next Grothendieck universe $\Univ^+$ satisfying $\Univ \ttin  \Univ^+$.
    \item \emph{Well-Founded Attribution Trees (Blocking Circular Attribution Paradoxes).} In the syntactic attribution-generated subclass, Axiom (Attribution) gives finite unpeeling to primitive roots, so no finite attribution tree is identical to a proper extension of itself. This does not by itself establish termination for semantic collections or processes; their well-founded dependency is separately postulated in Axiom (Dependency).
    \item \emph{The Principle of Bilateral Confinement (Blocking Half-Typing Paradoxes in Applications, Maps, Tuples, and Frames).} A parameterized construction forms a collection only when \emph{both} its input/index degrees of freedom and its output/target/attribute degrees of freedom are confined to previously constructed collections. Indeed, if for a non-empty collection $X \ttneq  \Empty$ (even $X \ttdefeq  \Unit[0]$) there existed an unrestricted collection ``$\Func(X)$'' of all applications $f: X \to \text{?}$ with unconstrained codomain, ``$\Func(X)$'' would already violate the well-founded evaluation stratification of Axiom (Dependency), and if one could fix $x_0 \ttin  X$ and separate via a membership predicate the subcollection $R \ttle  \Func(X)$ of applications satisfying $f \ttnotin  f(x_0)$, the constant application $c_R: X \to \text{?}$ with $c_R(x) \ttdefeq  R$ would yield the Russell contradiction $c_R \ttin  R$ if and only if $c_R \ttnotin  c_R(x_0) \tteq  R$! By the same diagonal argument, ``$\Map(X)$'' (all maps $f: X \nrightarrow \text{?}$), ``$\Fam(I)$'' (all families $a: I \to \text{?}$ for $I \ttneq  \Empty$), ``$\Tuple[n]$'' ($n \ttgt  0$), ``$\FTuple$'', and untyped frames ``$\Frame(X, I)$'' cannot exist as collections; they are \emph{open concepts}, whereas specifying a target collection $Y$ or signature $\mtt{Sig}: \mtt{Obj} \to \Fam(I, \allowbreak \Univ)$ produces the bilaterally confined collections $\Mor(X,Y)$, $\Map(X,Y)$,
$\Fam(I,Y)$, the dependent product
\[
\Prod(X[i],i\ttin I)\ttle\Fam(I,\Coprod(X[i],i\ttin I)),
\]
and the collections $\Tuple(Y)[n]$, $\FTuple(Y)$, and 
\[
\Frame(\mtt{Obj}, \mtt{Sig}) =_{\mtt{iso}} \Coprod(\Prod(\mtt{Sig}(x_0)[i], i \ttin  I), x_0 \ttin  \mtt{Obj}).
\]

\end{enumerate}

\section{Attributed Objects and Signature Architecture}\label{section.attributed-objects}

In this section, we carry out the ontological stage of the development, answering Question \ref{question.1}. We use the primitive attribution operator ($\ttcolons $) in two construction stages, followed by validation: first to attach an $I$-indexed family of structural attributes $t_0$ to a base entity $x_0$ (\emph{attribute frame}), second to attach a $K$-indexed family of predicates $p_0$ to $x_0 \ttcolons  t_0$ (\emph{property frame}), and third to validate that all predicates in $p_0$ evaluate to $\mtt{True}$ on $x_0 \ttcolons  t_0$ (\emph{object}).

\subsection{Attribute Frames, Property Frames, Objects, Reducts, and Specializations}

\begin{defn}[Attribution Projections]\label{defn.attribution-projections}
For every entity $x$ and attribute $a$, the structural projections are
defined on attributed entities by
\[
\mtt{unattr}_0(x\ttcolons a)\ttdefeq x,
\qquad
\mtt{unattr}_1(x\ttcolons a)\ttdefeq a.
\]
\end{defn}

\begin{defn}[Attribute Frame, Property Frame, and Object]\label{defn.3.1}
Let $I$ and $K$ be index collections.
\begin{enumerate}
    \item An \emph{attribute frame} (or \emph{pre-object}) indexed by $I$ is an entity $x_0$ endowed with an $I$-indexed family $t_0: I \to \text{?}$ ($\Dom(t_0) \tteq  I$), written $x_0 \ttcolons  t_0$. While ``attribute frame indexed by $I$'' is an open concept, whenever $x_0 \ttin  \mtt{Obj}$ and $t_0 \ttin  \Prod(\mtt{Sig}(x_0)[i], \allowbreak i \ttin  I)$ are confined by a signature scheme $\mtt{Sig}$ over $\mtt{Obj}$ (Definition \ref{defn.3.8}(2)), the resulting attribute frames form the bilaterally confined collection 
\[
\Frame(\mtt{Obj}, \mtt{Sig}) =_{\mtt{iso}} \Coprod(\Prod(\mtt{Sig}(x_0)[i], i \ttin  I), x_0 \ttin  \mtt{Obj})
\]
 (whose membership tests are
\[
(\mtt{unattr}_0(z),\mtt{unattr}_1(z))
\ttin\Coprod(\Prod(\mtt{Sig}(x_0)[i],i\ttin I),x_0\ttin\mtt{Obj})
\]
up to frame equality $\tteq_{\mtt{obj}}$). The isomorphism is implemented by
\[
z\mapsto(\mtt{unattr}_0(z),\mtt{unattr}_1(z)),
\]
with inverse $(x_0,t_0)\mapsto x_0\ttcolons t_0$; attribution injectivity
(A14) makes it bijective.
    \item A \emph{property frame} with attribute scheme $I$ and property scheme $K$ is an attribute frame $x_0 \ttcolons  t_0$ ($\Dom(t_0) \tteq  I$) endowed with a $K$-indexed family of processes $p_0: K \to \text{?}$ ($\Dom(p_0) \tteq  K$) in which each term $p_0[k]$ ($k \ttin  K$) is a domain-bounded predicate on a signature-confined frame collection $Z \ttdefeq  \Frame(\Unit[x_0], \allowbreak \mtt{Sig})$ containing $(x_0 \ttcolons  t_0)$ (or on $\Unit[x_0 \ttcolons  t_0]$, so $p_0[k] \ttin  \Pred(Z)$ in accordance with domain-boundedness of applicability (A6) and $p_0[k](x_0 \ttcolons  t_0) \ttin  \Bool$). We write $((x_0 \ttcolons  t_0) \ttcolons  p_0)$ (also abbreviated typographically as $x_0 \ttcolons  (t_0, p_0)$) for a property frame; termwise evaluation defines the predicate $\mtt{eval\_props}[p_0](x_0 \ttcolons  t_0) \ttin  \Pred(K)$ given by
\[
\mtt{eval\_props}[p_0](x_0 \ttcolons  t_0)[k] \ttdefeq  p_0[k](x_0 \ttcolons  t_0).
\]

    \item An \emph{object} (with attribute scheme $I$ and property scheme $K$) is a property frame $x \ttdefeq  ((x_0 \ttcolons  t_0) \ttcolons  p_0)$ such that, for every $k \ttin  K$,
    \begin{equation}\label{equation.3.1}
    p_0[k](x_0 \ttcolons  t_0) \mathrel{\mtt{is}}_{\Bool}\mtt{True}
    \end{equation}
    (equivalently,
    \[
    \mtt{eval\_props}[p_0](x_0\ttcolons t_0)\tteq\mtt{true}[K],
    \]
    or
    \[
    \ttforall_K(\mtt{eval\_props}[p_0](x_0\ttcolons t_0))
    \mathrel{\mtt{is}}_{\Bool}\mtt{True}
    \]
    ).
\end{enumerate}
\end{defn}

\begin{defn}[Canonical Projections and Arity of an Object]\label{defn.3.2}
Given a property frame or object $x \ttdefeq  ((x_0 \ttcolons  t_0) \ttcolons  p_0)$, we define its four canonical projections by unpeeling the outermost two attribution layers via $\mtt{unattr}_0$ and $\mtt{unattr}_1$ (Axioms (A14)--(A15)):
\begin{enumerate}
    \item the \emph{underlying frame}
\begin{align*}
    \frameobj(x) &\ttdefeq \mtt{unattr}_0(x) \\
      &\mathrel{\mtt{is}} (x_0 \ttcolons  t_0);
\end{align*}

    \item the \emph{property (or axiom) family}
\begin{align*}
    \props(x) &\ttdefeq \mtt{unattr}_1(x) \\
      &\mathrel{\mtt{is}} p_0
\end{align*}
 (with $\Dom(\props(x)) \tteq  K$);
    \item the \emph{base} (or \emph{carrier})
\begin{align*}
    \base(x) &\ttdefeq \mtt{unattr}_0(\frameobj(x)) \\
      &\mathrel{\mtt{is}} x_0;
\end{align*}

    \item the \emph{attribute family}
\begin{align*}
    \attrs(x) &\ttdefeq \mtt{unattr}_1(\frameobj(x)) \\
      &\mathrel{\mtt{is}} t_0
\end{align*}
 (with $\Dom(\attrs(x)) \tteq  I$).
\end{enumerate}
Because $\frameobj$, $\props$, $\base$, and $\attrs$ unpeel specifically the outermost two attribution layers of $x$, they are uniquely well-defined by Axioms (A14)--(A15) even when $x_0$ is itself an attributed entity (such as a morphism or an already-structured collection). When $K \tteq  \Empty$ ($p_0 \tteq  \mtt{null}$), $x \ttdefeq  ((x_0 \ttcolons  t_0) \ttcolons  \mtt{null})$ is vacuously an object, called a \emph{free object}. When $I \tteq  \Nat[:\!\ttlt \!n]$ for $n \ttin  \Nat$ (so $\attrs(x): \Nat[:\!\ttlt \!n] \to \text{?}$ is an $n$-tuple), $x$ is called an \emph{$n$-object}; if in addition $\props(x)$ is a finite tuple, $x$ is called a \emph{finite object}.

The two-stage attribution synthesis of an object $x \ttdefeq ((x_0 \ttcolons t_0) \ttcolons p_0)$ and its four canonical unpeeling projections are summarized by the architectural diagram:
\[
\xymatrix@C=4.4pc@R=2.5pc{
& x \ttdefeq ((x_0 \ttcolons t_0) \ttcolons p_0) \ar[dl]_-{\frameobj} \ar[dr]^-{\props} & \\
\frameobj(x) \tteq (x_0 \ttcolons t_0) \ar[d]_-{\base} \ar[dr]^-{\attrs} & & p_0 \ar[ll]_-{\mtt{eval\_props}[p_0] \tteq \mtt{true}[K]} \\
x_0 & t_0 &
}
\]

\end{defn}

\begin{defn}[Object Equality and Logical Equivalence of Objects]\label{defn.3.3}
Let $x$ and $y$ be property frames or objects over a common declared
base carrier $\mtt{Obj}$.
\begin{enumerate}
    \item We say that $x$ and $y$ are \emph{equal as objects}, written $x \tteq _{\mtt{obj}} y$ (or $x \tteq  y$ when $x, y$ are compared as objects rather than bare collections), if their bases have the same membership class in the declared carrier,
    \[
    \base(x)\sim_{\mtt{Obj}}\base(y),
    \]
    and $\attrs(x) \tteq  \attrs(y)$ and $\props(x) \tteq  \props(y)$. Outside an $\mtt{Obj}$-confined frame/class scope, the common base descriptor must be supplied explicitly. Collection extensional equality across different descriptors is not substituted for this typed base-membership equivalence. In the tagged model, $\sim_{\mtt{Obj}}$ is equality of descriptor keys.
    \item Given objects $x, y$ over a common frame scope $Z \ttdefeq  \Frame(\Unit[\base(x)], \allowbreak \mtt{Sig})$ (where $\props(x)[k], \allowbreak \props(y)[l] \ttin  \Pred(Z)$), we say that $x$ and $y$ are \emph{extensionally (or logically) equivalent}, written $x =_{\mtt{log}} y$, if $\frameobj(x) \tteq _{\mtt{obj}} \frameobj(y)$ and the intersections of the supports of their axiom families relative to $Z$ coincide:
    \[
    \Inter(\Supp[\props(x)[k]], k \ttin  \Dom(\props(x))) \tteq  \Inter(\Supp[\props(y)[l]], l \ttin  \Dom(\props(y))).
    \]
\end{enumerate}
\end{defn}

\begin{defn}[Reduct and Specialization of an Object]\label{defn.3.4}
Let $x \ttdefeq  ((x_0 \ttcolons  t_0) \ttcolons  p_0)$ be an object with schemes $I \ttdefeq  \Dom(t_0)$ and $K \ttdefeq  \Dom(p_0)$ over a signature $\mtt{Sig}_I(x_0)$.
\begin{enumerate}
    \item For any subcollection $J \ttle  I$ (with $J \ttin  \Dec(I)$ in the intuitionistic regime), let 
\[
\pi_{I, J}: \Frame(\Unit[x_0], \mtt{Sig}_I) \to \Frame(\Unit[x_0], \mtt{Sig}_I\ttbar _J)
\]
 be the frame-restriction morphism defined by 
\[
\pi_{I, \allowbreak J}(x_0 \ttcolons  t) \ttdefeq  (x_0 \ttcolons  (t\ttbar _J))
.
\] We say that a predicate
$p_0[k]\ttin\Pred(\Frame(\Unit[x_0],\mtt{Sig}_I))$
\emph{depends only on} $J$ if there is a reduced predicate
\[
p_0^{(J)}[k]\ttin\Pred(\Frame(\Unit[x_0],\mtt{Sig}_I\ttbar_J))
\]
such that
\[
p_0[k]\tteq(p_0^{(J)}[k]\ttll\pi_{I,J}).
\]
Such a predicate is unique when it exists: the restriction
\[
t_0\ttbar_{\Compl(J,I)}
\ttin\Prod(\mtt{Sig}_I(x_0)[i],i\ttin\Compl(J,I))
\]
provides an explicit choice-free section of $\pi_{I,J}$ by gluing any
$s\ttin\Prod(\mtt{Sig}_I(x_0)\ttbar_J)$ with
$t_0\ttbar_{\Compl(J,I)}$, so $\pi_{I,J}$ is surjective. In particular,
\[
p_0^{(J)}[k](x_0\ttcolons(t_0\ttbar_J))
\mathrel{\mtt{is}}p_0[k](x_0\ttcolons t_0)
\mathrel{\mtt{is}}_{\Bool}\mtt{True}.
\]
Given $J \ttle  I$ and $L \ttle  K$ such that $p_0[k]$ depends only on $J$ for every $k \ttin  L$, the \emph{reduct} of $x$ to $(J, L)$ is the object
    \[
    x\ttbar _{(J, L)} \ttdefeq  ((x_0 \ttcolons  (t_0\ttbar _J)) \ttcolons  (p_0^{(J)}\ttbar _L)).
    \]
    \item Given two objects $x \ttdefeq  ((x_0 \ttcolons  t_0) \ttcolons  p_0)$ and $y \ttdefeq  ((x_0 \ttcolons  t_0) \ttcolons  q_0)$ with the same underlying frame $\frameobj(x) \tteq  \frameobj(y)$, we say that $y$ is a \emph{specialization} (or \emph{axiomatic refinement}) of $x$ if $x$ is a property reduct of $y$, i.e., $\Dom(p_0) \ttle  \Dom(q_0)$ and $q_0\ttbar _{\Dom(p_0)} \tteq  p_0$.
\end{enumerate}
\end{defn}

\begin{lem}[Factorization of Forgetful Processes]\label{lem.3.5}
For any object $x$ with schemes $(I,K)$ and compatible subschemes
$J\le I$, $L\le K$, the object reducts satisfy
\[
x|_{(J,L)}=(x|_{(I,L)})|_{(J,L)}
           =(x|_{(J,K)})|_{(J,L)},
\]
and the following diagram, whose nodes are all objects (with the empty
property scheme written $\mtt{null}$), commutes:
\[
\xymatrix@C=3.4pc@R=2.8pc{
x \ar[r]^-{(-)|_{(I,L)}} \ar[d]_{(-)|_{(I,\Empty)}} &
x|_{(I,L)} \ar[r]^-{(-)|_{(J,L)}} \ar[d]^{(-)|_{(I,\Empty)}} &
x|_{(J,L)} \ar[d]^{(-)|_{(J,\Empty)}} \\
x|_{(I,\Empty)} \ar[r]_-{(-)|_{(J,\Empty)}} &
(x|_{(I,L)})|_{(J,\Empty)} \ar[r]_-{\cong} &
x|_{(J,\Empty)}
}
\]
The middle bottom object is
$((x_0\ttcolons (t_0\ttbar _J))\ttcolons\mtt{null})$, and the horizontal
isomorphism is the identity of object reducts.
\end{lem}
\begin{proof}
All four composites have base $x_0$, attribute family $t_0\ttbar _J$, and
property family $\mtt{null}$. Object equality is componentwise extensional
equality, and subfamily restriction is transitive:
$(t_0\ttbar _{J_1})\ttbar _{J_0}=t_0\ttbar _{J_0}$ for $J_0\le J_1$. The
corresponding property restrictions satisfy the same identity by
Definition \ref{defn.3.4}. Hence both squares commute.
\end{proof}

\subsection{Structures, Dependent Signatures, and Telescopic Schemes}

\begin{defn}[Structure and Multi-Sorted Structure]\label{defn.3.6}
We distinguish single-sorted and multi-sorted structures.
\begin{enumerate}
\item A \emph{structure} (or \emph{structured collection}) is an object
\[
x \ttdefeq  ((X \ttcolons  t_0) \ttcolons  p_0)
\]
whose base $X \ttdefeq  \base(x)$ is a collection. Given $n \ttin  \Nat$, an
\emph{$n$-structure} is a structure that is simultaneously an $n$-object
($\Dom(\attrs(x)) \tteq  \Nat[:\!\ttlt \!n]$). By Axiom (Attribution
Transparency), $x$ is itself a collection whose members are the members of
$X$ ($z \ttin  x$ if and only if $z \ttin  \base(x)$), so
$x \tteq  \base(x)$ extensionally as collections even though
$x \mathrel{\mathtt{!is}}  \base(x)$ as attributed entities.
\item A \emph{multi-sorted structure} indexed by a sort collection $S$ is a
structure whose base
\[
X \ttdefeq  \Coprod(X[s], s \ttin  S)
\]
is the dependent coproduct of the sort carriers $X[s]$, endowed with the
canonical $S$-indexed partition $\fib[\mtt{fst}] \ttin  \CMulti(S, X)$
induced by the sort-index projection
\[
\mtt{fst}\ttdefeq\copair[\mtt{const}[X[s],S](s),s\ttin S]:X\to S.
\]
\end{enumerate}
\end{defn}

\begin{prop}[Transparent Carrier and Process Inheritance]\label{thm.3.12}
Let $x \ttdefeq ((X \ttcolons t_0) \ttcolons p_0)$ be a structure.
\begin{enumerate}
    \item \emph{Carrier transparency:} For every entity $z$, $z \ttin x$ if and only if $z \ttin X$, whence $x \tteq X$ as collections even though $x \mathrel{\mathtt{!is}} X$ intensionally.
    \item \emph{Pure-carrier annotation:} If $X$ is a pure collection, then $a \ttin X$ implies $(a \ttcolons b) \ttin x$ for every annotation $b$.
    \item \emph{Process transparency:} If $f$ is a process applicable to $w$, then $(f \ttcolons m)$ is applicable to $w$ with $(f \ttcolons m)(w) \mathrel{\mtt{is}} f(w)$.
\end{enumerate}
\end{prop}
\begin{proof}
Item (1) follows by applying Axiom (A15) first to
$x\ttdefeq((X\ttcolons t_0)\ttcolons p_0)$ and then to the collection
$X\ttcolons t_0$: for every entity $z$,
\[
z\ttin x
\text{ if and only if }
z\ttin (X\ttcolons t_0)
\text{ if and only if }
z\ttin X.
\]
Item (2) is the pure-annotation clause (A16), using the same membership
transparency to pass from $X$ to $x$. Item (3) is immediate from (A18)
and (A19).
\end{proof}

\begin{rem}[Unification of Atomic Objects and Structures]\label{rem.3.7}
Every pure collection $X$ identifies canonically with the trivial $0$-structure $((X \ttcolons  \mtt{null}) \ttcolons  \mtt{null})$. Conversely, any object $x \ttdefeq  ((x_0 \ttcolons  t_0) \ttcolons  p_0)$ whose base $x_0$ is an individual entity can be embedded into the realm of structures by replacing $x_0$ with its typed unitary collection $\Unit[x_0]$, yielding the structure $((\Unit[x_0] \ttcolons  t_0) \ttcolons  p_0)$.
\end{rem}

\begin{defn}[Signature, Dependent Signature Scheme, and Telescopic Signature]\label{defn.3.8}
Let $\Univ$ be a Grothendieck universe, $\mtt{Obj} \ttle  \Univ$ be a collection of bases, and $I \ttin  \Univ$ be an index collection.
\begin{enumerate}
    \item A \emph{concrete signature} indexed by $I$ over $\Univ$ is a family of collections $T \ttin  \Fam(I, \Univ)$ ($T: I \to \Univ$). It is a \emph{signature for an object} $x$ (with $\Dom(\attrs(x)) \tteq  I$) if $\attrs(x) \ttin  \Prod(T[i], \allowbreak i \ttin  I)$.
    \item A \emph{signature scheme} (or \emph{base-dependent signature}) indexed by $I$ over $\mtt{Obj}$ in $\Univ$ is a morphism $\mtt{Sig}: \mtt{Obj} \to \Fam(I, \allowbreak \Univ)$ assigning to each base $X \ttin  \mtt{Obj}$ a concrete signature $\mtt{Sig}(X): I \to \Univ$ that is extensional on base membership classes ($X_0\sim_{\mtt{Obj}}X_1$ implies $\mtt{Sig}(X_0) \tteq  \mtt{Sig}(X_1)$). A frame $X \ttcolons  t_0$ ($X \ttin  \mtt{Obj}$) conforms to $\mtt{Sig}$ if and only if $t_0 \ttin  \Prod(\mtt{Sig}(X)[i], \allowbreak i \ttin  I)$.
    \item Given $n \ttin  \Pos$, an \emph{$n$-telescopic signature scheme} over $\mtt{Obj}$ in $\Univ$ is a sequence of morphisms
\[
\mtt{Sig}\ttdefeq(\mtt{Sig}[0],\mtt{Sig}[1],\dots,\mtt{Sig}[n-1])
\]
whose domains $E_k$ ($k \ttin  \Nat[:\!\ttlt \!n]$) are defined recursively by $E_0 \ttdefeq  \mtt{Obj}$ and $E_{\mtt{succ}(m)} \ttdefeq  \Coprod(\mtt{Sig}[m](w), \allowbreak w \ttin  E_m)$ for $m \ttin  \Nat[:\!\ttlt \!n-1]$:
    \begin{enumerate}
        \item $\mtt{Sig}[0]: E_0 \to \Univ$ assigns to each base $X \ttin  \mtt{Obj}$ the collection $\mtt{Sig}[0](X) \ttin  \Univ$ typing the first attribute $a_0$;
        \item for each $k \ttin  \Nat[1\!:\!\ttlt \!n]$, $\mtt{Sig}[k]: E_k \to \Univ$ (where nested coproduct pairs $((X, a_0), \dots, a_{k-1}) \ttin  E_k$ are canonically identified with flattened $(k+1)$-tuples $(X, a_0, \dots, a_{k-1})$ via the iterated coproduct associativity isomorphisms (the dual of the product-flattening Lemma \ref{lem.2.21b})) assigns to each prefix $(X, a_0, \dots, a_{k-1})$ the collection
\[
\mtt{Sig}[k](X,a_0,\dots,a_{k-1})\ttin\Univ
\]
that types the $k$-th attribute $a_k$.
    \end{enumerate}
\end{enumerate}
\end{defn}

\subsection{Point-Free Functional Equations, Closure Properties}\label{subsection.functional-equations}
We define point-free functional equations and higher-order closure properties for frames.

\begin{defn}[Functional Equation and Higher-Order Closure Property]\label{defn.3.9}
Let $X \ttin \Univ$ be a base collection.
\begin{enumerate}
    \item Let $T \ttin \Fam(I, \Univ)$ be a signature over $X$, let
$D,C:\Univ\to\Univ$ be morphisms, and let
    \[
    L_X, R_X: \Prod(T[i], i \ttin I) \to \Mor(D(X), C(X))
    \]
    be morphisms. Thus, for every attribute family $t_0 \ttin \Prod(T)$, the
    values $L_X(t_0)$ and $R_X(t_0)$ are morphisms $D(X)\to C(X)$. The
    \emph{functional equation} (or \emph{operational identity}) defined by $L_X$ and $R_X$ is the predicate $\mtt{eq}[L_X, R_X]$ on frames $(X \ttcolons t_0)$ such that $\mtt{eq}[L_X, R_X](X \ttcolons t_0) \mathrel{\mtt{is}}_{\Bool}\mtt{True}$ if and only if
    \begin{equation}\label{equation.3.2}
    L_X(t_0) \tteq R_X(t_0) \quad \text{in } \Mor(D(X), C(X)).
    \end{equation}
    \item Let $n \ttin \Nat$, let $D:\Univ\to\Univ$ be a morphism such that
$T\ttle\Pow(X,n)$ implies $D(T)\ttle D(\Pow(X,n))$ (for example,
$D(Y)=\Prod(Y,m)$, $D(Y)=\Tuple(Y)$, or $D(Y)=\Pow(Y,1)$), and let
$F_X: D(\Pow(X, n)) \to \Pow(X, n)$ be an operator on $\Pow(X, n)$. We say that $T \ttin \Pow(X, \mtt{succ}(n))$ (that is, $T \ttle \Pow(X, n)$) is \emph{closed under} $F_X$ if $\NCod(F_X\ttbar_{D(T)}) \ttle T$. The \emph{closure property of order} $n$ (or \emph{invariance axiom}) defined by $F_X$ on an attribute $T \ttin \Pow(X, \mtt{succ}(n))$ is the predicate $\mtt{closed}[F_X]$ such that $\mtt{closed}[F_X](X \ttcolons (T)) \mathrel{\mtt{is}}_{\Bool}\mtt{True}$ if and only if
    \begin{equation}\label{equation.3.3}
    \NCod(F_X\ttbar_{D(T)}) \ttle T.
    \end{equation}
\end{enumerate}
\end{defn}

\begin{defn}[Property Scheme and Class of Structures]\label{defn.3.10}
Let $\mtt{Sig}$ be a (dependent or telescopic) signature scheme indexed by $I$ over $\mtt{Obj}$ in $\Univ$, and let $K \ttin  \Univ$ be an index collection.
\begin{enumerate}
    \item A \emph{property scheme} (or \emph{axiomatic scheme}) indexed by $K$ for $\mtt{Sig}$ is a family $\mtt{Ax} \ttdefeq (\mtt{Ax}[X],\allowbreak X \ttin  \mtt{Obj})$ assigning to each base $X \ttin  \mtt{Obj}$ a $K$-indexed family
\[
\mtt{Ax}[X]\ttin\Fam(K,\Pred(\Frame(\Unit[X],\mtt{Sig})))
\]
of predicates applicable to frames $(X \ttcolons  t_0)$ of signature $\mtt{Sig}(X)$ that is extensional on base membership classes and object equality ($X_0\sim_{\mtt{Obj}}X_1$ implies $\mtt{Ax}[X_0] \tteq  \mtt{Ax}[X_1]$, and
\begin{align*}
    (X \ttcolons t_0) \tteq _{\mtt{obj}} (X \ttcolons t_1) &\text{implies}\quad \mtt{Ax}[X][k](X \ttcolons t_0) \mathrel{\mtt{is}} \mtt{Ax}[X][k](X \ttcolons t_1)
\end{align*}
 for all $k \ttin  K$).
    \item The \emph{class} (or \emph{species of structure})
    $\mathcal{C}\ttdefeq(\mtt{Obj},\allowbreak\mtt{Sig},\allowbreak\mtt{Ax})$
    specified by $(\mtt{Obj},\mtt{Sig},\mtt{Ax})$ has \emph{instance
    collection}
    \[
    \mtt{Inst}(\mathcal{C})\ttdefeq\Supp[p_{\mathcal{C}}]
    \le\Frame(\mtt{Obj},\mtt{Sig}),
    \]
    where $p_{\mathcal{C}}\in\Pred(\Frame(\mtt{Obj},\mtt{Sig}))$ is the
    predicate such that $p_{\mathcal{C}}(x)\mathrel{\mtt{is}}_{\Bool}\mtt{True}$
    if and only if, writing $X\ttdefeq\base(x)$ and $t_0\ttdefeq\attrs(x)$,
    one has $X\ttin\mtt{Obj}$,
    $t_0\ttin\Prod(\mtt{Sig}(X)[i],i\ttin I)$, and
    $\mtt{Ax}[X][k](X\ttcolons t_0)\mathrel{\mtt{is}}_{\Bool}\mtt{True}$ for
    every $k\ttin K$. The instance associated to such a frame is
    $((X\ttcolons t_0)\ttcolons\mtt{Ax}[X])$.
\end{enumerate}
\end{defn}

\subsection{Trace Factorization}\label{subsection.trace-factorization}
We record the direct trace construction and the criterion under which a
morphism factors through a strict trace.

\begin{defn}[Direct trace data]\label{defn.trace.data}
Let $\mathcal{C}=(\mtt{Obj},\mtt{Sig},\mtt{Ax})$ be a class of structures
with a single contravariant attribute slot
$T_X\ttin\Pow(F(X),\mtt{succ}(n))$, $n\ttin\Pos$, over an inclusion- and
surjection-preserving functor $F$, axiomatized by order-$n$ closure
properties $(\mtt{closed}[F_X^{(k)}],k\ttin K)$ that commute with
$\coimg[F(h),n]$ along all morphisms $h$. Given $x,y\ttin\mathcal{C}$ and
$f\ttin\Mor(x,y)$, put $I_f\ttdefeq\NCod(f_{\base})\le\base(y)$ and assume
$I_f\ttin\mtt{Obj}$ and $\mtt{Sig}(I_f)$-conformance of the constructed
trace. Write $f_{\base}=\iota\ttll e$ with
$e\ttdefeq\coeff[f_{\base}]\ttin\Surj(\base(x),I_f)$ and
$\iota\ttdefeq\inc[I_f,\base(y)]$, and set
\[
T_{\tr}\ttdefeq\coimg[\iota,\mtt{succ}(n)](T_Y)
\ttin\Pow(F(I_f),\mtt{succ}(n)).
\]
These data are the \emph{direct trace data} of $f$.
\end{defn}

\begin{prop}[Strict Factorization Criterion]\label{prop.trace.criterion}
In the direct trace data of Definition \ref{defn.trace.data}, the following
are equivalent:
\begin{enumerate}
\item $T_{\tr}$ satisfies $\mtt{closed}[F_{I_f}^{(k)}]$ for all $k\ttin K$,
i.e.\ $\gen_K(T_{\tr})=T_{\tr}$ (with $\gen_K$ as defined in
Proposition \ref{prop.5.4b});
\item there exists $z\ttin\mathcal{C}$ with $\base(z)=I_f$ such that
$\iota:z\to y$ is initial-strict in the direct-trace sense
($T_Z=T_{\tr}$) and $e:x\to z$ is a morphism.
\end{enumerate}
When they hold, $z$ is unique up to strict isomorphism with property family
$\mtt{Ax}[I_f]$.
\end{prop}
\begin{proof}
$(1)\text{ implies }(2)$: Suppose $\gen_K(T_{\tr})=T_{\tr}$. Endow $I_f$ with
$T_Z\ttdefeq T_{\tr}$ and $\mtt{Ax}[I_f]$; then $z\ttin\mathcal{C}$, and
$T_Z=T_{\tr}$ holds by construction. Contravariant functoriality (Lemma
\ref{lem.4.2}(4)) and compatibility of $f$ give
\begin{align*}
\coimg[F(e_{\base}),\mtt{succ}(n)](T_Z)
&=\coimg[F(\iota\ttll e),\mtt{succ}(n)](T_Y)\\
&=\coimg[F(f_{\base}),\mtt{succ}(n)](T_Y)\le T_X,
\end{align*}
so $e\ttin\Mor(x,z)$.

$(2)\text{ implies }(1)$: If $z\ttin\mathcal{C}$ and $T_Z=T_{\tr}$, then
$T_{\tr}$ satisfies all axioms in $K$ because $z\ttin\mathcal{C}$; hence
$\gen_K(T_{\tr})=T_{\tr}$ by Proposition \ref{prop.5.4b}. Uniqueness is
immediate since the base is $I_f$, the trace slot is fixed as $T_{\tr}$, and
the property family is prescribed as $\mtt{Ax}[I_f]$.
\end{proof}

\begin{prop}[Strict Factorization through the Trace]\label{prop.trace.strict}
In the direct trace data of Definition \ref{defn.trace.data}, $f$ admits a
strict factorization $x\xrightarrow{e}z\xrightarrow{\iota}y$ exactly when
$T_{\tr}$ is $K$-closed (equivalently,
$\gen_K(T_{\tr})\tteq T_{\tr}$) and
\[
\preimg[\multi[\coimg[F(e_{\base}),n]]](T_X)=T_{\tr}.
\]
\end{prop}
\begin{proof}
The closedness of $T_{\tr}$ is exactly the condition that the intermediate
structure $z$ lies in $\mathcal{C}$. The displayed equality is exactly the
condition that $e$ be final-strict onto $z$. Conversely, if $f=m\circ e$ is
a strict factorization, then $m$ is an initial embedding, its codomain is
isomorphic to $\img(f)$, and its trace is $T_{\tr}$. Transporting the
final-strictness equation for $e$ along that isomorphism gives the displayed
preimage equality.
\end{proof}

\part{Structural Results}

\section{Higher-Order Transport and Lax-Square Formulations}\label{section.4}

We now turn to Question \ref{question.2}. We first construct the recursive higher-order covariant and contravariant transport functors on $\Pow(X, n)$, and then prove that all attribute types (including functorially constructed higher-order attributes $\Pow(F(X), n)$) are instances of a single \emph{Ordered Hom-Signature} governed by a lax commutative square.

\subsection{Higher-Order Image and Pre-Image Transport on Higher-Order Power Collections}

\begin{defn}[Higher-Order Covariant and Contravariant Transport]\label{defn.4.1}
Let $\Univ$ be a Grothendieck universe, let $X, Y \ttin  \Univ$ be collections, and let $f: X \to Y$ be a morphism.
\begin{enumerate}
    \item For each $n \ttin  \Nat$, the \emph{covariant image morphism of order} $n$, $\img[f, n]: \Pow(X, n) \to \Pow(Y, n)$, is defined by recursion on $n \ttin  \Nat$ (Proposition \ref{prop.2.16}):
    \begin{equation}\label{equation.4.1}
    \begin{aligned}
    \img[f, 0] &\ttdefeq  f: X \to Y, \\
    \img[f, \mtt{succ}(n)] &\ttdefeq  \img[\multi[\img[f, n]]]: \Pow(X, \mtt{succ}(n)) \to \Pow(Y, \mtt{succ}(n)).
    \end{aligned}
    \end{equation}
    \item For each $n \ttin  \Pos$, the \emph{contravariant pre-image morphism of order} $n$, $\coimg[f, \allowbreak n]: \Pow(Y, \allowbreak n) \to \Pow(X, \allowbreak n)$, is defined by applying the covariant image of order $\mtt{pred}(n)$ to the first-order pre-image morphism $\preimg[\multi[f]]: \Pow(Y, \allowbreak 1) \to \Pow(X, \allowbreak 1)$:
    \begin{equation}\label{equation.4.2}
    \coimg[f, n] \ttdefeq  \img[\preimg[\multi[f]], \mtt{pred}(n)]: \Pow(Y, n) \to \Pow(X, n).
    \end{equation}
\end{enumerate}
\end{defn}

\begin{lem}[Recurrence and Functoriality of Higher-Order Transport]\label{lem.4.2}
Let $X, Y, Z \ttin  \Univ$ and let $f: X \to Y$ and $g: Y \to Z$ be morphisms.
\begin{enumerate}
    \item For every $n \ttin  \Nat$ and $S \ttin  \Pow(X, \mtt{succ}(n))$ ($S \ttle  \Pow(X, n)$):
    \[
\img[f, \mtt{succ}(n)](S) \mathrel{\mtt{is}} \allowbreak \NCod(\img[f, n]\ttbar _S)
\]
in $\Pow(Y, \mtt{succ}(n))$.
\item For $n \tteq  1$,
    \[
    \coimg[f, 1] \tteq  \preimg[\multi[f]]: \Pow(Y, 1) \to \Pow(X, 1).
    \] For every $n \ttin  \Pos$ and $T \ttin  \Pow(Y, \mtt{succ}(n))$ ($T \ttle  \Pow(Y, n)$):
    \[
\coimg[f, \mtt{succ}(n)](T) \mathrel{\mtt{is}} \NCod(\coimg[f, n]\ttbar _T)
\]
in $\Pow(X, \mtt{succ}(n))$.
\item \emph{Covariant Functoriality:} For all $n \ttin  \Nat$:
    \begin{align*}
    \img[\id[X], n] &\tteq \id[\Pow(X, n)], \\
    \img[g \ttll  f, n] &\tteq (\img[g, n] \ttll  \img[f, n]).
\end{align*}
\item \emph{Contravariant Functoriality:} For all $n \ttin  \Pos$:
    \begin{align*}
    \coimg[\id[X], n] &\tteq \id[\Pow(X, n)], \\
    \coimg[g \ttll  f, n] &\tteq (\coimg[f, n] \ttll  \coimg[g, n]).
\end{align*}
\item \emph{Invertibility on Isomorphisms:} If $f \ttin  \Iso(X, Y)$, then for all $n \ttin  \Pos$:
    \begin{align*}
    \img[f, n] &\ttin \allowbreak \Iso(\allowbreak\Pow(X,\allowbreak n),\allowbreak \Pow(Y,\allowbreak n)), \\
    \coimg[f, n] &\ttin \allowbreak \Iso(\allowbreak\Pow(Y,\allowbreak n),\allowbreak \Pow(X,\allowbreak n)), \\
    \mtt{inv}(\img[f,\allowbreak n]) &\tteq \allowbreak \img[\mtt{inv}(f),\allowbreak n] \\
      &\tteq \allowbreak \coimg[f,\allowbreak n].
\end{align*}
\end{enumerate}
\end{lem}
\begin{proof}
For a functional multivalued map $H$, its image satisfies the identity
\[
\img[H](S)\tteq\NCod(H\ttbar_S).
\tag{4.6}
\]
Item (1) follows by applying (4.6) at $H=\multi[\img[f,n]]$. Item (2)
follows from the same identity and the definition of $\coimg$; the case
$n=1$ is the first-order preimage. For item (3), proceed by induction on
$n$. The case $n=0$ is functoriality of morphisms. Assume the identity at
$n$. Then
\[
\img[g\ttll f,n+1]
=\img[\multi[\img[g\ttll f,n]]]
=\img[\multi[(\img[g,n]\ttll\img[f,n])]],
\]
and (4.6), naturality of direct image under composition, and the induction
hypothesis give
$\img[g\ttll f,n+1]=\img[g,n+1]\ttll\img[f,n+1]$.
The identity case is the same calculation with $\id$ and the fact that
$\multi[\id]$ has the identity graph. Item (4) follows by applying item (3)
at order $\mtt{pred}(n)$ to
\[
\preimg[\multi[g\ttll f]]
=\preimg[\multi[f]]\ttll\preimg[\multi[g]],
\]
which is proved by the pointwise equivalence
$x\ttin\preimg[g\ttll f](V)\text{ if and only if } f(x)\ttin\preimg[g](V)$.
For item (5), the first-order Galois equivalence of
Proposition \ref{prop.2.13c} specializes, because $f$ is an isomorphism, to
the two-sided inverse identities
\begin{align*}
\preimg[\multi[f]]\ttll\img[\multi[f]] &\tteq\id[\Pow(X)],\\
\img[\multi[f]]\ttll\preimg[\multi[f]] &\tteq\id[\Pow(Y)].
\end{align*}
These are the case $n=1$, since
$\coimg[f,1]=\preimg[\multi[f]]$. For the induction step, assume that
$\img[f,n]$ and $\coimg[f,n]$ are two-sided inverses. Then (4.6) and the
definitions of the higher-order transports show that $\img[f,n+1]$ and
$\coimg[f,n+1]$ are two-sided inverses. By Definition \ref{defn.2.9}, this
gives the stated memberships in $\Iso$ and the displayed inverse
identities.
\end{proof}

\subsection{Ordered Hom-Signatures and the Lax-Square Packaging Theorem}\label{subsection.ordered-hom-signatures}
This subsection has two aims. First, it introduces the six attribute regimes and isolates their compatibility and strictness data. Second, it proves that these data are packaged by a single lax-square criterion, stated as Theorem \ref{thm.lax-square-packaging} at the end of the subsection.

In our axiomatic base, every standard attribute type embeds canonically into a morphism space $\Mor(D(X), C(X))$ whose codomain $C(X)$ carries a canonical partial order $\ttle _{C(X)}$. We separate the six regimes. Throughout, $X,Y\ttin\Univ$ and
$f:X\to Y$. We use the operations, actions, relations, multivalued maps,
and partial operations of Definitions \ref{defn.2.11}, \ref{defn.2.22}, and
\ref{defn.2.23}. The discrete order is equality of members; the flat order
on $\Maybe(X)$ has least element $\mtt{none}$ and no relation between
distinct present values; and $\Bool$ carries the implication order
$\mtt{False}\ttle\mtt{True}$.

\begin{defn}[Total Operations, External Actions, and Fixed-Codomain Attributes]\label{defn.4.3}
The first regime has three variants.
\begin{enumerate}[label=(\alph*)]
    \item Total operations: $D(X)\ttdefeq\Prod(X,n)$,
    $C(X)\ttdefeq X$ with the discrete order,
    $D^+(f)\ttdefeq\prodmor[f,\dots,f]$, and $C(f)\ttdefeq f$.
    \item External actions: $D(X)\ttdefeq\Prod(A,X)$,
    $C(X)\ttdefeq X$ with the discrete order,
    $D^+(f)\ttdefeq\prodmor[\id[A],f]$, and $C(f)\ttdefeq f$.
    \item Fixed-codomain attributes: $D(X)\ttdefeq X$,
    $C(X)\ttdefeq S$ with a prescribed order $\ttle_S$ (the discrete
    order for strict degree preservation),
    $D^+(f)\ttdefeq f$, and $C(f)\ttdefeq\id[S]$.
\end{enumerate}
\end{defn}

\begin{defn}[Partial Operations]\label{defn.4.3.partial}
$D(X)\ttdefeq\Prod(X,n)$, $C(X)\ttdefeq\Maybe(X)$ with the flat order,
$D^+(f)\ttdefeq\prodmor[f,\dots,f]$, and
$C(f)\ttdefeq\Maybe(f)$.
\end{defn}

\begin{defn}[Multivalued Transitions]\label{defn.4.3.multi}
For a covariant constructor $D$, $C(X)\ttdefeq\Pow(X)$ with inclusion,
$D^+(f)\ttdefeq D(f)$, and $C(f)\ttdefeq\img[f,1]$. For example,
\(D(X)=\Prod(X,n)\) with \(D(f)=\prodmor[f,\dots,f]\),
\(D(X)=\Pow(X,1)\) with \(D(f)=\img[f,1]\), and \(D(X)=\Nat\) with
\(D(f)=\id[\Nat]\).
\end{defn}

\begin{defn}[Relations]\label{defn.4.3.rel}
$D(X)\ttdefeq\Prod(X,n)$, $C(X)\ttdefeq\Bool$ with the implication
order, $D^+(f)\ttdefeq\prodmor[f,\dots,f]$, and
$C(f)\ttdefeq\id[\Bool]$.
\end{defn}

\begin{defn}[Higher-Order Attributes]\label{defn.4.3.higher}
For $n\ttin\Nat$ in the covariant case and $n\ttin\Pos$ in the
contravariant case, $D(X)\ttdefeq\Pow(F(X),n)$, $C(X)\ttdefeq\Bool$ with
the implication order, $D^+(f)\ttdefeq\img[F(f),n]$,
$D^-(f)\ttdefeq\coimg[F(f),n]$, and $C(f)\ttdefeq\id[\Bool]$; in the
intuitionistic regime replace $\Bool$ by $\Omega$.
\end{defn}

\begin{defn}[Telescopic Attributes]\label{defn.4.3.telescopic}
Given contravariant $T_X\ttin\Pow(X,\mtt{succ}(n))$ and
$T_Y\ttin\Pow(Y,\mtt{succ}(n))$ with
$\coimg[f,\mtt{succ}(n)](T_Y)\ttle T_X$, set
$D(X,T_X)\ttdefeq T_X$, $C(X)\ttdefeq C(Y)\ttdefeq V$ with the prescribed
order $\ttle_V$,
\[
D^-(f)\ttdefeq
\corest(\coimg[f,n]\ttbar_{T_Y},T_X):T_Y\to T_X,
\]
and $C(f)\ttdefeq\id[V]$.
\end{defn}

\begin{rem}[Uniform $\pm$ Description]\label{rem.4.3.uniform}
The six definitions above are the unpacked instances of one scheme. Each
regime supplies a domain \(D_i(X)\), an ordered codomain
\((C_i(X),\ttle_{C_i(X)})\), a variance
\(\mtt{var}(i)\ttin\{+,-\}\), a transport \(D_i^{\pm}(f)\), and a map
\(C_i(f)\). For variance \(+\), the transport is \(D_i^+(f)\); for
variance \(-\), it is \(D_i^-(f)\). The variance is \(+\) for total
operations, external actions, fixed-codomain attributes, partial
operations, multivalued transitions, and relations; it is \(+\) or \(-\)
for higher-order attributes according to the chosen case; and it is \(-\)
for telescopic attributes. Thus the separate clauses are the instances of
a single ordered hom-signature, and the sign records the direction of
transport.
\end{rem}

\begin{defn}[Classical Compatibility of Attributes]\label{defn.4.4}
Let $X,Y\ttin\Univ$ be collections, let $f:X\to Y$ be a morphism, and let
$t_X\ttin\Mor(D_i(X),C_i(X))$ and $t_Y\ttin\Mor(D_i(Y),C_i(Y))$ be
attributes in one of the six regimes of Definitions \ref{defn.4.3}--\ref{defn.4.3.telescopic}. We say
that $f$ is \emph{compatible} with $t_X$ and $t_Y$ when the condition for
the relevant regime holds:
\begin{enumerate}
    \item \emph{Total operations, fixed-codomain attributes, and external
    actions.}
    \begin{enumerate}[label=(\alph*)]
        \item For $\mtt{op}_X\ttin\Op(X,n)$ and $\mtt{op}_Y\ttin\Op(Y,n)$,
        \[
        f\ttll\mtt{op}_X\tteq\mtt{op}_Y\ttll\prodmor[f,\dots,f].
        \]
        \item For $d_X:X\to S$ and $d_Y:Y\to S$,
        \[
        d_X\ttle_S(d_Y\ttll f),
        \]
        with equality when $\ttle_S$ is the discrete order.
        \item For $\mtt{act}_X\ttin\LAct(A,X)$ and
        $\mtt{act}_Y\ttin\LAct(A,Y)$,
        \[
        f\ttll\mtt{act}_X\tteq
        \mtt{act}_Y\ttll\prodmor[\id[A],f].
        \]
        \item For $\mtt{op}_X\ttin\POp(X,n)$ and
        $\mtt{op}_Y\ttin\POp(Y,n)$,
        \[
        (\Maybe(f)\ttll\tot[\mtt{op}_X])
        \ttle_{\Maybe(Y)}
        (\tot[\mtt{op}_Y]\ttll\prodmor[f,\dots,f]).
        \]
    \end{enumerate}
    \item \emph{Relations and multivalued transitions.}
    \begin{enumerate}[label=(\alph*)]
        \item For $R_X\ttin\Rel(X,n)$ and $R_Y\ttin\Rel(Y,n)$,
        \[
        R_X\ttle(R_Y\ttll\prodmor[f,\dots,f]).
        \]
        \item For $\delta_X:D(X)\Rightarrow X$ and
        $\delta_Y:D(Y)\Rightarrow Y$,
        \[
        (\img[f,1]\ttll\delta_X)\ttle
        (\delta_Y\ttll D^+(f)).
        \]
    \end{enumerate}
    \item \emph{Functorial higher-order attributes.}
    \begin{enumerate}[label=(\alph*)]
        \item Covariantly, for $n\ttin\Nat$,
        \[
        \img[F(f),\mtt{succ}(n)](T_X)\ttle T_Y.
        \]
        \item Contravariantly, for $n\ttin\Pos$,
        \[
        \coimg[F(f),\mtt{succ}(n)](T_Y)\ttle T_X.
        \]
    \end{enumerate}
    \item \emph{Telescopic functional attributes.} Suppose
    \[
    \coimg[f,\mtt{succ}(n)](T_Y)\ttle T_X,
    \]
    and put
    \[
    D^-(f)\ttdefeq
    \corest(\coimg[f,n]\ttbar_{T_Y},T_X):T_Y\to T_X.
    \]
    For $\mu_X\ttin\Mor(T_X,V)$ and $\mu_Y\ttin\Mor(T_Y,V)$,
    compatibility means
    \[
    \mu_Y\ttle_V(\mu_X\ttll D^-(f)).
    \]
\end{enumerate}
\end{defn}

\begin{defn}[Classical Strictness of Attributes]\label{defn.4.4.strict}
Let $f:X\to Y$ and let $t_X,t_Y$ be compatible attributes in one of the six
regimes of Definitions \ref{defn.4.3}--\ref{defn.4.3.telescopic}. The strictness refinements are as
follows.
\begin{enumerate}
    \item \emph{Total operations, fixed-codomain attributes, and external
    actions.} For total operations and external actions, compatibility is
    already an equality, so it is both \emph{initial-strict} and
    \emph{final-strict}. For fixed-codomain attributes, compatibility is the
    order inequality of Definition \ref{defn.4.4}(1)(b); when that order is
    discrete, it is equality. For partial operations, with
    $D_X\ttdefeq\EDom(\mtt{op}_X)$ and $D_Y\ttdefeq\EDom(\mtt{op}_Y)$,
    initial strictness is the concrete initial-lift condition
    \begin{align*}
    D_X\ttdefeq\Inter\bigl(&
      \preimg[\multi[\prodmor[f,\dots,f]]](D_Y),\\
      &\preimg[\multi[\eff(\mtt{op}_Y)\ttll\prodmor[f,\dots,f]]](\NCod(f))
    \bigr),
    \end{align*}
    while final strictness is
    \[
    D_Y\ttdefeq\NCod(\prodmor[f,\dots,f]\ttbar_{D_X}),
    \]
    with agreement of the defined values in both cases.
    \item \emph{Relations and multivalued transitions.}
    \begin{enumerate}[label=(\alph*)]
        \item For relations, $f$ is \emph{initial-strictly
        (subobject-strictly) compatible} if
        \[
        R_X\tteq(R_Y\ttll\prodmor[f,\dots,f]),
        \]
        equivalently
        $\cont(R_X)\tteq
        \preimg[\multi[\prodmor[f,\dots,f]]](\cont(R_Y))$,
        and \emph{final-strictly (quotient-strictly) compatible onto $Y$}
        if
        \[
        \cont(R_Y)\tteq
        \img[\prodmor[f,\dots,f],1](\cont(R_X)).
        \]
        \item For multivalued transitions, $f$ is
        \emph{bisimulation-strictly compatible} if
        \[
        (\img[f,1]\ttll\delta_X)\tteq
        (\delta_Y\ttll D^+(f)),
        \]
        \emph{initial-strictly (subobject-strictly) compatible} if
        \[
        \delta_X\tteq
        (\preimg[\multi[f]]\ttll\delta_Y\ttll D^+(f)),
        \]
        and \emph{final-strictly compatible onto $Y$} if
        \[
        \delta_Y(v)\tteq
        \Union(\img[f,1](\delta_X(u)),
        u\ttin\fib[D^+(f)](v))
        \]
        for all $v\ttin D(Y)$.
    \end{enumerate}
    \item \emph{Functorial higher-order attributes.}
    \begin{enumerate}[label=(\alph*)]
        \item Covariantly, $f$ is \emph{initial-strictly} compatible if
        \[
        T_X\tteq\preimg[\multi[\img[F(f),n]]](T_Y),
        \]
        and \emph{final-strictly} compatible if
        \[
        T_Y\tteq\img[F(f),\mtt{succ}(n)](T_X).
        \]
        \item Contravariantly, $f$ is \emph{initial-strictly
        (subspace-strictly)} compatible if
        \[
        T_X\tteq\coimg[F(f),\mtt{succ}(n)](T_Y),
        \]
        or, relative to a $K$-closed class $\mathcal{C}$,
        \[
        T_X\tteq\gen_K(\coimg[F(f),\mtt{succ}(n)](T_Y)),
        \]
        and \emph{final-strictly (quotient-strictly)} compatible if
        \[
        T_Y\tteq\preimg[\multi[\coimg[F(f),n]]](T_X).
        \]
    \end{enumerate}
    \item \emph{Telescopic functional attributes.} With $D^-(f)$ as in
    Definition \ref{defn.4.4}(4), $f$ is \emph{final-strictly compatible}
    if it is final-strictly compatible with $T_X,T_Y$ and
    \[
    \mu_Y\tteq(\mu_X\ttll D^-(f)).
    \]
    It is \emph{initial-strictly compatible} if it is initial-strictly
    compatible with $T_X,T_Y$ and the same equality holds.
\end{enumerate}
\end{defn}

\begin{rem}[Coincidence and Kernel Conditions]\label{rem.strictness}
For multivalued transitions, initial strictness coincides with
bisimulation strictness whenever $\NCod(f)$ is forward-closed under
$\delta_Y$ on $D^+(f)(D(X))$, in particular whenever $f$ is surjective.
Final strictness coincides with bisimulation strictness whenever
$\delta_Y\ttll D^+(f)$ is constant on the fibers of $D^+(f)$, for example
when $f$ is a bijection.
For telescopic attributes, initial strictness entails the kernel
condition
\[
\mtt{ker}[\coimg[f,n]\ttbar_{T_Y}]\ttle\mtt{ker}[\mu_Y]
\]
on $T_Y$. 
\end{rem}

We now prove the packaging theorem. Proposition \ref{thm.4.5} gives the
lax-square criterion regime by regime. The exact-square dictionary and the
transpose strictness results that follow extract the consequences needed for
the final statement, Theorem \ref{thm.lax-square-packaging}.

\begin{prop}[Lax-Square Characterization for the Listed Attribute Regimes]\label{thm.4.5}
Let $X, Y \ttin \Univ$ be collections, let $f: X \to Y$ be a morphism, and let $t_0[i] \ttin \Mor(D_i(X), C_i(X))$ and $s_0[i] \ttin \Mor(D_i(Y), C_i(Y))$ be attributes of one of the six regimes explicitly listed in Definitions \ref{defn.4.3}--\ref{defn.4.3.telescopic} (evaluated sequentially for telescopic signatures, so compatibility at earlier stages makes $D_k^{\pm}(f)$ well-defined). For each index, use precisely the representation and variance data specified there. Then $f$ is compatible with $t_0[i]$ and $s_0[i]$ (in the sense of Definitions \ref{defn.2.25}(2) and \ref{defn.4.4}) if and only if the following lax square inequality holds pointwise in $(C_i(Y), \ttle_{C_i(Y)})$:
\begin{equation}\label{equation.4.4}
\begin{aligned}
(C_i(f) \ttll t_0[i]) &\ttle_{C_i(Y)} (s_0[i] \ttll D_i^+(f)) \qquad (\text{when } \mtt{var}(i) \mathrel{\mtt{is}} +), \\
(C_i(f) \ttll s_0[i]) &\ttle_{C_i(Y)} (t_0[i] \ttll D_i^-(f)) \qquad (\text{when } \mtt{var}(i) \mathrel{\mtt{is}} -),
\end{aligned}
\end{equation}
\end{prop}
\begin{proof}
We check the six regimes of Definitions \ref{defn.4.3}--\ref{defn.4.3.telescopic}:
\begin{enumerate}
    \item \emph{Total operations and fixed-codomain attributes:} For $\mtt{op}_X \ttin \Op(X, n)$, $\ttle_Y$ is $\Diag(Y)$, so $(f \ttll \mtt{op}_X) \ttle_Y (\mtt{op}_Y \ttll \prodmor[f, \dots, f])$ holds if and only if $(f \ttll \mtt{op}_X) \tteq (\mtt{op}_Y \ttll \prodmor[f, \dots, f])$, matching Definition \ref{defn.2.25}(2). For fixed-codomain $d_X,d_Y$, the inequality is $d_X\le_S(d_Y\circ f)$ by Definition \ref{defn.4.4}(1), and for external actions the equation is their defining commutation.
    \item \emph{Partial operations:} Under $\tot[\mtt{op}_X]: \Prod(X, n) \to \Maybe(X)$, the pointwise inequality
    \[
    (\Maybe(f) \ttll \tot[\mtt{op}_X])(u) \ttle_{\Maybe(Y)} (\tot[\mtt{op}_Y] \ttll \prodmor[f, \dots, f])(u)
    \]
    holds for all $u\ttin\Prod(X,n)$ if and only if, whenever $u\ttin\EDom(\mtt{op}_X)$
    (so the left-hand side is $(0,f(\mtt{op}_X(u)))\ttneq\mtt{none}$), the
    right-hand side equals $(0,f(\mtt{op}_X(u)))$, meaning
    \[
    \prodmor[f,\dots,f](u)\ttin\EDom(\mtt{op}_Y),
    \qquad
    \mtt{op}_Y(\prodmor[f,\dots,f](u))\tteq f(\mtt{op}_X(u))
    \]
    in the output setoid.
    \item \emph{Relations and multivalued transitions:} For
    $R_X\ttin\Rel(X,n)$, \eqref{equation.4.4} is
    \[
    R_X\ttle_{\Bool}(R_Y\ttll\prodmor[f,\dots,f]);
    \]
    for $\delta_X\ttin\Multi(D(X),X)$, \eqref{equation.4.4} is
    \[
    (\img[f,1]\ttll\delta_X)\ttle(\delta_Y\ttll D^+(f)),
    \]
    matching Definition \ref{defn.4.4}(2).
    \item \emph{Functorial higher-order attributes:} In the classical regime
    write
    \[
    \chi_X\ttdefeq\mtt{char}[\Pow(F(X),n)](T_X),
    \qquad
    \chi_Y\ttdefeq\mtt{char}[\Pow(F(Y),n)](T_Y);
    \]
    in the $\Omega$-regime use the corresponding classifying maps of the
    subobjects. The covariant inequality
    \[
    \chi_X\ttle_{\Bool}(\chi_Y\ttll\img[F(f),n])
    \]
    means $U\ttin T_X\text{ implies }\img[F(f),n](U)\ttin T_Y$, i.e.,
    \[
    \img[F(f),\mtt{succ}(n)](T_X)\ttle T_Y.
    \]
    The contravariant inequality
    \[
    \chi_Y\ttle_{\Bool}(\chi_X\ttll\coimg[F(f),n])
    \]
    means $V\ttin T_Y\text{ implies }\coimg[F(f),n](V)\ttin T_X$, i.e.,
    \[
    \coimg[F(f),\mtt{succ}(n)](T_Y)\ttle T_X.
    \]
    \item \emph{Telescopic functional attributes:} Once $\coimg[f, \mtt{succ}(n)](T_Y) \ttle T_X$ holds at the prior stage, $D^-(f) \ttdefeq \corest(\coimg[f, n]\ttbar_{T_Y}, T_X)$ is well-defined and \eqref{equation.4.4} reduces directly to $\mu_Y \ttle_V (\mu_X \ttll D^-(f))$. \qedhere
\end{enumerate}
\end{proof}

\begin{prop}[Exact-Square Dictionary for the Six Regimes]\label{thm.4.5a}
Under the hypotheses of Proposition \ref{thm.4.5}, let $f$ be compatible
with $t_0[i]$ and $s_0[i]$. Write \eqref{equation.4.5} for exact equality in
the lax square:
\begin{equation}\label{equation.4.5}
\begin{aligned}
(C_i(f) \ttll t_0[i]) &\tteq (s_0[i] \ttll D_i^+(f))
 &&(\text{if } \mtt{var}(i) \mathrel{\mtt{is}} +),\\
(C_i(f) \ttll s_0[i]) &\tteq (t_0[i] \ttll D_i^-(f))
 &&(\text{if } \mtt{var}(i) \mathrel{\mtt{is}} -).
\end{aligned}
\end{equation}
For each regime, \eqref{equation.4.5} is the strictness notion listed in
Table \ref{table.strictness}. In particular, a single undifferentiated
initial- or final-strictness reading is not valid across regimes.
\end{prop}
\begin{proof}
For each row, replace the lax inequality \eqref{equation.4.4} by equality and
compare with the corresponding clause of Definition \ref{defn.4.4.strict}. The
partial row also includes the domain equality stated in the proof of
Proposition \ref{thm.4.5}; the higher-order rows use the first-order Galois
equivalence of Proposition \ref{prop.2.13c} applied to the relevant
transport morphisms; the telescopic row retains the
prior $T$-compatibility specified in Definition \ref{defn.4.4}(4).
\end{proof}

\begin{prop}[Final-Strictness as a Galois Equality]\label{prop.4.5a.final}
In the setting of Proposition \ref{thm.4.5}, the exact equality of the
direct-image transpose of \eqref{equation.4.4} characterizes final-strictness
onto $Y$. Explicitly:
\begin{align*}
\EDom(\mtt{op}_Y) &\tteq \NCod(\prodmor[f,\dots,f]\ttbar_{\EDom(\mtt{op}_X)})
 &&(\text{for }\POp),\\
\cont(R_Y) &\tteq \img[\prodmor[f,\dots,f],1](\cont(R_X))
 &&(\text{for }\Rel),\\
\delta_Y(v) &\tteq \Union(\img[f,1](\delta_X(u)),\,u\ttin\fib[D^+(f)](v))
 &&(\text{for }\Multi),\\
T_Y &\tteq \img[F(f),\mtt{succ}(n)](T_X)
 &&(\text{for covariant }\Pow),\\
T_Y &\tteq \preimg[\multi[\coimg[F(f),n]]](T_X)
 &&(\text{for contravariant }\Pow).
\end{align*}
\end{prop}
\begin{proof}
The first identity is the direct-image transpose of the domain equality for
partial operations. The remaining identities are the direct-image
transposes of the relation, multivalued, and covariant power inequalities;
the contravariant power identity is the corresponding preimage transpose.
All use the first-order Galois equivalence of Proposition \ref{prop.2.13c}.
\end{proof}

\begin{prop}[Initial-Lift Strictness]\label{prop.4.5a.initial}
In the setting of Proposition \ref{thm.4.5}, the concrete initial-lift
strictness conditions are:
\begin{align*}
\EDom(\mtt{op}_X) &\tteq \Inter\bigl(
 \preimg[\multi[\prodmor[f,\dots,f]]](\EDom(\mtt{op}_Y)),\\
 &\qquad \preimg[\multi[\eff(\mtt{op}_Y)\ttll\prodmor[f,\dots,f]]](\NCod(f))\bigr)
 &&(\text{for }\POp),\\
\delta_X &\tteq \preimg[\multi[f]]\ttll\delta_Y\ttll D^+(f)
 &&(\text{for }\Multi),\\
T_X &\tteq \preimg[\multi[\img[F(f),n]]](T_Y)
 &&(\text{for covariant }\Pow),\\
T_X &\tteq \coimg[F(f),\mtt{succ}(n)](T_Y)
 &&(\text{for contravariant }\Pow).
\end{align*}
For generated contravariant lifts, the direct equality is replaced by
\[
T_X\ttdefeq\gen_K(\coimg[F(f),\mtt{succ}(n)](T_Y)).
\]
For $\POp$, closure of $\NCod(f)$ under $\mtt{op}_Y$ on
$\prodmor[f,\dots,f](\Prod(X,n))$ is sufficient for this condition to
coincide with \eqref{equation.4.5}, but it is not necessary in degenerate
domain cases.
\end{prop}
\begin{proof}
The partial-operation formula is obtained by intersecting the pullback of
the effective domain with the condition that the actual output lies in
$\NCod(f)$. The multivalued, covariant-power, and contravariant-power formulas are the
respective initial lifts; see Definition \ref{defn.5.1a} and Proposition
\ref{prop.2.13c}. The final assertion follows by comparing the two
displayed domain formulas.
\end{proof}

\begin{cor}[Collapse of Strictness on Isomorphisms]\label{cor.4.5a.iso}
If $f\ttin\Iso(X,Y)$, then the transports $D_i^\pm(f)$ are isomorphisms.
Consequently initial-, bisimulation-, and final-strictness coincide with the
respective exact equalities; for telescopic attributes one additionally keeps
the underlying $T$-exactness condition.
\end{cor}
\begin{proof}
Lemma \ref{lem.4.2}(5) gives inverse transports, and the exact square for
$f$ is equivalent to the exact square for its inverse. The telescopic clause
retains the $T$-compatibility required in Definition \ref{defn.4.4}(4).
\end{proof}

\begin{cor}[Automatic Strictness over Discrete Codomains]\label{cor.4.5b}
Whenever the partial order $\ttle_{C_i(Y)}$ is the discrete identity order $\Diag(C_i(Y))$ (in particular, for all total operations $t_0[i] \ttin \Op(X, n_i)$ and external actions in $\LAct(A, X)$), the lax inequality \eqref{equation.4.4} and the exact equality \eqref{equation.4.5} coincide, so every compatible morphism automatically satisfies exact attribute commutation.
\end{cor}
\begin{proof}
In the discrete order, $u\ttle_{C_i(Y)}v$ holds if and only if
$u\tteq v$. Therefore the lax inequality \eqref{equation.4.4} and the exact
equality \eqref{equation.4.5} are the same condition.
\end{proof}

\begin{samepage}
\begin{thm}[Lax-Square Packaging]\label{thm.lax-square-packaging}
Let $X,Y\ttin\Univ$, let $f:X\to Y$, and let
$t_0[i]\ttin\Mor(D_i(X),C_i(X))$ and
$s_0[i]\ttin\Mor(D_i(Y),C_i(Y))$ be attributes in the six regimes of
Definitions \ref{defn.4.3}--\ref{defn.4.3.telescopic}. Then:
\begin{enumerate}
    \item $f$ is compatible with $t_0[i]$ and $s_0[i]$ for every $i$ if and
    only if the single lax-square inequality \eqref{equation.4.4} holds for
    every $i$.
    \item If $f$ is compatible, then for each $i$ the exact equality
    \eqref{equation.4.5} is equivalent to the strictness notion listed in
    Table \ref{table.strictness}.
    \item The Galois equalities of Proposition \ref{prop.4.5a.final} and
    the initial-lift formulas of Proposition \ref{prop.4.5a.initial}
    characterize the corresponding final- and initial-strictness notions
    for the regimes listed there.
\end{enumerate}
\end{thm}
\begin{proof}
Item (1) is Proposition \ref{thm.4.5}. Item (2) is
Proposition \ref{thm.4.5a} together with Table \ref{table.strictness}.
Item (3) is Propositions \ref{prop.4.5a.final} and
\ref{prop.4.5a.initial}.
\end{proof}
\end{samepage}

\subsection{Morphisms of Structures}\label{subsection.structure-morphisms}
We now apply the lax-square packaging theorem to define morphisms and
strict morphisms of structures, and to record their composition and
isomorphism properties.

\begin{defn}[Morphism and Strict Morphism of Structures]\label{defn.4.6}
Let $x \ttdefeq  ((X \ttcolons  t_0) \ttcolons  p_0)$ and $y \ttdefeq  ((Y \ttcolons  s_0) \ttcolons  q_0)$ be structures with the same attribute scheme $I$.
\begin{enumerate}
    \item A \emph{morphism} (or \emph{homomorphism}) $f: x \to y$, a member of $\Mor(x, y)$, is a process $f_0$ (applicable on $X$ with values in $Y$) endowed with $x$ as domain and $y$ as codomain, $f \ttdefeq  ((f_0 \ttcolons  x) \ttcolons  y)$, whose underlying base morphism
\[
f_{\base} \ttdefeq ((f_0 \ttcolons X) \ttcolons Y)
\]
in $\Mor(X, Y)$
 satisfies the lax square inequality \eqref{equation.4.4} of Proposition \ref{thm.4.5} for every $i \ttin  I$ (evaluated sequentially by induction on $k \ttin  \Nat[:\!\ttlt \!m]$ when $I$ is an $m$-telescopic signature scheme). Because $x \tteq  X$ and $y \tteq  Y$ as collections by Axiom (Collection transparency) (A15), $\Dom(f) \tteq  x \tteq  X$ and $\Cod(f) \tteq  y \tteq  Y$, and by Axioms (A18) and (A19),
\begin{align*}
    f(a) &\mathrel{\mtt{is}} f_0(a) \\
      &\mathrel{\mtt{is}} f_{\base}(a)
\end{align*}
 for all $a \ttin  x$ (any additional process metadata $m$ is attached to $f_0$ as $(((f_0 \ttcolons  m) \ttcolons  x) \ttcolons  y)$ so that $\Dom(f)$ and $\Cod(f)$ always remain in the outermost two attribution slots).
    \item A morphism $f \ttin  \Mor(x, y)$ is called \emph{initial-strict} (or \emph{subobject-strict}) if it is initial-strictly compatible with $t_0[i], s_0[i]$ for every $i \ttin  I$, and \emph{final-strict} (or \emph{quotient-strict}) if it is final-strictly compatible with $t_0[i], s_0[i]$ for every $i \ttin  I$ (see Proposition \ref{thm.4.5a} and Propositions \ref{prop.4.5a.final}--\ref{prop.4.5a.initial}). For total-operation slots, or when the base map is an isomorphism, the relevant initial and final strictness conditions collapse. For higher-order/telescopic slots, strictness means the exact equation together with exactness of the underlying $T$-slot.
\end{enumerate}
\end{defn}

\begin{prop}[Composition and Reducts of Structure Morphisms]\label{prop.4.7}
Let $x$, $y$, and $z$ be structures with attribute scheme $I$.
\begin{enumerate}
\item The base identity $\id[\base(x)]$ endowed with $(x,x)$ is a strict
morphism $\id[x]\ttin\Mor(x,x)$.
\item If $f\ttin\Mor(x,y)$ and $g\ttin\Mor(y,z)$, their base composition defines
a morphism $g\ttll f\ttin\Mor(x,z)$. If $f$ and $g$ are pullback
initial-strict (respectively final-strict), or concrete initial-lift strict
with $g\ttin\Mono(y,z)$ (or with $\NCod(f)$ closed under the partial operations
of $y$), then $g\ttll f$ is strict of the same kind.
\item For any compatible reduct subschemes $(J,L)$, every
$f\ttin\Mor(x,y)$ induces $f\ttin\Mor(x\ttbar_{(J,L)},y\ttbar_{(J,L)})$.
\end{enumerate}
\end{prop}
\begin{proof}
For composition, each codomain transport is monotone: $C_i(f)=f$ on discrete
membership classes preserves membership equivalence; $\Maybe(f)$ preserves the flat order; direct
image preserves support inclusion; Boolean, identity, and telescopic
transports are identities or act on $V$. Hence composing the two lax
inequalities for $f$ and $g$ gives the lax inequality for $g\ttll f$.
For contravariant and telescopic slots, replace the covariance step by the
functorial identities
$D_i^-(g\ttll f)\tteq D_i^-(f)\ttll D_i^-(g)$ from Lemma \ref{lem.4.2}(4)
and the componentwise $\mu$-square. Initial-strict composition follows by applying the same computation to the
two exact squares; the stated monomorphism or closed-domain hypotheses make
the partial-operation domains match. The identity and reduct assertions are
immediate from the defining equations, the induced morphism being the same
evaluator re-attributed as $((f_0:x|_{(J,L)}):y|_{(J,L)})$ with the
$i\ttin J$ instances of the lax squares.
\end{proof}

\begin{prop}[Isomorphisms of Structures]\label{prop.4.7b}
Let $x,y$ be structures with attribute scheme $I$.
\begin{enumerate}
\item A morphism $f\ttin\Mor(x,y)$ is an isomorphism of structures if and only if
$f_{\base}\ttin\Iso(\base(x),\base(y))$ and $f$ is strict. For
covariant/partial/relation slots strictness is the appropriate exact square;
for telescopic slots it includes exactness of the underlying $T$-slot as
well as the $\mu$-square.
\item If every attribute slot is a total operation (equivalently, its
codomain order is discrete and no higher-order or telescopic slot requires an
additional condition), then every $f\ttin\Mor(x,y)$ is automatically strict.
Consequently $f\ttin\Iso(x,y)$ if and only if $f\ttin\Mor(x,y)$ and
$f_{\base}\ttin\Iso(\base(x),\base(y))$.
\end{enumerate}
\end{prop}
\begin{proof}
Suppose $f_{\base}\ttin\Iso(X,Y)$ has inverse $g_{\base}$ and $f$ satisfies
the exact square in every slot. Since the transport functors preserve
identities and composition, $D_i^\pm(f)$ and $C_i(f)$ are isomorphisms with
inverses $D_i^\pm(g)$ and $C_i(g)$. For the covariant square
$C_i(f)t_X=s_YD_i^+(f)$, applying $C_i(g)$ on the left and $D_i^+(g)$ on the
right gives $t_XD_i^+(g)=C_i(g)s_Y$, which is the exact square for $g$. For a contravariant slot, the exact square is
$C_i(f)s_Y=t_XD_i^-(f)$. Applying $C_i(g)$ on the left and $D_i^-(g)$ on
the right, and using
$C_i(g)C_i(f)=C_i(g\ttll f)=C_i(\id[X])$ and
$D_i^-(f)D_i^-(g)=D_i^-(g\ttll f)=D_i^-(\id[Y])$, gives
$s_YD_i^-(g)=C_i(g)t_X$, which is the exact square for $g$. The telescopic
square is the same componentwise equality on $\mu$, with the underlying
$T$-exactness fixed by strictness. Thus the base inverse extended by
attribution is a structure morphism, and $f$ is a structure isomorphism.
Conversely, an isomorphism has lax squares in both directions; antisymmetry
of the typed orders forces exactness.

The second item follows from Corollary \ref{cor.4.5b} and the first item.
\end{proof}

\section{Universal Constructions and Preservation}\label{section.5}

In this section, we construct subobjects, products, coproducts, and quotients of structures (realizing concrete initial and final lifts \cite{adamek, herrlich}), and establish the general existence of generated substructures and generated higher-order systems via Moore families.

\subsection{Subobjects}\label{subsection.subobjects}
We define subobjects, their universal property, and the Moore-generated
subobject construction.

\begin{defn}[Initial Restriction of Attributes Along Inclusions]\label{defn.5.1a}
Let $Y \ttin \Univ$, let $X \ttle Y$ with inclusion $\iota \ttdefeq \inc[X, Y]: X \to Y$, and let $s_0$ be an $I$-indexed attribute family on $Y$. Assuming $X$ is $n_i$-closed under every total operation $s_0[i] \ttin \Op(Y, n_i)$ (Definition \ref{defn.2.25}(1)), the \emph{initial restriction} $t_0[i]$ of $s_0[i]$ to $X$ is defined per regime by:
\begin{enumerate}
    \item \emph{Operations and fixed-codomain attributes:} For $s_0[i] \ttin \Op(Y, n)$ or $\POp(Y, n)$, set $t_0[i] \ttdefeq s_0[i]\ttdbar_X$, where for $\POp(Y, n)$ the concrete initial-lift domain is
    \[
    \EDom(s_0[i]\ttdbar_X) \tteq \Inter\big(\EDom(s_0[i]),\, \Inter(\Prod(X, n),\, \preimg[\multi[\eff(s_0[i])]](X))\big);
    \]
    for $s_0[i] \ttin \Mor(Y, S)$, set $t_0[i] \ttdefeq (s_0[i] \ttll \iota)$.
    For $s_0[i]\ttin\LAct(A,Y)$, assuming
    $s_0[i](\Prod(A,X))\le X$, set
    \[
    t_0[i]\ttdefeq
    \corest(s_0[i]\ttll\prodmor[\id[A],\iota],X).
    \]
    \item \emph{Relations and multivalued transitions:} For $s_0[i] \ttin \Rel(Y, n)$, set $t_0[i] \ttdefeq (s_0[i] \ttll \prodmor[\iota, \dots, \iota])$; for $s_0[i] \ttin \Multi(D(Y), Y)$, set
    \[
    t_0[i] \ttdefeq (\preimg[\multi[\iota]] \ttll s_0[i] \ttll D^+(\iota)).
    \]
    \item \emph{Contravariant higher-order attributes:} For $s_0[i] \ttin \Pow(F(Y), \mtt{succ}(n))$ over an inclusion-preserving constructor $F$ ($F(\iota) \tteq \inc[F(X), F(Y)]$), the \emph{direct initial lift} is
    \[
    t_0^{\mtt{dir}}[i] \ttdefeq \coimg[F(\iota), \mtt{succ}(n)](s_0[i]),
    \]
    and relative to order-$n$ closure properties $K$, the \emph{generated initial lift} is
    \[
    t_0^{\mtt{gen}}[i] \ttdefeq \gen_K\big(\coimg[F(\iota), \mtt{succ}(n)](s_0[i])\big)
    \]
    (coinciding with $t_0^{\mtt{dir}}[i]$ whenever $t_0^{\mtt{dir}}[i]$ is already $K$-closed, as characterized in Proposition \ref{prop.trace.criterion} and Corollary \ref{cor.6.4.direct}).
    \item \emph{Covariant higher-order attributes:} For $s_0[i] \ttin \Pow(F(Y), \mtt{succ}(n))$ ($n \ttin \Nat$), set
    \[
    t_0[i] \ttdefeq \preimg[\multi[\img[F(\iota), n]]](s_0[i]).
    \]
    \item \emph{Telescopic functional attributes:} For
    $s_0[i]\tteq\mu_Y\ttin\Mor(T_Y,V)$ over the $K$-closed direct trace
    $T_X\ttdefeq\coimg[\iota,\mtt{succ}(n)](T_Y)$ with canonical surjection
    $p\ttdefeq\corest(\coimg[\iota,n]\ttbar_{T_Y},T_X):T_Y\to T_X$:
    \begin{itemize}
        \item If
        \[
        \mtt{ker}[\coimg[\iota,n]\ttbar_{T_Y}]\ttle\mtt{ker}[\mu_Y],
        \]
        then the initial lift is the morphism
        $\mu_X\ttin\Mor(T_X,V)$ satisfying
        $\mu_Y\tteq(\mu_X\ttll p)$. It is unique in $\Mor(T_X,V)$: if
        $\mu'_X\ttin\Mor(T_X,V)$ satisfies the same equality, then
        $\mu_X\tteq\mu'_X$.
        \item In general, if the initial lift exists, it is the morphism
        $\mu_X\ttin\Mor(T_X,V)$ such that for every $U\ttin T_X$,
        \[
        \mu_Y(W)\ttle_V\mu_X(U)
        \quad\text{for all }W\ttin\fib[p](U),
        \]
        and for every $v\ttin V$ with $\mu_Y(W)\ttle_V v$ for all such
        $W$, one has $\mu_X(U)\ttle_V v$. It is unique in
        $\Mor(T_X,V)$: if $\mu'_X\ttin\Mor(T_X,V)$ satisfies the same
        conditions, then $\mu_X\tteq\mu'_X$.
    \end{itemize}
\end{enumerate}
\end{defn}

\begin{defn}[Subobject, Closed Subobject, and $\mathcal{C}$-Subobject]\label{defn.5.1}
Let $x \ttdefeq ((X \ttcolons t_0) \ttcolons p_0)$ and $y \ttdefeq ((Y \ttcolons s_0) \ttcolons q_0)$ be structures of schemes $(I, K)$ in a class $\mathcal{C} = (\mtt{Obj}, \mtt{Sig}, \mtt{Ax})$.
\begin{enumerate}
    \item We say that $x$ is a \emph{subobject} (or \emph{substructure}) of $y$, written $x \ttle y$, if $X \ttle Y$ is closed under all total operations and external actions of $y$ (and satisfies the kernel condition of Definition \ref{defn.5.1a}(5) for every discrete-valued telescopic attribute), each $t_0[i]$ is given by Definition \ref{defn.5.1a} (using the direct initial lift $t_0^{\mtt{dir}}[i]$ for strict subobjects, or $t_0^{\mtt{gen}}[i]$ for \emph{$\mathcal{C}$-internal subobjects} in contravariant closure classes), and $p_0 \tteq \mtt{Ax}[X]$ when $(X \ttcolons t_0)$ satisfies $\mtt{Ax}[X]$ (or $p_0 \tteq \mtt{null}$ in $\Frame(\mtt{Obj}, \mtt{Sig})$ otherwise).
    \item We say that $x \ttle y$ is a \emph{closed subobject} if $X$ is additionally closed under all partial operations $s_0[i] \ttin \POp(Y, n_i)$ and forward-closed under all transitions $s_0[i] \ttin \Multi(D(Y), Y)$, so that concrete initial-lift strictness coincides with the exact square \eqref{equation.4.5}. We write $x \ttlt y$ when $x \ttle y$ and $\base(x) \ttlt \base(y)$.
\end{enumerate}
\end{defn}

\begin{defn}[Moore System and Generated Closure]\label{defn.5.3}
Let $Z$ be a collection. A system of subcollections
$\mathcal{M}\ttle\Pow(Z)$ is a \emph{Moore system} on $Z$ if it is closed
under co-agglutination: for every subsystem $\mathcal{S}\ttle\mathcal{M}$,
$\Coagg[\mathcal{S},Z]\ttin\mathcal{M}$. The empty subsystem gives
$\Coagg[\Empty_{\Pow(Z)},Z]\tteq Z\ttin\mathcal{M}$. Given a Moore system $\mathcal{M}$ on $Z$ and any $A \ttle Z$, let
\[
p_A \ttdefeq (\curry[\mtt{sub\_test}[Z]](A) \ttll \inc[\mathcal{M}, \Pow(Z)]) \ttin \Pred(\mathcal{M})
\]
be the domain-bounded predicate such that $p_A(U) \mathrel{\mtt{is}}_{\Bool}\mtt{True}$ if and only if $A \ttle U$. The \emph{$\mathcal{M}$-closure} (or subcollection \emph{generated} by $A$ relative to $\mathcal{M}$) is
\begin{equation}\label{equation.5.1}
\mtt{cl}[\mathcal{M}](A) \ttdefeq \Coagg[\Supp[p_A], Z].
\end{equation}
The following theorem proves that this is the least member of
$\mathcal{M}$ containing $A$.
\end{defn}

\begin{thm}[Moore Closure Principle]\label{thm.moore.general}
Let $Z\ttin\Univ$ and let $\mathcal{M}\le\Pow(Z)$ be a Moore system in the
sense of Definition \ref{defn.5.3}. For $A\le Z$, let
\[
S_A\ttdefeq\Supp[p_A]\le\mathcal{M},
\qquad
C_A\ttdefeq\Coagg[S_A,Z].
\]
Then:
\begin{enumerate}
\item $C_A\ttin\mathcal{M}$;
\item $A\le C_A$;
\item $C_A\le N$ for every $N\ttin\mathcal{M}$ with $A\le N$;
\item if $A\le B$, then $C_A\le C_B$, and $C_{C_A}\tteq C_A$.
\end{enumerate}
Thus $\mtt{cl}[\mathcal{M}](A)\ttdefeq C_A$ is the least member of
$\mathcal{M}$ containing $A$, and $\mtt{cl}[\mathcal{M}]$ is extensive,
monotone, and idempotent.
\end{thm}
\begin{proof}
(1) By Definition \ref{defn.5.3}, $p_A\ttin\Pred(\mathcal{M})$ and
$S_A=\Supp[p_A]\le\mathcal{M}$. Since $\mathcal{M}$ is a Moore system, the
co-agglutination satisfies $\Coagg[S_A,Z]\ttin\mathcal{M}$.

(2) Since $Z\ttin\mathcal{M}$ and $A\le Z$, we have
$p_A(Z)\mathrel{\mtt{is}}_{\Bool}\mtt{True}$ and
$Z\ttin\Supp[p_A]=S_A$. For $a\ttin A$ and $U\ttin S_A$, the defining equivalence
of $p_A$ gives $A\le U$, hence $a\ttin U$. Therefore
$a\ttin\Coagg[S_A,Z]=C_A$, and $A\le C_A$.

(3) If $N\ttin\mathcal{M}$ and $A\le N$, then
$p_A(N)\mathrel{\mtt{is}}_{\Bool}\mtt{True}$, so $N\ttin S_A$. If
$x\ttin C_A=\Coagg[S_A,Z]$, the defining equivalence of co-agglutination (Definition \ref{defn.2.4}(4)) gives
$x\ttin U$ for every $U\ttin S_A$; taking $U=N$ yields $x\ttin N$. Hence
$C_A\le N$.

(4) If $A\le B$ and $U\ttin S_B$, then $B\le U$, hence $A\le U$, so
$U\ttin S_A$. Thus $S_B\le S_A$, and therefore $C_A\le C_B$. For idempotence,
$C_A\ttin\mathcal{M}$ by (1) and $A\le C_A$ by (2); applying (3) with
$N=C_A$ gives $C_{C_A}\le C_A$, while applying (2) to $C_A$ gives
$C_A\le C_{C_A}$. Antisymmetry of $\ttle$ on subcollections yields
$C_{C_A}\tteq C_A$.
\end{proof}

\begin{prop}[Generated Higher-Order Systems]\label{prop.5.4b}
Let $n\ttin\Pos$ and let $(\mtt{closed}[F[k]],k\ttin K)$ be a family of closure
properties of order $n$ on $X$. The systems
$T\ttin\Pow(X,\mtt{succ}(n))$ satisfying $\mtt{closed}[F[k]]$ for all $k\ttin K$
form a Moore system $\mathcal M_K$ on $\Pow(X,n)$. Consequently every
subbase $\mathcal B\le\Pow(X,n)$ generates a smallest $K$-closed system
\[
\gen_K(\mathcal B)\ttdefeq\mtt{cl}[\mathcal M_K](\mathcal B)
\ttin\Pow(X,\mtt{succ}(n))
\]
containing $\mathcal B$.
\end{prop}
\begin{proof}
The intersection of any family of $K$-closed systems is $K$-closed because
each $D_k$ preserves inclusions. Hence $\mathcal M_K$ is a Moore system, and
the conclusion follows from Theorem \ref{thm.moore.general}.
\end{proof}

\begin{lem}[Universal Property of Subobjects]\label{lem.5.2}
Within any class $\mathcal{C}$ using a fixed initial-lift convention (direct initial lifts, or generated contravariant initial lifts whose closure operators $F^{(k)}$ commute with $\coimg[h, n]$ along all morphisms $h$ as in Theorem \ref{thm.6.4}(2), together with the telescopic initial-lift convention of Definition \ref{defn.5.1a}(5); for telescopic slots we use the direct-trace convention, so the hypothesis that $T_X$ is $K$-closed is part of the data), the subobject relation $\ttle$ is a partial order. Moreover, for any $x \ttle y$, any $w \ttin \mathcal{C}$, and any morphism $g \ttin \Mor(w, y)$ with $\NCod(g) \ttle \base(x)$, the corestriction
\[
h \ttdefeq \corest(g_{\base}, \base(x)): w \to x
\]
is the unique morphism in $\Mor(w, x)$ satisfying $(\inc[x, y] \ttll h) \tteq g$:
\[
\xymatrix@C=4.0pc@R=2.4pc{
w \ar[rr]^-{g} \ar@{-->}[dr]_-{\text{unique }\corest(g, \base(x))} & & y \\
& x \ar@{^{(}->}[ur]_-{\inc[x, y]} &
}
\]
\end{lem}
\begin{proof}
Reflexivity, antisymmetry, and transitivity of $\ttle$ follow from subcollection inclusion on bases together with idempotence and functoriality of initial restrictions (for generated contravariant lifts under naturality of $F^{(k)}$,
\begin{align*}
&\gen_K(\coimg[F(\iota_1),\mtt{succ}(n)](\gen_K(\coimg[F(\iota_2),\mtt{succ}(n)](s_0[i]))))\\
&\qquad\tteq
\gen_K(\coimg[F(\iota_2\ttll\iota_1),\mtt{succ}(n)](s_0[i]))
\end{align*}
holds by mutual inclusion via the preimage closure argument of item (7) below). Let $\iota \ttdefeq \inc[X, Y]$ and $g_{\base} \tteq (\iota \ttll h)$. Uniqueness of $h$ holds by faithfulness of $\base(-)$ and left-cancellability of $\iota \ttin \Mono(\base(w), \base(y))$ (Proposition \ref{prop.2.13b}). We verify that $h$ satisfies the lax square \eqref{equation.4.4} in every regime:
\begin{enumerate}
    \item \emph{Total and partial operations:} For total operations,
    reassociating $g_{\base} \tteq (\iota \ttll h)$ and left-canceling
    $\iota$ where needed yields exact commutation for $h$. For partial
    operations, Definition \ref{defn.5.1a}(1) gives
    \[
    (\Maybe(\iota) \ttll \Maybe(h) \ttll \tot[t_W[i]]) \ttle_{\Maybe(Y)} (\Maybe(\iota) \ttll \tot[t_0[i]] \ttll D_i^+(h)),
    \]
    and injectivity of $\iota$ reflects $\ttle_{\Maybe(Y)}$ to $\ttle_{\Maybe(X)}$.
    \item \emph{External actions:} From $g_{\base}\tteq(\iota\ttll h)$ and
    the action-commutation square for $g$, reassociation gives
    \[
    (h\ttll\mtt{act}_W)\tteq
    (\mtt{act}_X\ttll\prodmor[\id[A],h]),
    \]
    which is the required square for $h$.
    \item \emph{Fixed-codomain attributes:} Let $t_0[i]:X\to S$ and
    $s_0[i]:Y\to S$ be the fixed-codomain attributes. Since $x\ttle y$,
    \[
    t_0[i]\ttle_S(s_0[i]\ttll\iota).
    \]
    Compatibility of $g$ gives $s_0[i]\ttll g\ttle_S t_W[i]$. Because
    $g=\iota\ttll h$, transitivity yields
    \[
    t_0[i]\ttll h\ttle_S(s_0[i]\ttll\iota)\ttll h
    =s_0[i]\ttll g\ttle_S t_W[i],
    \]
    which is the required fixed-codomain square for $h$.
    \item \emph{Relations:} Since
    \[
    \cont(t_0[i])=\preimg[\multi[D_i^+(\iota)]](\cont(s_0[i])),
    \qquad
    D_i^+(g_{\base})=D_i^+(\iota)\ttll D_i^+(h),
    \]
    contravariant functoriality of $\preimg$ transports
    \[
    \cont(t_W[i])\le\preimg[\multi[D_i^+(g_{\base})]](\cont(s_0[i]))
    \]
    directly to
    \[
    \cont(t_W[i])\le\preimg[\multi[D_i^+(h)]](\cont(t_0[i])).
    \]
    \item \emph{Multivalued transitions:} From
\[
(\img[\iota,1]\ttll\img[h,1]\ttll t_W[i])
\ttle
(s_0[i]\ttll D_i^+(\iota)\ttll D_i^+(h)),
\]
the first-order Galois equivalence of Proposition \ref{prop.2.13c} for $\img[\iota,1]$ yields $(\img[h, 1] \ttll t_W[i]) \ttle (t_0[i] \ttll D_i^+(h))$.
    \item \emph{Covariant and direct contravariant higher-order attributes:}
    For covariant $t_0[i]$, the first-order Galois equivalence of Proposition
    \ref{prop.2.13c} applied to $\img[F(\iota), n]$ gives
    $\img[F(h), \mtt{succ}(n)](t_W[i]) \ttle t_0[i]$. For direct
    contravariant attributes with
    \[
    t_0^{\mtt{dir}}[i]\tteq
    \coimg[F(\iota), \mtt{succ}(n)](s_0[i]),
    \]
    Lemma \ref{lem.4.2}(4) gives
    \[
    \coimg[F(h), \mtt{succ}(n)](t_0^{\mtt{dir}}[i]) \tteq \coimg[F(g_{\base}), \mtt{succ}(n)](s_0[i]) \ttle t_W[i].
    \]
    \item \emph{Generated contravariant higher-order attributes:} Suppose $t_0[i] \tteq \gen_K(t_0^{\mtt{dir}}[i])$ and each $F^{(k)}$ commutes with $\coimg[h, n]$. Consider the system
    \[
    S_h \ttdefeq \preimg[\multi[\coimg[h, n]]](t_W[i]) \ttin \Pow(F(X), \mtt{succ}(n)).
    \]
    Because $w \ttin \mathcal{C}$ satisfies $\mtt{closed}[F_W^{(k)}]$ and $F^{(k)}$ commutes with $\coimg[h, n]$, for every $u \ttin D_k(S_h)$ we have $D_k(\coimg[h, n])(u) \ttin D_k(t_W[i])$, whence
    \[
    \coimg[h, n](F_X^{(k)}(u)) \tteq F_W^{(k)}\big(D_k(\coimg[h, n])(u)\big) \ttin t_W[i],
    \]
    so $F_X^{(k)}(u) \ttin S_h$. Thus $S_h$ is $K$-closed! Moreover, compatibility of $g$ gives $\coimg[F(h), \mtt{succ}(n)](t_0^{\mtt{dir}}[i]) \ttle t_W[i]$, which by the first-order Galois equivalence of Proposition \ref{prop.2.13c} means $t_0^{\mtt{dir}}[i] \ttle S_h$. By Moore minimality of $\gen_K$ (Proposition \ref{prop.5.4b}), $t_0[i] \tteq \gen_K(t_0^{\mtt{dir}}[i]) \ttle S_h$, which transposes back to $\coimg[F(h), \mtt{succ}(n)](t_0[i]) \ttle t_W[i]$.
    \item \emph{Telescopic functional attributes:} Let
    \[
    p\ttdefeq\corest(\coimg[\iota,n]\ttbar_{T_Y},T_X):T_Y\to T_X
    \]
    be the canonical surjection of the telescopic initial-lift data. If the
    kernel condition $\mtt{ker}[p]\ttle\mtt{ker}[\mu_Y]$ holds, then
    $\mu_Y\ttdefeq\mu_X\ttll p$ with $p$ surjective, and compatibility of
    $g$ reads
    $\mu_Y\ttle_V(\mu_W\ttll D_i^-(g_{\base}))
    =(\mu_W\ttll D_i^-(h)\ttll p)$; surjectivity of $p$ cancels it and
    gives $\mu_X\ttle_V(\mu_W\ttll D_i^-(h))$.
    In general, let $\mu_X$ be the initial lift characterized by the
    universal property in Definition \ref{defn.5.1a}(5). For
    $U\ttin T_X$ and $W\ttin\fib[p](U)$, compatibility of $g$ gives
    $\mu_Y(W)\ttle_V\mu_W(D_i^-(h)(U))$. By the universal property of
    $\mu_X(U)$, this implies
    $\mu_X(U)\ttle_V\mu_W(D_i^-(h)(U))$, which is the required lax square.
    \qedhere
\end{enumerate}
\end{proof}

\begin{prop}[Generated Subobjects from Operations]\label{prop.5.4}
Let $\mathcal C=(\mtt{Obj},\mtt{Sig},\mtt{Ax})$ be a class of structures with
attribute scheme $(I,K)$, and let
$x\ttdefeq((X\ttcolons t_0)\ttcolons p_0)\in\mtt{Inst}(\mathcal C)$.
Let \(I_{\mtt{op}}\le I\) and \(n:I_{\mtt{op}}\to\Nat\) be given as part
of the signature data, so that \(t_0[i]\in\Op(X,n(i))\) for every
\(i\in I_{\mtt{op}}\). Let \(p_{\mtt{op}}\in\Pred(\Pow(X))\) be the
predicate with
\[
p_{\mtt{op}}(S)\mathrel{\mtt{is}}_{\Bool}\mtt{True}
\quad\text{if and only if}\quad
S \text{ is } n(i)\text{-closed under } t_0[i]
\text{ for every } i\in I_{\mtt{op}},
\]
and \(t_0[i](\Prod(A(i),S))\le S\) for every \(i\in I_{\mtt{act}}\).
Put
$\mathcal M_{\mtt{op}}\ttdefeq\Supp[p_{\mtt{op}}]\le\Pow(X)$.
Assume:
\begin{enumerate}
    \item $S\ttin\mtt{Obj}$ for every $S\ttin\mathcal M_{\mtt{op}}$;
    \item for every $S\ttin\mathcal M_{\mtt{op}}$, the initial restriction
    $t_S$ of $t_0$ to $S$ exists and
    $t_S\ttin\Prod(\mtt{Sig}(S)[i],i\ttin I)$;
    \item for every such $S$, $(S\ttcolons t_S)$ satisfies $\mtt{Ax}[S]$;
    \item the initial-lift convention is one of those in Lemma
    \ref{lem.5.2}.
\end{enumerate}
Then for every $A\le X$ there is
$\gen[x](A)\ttin\mtt{Inst}(\mathcal C)$ such that:
\begin{enumerate}
    \item $\gen[x](A)\le x$ and $A\le\base(\gen[x](A))$;
    \item $\base(\gen[x](A))\tteq\mtt{cl}[\mathcal M_{\mtt{op}}](A)$;
    \item for every $z\ttin\mtt{Inst}(\mathcal C)$ with $z\le x$ and
    $A\le\base(z)$, one has $\gen[x](A)\le z$.
\end{enumerate}
\end{prop}
\begin{proof}
Let $\mathcal S\le\mathcal M_{\mtt{op}}$ and
$u\ttin\Prod(\Coagg[\mathcal S,X],n(i))$ for some
$i\in I_{\mtt{op}}$. For every $U\in\mathcal S$ we have
$u\in\Prod(U,n(i))$, so $t_0[i](u)\ttin U$; hence
$t_0[i](u)\ttin\Coagg[\mathcal S,X]$. For external actions, if
\(u\ttin\Prod(A(i),\Coagg[\mathcal S,X])\), then \(u\ttin\Prod(A(i),U)\)
for every \(U\ttin\mathcal S\), so \(t_0[i](u)\ttin U\); hence
\(t_0[i](u)\ttin\Coagg[\mathcal S,X]\). Thus
$\Coagg[\mathcal S,X]\ttin\mathcal M_{\mtt{op}}$, and
$\mathcal M_{\mtt{op}}$ is a Moore system.

Put $S\ttdefeq\mtt{cl}[\mathcal M_{\mtt{op}}](A)$. Then
$S\ttin\mathcal M_{\mtt{op}}$ and $A\le S$. By hypotheses (1)--(3),
$t_S$ exists and
\[
y\ttdefeq((S\ttcolons t_S)\ttcolons\mtt{Ax}[S])
\ttin\mtt{Inst}(\mathcal C).
\]
Since $S$ is closed under every total operation of $x$ and $t_S$ is the
initial restriction of $t_0$, Definition \ref{defn.5.1}(1) gives $y\le x$.
We set $\gen[x](A)\ttdefeq y$.

For minimality, let
$z\ttdefeq((Z\ttcolons u_Z)\ttcolons q)\ttin\mtt{Inst}(\mathcal C)$ with
$z\le x$ and $A\le Z$. Since $z\le x$, Definition \ref{defn.5.1}(1)
shows that $Z$ is closed under every total operation and external action
$t_0[i]$, so
$Z\ttin\mathcal M_{\mtt{op}}$. By the Moore closure principle
(Theorem \ref{thm.moore.general}), $S\le Z$. The attributes
$t_S$ and $u_Z$ are the initial restrictions of $t_0$ to $S$ and $Z$,
respectively, so Lemma \ref{lem.5.2} applied to $S\le Z$ gives $y\le z$. Hence $y$ is the smallest instance of
$\mathcal C$ below $x$ and above $A$.
\end{proof}

\subsection{Products and Coproducts}\label{subsection.products-coproducts}
We define dependent products and coproducts of structures and record their
universal properties.

\begin{defn}[Dependent Product of Structures]\label{defn.5.5}
Let $(x[j] \ttdefeq ((X[j] \ttcolons t[j]) \ttcolons p[j]),\, j \ttin J)$ be a $J$-indexed family of structures of schemes $(I, K)$, and write $P \ttdefeq \Prod(X[j], j \ttin J)$. Their \emph{dependent product} $\Prod(x[j], j \ttin J)$ is defined on $P$ (or on the fibered carrier $P_S$ in item (4)) with initial attributes $t_{\Prod}[i]$ given by:
\begin{enumerate}
    \item \emph{Total and partial operations:} For $t[j][i] \ttin \Op(X[j], n)$ or $\POp(X[j], n)$, set
    \[
    t_{\Prod}[i](u)[j] \ttdefeq t[j][i]\big(\prodmor[\proj[j], \dots, \proj[j]](u)\big),
    \]
    where for $\POp(X[j], n)$ the effective domain is
    \[
    \EDom(t_{\Prod}[i]) \ttdefeq \Inter\big(\preimg[\multi[\prodmor[\proj[j], \dots, \proj[j]]]](\EDom(t[j][i])),\, j \ttin J\big).
    \]
    For external actions $t[j][i]\ttin\LAct(A,X[j])$, set
    \[
    t_{\Prod}[i](a,u)[j]\ttdefeq t[j][i](a,u[j]).
    \]
    \item \emph{Relations and multivalued transitions:} For $t[j][i] \ttin \Rel(X[j], n)$, $t_{\Prod}[i](u) \mathrel{\mtt{is}}_{\Bool}\mtt{True}$ if and only if 
\[
t[j][i](\prodmor[\proj[j], \dots, \proj[j]](u)) \mathrel{\mtt{is}}_{\Bool}\mtt{True}
\]
 for all $j \ttin J$; for $t[j][i] \ttin \Multi(D(X[j]), X[j])$, set
    \[
    t_{\Prod}[i](u) \ttdefeq \Inter\big(\preimg[\multi[\proj[j]]]\big(t[j][i](D^+(\proj[j])(u))\big),\, j \ttin J\big).
    \]
    \item \emph{Higher-order attributes:} For contravariant $t[j][i] \ttin \Pow(F(X[j]), \mtt{succ}(n))$, set
    \[
    t_{\Prod}[i] \ttdefeq \gen_K\Big(\Union\big(\coimg[F(\proj[j]), \mtt{succ}(n)](t[j][i]),\, j \ttin J\big)\Big),
    \]
    and for covariant $t[j][i] \ttin \Pow(F(X[j]), \mtt{succ}(n))$, set
    \[
    t_{\Prod}[i] \ttdefeq \Inter\big(\preimg[\multi[\img[F(\proj[j]), n]]](t[j][i]),\, j \ttin J\big).
    \]
    \item \emph{Fixed-codomain and filtered attributes:} For discrete fixed-codomain attributes $d_j: X[j] \to S$ with $J \ttneq \Empty$ ($j_0 \ttin J$), replace $P$ by the fibered carrier
    \[
    P_S \ttdefeq \Inter\Big(\Supp\big[\mtt{eq\_test}[S] \ttll \pair[d_j \ttll \proj[j],\, d_{j_0} \ttll \proj[j_0]]\big],\, j \ttin J\Big)
    \]
    with $d_P \ttdefeq (d_{j_0} \ttll \proj[j_0]\ttbar_{P_S})$; for finite products of $\Nat$-filtered structures (Example \ref{example.main.8}), retain $P$ with $\mtt{ord}_P(u)$ the finite maximum of the family $(\mtt{ord}_j(u[j]),j\ttin J)$, computed by recursion on the finite index $J$ using the total order on $\Nat$. (Telescopic attributes have no general product formula without monoidal structure on $V$.) For the carrier $P$ (respectively $P_S$), set
$p_{\Prod} \ttdefeq \mtt{Ax}[P]$ (respectively $\mtt{Ax}[P_S]$) when the
resulting frame is preserved, and $p_{\Prod} \ttdefeq \mtt{null}$ in
$\Frame(\mtt{Obj}, \mtt{Sig})$ otherwise. When \(P_S\ne P\), the product is
defined only when the following fibered compatibility conditions hold:
\begin{enumerate}[label=(\roman*)]
\item every total operation of items (1)--(3) maps \(P_S^{\,n}\) into
\(P_S\);
\item every partial operation maps its effective domain in \(P_S^{\,n}\)
into \(P_S\);
\item every external action maps \(A\times P_S\) into \(P_S\);
\item every multivalued transition maps \(D(P_S)\) into
\(\Pow(P_S)\);
\item every higher-order attribute maps into
\(\Pow(F(P_S),\mtt{succ}(n))\), with the variance prescribed in item (3);
\item the fixed-codomain attribute \(d_P\) is the common composite, the
resulting attribute tuple conforms to \(\mtt{Sig}(P_S)\), and
\(\mtt{Ax}[P_S]\) is an instance of the ambient class.
\end{enumerate}
Under these conditions the coordinatewise formulas of items (1)--(3) are
read with \(P_S\) in place of \(P\), with the restricted projections
\(P_S\to X[j]\), and with \(F(P_S),D(P_S)\) in place of \(F(P),D(P)\).
\end{enumerate}
\end{defn}

\begin{prop}[Universal Property of Dependent Products]\label{prop.5.5a}
Let $(x[j], j \ttin J)$ be a family of structures in a class $\mathcal{C}$ whose attributes lie in the regimes of Definition \ref{defn.5.5}(1)--(4). For contravariant closure classes in item (3), each arity constructor $D_k$ is one of the pointwise constructors $\Prod(-,m),\Tuple(-),\Pow(-,1)$, and each operator $F^{(k)}$ commutes with $\coimg[F(h),n]$ along all morphisms $h$; and assume $\Prod(x[j], j \ttin J) \ttin \mathcal{C}$. If a discrete
fixed-codomain attribute occurs, assume \(J\ttneq\Empty\) and the fibered
compatibility conditions of Definition \ref{defn.5.5}(4); if a
\(\Nat\)-filtered attribute occurs, assume \(J\) is finite. Then every
canonical projection $\proj[j_0]: \Prod(x[j], j \ttin J) \to x[j_0]$ is a member of $\Mor(\Prod(x[j], j \ttin J), x[j_0])$, and for every $w \ttin \mathcal{C}$ and family $f \ttin \Prod(\Mor(w, x[j]), j \ttin J)$ (with $d_j \ttll f[j] \tteq d_{j_0} \ttll f[j_0]$ in case (4)), the base pairing $\pair[f]: w \to \Prod(x[j], j \ttin J)$ is the unique morphism in $\Mor(w, \Prod(x[j], j \ttin J))$ satisfying $(\proj[j] \ttll \pair[f]) \tteq f[j]$ for all $j \ttin J$.
\end{prop}
\begin{proof}
Each $\proj[j_0]$ satisfies the
lax square \eqref{equation.4.4} by construction of \(t_{\Prod}[i]\). Let $h \ttdefeq \pair[f_{\base}]$; uniqueness of $h$ holds by the universal property of collection pairing (Definition \ref{defn.2.19}(2)) and faithfulness of $\base(-)$. Coordinatewise compatibility of $f[j] \tteq (\proj[j] \ttll h)$ yields the lax square for $h$ directly on operations, external actions, relations, transitions (via the first-order Galois equivalence of Proposition \ref{prop.2.13c} for $\img[h,1]$), covariant powers, and fibered/filtered codomains. For contravariant higher-order attributes (item (3)), let $S_h \ttdefeq \preimg[\multi[\coimg[h, n]]](t_W[i])$. Exactly as in the proof of Lemma \ref{lem.5.2}(7), naturality of $F^{(k)}$ along $h$ implies that $S_h$ is $K$-closed on $F(P)$. For each $j \ttin J$, compatibility of $f[j] \tteq (\proj[j] \ttll h)$ gives 
\[
\coimg[F(h), \mtt{succ}(n)](\coimg[F(\proj[j]), \mtt{succ}(n)](t[j][i])) \ttle t_W[i]
,
\] so $\coimg[F(\proj[j]), \mtt{succ}(n)](t[j][i]) \ttle S_h$. Taking the union over $j \ttin J$ and applying Moore minimality of $\gen_K$ gives $t_{\Prod}[i] \ttle S_h$, i.e., $\coimg[F(h), \mtt{succ}(n)](t_{\Prod}[i]) \ttle t_W[i]$.
When \(P_S\ne P\), the restricted projections $\proj_S[j]:P_S\to X[j]$
are the composites $\proj[j]\ttbar_{P_S}$. The equalizer defining \(P_S\)
gives the unique factorization of a compatible family \(f\) through
\(P_S\). Lemma \ref{lem.fibered-products} verifies that the restricted
coordinatewise attributes make \(P_S\) a structure of the same scheme and
that their lax squares hold. Hence the universal property holds for
\(P_S\) as well.
\end{proof}

\begin{lem}[Universal Property of Fibered Products]\label{lem.fibered-products}
Let \((x[j],j\ttin J)\) be a family with a discrete fixed-codomain attribute
\(d_j:X[j]\to S\), and let \(P_S\le P\) be the fibered carrier of
Definition \ref{defn.5.5}(4). Assume the fibered compatibility conditions of that
definition and that the resulting frame with property family
\(\mtt{Ax}[P_S]\) is an instance of the ambient class. Then the restricted projections
\(\proj_S[j]:P_S\to x[j]\) satisfy the universal property of Proposition
\ref{prop.5.5a} for compatible families \(f\) satisfying
\(d_j\ttll f[j]\tteq d_{j_0}\ttll f[j_0]\): there is a unique
\(\pair_S[f]:w\to P_S\) with
\((\proj_S[j]\ttll\pair_S[f])\tteq f[j]\) for all \(j\ttin J\).
\end{lem}
\begin{proof}
The carrier \(P_S\) is defined as the intersection of the equalizers of the
pairs \(d_j\ttll\proj[j]\) and \(d_{j_0}\ttll\proj[j_0]\). It is therefore
the equalizer of the family of fixed-codomain maps. The attribute
\(d_P=d_{j_0}\ttll\proj_S[j_0]\) is the common composite: for every
\(j\ttin J\),
\[
d_j\ttll\proj_S[j]\tteq d_{j_0}\ttll\proj_S[j_0]\tteq d_P,
\]
so the fixed-codomain clause is satisfied. A compatible family
\(f\) equalizes these maps by hypothesis, so the universal property of the
equalizer gives a unique factorization through \(P_S\). Composing with the
restricted projections recovers the components \(f[j]\). The attributes are verified regime by regime:
\begin{enumerate}
\item \emph{Total operations.} For \(u\in P_S^{\,n}\), the formula
\(t_S[i](u)[j]\ttdefeq t[j][i](u[j])\) lies in \(P_S\) by condition (i).
The coordinatewise equations are the restrictions of those of
Proposition \ref{prop.5.5a}.
\item \emph{Partial operations.} The effective domain is the intersection
of the preimages of the \(\EDom(t[j][i])\) along the restricted
projections; condition (ii) puts every defined value in \(P_S\), and the
restricted domain formula is the initial lift of Definition
\ref{defn.5.1a}(1).
\item \emph{External actions.} For \(a\in A\) and \(u\in P_S\), the
formula \(t_S[i](a,u)[j]\ttdefeq t[j][i](a,u[j])\) lies in \(P_S\) by
condition (iii), and the action square is coordinatewise.
\item \emph{Relations.} The formula
\[
t_S[i](u)\mathrel{\mtt{is}}_{\Bool}\mtt{True}
\quad\text{iff}\quad
t[j][i](u[j])\mathrel{\mtt{is}}_{\Bool}\mtt{True}\text{ for all }j
\]
is \(\Bool\)-valued, so no codomain restriction is needed; its support is
the intersection of the preimages of the coordinate supports.
\item \emph{Multivalued transitions.} The displayed intersection formula
uses the restricted projections and condition (iv) puts its value in
\(\Pow(P_S)\); the lax square follows from the Galois equivalence of
Proposition \ref{prop.2.13c} coordinatewise.
\item \emph{Higher-order attributes.} The contravariant union of coimages
and the covariant intersection of preimages use \(F(\proj_S[j])\) and
condition (v) puts their values in \(\Pow(F(P_S),\mtt{succ}(n))\). The
\(K\)-closure and lax-square checks are the coordinatewise checks of the
\(P\) case of Proposition \ref{prop.5.5a}.
\item \emph{Fixed-codomain and filtered attributes.} The equality
\(d_j\ttll\proj_S[j]\tteq d_{j_0}\ttll\proj_S[j_0]\tteq d_P\) is the
fixed-codomain clause; the filtered order is the finite maximum of the
restricted orders. The property family is the prescribed
\(\mtt{Ax}[P_S]\).
\end{enumerate}
This exhausts the regimes of Definition \ref{defn.5.5}(1)--(4);
telescopic attributes are not part of this product construction. Thus the
restricted coordinatewise attributes make \(P_S\) a structure of the same
scheme, and the coordinatewise lax squares are exactly those of the \(P\)
case of Proposition \ref{prop.5.5a}.
\end{proof}

\begin{defn}[Dependent Coproduct of Structures]\label{defn.5.6}
Let $(x[j]\ttdefeq((X[j]\ttcolons t[j])\ttcolons p[j]),j\ttin J)$ be a
family of structures of schemes $(I,K)$. When it exists in the ambient
signature class $\Frame(\mtt{Obj},\mtt{Sig})$, their \emph{dependent
coproduct} $\Coprod(x[j],j\ttin J)$ is characterized by
$\inj[j_0]:x[j_0]\to\Coprod(x[j],j\ttin J)$ and
\[
\Prod(\Mor(x[j],w),\,j\ttin J)
=_{\mtt{iso}}
\Mor(\Coprod(x[j],j\ttin J),w).
\]
For relational and higher-order structures ($n\ttin\Pos$ contravariant,
$n\ttin\Nat$ covariant when $F$ preserves coproducts),
$\base(\Coprod(x[j],j\ttin J))\tteq C\ttdefeq\Coprod(X[j],j\ttin J)$ with:
\begin{align*}
\cont(t_{\Coprod}[i]) &\ttdefeq \Union\big(\img[\prodmor[\inj[j], \dots, \inj[j]], 1](\cont(t[j][i])),\, j \ttin J\big), \\
t_{\Coprod}^{-}[i] &\ttdefeq \Inter\big(\preimg[\multi[\coimg[F(\inj[j]), n]]](t[j][i]),\, j \ttin J\big), \\
t_{\Coprod}^{+}[i] &\ttdefeq \Union\big(\img[F(\inj[j]), \mtt{succ}(n)](t[j][i]),\, j \ttin J\big).
\end{align*}
The universal properties of products (Proposition \ref{prop.5.5a}) and
coproducts are dual:
\[
\xymatrix@C=2.8pc@R=2.5pc{
& w \ar[dl]_-{f[j]} \ar@{-->}[d]^-{\text{unique }\pair[f]} \\
x[j] & \Prod(x[i], i \ttin J) \ar[l]^-{\proj[j]}
}
\qquad\quad
\xymatrix@C=2.8pc@R=2.5pc{
x[j] \ar[r]^-{\inj[j]} \ar[dr]_-{g[j]} & \Coprod(x[i], i \ttin J) \ar@{-->}[d]^-{\text{unique }\copair[g]} \\
& w
}
\]
\end{defn}

\subsection{Quotients}\label{subsection.quotients}
We define final-lift quotients of structures by operational congruences.

\begin{defn}[Raw Final-Lift Quotient]\label{defn.5.6q}
Let $\mathcal C=(\mtt{Obj},\mtt{Sig},\mtt{Ax})$ be a class of structures of
schemes $(I,K)$, and let
$x\ttdefeq((X\ttcolons t_0)\ttcolons p_0)\in\mtt{Inst}(\mathcal C)$.
Let $R\ttin\Eq(X)$ be an operational congruence for all operations and
external actions of $x$.
The \emph{quotient structure} $\Quot(x,R)$ has base
$Q\ttdefeq\Quot(X,R)$ and final attributes $t_{\Quot}[i]$ making
$\quot[R]:x\to\Quot(x,R)$ final-strict onto $Q$:
\begin{enumerate}[label=(\alph*)]
    \item for $t_0[i] \ttin \Op(X, n)$ or $\POp(X, n)$, set $t_{\Quot}[i] \ttdefeq t_0[i]/R$;
    \item for $t_0[i]\ttin\LAct(A,X)$, set
    \[
    t_{\Quot}[i](a,[x])\ttdefeq [t_0[i](a,x)].
    \]
    \item for $t_0[i] \ttin \Rel(X, n)$, set
    \[
    \cont(t_{\Quot}[i]) \ttdefeq \img[\prodmor[\quot[R], \dots, \quot[R]], 1](\cont(t_0[i])),
    \]
    and for $t_0[i] \ttin \Multi(D(X), X)$, set
    \[
    t_{\Quot}[i](v) \ttdefeq \Union\big(\img[\quot[R], 1](t_0[i](u)),\, u \ttin \fib[D^+(\quot[R])](v)\big);
    \]
    \item for contravariant $t_0[i] \ttin \Pow(F(X), \mtt{succ}(n))$, set
    \[
    t_{\Quot}[i] \ttdefeq \preimg[\multi[\coimg[F(\quot[R]), n]]](t_0[i]);
    \]
    \item for covariant $t_0[i]\ttin\Pow(F(X),\mtt{succ}(n))$, set
    \[
    t_{\Quot}[i]\ttdefeq\img[F(\quot[R]),\mtt{succ}(n)](t_0[i]);
    \]
    \item for telescopic $\mu_X\ttin\Mor(T_X,V)$ over
    $T_X\ttin\Pow(X,\mtt{succ}(n))$, set
    \[
    T_Q\ttdefeq\preimg[\multi[\coimg[\quot[R],n]]](T_X)
    \]
    and
    \[
    \mu_Q \ttdefeq \big(\mu_X \ttll \corest(\coimg[\quot[R], n]\ttbar_{T_Q}, T_X)\big).
    \]
    \item for a fixed-codomain attribute $d_X:X\to S$, the final lift
    $d_Q:Q\to S$ exists only when $d_X$ is constant on every
    $R$-class; in that case $d_Q([a])\ttdefeq d_X(a)$. If it is not
    class-invariant, the raw quotient is not a structure of the same
    signature.
\end{enumerate}
Whenever $(Q \ttcolons t_{\Quot})$ satisfies $\mtt{Ax}[Q]$ (which holds
unconditionally under Theorems \ref{thm.6.3} and \ref{thm.6.4}, or when $R$
is an $\mtt{Ax}$-admissible congruence), $\Quot(x,R)$ lies in
$\mathcal{C}$; otherwise $\Quot(x,R)$ resides in the ambient signature
class $\Frame(\mtt{Obj}, \mtt{Sig})$.
\end{defn}

\subsection{Equational and Higher-Order Preservation}\label{subsection.equational-preservation}

We now prove that operational equations and contravariant higher-order closure properties are preserved under subobjects, quotients, and dependent products.

\begin{defn}[Inductive Syntax of Operational Term Builders]\label{defn.6.1}
Let $\mtt{Sig}$ be an algebraic signature scheme indexed by $I$ assigning to each $X \ttin  \Univ$ a family of total operation types $\mtt{Sig}(X)[i] \tteq  \Op(X, n_i)$. For each arity $m \ttin  \Nat$, the collection $\mtt{Term}(\mtt{Sig}, m)$ of \emph{$m$-ary operational term builders}
\[
L\ttdefeq(L_X:\Prod(\mtt{Sig}(X))\to\Op(X,m),\;X\ttin\Univ)
\]
is defined inductively by:
\begin{enumerate}
    \item \emph{Coordinate Projections:} For each $k \ttin  \Nat[:\!\ttlt \!m]$, $\mtt{Var}[m, \allowbreak k] \ttin  \mtt{Term}(\mtt{Sig}, \allowbreak m)$ is given for all $X \ttin  \Univ$ and $t_0 \ttin  \Prod(\mtt{Sig}(X))$ by
\[
\mtt{Var}[m, k]_X(t_0) \ttdefeq  \proj[k]: \Prod(X, m) \to X.
\]

    \item \emph{Operational Composition:} Given $i\ttin I$ of arity $n\ttdefeq n_i\ttin\Nat$ and an $n$-tuple of
builders
\[
(L_0,\dots,L_{n-1})\ttin\Tuple(\mtt{Term}(\mtt{Sig},m))[n],
\]
the composite builder
\[
\mtt{Comp}[i;L_0,\dots,L_{n-1}]\ttin\mtt{Term}(\mtt{Sig},m)
\]
is given by
    \[
    \mtt{Comp}[i; L_0, \dots, L_{n-1}]_X(t_0) \ttdefeq  (t_0[i] \ttll  \pair[(L_0)_X(t_0), \dots, (L_{n-1})_X(t_0)]): \Prod(X, m) \to X.
    \]
\end{enumerate}
\end{defn}

\begin{lem}[Point-Free Naturality of Operational Term Builders]\label{lem.6.2}
Let $L \ttin  \mtt{Term}(\mtt{Sig}, m)$ be an $m$-ary operational term builder. For every morphism $f: X \to Y$ between frames $(X \ttcolons  t_0)$ and $(Y \ttcolons  s_0)$ that commutes with the basic operations in $I$, $f$ also commutes with the composite operations $L_X(t_0) \ttin  \Op(X, m)$ and $L_Y(s_0) \ttin  \Op(Y, m)$:
\begin{equation}\label{equation.6.1}
\begin{aligned}
    (f \ttll  L_X(t_0)) &\tteq (L_Y(s_0) \ttll  \prodmor[f, \dots, f]), \\
    &\text{in } \Mor(\Prod(X, m), Y).
\end{aligned}
\end{equation}
For composite builders $\mtt{Comp}[i; L_0, \dots, L_{n-1}]$, naturality arises by pasting the inductive pairing square with the operational commutation square for $t_0[i]$ and $s_0[i]$:
\[
\xymatrix@C=4.8pc@R=2.6pc{
\Prod(X, m) \ar[r]^-{\pair[(L_0)_X(t_0), \dots]} \ar[d]_-{\prodmor[f, \dots, f]} & \Prod(X, n) \ar[r]^-{t_0[i]} \ar[d]^-{\prodmor[f, \dots, f]} & X \ar[d]^-{f} \\
\Prod(Y, m) \ar[r]_-{\pair[(L_0)_Y(s_0), \dots]} & \Prod(Y, n) \ar[r]_-{s_0[i]} & Y
}
\]
\end{lem}
\begin{proof}
We proceed by structural induction on $L \ttin  \mtt{Term}(\mtt{Sig}, m)$. For $L\ttdefeq\mtt{Var}[m,k]$,
\[
(\proj[k]\ttll\prodmor[f,\dots,f])\tteq(f\ttll\proj[k])
\]
by Definition \ref{defn.2.19}(3). For $L \tteq  \mtt{Comp}[i; L_0, \allowbreak \dots, \allowbreak L_{n-1}]$, using 
\[
(\prodmor[f, \dots, f] \ttll  \pair[g_0, \dots, g_{n-1}]) \tteq  \pair[f \ttll  g_0, \dots, f \ttll  g_{n-1}],
\]
 the commutation of $f$ with $t_0[i], s_0[i]$, and the induction hypothesis on each $L_r$, we have
\begin{align*}
f \ttll  L_X(t_0) &\tteq  f \ttll  t_0[i] \ttll  \pair[(L_0)_X(t_0), \dots, (L_{n-1})_X(t_0)] \\
&\tteq  s_0[i] \ttll  \pair[f \ttll  (L_0)_X(t_0), \dots, f \ttll  (L_{n-1})_X(t_0)] \\
&\tteq  s_0[i] \ttll  \pair[(L_0)_Y(s_0) \ttll  \prodmor[f, \dots, f], \dots, (L_{n-1})_Y(s_0) \ttll  \prodmor[f, \dots, f]] \\
&\tteq  L_Y(s_0) \ttll  \prodmor[f, \dots, f]. \qedhere
\end{align*}
\end{proof}

\begin{thm}[Preservation of Equations under Subobjects, Quotients, and Products]\label{thm.6.3}
Let $\mathcal{C} \ttdefeq  (\Univ, \allowbreak \mtt{Sig}, \allowbreak \mtt{Ax})$ be an equational class of structures where $\mtt{Sig}(X)[i] \tteq  \Op(X, n_i)$ for all $i \ttin  I$ and each axiom $\mtt{Ax}[X][k] \tteq  \mtt{eq}[L^{(k)}_X, \allowbreak R^{(k)}_X]$ ($k \ttin  K$) is a functional equation between term builders $L^{(k)}, \allowbreak R^{(k)} \ttin  \mtt{Term}(\mtt{Sig}, \allowbreak m_k)$. Then $\mathcal{C}$ is closed under: (1) Subobjects ($S$); (2) Quotients by operational congruences ($H$); and (3) Dependent Products ($P$).
\end{thm}
\begin{proof}
Fix $k \ttin  K$ and write $L \ttdefeq  L^{(k)}$, $R \ttdefeq  R^{(k)}$, and $m \ttdefeq  m_k$.
(1) For $x \ttle  y \ttin  \mathcal{C}$ with $\inc[X, Y] \ttin  \Mono(X, Y)$, Lemma \ref{lem.6.2} gives 
\[
(\inc[X, \allowbreak Y] \ttll  L_X(t_0)) \tteq  (\inc[X, \allowbreak Y] \ttll  R_X(t_0))
,
\] and left-canceling $\inc[X, Y]$ yields $L_X(t_0) \tteq  R_X(t_0)$.
(2) For $\quot[E]: x \to \Quot(x, E)$ with $x \ttin  \mathcal{C}$ and an operational congruence $E \ttin  \Eq(X)$, Lemma \ref{lem.6.2} gives 
\[
(L_Q(t_Q) \ttll \prodmor[\quot[E],\dots,\quot[E]]) \tteq (R_Q(t_Q) \ttll \prodmor[\quot[E],\dots,\quot[E]]),
\]
 and right-canceling
\[
\prodmor[\quot[E],\dots,\quot[E]]
\ttin\Epi(\Prod(X,m),\Prod(Q,m))
\]
(Lemma \ref{lem.2.21}) yields $L_Q(t_Q)\tteq R_Q(t_Q)$.
(3) For $P \ttdefeq  \Prod(X[j], j \ttin  J)$, Lemma \ref{lem.6.2} gives $(\proj[j] \ttll  L_P(t_P)) \tteq  (\proj[j] \ttll  R_P(t_P))$ for all $j \ttin  J$, which by the universal property of pairing (Definition \ref{defn.2.19}(2)) implies $L_P(t_P) \tteq  R_P(t_P)$.
\end{proof}

\begin{defn}[Higher-order closure classes]\label{defn.6.4}
A \emph{higher-order closure class} consists of a class
$\mathcal{C}=(\Univ,\mtt{Sig},\mtt{Ax})$ of structures with the single
contravariant attribute slot $T_X$, an integer
$n\ttin\Pos$, a contravariant attribute $T_X\ttin\Pow(X,\mtt{succ}(n))$, and
closure operators
\[
F_X^{(k)}:D_k(\Pow(X,n))\to\Pow(X,n)\qquad(k\ttin K),
\]
where each $D_k$ is one of the pointwise arity constructors
$\Prod(-,m)$, $\Tuple(-)$, or $\Pow(-,1)$. An operator $F^{(k)}$ is
\emph{transport-natural} if
\[
\coimg[h,n]\ttll F_Y^{(k)}
 \tteq F_X^{(k)}\ttll D_k(\coimg[h,n])
\]
for every morphism $h:X\to Y$ for which both composites are defined.
\end{defn}

\begin{thm}[Preservation of Higher-Order Contravariant Closure Properties]\label{thm.6.4}
Let $\mathcal{C}$ be a higher-order closure class in the sense of Definition
\ref{defn.6.4}.
\begin{enumerate}
\item \emph{Subobjects:} If every $F^{(k)}$ is transport-natural and every
$D_k$ acts pointwise, then $\mathcal{C}$ is closed under subobjects when the
subspace system is formed by Moore generation.
\item \emph{Quotients:} If every $F^{(k)}$ is transport-natural along
arbitrary morphisms, then $\mathcal{C}$ is closed under quotients by kernel
congruences.
\item \emph{Coproducts:} Under the hypothesis of item (2), $\mathcal{C}$ is
closed under dependent coproducts whenever the initial lift is already
$K$-closed; in general its $K$-closure is closed.
\item \emph{Products:} Under the hypothesis of item (1), $\mathcal{C}$ is
closed under dependent products via Moore generation.
\end{enumerate}
\end{thm}
\begin{proof}
Fix $k\ttin K$ and write $F_X\ttdefeq F_X^{(k)}:D(\Pow(X,n))\to\Pow(X,n)$,
with $D$ the corresponding covariant arity constructor, so that
transport-naturality reads
$(\coimg[f,n]\ttll F_Y)\tteq(F_X\ttll D(\coimg[f,n]))$.

(1) The generated initial lift is
$T_X\ttdefeq\gen_K(\coimg[\iota,\mtt{succ}(n)](T_Y))$. By Proposition
\ref{prop.5.4b}, $\gen_K$ lands in the Moore family $\mathcal M_K$, so
$T_X$ satisfies $\mtt{closed}[F_X]$; the remaining subobject data are
inherited from the initial-restriction construction of Definition
\ref{defn.5.1a}. This proves closure under subobjects.

(2) Let $q\ttdefeq\quot[R]:X\to Q\ttdefeq\Quot(X,R)$ with
$x\ttin\mathcal C$. By Definition \ref{defn.5.6q}(c), $T_Q\ttdefeq
\preimg[\multi[\coimg[q,n]]](T_X)$. For $w\ttin D(T_Q)$, naturality along $q$
gives
\[
\coimg[q,n](F_Q(w))\tteq F_X(D(\coimg[q,n])(w))\ttin T_X,
\]
hence $F_Q(w)\ttin T_Q$. Thus $T_Q$ is $K$-closed, proving closure under
kernel quotients.

(3) The coproduct initial lift is the intersection
\[
t_{\Coprod}^-\ttdefeq\Inter(\preimg[\multi[\coimg[\inj[j],n]]](t[j]),j\ttin J).
\]
If it is already $K$-closed, the naturality argument applied to
the injections proves $\mtt{closed}[F_{\Coprod}]$; otherwise
$\gen_K(t_{\Coprod}^-)$ is $K$-closed by Proposition \ref{prop.5.4b}.

(4) For $P\ttdefeq\Prod(X[j],j\ttin J)$, Definition \ref{defn.5.5}(3) sets
\[
T_P\ttdefeq\gen_K(\Union(\coimg[\proj[j],\mtt{succ}(n)](T_{X[j]}),j\ttin J)).
\]
Proposition \ref{prop.5.4b} again gives $\mtt{closed}[F_P^{(k)}]$ for all
$k\ttin K$.
\end{proof}

\begin{cor}[Direct traces in higher-order closure classes]\label{cor.6.4.direct}
In a higher-order closure class, assume each $F^{(k)}$ is transport-natural
along inclusions $\iota:X\to Y$ and each $D_k$ preserves the surjectivity of
the canonical map $p:T_Y\to T_X$. Then the direct trace
$\coimg[\iota,\mtt{succ}(n)](T_Y)$ is already $K$-closed. The surjectivity
hypothesis holds without choice for $D_k=\Prod(-,m)$ and
$D_k=\Pow(-,1)$, and for $D_k=\Tuple(-)$ when $p$ admits an explicit section
(in particular at $n=1$ when $T_Y$ is $\cap$-closed and $X\ttin T_Y$, or under
Countable Choice).
\end{cor}
\begin{proof}
Put $T_X\ttdefeq\coimg[\iota,\mtt{succ}(n)](T_Y)$ and
$p\ttdefeq\corest(\coimg[\iota,n]\ttbar_{T_Y},T_X):T_Y\to T_X$.
For $u\ttin D(T_X)$, choose $v\ttin D(T_Y)$ with $u=D(p)(v)$; this is possible
by the stated surjectivity hypothesis. Since $T_Y$ is $K$-closed,
$F_Y(v)\ttin T_Y$, and transport-naturality along $\iota$ gives
\[
F_X(u)\tteq F_X(D(\coimg[\iota,n])(v))
\tteq\coimg[\iota,n](F_Y(v))
\ttin\NCod(\coimg[\iota,n]\ttbar_{T_Y})\tteq T_X.
\]
Thus $T_X$ satisfies $\mtt{closed}[F_X]$.
\end{proof}

\begin{cor}[First-Order Preimage Operations]\label{cor.6.4.n1}
For $n=1$, $\coimg[f,1]=\preimg[\multi[f]]$ commutes with the nullary
constants $\Empty_Y$ and $Y$ and with $\Union$, $\Inter$, $\Compl$,
$\Agg$, and $\Coagg$ along every morphism $f:X\to Y$.
\end{cor}
\begin{proof}
The nullary identities are $\preimg[\multi[f]](\Empty_Y)=\Empty_X$ and
$\preimg[\multi[f]](Y)=X$. The remaining commutations are the pointwise
preimage identities of Proposition \ref{prop.2.13c}.
\end{proof}

\section{Coimage-to-Image Comparison and Regularity Criteria}\label{section.7}

This section proves the coimage-to-image comparison and regularity criteria for structures. It constructs the image subobject, kernel congruence, and nuclear morphism; defines the category associated with a class of structures; and characterizes strict monomorphisms, strict epimorphisms, universal coequalizers, and internal regularity. The presentation gives an internal realization of the concrete-categorical $(\text{RegEpi}, \allowbreak \text{Bimorphism}, \allowbreak \text{RegMono})$-factorization \cite[Chapter 21]{adamek} and a formal bridge to the theory of Barr-regular categories \cite{barr, borceux}. Throughout this section, let $x \ttdefeq  ((X \ttcolons  t_0) \ttcolons  p_0)$ and $y \ttdefeq  ((Y \ttcolons  s_0) \ttcolons  q_0)$ be structures of the same schemes $(I, K)$ (where subobjects and quotients by kernel congruences are taken within $\mathcal{C}$ whenever $\mtt{Ax}$ is preserved, or in the ambient frame class otherwise), and let $f: x \to y$ be a morphism of structures.

\subsection{Image Subobject, Kernel Congruence, and Nuclear Morphism}\label{subsection.7.1}

\begin{defn}[Image Subobject, Kernel Congruence, and Nuclear Morphism]\label{defn.7.1}
Associated to any morphism of structures $f: x \to y$, we define:
\begin{enumerate}
    \item The \emph{image} of $f$, denoted $\img(f) \ttle  y$, is the subobject of $y$ whose base collection is the canonical natural codomain $\base(\img(f)) \ttdefeq  \NCod(f) \ttin  \Pow(Y)$ and whose attributes and properties are induced by initial restriction from $y$ along $\inc[\NCod(f), Y]$ (Definition \ref{defn.5.1}).
    \item The \emph{kernel} of $f$, denoted $\mtt{ker}[f] \ttin  \Eq(X)$, is the equivalence relation on $X \tteq  \base(x)$ given by 
\[
\mtt{ker}[f] \ttdefeq (\mtt{char}[\Prod(Y, 2)](\Diag(Y)) \ttll \prodmor[f, f])
\]
in $\Rel(X, 2)$
 (or $\mtt{eq\_test}[Y] \ttll  \prodmor[f, \allowbreak f]$), whose content is the fibered product of $f$ with itself:
    \begin{equation}\label{equation.7.1}
\begin{aligned}
    \cont(\mtt{ker}[f]) &\tteq \FibProd[f, f](X, X) \\
    &\tteq \preimg[\multi[\prodmor[f, f]]](\Diag(Y))
\end{aligned}
\end{equation}
in $\Pow(\Prod(X, 2))$,
    so that
\[
\mtt{ker}[f](a,b)\mathrel{\mtt{is}}_{\Bool}\mtt{True}
\quad\text{if and only if}\quad
f(a)\sim_Y f(b),
\]
and
\[
\cls[\mtt{ker}[f]](a) \tteq \fib[f](f(a))
\]
in $\Pow(X)$.
 Because $\mtt{ker}[f]$ is an operational congruence by Lemma \ref{lem.7.2}(2) below, $\cont(\mtt{ker}[f]) \ttin  \Pow(\Prod(X, \allowbreak 2))$ is closed under the componentwise operations of $\Prod(x, x)$; endowing $\cont(\mtt{ker}[f])$ with the subobject structure induced from $\Prod(x, x)$ yields the \emph{kernel pair structure} $\mtt{KerPair}(f) \ttle  \Prod(x, x)$ equipped with projections $\proj[0], \allowbreak \proj[1]: \mtt{KerPair}(f) \to x$. The quotient structure $\Quot(x, \mtt{ker}[f])$ (Definition \ref{defn.5.6q}) is called the \emph{coimage} of $f$.
    \item The \emph{nuclear morphism} (or \emph{bijective core}) of $f$ is the morphism
    \begin{equation}\label{equation.7.2}
\begin{aligned}
    &\core[f]: \Quot(x, \mtt{ker}[f]) \to \img(f), \\
    \core[f](\cls[\mtt{ker}[f]](a)) &\ttdefeq f(a), \\
    \text{for all } a &\ttin X.
\end{aligned}
\end{equation}
\end{enumerate}
\end{defn}

\begin{lem}[Stability of the Image and Congruence of the Kernel]\label{lem.7.2}
For every morphism of structures $f: x \to y$:
\begin{enumerate}
    \item The image carrier $\NCod(f) \ttin \Pow(Y)$ is closed under every total operation $s_0[i] \ttin \Op(Y, n)$ of $y$, and satisfies the kernel condition of Definition \ref{defn.5.1a}(5) whenever $y$ carries a discrete-ordered telescopic attribute $\mu_Y: T_Y \to V$ over a $K$-closed direct trace. Thus $\img(f) \ttle y$ is a well-defined subobject (forming a closed subobject whenever $\NCod(f)$ is also closed under partial operations and transitions), and $\coeff[f]: x \to \img(f)$ is a member of $\Epi(x, \img(f))$ with $f \tteq (\inc[\img(f), y] \ttll \coeff[f])$.
    \item For every operation $t_0[i] \ttin \Op(X, n)$ or $\POp(X, n)$ of
    $x$, and every external action $t_0[i]\ttin\LAct(A,X)$, the kernel
    $\mtt{ker}[f] \ttin \Eq(X)$ is an operational congruence for $t_0[i]$. Thus the raw final-lift quotient $\Quot(x, \mtt{ker}[f])$ is a well-defined structure in $\Frame(\mtt{Obj}, \mtt{Sig})$ (and in $\mathcal{C}$ whenever $\mtt{Ax}$ is preserved under kernel quotients), and $\quot[\mtt{ker}[f]]: x \to \Quot(x, \mtt{ker}[f])$ is a member of $\Epi_{\mtt{str}}(x, \Quot(x, \mtt{ker}[f]))$.
\end{enumerate}
\end{lem}
\begin{proof}
(1) If $y_k \tteq f(x_k) \ttin \NCod(f)$ for $k \ttin \Nat[:\!\ttlt \!n]$, then
\[
s_0[i](y_0, \dots, y_{n-1}) \tteq f(t_0[i](x_0, \dots, x_{n-1})) \ttin \NCod(f),
\]
so $\NCod(f)$ is closed under $s_0[i]$. Partial operations restrict via $s_0[i]\ttdbar_{\NCod(f)}$ (Definition \ref{defn.5.1a}(1)), and for any discrete-ordered telescopic attribute $\mu_Y: T_Y \to V$ (where compatibility of $f$ means $\mu_Y \tteq \mu_X \ttll D^-(f)$), functoriality $\coimg[f, n] \tteq (\coimg[\coeff[f], n] \ttll \coimg[\inc[\NCod(f), Y], n])$ yields
\[
\mtt{ker}\big[\coimg[\inc[\NCod(f), Y], n]\ttbar_{T_Y}\big] \ttle \mtt{ker}\big[\coimg[f, n]\ttbar_{T_Y}\big] \ttle \mtt{ker}[\mu_Y],
\]
establishing the kernel condition of Definition \ref{defn.5.1a}(5). Lemma \ref{lem.5.2} then gives $\coeff[f] \ttin \Mor(x, \img(f))$.
(2) Suppose $t_0[i] \ttin  \Op(X, n)$ (or $t_0[i] \ttin  \POp(X, n)$). For any $(a_0, \dots, a_{n-1})$ and $(b_0, \dots, b_{n-1})$ in $\Prod(X, n)$ (or both in $\EDom(t_0[i])$ when $t_0[i] \ttin  \POp(X, n)$) such that $(a_k, b_k) \ttin  \cont(\mtt{ker}[f])$ for all $k \ttin  \Nat[:\!\ttlt \!n]$, compatibility of $f$ with $t_0[i]$ and $s_0[i]$ implies that 
\[
(f(a_0), \dots, f(a_{n-1})) \tteq (f(b_0), \dots, f(b_{n-1}))
\]
in $\EDom(s_0[i])$
 and
\begin{align*}
    f(t_0[i](a_0, \dots, a_{n-1})) &\tteq  s_0[i](f(a_0), \dots, f(a_{n-1})) \\
      &\tteq s_0[i](f(b_0), \dots, f(b_{n-1})) \\
      &\tteq f(t_0[i](b_0, \dots, b_{n-1})).
\end{align*}
By \eqref{equation.2.5b} in Definition \ref{defn.2.22}(2), 
\[
\quot[\mtt{ker}[f]](t_0[i](a_0,\dots,a_{n-1})) \tteq \quot[\mtt{ker}[f]](t_0[i](b_0,\dots,b_{n-1})),
\]
 so $t_0[i]/\mtt{ker}[f]$ is uniquely well-defined on 
\[
\EDom(t_0[i]/\mtt{ker}[f]) \ttdefeq \NCod(\prodmor[\quot[\mtt{ker}[f]],\dots,\quot[\mtt{ker}[f]]]\ttbar _{\EDom(t_0[i])}),
\]
 and $\mtt{ker}[f]$ is an operational congruence for $t_0[i]$.
For an external action, if $(x,y)\in\cont(\mtt{ker}[f])$ and $a\in A$, then
$f(x)\sim_Y f(y)$ and compatibility of $f$ gives
\[
f(t_0[i](a,x))\sim_Y s_0[i](a,f(x))
\sim_Y s_0[i](a,f(y))
\sim_Y f(t_0[i](a,y)),
\]
so $\mtt{ker}[f]$ is an operational congruence for the action.
\end{proof}

\subsection{The Category Associated to a Class of Structures}\label{subsection.7.2}

Throughout this section the word ``category'' refers to the following small structure assembled from $\mathcal{C}$ inside $\Univ$; no external category theory is presupposed.

\begin{defn}[Category of Structures $\Str(\mathcal{C})$]\label{defn.cat.str}
Let $\mathcal{C} \ttdefeq (\mtt{Obj}, \mtt{Sig}, \mtt{Ax})$ be a class of structures of schemes $(I, K)$ whose instance collection $\mtt{Inst}(\mathcal{C}) \ttle \Frame(\mtt{Obj}, \mtt{Sig})$ of Definition \ref{defn.3.10}(2) lies in $\Univ$, and which is closed under the constructions of Definitions \ref{defn.5.1}, \ref{defn.5.5}, \ref{defn.5.6}, and \ref{defn.5.6q}. The \emph{category of structures} $\Str(\mathcal{C})$ has
\begin{itemize}
    \item \emph{objects} the instances $x \ttin \mtt{Inst}(\mathcal{C})$;
    \item \emph{arrows} $x \to y$ the members of the bilaterally confined collection $\Mor(x, y)$ of Definition \ref{defn.4.6}(1), which lies in $\Univ$ because $\base(x), \base(y) \ttin \Univ$ and attribution preserves confinement (Section \ref{subsection.guardrails}(5));
    \item \emph{composition} the morphism composition of Definition \ref{defn.2.8}(3), restricted to structure-attributed morphisms, and \emph{identities} $\id[x]$ of Proposition \ref{prop.4.7}(1).
\end{itemize}
Proposition \ref{prop.4.7}(1)--(2) states exactly that these data satisfy the category laws, and the assignment $x \mapsto \base(x)$, $f \mapsto f_{\base}$ defines the \emph{base projection} $\base(-) \ttin \Func(\Str(\mathcal{C}), \Set_{\Univ})$ into the category of collections of $\Univ$. We say that $\mathcal{C}$ is \emph{small over} $\Univ$ when both $\mtt{Inst}(\mathcal{C})$ and all hom-collections $\Mor(x, y)$ lie in $\Univ$; this holds for every example of Section \ref{section.examples} once the ambient carrier collection is fixed in $\Univ$.
\end{defn}

\begin{lem}[Faithfulness of the Base Projection]\label{lem.cat.str}
For every small-over-$\Univ$ class $\mathcal{C}$ whose generated
contravariant lifts satisfy the naturality hypothesis of Lemma
\ref{lem.5.2}, the base projection $\base(-)$ is faithful: $f=g$ in
$\Mor(x,y)$ as soon as $f_{\base}=g_{\base}$ in
$\Mor(\base(x),\base(y))$. Consequently every concrete monomorphism of
Definition \ref{defn.7.3}(1) is left-cancellable in $\Str(\mathcal{C})$ and
every concrete epimorphism is right-cancellable.
\end{lem}
\begin{proof}
(1) By Definition \ref{defn.4.6}(1), $f$ is the attribution of $f_{\base}$ to $(x, y)$, so $f_{\base} \tteq g_{\base}$ implies $f \tteq g$; cancellation lifts from $\Univ$.
\end{proof}

\begin{lem}[Selected Limits in $\Str(\mathcal{C})$]\label{lem.cat.limits}
Let $\mathcal{C}$ be as in Lemma \ref{lem.cat.str}.
\begin{enumerate}
\item If the empty dependent product, with carrier $\Unit[\mtt{null}]$ and
its induced attribute and property families, lies in $\mathcal{C}$, then
it is terminal. If a construction of Definition \ref{defn.5.5} lies in
$\mathcal{C}$ and has the stated universal property, then it is a categorical
product with its projections. No terminal or product object is inferred merely
from an empty carrier.
\item For $f,g\ttin\Mor(x,y)$, the subcollection
$\Supp[\mtt{eq\_test}[\base(y)]\ttll\pair[f,g]]$ carrying the initial lift of
Definition \ref{defn.5.1a} is an equalizer of $f$ and $g$ whenever it lies in
$\mathcal{C}$. Dually, $\FibProd[f,g](\base(x),\base(y))$ with the initial
lift of $\Prod(x,y)$ is a pullback whenever it lies in $\mathcal{C}$.
\item For every $f\ttin\Mor(x,y)$, $\mtt{KerPair}(f)$ of Definition
\ref{defn.7.1}(2) is the pullback of $f$ along itself whenever
$\mtt{KerPair}(f)\ttin\mathcal{C}$.
\end{enumerate}
\end{lem}
\begin{proof}
The empty product has carrier $\Unit[\mtt{null}]$, into which every $w \ttin \mathcal{C}$ has the unique base morphism $\pair[\mtt{null}]$; binary products hold by Proposition \ref{prop.5.5a}.
Membership in $\Supp[\mtt{eq\_test}[\base(y)] \ttll \pair[f, g]]$ characterizes $f(u) \tteq g(u)$ (closed under all total operations of $x$ by operational commutation of $f$ and $g$), so Lemma \ref{lem.5.2} yields the equalizer universal property; pullbacks follow by combining Proposition \ref{prop.5.5a} with the equalizer of $f \ttll \proj[0]$ and $g \ttll \proj[1]$. Item (3) is item (2) with $f \tteq g$.
\end{proof}

\begin{prop}[Initial-Structure Construction for the Stated Ordered-Hom Classes]\label{thm.top.construct}
Let $\mathcal{C} \ttdefeq (\mtt{Obj}, \mtt{Sig}, \mtt{Ax})$ be a small-over-$\Univ$ class of structures whose signature slots consist of relations $\Rel(-, n_i)$, multivalued transitions $\Multi(D_i(-), -)$, covariant power systems $\Pow(F_i(-), \mtt{succ}(n_i))$, and contravariant power systems $\Pow(F_i(-), \mtt{succ}(n_i))$, axiomatized by contravariant order-$n_i$ closure properties $(\mtt{closed}[F^{(k)}], k \ttin K)$ that commute with $\coimg[F_i(h), n_i]$ along all morphisms $h$. Assume the displayed initial-lift constructions exist in $\mathcal{C}$ and that the axioms $\mtt{Ax}$ hold for the resulting lifts. Then the base projection has the following initial-structure property: for every collection $X \ttin \mtt{Obj}$ and every $J$-indexed structured source $(f_j: X \to \base(y_j))_{j \ttin J}$ with $y_j \ttin \mathcal{C}$ ($J \ttin \Univ$), there is an initial structure $x \ttin \mathcal{C}$ on $\base(x) \tteq X$ such that, for every $w \ttin \mathcal{C}$ and $h: \base(w) \to X$,
\[
h \ttin \Mor(w, x) \quad\text{if and only if}\quad (f_j \ttll h) \ttin \Mor(w, y_j) \text{ for all } j \ttin J.
\]
\end{prop}
\begin{proof}
Define the initial attribute family $t_0$ on $X$ slotwise along the source $(f_j)_{j \ttin J}$ by setting:
\begin{align*}
\cont(t_0[i]) &\ttdefeq \Inter\big(\preimg[\multi[D_i^+(f_j)]](\cont(s_j[i])),\, j \ttin J\big) && (\text{for } \Rel), \\
t_0[i](u) &\ttdefeq \Inter\big(\preimg[\multi[f_j]](s_j[i](D_i^+(f_j)(u))),\, j \ttin J\big) && (\text{for } \Multi), \\
t_0[i] &\ttdefeq \Inter\big(\preimg[\multi[\img[F_i(f_j), n_i]]](s_j[i]),\, j \ttin J\big) && (\text{for covariant } \Pow), \\
t_0[i] &\ttdefeq \gen_K\Big(\Union\big(\coimg[F_i(f_j), \mtt{succ}(n_i)](s_j[i]),\, j \ttin J\big)\Big) && (\text{for contravariant } \Pow).
\end{align*}
By Proposition \ref{prop.5.4b}, every contravariant slot $t_0[i]$ satisfies $\mtt{closed}[F_X^{(k)}]$ for all $k \ttin K$, so $x \ttdefeq ((X \ttcolons t_0) \ttcolons \mtt{Ax}[X]) \ttin \mathcal{C}$, and each $f_j$ is a member of $\Mor(x, y_j)$ by construction. Conversely, suppose $h: \base(w) \to X$ satisfies $(f_j \ttll h) \ttin \Mor(w, y_j)$ for all $j \ttin J$. Compatibility on $\Rel$, $\Multi$, and covariant $\Pow$ follows directly from the first-order Galois equivalences of Proposition \ref{prop.2.13c} applied to $\img[f_j, 1]$ and $\img[F_i(f_j), n_i]$. For contravariant $\Pow$, set $S_h \ttdefeq \preimg[\multi[\coimg[F_i(h), n_i]]](t_W[i])$; since $w \ttin \mathcal{C}$ is $K$-closed and each $F^{(k)}$ commutes with $\coimg[F_i(h), n_i]$, $S_h$ is $K$-closed on $F_i(X)$ (by the calculation of Lemma \ref{lem.5.2}(7)), and contains $\coimg[F_i(f_j), \mtt{succ}(n_i)](s_j[i])$ for every $j \ttin J$. By Moore minimality of $\gen_K$, $t_0[i] \ttle S_h$, i.e., $\coimg[F_i(h), \mtt{succ}(n_i)](t_0[i]) \ttle t_W[i]$. Thus $h \ttin \Mor(w, x)$. Uniqueness of $x$ up to equality of attributes follows by testing $\id[X]$ in both directions.
\end{proof}

\subsection{Strict Mono/Epi, Universal Coequalizers, and Internal Regularity of Structures}

Recall from Proposition \ref{prop.2.13b} that for pure collections ($0$-structures), $\Bi(X, Y) \tteq  \Iso(X, Y)$ and $\Reg(X, Y) \tteq  \Mor(X, Y)$. For general structures $x, y$, however, a morphism can be a bijection on the underlying bases without being strict. To capture this phenomenon intrinsically, we lift the hierarchy of Definition \ref{defn.2.10} to structures:

\begin{defn}[Mono, Epi, Bimorphisms, Strict Mono/Epi, and Regular Morphisms of Structures]\label{defn.7.3}
Let $x$ and $y$ be structures of the same schemes $(I, K)$, and let $f \ttin \Mor(x, y)$.
\begin{enumerate}
    \item We say that $f$ is a \emph{(concrete) monomorphism of structures} if $f_{\base} \ttin \Mono(\base(x), \base(y))$ (equivalently, $f_{\base} \ttin \Inj(\base(x), \base(y))$ by Proposition \ref{prop.2.13b}), and a \emph{(concrete) epimorphism of structures} if $f_{\base} \ttin \Surj(\base(x), \base(y))$. Let $\Mono(x, y) \ttle \Mor(x, y)$ and $\Epi(x, y) \ttle \Mor(x, y)$ denote the collections whose members are concrete monomorphisms and concrete epimorphisms of structures between $x$ and $y$, respectively. By faithfulness of $\base(-)$ (Lemma \ref{lem.cat.str}), every $f \ttin \Mono(x, y)$ is categorically left-cancellable in $\Str(\mathcal{C})$ and every $f \ttin \Epi(x, y)$ is categorically right-cancellable. The converses are \emph{not} used anywhere in this paper and are not asserted here: they hold for monomorphisms when $\mathcal{C}$ admits free objects on one generator, and for epimorphisms under additional hypotheses on $\mathcal{C}$ (existence of codomain classifiers, or choice principles); these converse issues are outside the scope of the present paper.
    \item We say that $f$ is a \emph{bimorphism of structures} if it is both a monomorphism and an epimorphism of structures (that is, $f_{\base} \ttin \Iso(\base(x), \base(y))$ is a bijection on the underlying bases). Let
    \[
    \Bi(x, y) \ttdefeq \Inter(\Mono(x, y), \Epi(x, y))
    \]
    denote the collection whose members are bimorphisms between $x$ and $y$.
    \item We say that $f$ is a \emph{strict concrete monomorphism} (or \emph{initial embedding}) if $f \ttin \Mono(x, y)$ and $\coeff[f] \ttin \Iso(x, \img(f))$ (that is, $f$ is an initial-strict morphism onto the subobject $\img(f) \ttle y$ of Definition \ref{defn.5.1}, which for $\POp$ is concrete initial-lift strictness with respect to $s_0[i]\ttdbar_{\NCod(f)}$ and coincides with pullback-strictness whenever $\NCod(f)$ is closed under $s_0[i]$). Let $\Mono_{\mtt{str}}(x, y) \ttle \Mono(x, y)$ denote the collection whose members are strict monomorphisms between $x$ and $y$.
    \item We say that $f$ is a \emph{strict concrete epimorphism} (or \emph{final quotient morphism}) if $f \ttin \Epi(x, y)$ and $f$ is a final-strict morphism onto $y$. Let $\Epi_{\mtt{str}}(x, y) \ttle \Epi(x, y)$ denote the collection whose members are strict epimorphisms between $x$ and $y$.
    \item We say that $f$ is a \emph{regular morphism of structures} if
    there exist a structure $z$ of the same schemes with $z\ttin\mathcal C$,
    a strict epimorphism $e \ttin \Epi_{\mtt{str}}(x, z)$ in $\mathcal C$,
    and a strict monomorphism $m \ttin \Mono_{\mtt{str}}(z, y)$ in
    $\mathcal C$ such that $f \tteq (m \ttll e)$. Let $\Reg(x, y) \ttle
    \Mor(x, y)$ denote the collection whose members are regular morphisms
    between $x$ and $y$.
\end{enumerate}
\end{defn}

\begin{rem}[Concrete versus Categorical Cancellation]\label{rem.concrete.categorical}
The adjectives \emph{mono} and \emph{epi} in $\Mono_{\mtt{str}}$ and $\Epi_{\mtt{str}}$ refer to injective and surjective base maps. Proposition \ref{prop.7.4}(1) shows that a strict concrete epimorphism is a regular epimorphism when the relevant kernel pair and its universal quotient exist. By contrast, a strict concrete monomorphism need not be a regular or extremal monomorphism in the categorical sense. For example, $\mathbb Z\hookrightarrow\mathbb Q$ is an initial embedding of unital rings and a categorical monomorphism and epimorphism, but it is not an isomorphism, hence not an extremal monomorphism. Proposition \ref{prop.7.4b}(1) therefore uses only extremality relative to surjective base epimorphisms.
\end{rem}

\begin{prop}[Strict Epimorphisms as Universal Coequalizers]\label{prop.7.4}
Let $x,y,q$ be structures in a class $\mathcal{C}$ (or in the ambient
signature class $\Frame(\mtt{Obj},\mtt{Sig})$). Every
$p\ttin\Epi_{\mtt{str}}(x,q)$ satisfies
$q=_{\mtt{iso}}\Quot(x,\mtt{ker}[p])$ and is the universal coequalizer of
its kernel pair $\proj[0],\proj[1]:\mtt{KerPair}(p)\to x$: for every
$w\ttin\mathcal{C}$ and $g\ttin\Mor(x,w)$ with
$\mtt{ker}[p]\le\mtt{ker}[g]$, there is a unique
$g_{\mtt{quot}}\ttin\Mor(q,w)$ making the diagram commute:
\[
\xymatrix@C=4.2pc@R=2.4pc{
\mtt{KerPair}(p) \ar@<0.6ex>[r]^-{\proj[0]} \ar@<-0.6ex>[r]_-{\proj[1]} & x \ar@{->>}[r]^-{p \ttin \Epi_{\mtt{str}}} \ar[dr]_-{g} & q \ar@{-->}[d]^-{\text{unique } g_{\mtt{quot}}} \\
& & w
}
\]
Conversely, if $\mathcal{C}$ is closed under raw kernel quotients and
$\mtt{KerPair}(p)\ttin\mathcal{C}$, any categorical coequalizer $p$ of
$\mtt{KerPair}(p)$ in $\Str(\mathcal{C})$ is a member of
$\Epi_{\mtt{str}}(x,q)$.
\end{prop}
\begin{proof}
(1) Suppose $p \ttin \Epi_{\mtt{str}}(x, q)$, and let $g \ttin \Mor(x, w)$ satisfy $\mtt{ker}[p] \ttle \mtt{ker}[g]$. Since $p: X \to Q$ is surjective and $g$ is constant on the fibers of $p$, there is a unique base function $g_{\mtt{quot}}: Q \to \base(w)$ satisfying $(g_{\mtt{quot}} \ttll p) \tteq g$, given by $g_{\mtt{quot}} \ttdefeq \unfib(\img[\multi[p]] \ttll \fib[g])$ via Proposition \ref{prop.2.13}. Because $p \ttin \Epi_{\mtt{str}}(x, q)$ is final-strict onto $q$ (Definition \ref{defn.4.4.strict} and Proposition \ref{prop.4.5a.final}) and $g \tteq (g_{\mtt{quot}} \ttll p)$ satisfies the lax square inequality of Proposition \ref{thm.4.5}, we verify that $g_{\mtt{quot}}$ satisfies \eqref{equation.4.4} across all six regimes of Definitions \ref{defn.4.3}--\ref{defn.4.3.telescopic}:
\begin{itemize}
    \item for $\Op(X, n)$ and $\POp(X, n)$, $\EDom(t_Q[i]) \tteq  \NCod(D_i^+(p)\ttbar _{\EDom(t_0[i])})$, so any $\bar{u} \tteq  D_i^+(p)(u) \ttin  \EDom(t_Q[i])$ ($u \ttin  \EDom(t_0[i])$) satisfies
\[
D_i^+(g_{\mtt{quot}})(\bar{u}) \tteq D_i^+(g)(u)
\]
in $\EDom(t_W[i])$
 and 
\begin{align*}
    g_{\mtt{quot}}(t_Q[i](\bar{u})) &\tteq g(t_0[i](u)) \\
      &\tteq t_W[i](D_i^+(g_{\mtt{quot}})(\bar{u}));
\end{align*}

    \item for $\LAct(A,X)$, the finality equality
    $t_Q[i](a,\quot[R](x))=\quot[R](t_0[i](a,x))$ and
    $g_{\mtt{quot}}\ttll\quot[R]=g$ give
\[
\begin{aligned}
g_{\mtt{quot}}(t_Q[i](a,\quot[R](x)))
&=g_{\mtt{quot}}(\quot[R](t_0[i](a,x)))\\
&=g(t_0[i](a,x))
=t_W[i](a,g(x))\\
&=t_W[i](a,g_{\mtt{quot}}(\quot[R](x))).
\end{aligned}
\]

    \item for $\Rel(X, n)$, the finality equality $\cont(t_Q[i]) \tteq \allowbreak \img[D_i^+(p), \allowbreak 1](\cont(t_0[i]))$ yields
\begin{align*}
    \img[D_i^+(g_{\mtt{quot}}),1](\cont(t_Q[i])) &\tteq \img[D_i^+(g), 1](\cont(t_0[i])) \\
      &\ttle \cont(t_W[i]);
\end{align*}

    \item for $\Multi(D(X), X)$, for all $v \ttin  D(Q)$, 
\begin{align*}
    \img[g_{\mtt{quot}}, 1](t_Q[i](v)) &\tteq \Union(\img[g, 1](t_0[i](u)),\ u \ttin  \fib[D_i^+(p)](v)) \\
      &\ttle t_W[i](D_i^+(g_{\mtt{quot}})(v));
\end{align*}

    \item for covariant $\Pow(F(X), \mtt{succ}(n))$, $t_Q[i] \tteq  \img[F(p), \allowbreak \mtt{succ}(n)](t_0[i])$, so by functoriality 
\begin{align*}
    \img[F(g_{\mtt{quot}}), \mtt{succ}(n)](t_Q[i]) &\tteq \img[F(g), \mtt{succ}(n)](t_0[i]) \\
      &\ttle t_W[i];
\end{align*}

    \item for a fixed-codomain attribute $d_X:X\to S$ with final lift
    $d_Q$, class-invariance gives $d_Q(\quot[R](x))=d_X(x)$.
    Compatibility of $g$ gives $d_X(x)\ttle_S d_W(g(x))$, hence
\[
d_Q(\quot[R](x))=d_X(x)\ttle_S d_W(g(x))
=d_W(g_{\mtt{quot}}(\quot[R](x))).
\]

    \item for contravariant $\Pow(F(X), \mtt{succ}(n))$ and telescopic $\Mor(T_X, V)$, the finality equality
\[
t_Q[i]\tteq\preimg[\multi[\coimg[F(p),n]]](t_0[i])
\]
implies that for every $V \ttin  t_W[i]$, we have 
\[
\coimg[F(p), n](\coimg[F(g_{\mtt{quot}}),n](V)) \tteq \coimg[F(g), n](V)
\]
in $t_0[i]$
 and therefore $\coimg[\allowbreak F(g_{\mtt{quot}}),\allowbreak n](V) \ttin  t_Q[i]$, while for $\mu_Q \tteq  (\mu_X \ttll  D_i^-(p))$ we have 
\begin{align*}
    \mu_W &\ttle _V (\mu_X \ttll  D_i^-(g)) \\
      &\tteq (\mu_Q \ttll  D_i^-(g_{\mtt{quot}})).
\end{align*}

\end{itemize}
Thus $g_{\mtt{quot}} \ttin \Mor(q, w)$. Applying this to $w \ttdefeq \Quot(x, \mtt{ker}[p])$ in $\Frame(\mtt{Obj}, \mtt{Sig})$ and vice versa yields $q =_{\mtt{iso}} \Quot(x, \mtt{ker}[p])$. Conversely, when $\Quot(x, \mtt{ker}[p]) \ttin \mathcal{C}$ and $p$ is the categorical coequalizer of $\mtt{KerPair}(p)$ in $\Str(\mathcal{C})$, comparing $p$ with $\quot[\mtt{ker}[p]] \ttin \Epi_{\mtt{str}}(x, \Quot(x, \mtt{ker}[p]))$ yields $q =_{\mtt{iso}} \Quot(x, \mtt{ker}[p])$, so $p \ttin \Epi_{\mtt{str}}(x, q)$.
\end{proof}

\begin{prop}[Surjective-Extremal Monomorphisms]\label{prop.7.4b}
Let $s,y$ be structures in $\mathcal{C}$, and assume images $\img(i)\le y$
lie in $\mathcal{C}$.
\begin{enumerate}
\item A concrete monomorphism $i\ttin\Mono(s,y)$ is a member of
$\Mono_{\mtt{str}}(s,y)$ if and only if it is surjective-extremal: whenever
$i=m\ttll b$ with $b\ttin\Epi(s,z)$ surjective on bases and $m\ttin\Mor(z,y)$ in
$\mathcal{C}$, one has $b\ttin\Iso(s,z)$.
\item For all structures $x,y$,
\[
\Iso(x,y)=\Inter(\Mono_{\mtt{str}}(x,y),\Epi_{\mtt{str}}(x,y))\le\Bi(x,y).
\]
\end{enumerate}
\end{prop}
\begin{proof}
Suppose $i \ttin \Mono_{\mtt{str}}(s, y)$ and $i \tteq (m \ttll b)$ for $b \ttin \Epi(s, z)$ and $m \ttin \Mor(z, y)$. Since $i_{\base}$ is injective and $b_{\base}$ is surjective, $b \ttin \Bi(s, z)$, $m \ttin \Mono(z, y)$, and $\NCod(m) \tteq \NCod(i) \tteq \base(\img(i))$. By Lemma \ref{lem.5.2} and Lemma \ref{lem.7.2}(1), $\coeff[m] \ttdefeq \corest(m, \base(\img(i))) \ttin \Mor(z, \img(i))$ satisfies $(\coeff[m] \ttll b) \tteq \coeff[i]$. Because $\coeff[i] \ttin \Iso(s, \img(i))$, $g \ttdefeq (\mtt{inv}(\coeff[i]) \ttll \coeff[m]) \ttin \Mor(z, s)$ satisfies $(g \ttll b) \tteq \id[s]$ and $(b \ttll g) \tteq \id[z]$, proving $b \ttin \Iso(s, z)$. Conversely, $i \tteq (\inc[\img(i), y] \ttll \coeff[i])$ with $\coeff[i] \ttin \Bi(s, \img(i)) \ttle \Epi(s, \img(i))$; if $i$ is surjective-extremal, $\coeff[i] \ttin \Iso(s, \img(i))$, so $i \ttin \Mono_{\mtt{str}}(s, y)$. Item (2) follows from Proposition \ref{prop.4.7b}(1) and Corollary \ref{cor.4.5a.iso}.
\end{proof}

\begin{thm}[Canonical Three-Factorization Theorem]\label{thm.7.5}
Let $\mathcal{C} \ttdefeq (\mtt{Obj}, \mtt{Sig}, \mtt{Ax})$ be a class of structures. For a morphism $f:x\to y$ in $\mathcal{C}$, assume that the kernel quotient $\Quot(x,\mtt{ker}[f])$ and the image subobject $\img(f)$ exist in the ambient signature class; if a factorization internal to $\mathcal{C}$ is desired, assume in addition that both intermediate structures lie in $\mathcal{C}$. Then:
\begin{enumerate}
    \item $\quot[\mtt{ker}[f]]: x \to \Quot(x, \mtt{ker}[f])$ is a strict concrete epimorphism ($\quot[\mtt{ker}[f]] \ttin \Epi_{\mtt{str}}(x, \Quot(x, \mtt{ker}[f]))$);
    \item $\inc[\img(f), y]: \img(f) \to y$ is a strict concrete monomorphism ($\inc[\img(f), y] \ttin \Mono_{\mtt{str}}(\img(f), y)$);
    \item $\core[f]: \Quot(x, \mtt{ker}[f]) \to \img(f)$ is a member of $\Bi(\Quot(x, \mtt{ker}[f]), \img(f))$, yielding the unique \emph{Canonical Ternary Factorization}:
    \begin{equation}\label{equation.7.4}
    f \tteq (\inc[\img(f), y] \ttll \core[f] \ttll \quot[\mtt{ker}[f]]).
    \end{equation}
\end{enumerate}
\end{thm}
\begin{proof}
Item (1) follows from Definition \ref{defn.5.6q} and
Definition \ref{defn.7.3}(4). Item (2) follows from
Definition \ref{defn.7.3}(3), Lemma \ref{lem.7.2}(1), and the fact that the
co-effectivation of the image inclusion is the identity on $\img(f)$. For
item (3), since $\coeff[f] \ttin \Mor(x, \img(f))$ satisfies $\mtt{ker}[\coeff[f]] \tteq \mtt{ker}[f] \tteq \mtt{ker}[\quot[\mtt{ker}[f]]]$, Proposition \ref{prop.7.4}(1) applied in $\Frame(\mtt{Obj}, \mtt{Sig})$ (and hence in $\mathcal{C}$ whenever $\Quot(x, \mtt{ker}[f]), \img(f) \ttin \mathcal{C}$) guarantees $\core[f] \ttin \Mor(\Quot(x, \mtt{ker}[f]), \img(f))$. Since $\core[f]$ is a base bijection, $\core[f] \ttin \Bi(\Quot(x, \mtt{ker}[f]), \img(f))$.
\end{proof}

\begin{thm}[Regularity Criterion]\label{thm.7.6}
Let $\mathcal{C}=(\mtt{Obj},\mtt{Sig},\mtt{Ax})$ be a class whose axioms are
preserved under images and strict isomorphisms, and let $f:x\to y$ be a
morphism in $\mathcal{C}$. Form $\Quot(x,\mtt{ker}[f])$ in
$\Frame(\mtt{Obj},\mtt{Sig})$. The following conditions are equivalent:
\begin{enumerate}
\item[(i)] $\core[f]:\Quot(x,\mtt{ker}[f])\to\img(f)$ is an isomorphism of
structures;
\item[(ii)] $\core[f]$ is a strict morphism;
\item[(iii)] $\coeff[f]:x\to\img(f)$ is a strict concrete epimorphism;
\item[(iv)] $f$ is a regular morphism in $\mathcal{C}$.
\end{enumerate}
Under (i), isomorphism-invariance of $\mtt{Ax}$ upgrades
$\Quot(x,\mtt{ker}[f])$ to an object of $\mathcal{C}$.
\end{thm}
\begin{proof}
By Theorem \ref{thm.7.5}(3),
$\core[f]\ttin\Bi(\Quot(x,\mtt{ker}[f]),\img(f))$, so Proposition
\ref{prop.4.7b}(1) gives (i) if and only if (ii). Since $\img(f)\ttin\mathcal{C}$,
$\Quot(x,\mtt{ker}[f])=_{\mtt{iso}}\img(f)$ implies
$\Quot(x,\mtt{ker}[f])\ttin\mathcal{C}$.

Final-strictness is the assertion that the target attribute is the direct
image of the source attribute under the relevant transport. Since
$\coeff[f]=\core[f]\ttll\quot[\mtt{ker}[f]]$, the transports are functorial,
and $\quot[\mtt{ker}[f]]$ is final-strict, the exact target equality for
$\coeff[f]$ is equivalent to the exact target equality for $\core[f]$.
Thus (ii) if and only if (iii). If (iii) holds, $f=\inc[\img(f),y]\ttll\coeff[f]$ exhibits
$f\ttin\Reg(x,y)$ inside $\mathcal{C}$. Conversely, if $f=m\ttll e$ with
$e\ttin\Epi_{\mtt{str}}(x,z)$ and $m\ttin\Mono_{\mtt{str}}(z,y)$ in
$\mathcal{C}$, then $\coeff[m]\ttin\Iso(z,\img(f))$, so
$\coeff[f]=\coeff[m]\ttll e\ttin\Epi_{\mtt{str}}(x,\img(f))$. Thus
(iii) if and only if (iv).

The factorization is depicted by
\[
\xymatrix@C=3.6pc@R=2.6pc{
\mtt{KerPair}(f) \ar@<0.5ex>[r]^-{\proj[0]} \ar@<-0.5ex>[r]_-{\proj[1]} & x \ar@{->>}[d]_-{\quot[\mtt{ker}[f]]} \ar[dr]^-{\coeff[f]} \ar[rr]^-{f} & & y \\
& \Quot(x, \mtt{ker}[f]) \ar[r]_-{\core[f] \ttin \Bi} & \img(f) \ar@{^{(}->}[ur]_-{\inc[\img(f), y]} &
}
\]
\end{proof}

\begin{prop}[Internally Regular Classes]\label{prop.7.6.regular}
Assume $\mathcal{C}$ is closed under quotients by kernel congruences and
that its axioms are preserved under images and strict isomorphisms. Then
$\mathcal{C}$ is internally regular, meaning $\Reg(x,y)=\Mor(x,y)$ and
$\Quot(x,\mtt{ker}[f])=_{\mtt{iso}}\img(f)$ for all $f\ttin\Mor(x,y)$, if and only if
$\Bi(x,y)=\Iso(x,y)$ for all $x,y\ttin\mathcal{C}$.
\end{prop}
\begin{proof}
Under closure under kernel quotients, $\core[f]$ lies in $\mathcal{C}$ for
every $f$.

Suppose first that $\Reg=\Mor$ and let $g\ttin\Bi(x,y)$. Then $g_{\base}$ is
bijective, so $\mtt{ker}[g]$ is the diagonal and
$\quot[\mtt{ker}[g]]:x\to\Quot(x,\mtt{ker}[g])$ is an isomorphism; also
$\img(g)=y$. Since $g$ is regular, Theorem \ref{thm.7.6}, condition (iv) implies condition (iii), makes $\coeff[g]$ a strict concrete epimorphism.
By Theorem \ref{thm.7.5}(3), $\core[g]$ is a bimorphism, and Theorem
\ref{thm.7.6}, condition (iii) implies condition (i), makes it an isomorphism. The inclusion
$\inc[\img(g),y]=\inc[y,y]$ is the identity. Hence
$g=\inc[\img(g),y]\ttll\core[g]\ttll\quot[\mtt{ker}[g]]$ is a composite of
isomorphisms, so $g\ttin\Iso(x,y)$.

Conversely, $\Bi=\Iso$ forces $\core[f]\ttin\Iso$ for every $f$ by Theorem
\ref{thm.7.5}(3). Then
$f=\inc[\img(f),y]\ttll\core[f]\ttll\quot[\mtt{ker}[f]]$ is a strict
factorization, so $f\ttin\Reg(x,y)$.
\end{proof}

\begin{cor}[Unconditional Regularity of Total Algebraic Varieties]\label{cor.7.6.total}
If every attribute slot has discrete codomain order $\Diag(C_i)$ and
$\mathcal{C}$ is an equational class of total algebras, closed under kernel
quotients by Theorem \ref{thm.6.3}(2), then
$\Bi(x,y)=\Iso(x,y)$, $\Reg(x,y)=\Mor(x,y)$, and
\[
\Quot(x,\mtt{ker}[f])=_{\mtt{iso}}\img(f)
\qquad\text{for every }f\ttin\Mor(x,y).
\]
\end{cor}
\begin{proof}
Corollary \ref{cor.4.5b} and Proposition \ref{prop.4.7b}(2) give
$\Bi=\Iso$; Proposition \ref{prop.7.6.regular} then gives the remaining
assertions.
\end{proof}

\begin{lem}[Epimorphisms are Strict in Internally Regular Classes]\label{lem.epi.str}
Let $\mathcal{C}$ be small over $\Univ$ (Definition \ref{defn.cat.str}) and closed under images and quotients by kernel congruences, and assume $\Bi(u, v) \tteq \Iso(u, v)$ for all $u, v \ttin \mathcal{C}$. Then every $e \ttin \Epi(w, v)$ is a member of $\Epi_{\mtt{str}}(w, v)$.
\end{lem}
\begin{proof}
Write 
\[
q \ttdefeq \quot[\mtt{ker}[e]] \ttin \Epi_{\mtt{str}}(w, \Quot(w, \mtt{ker}[e]))
.
\] Surjectivity of $e$ gives $\img(e) \tteq v$, so 
\[
\core[e] \ttin \Bi(\Quot(w, \mtt{ker}[e]), v) \tteq \Iso(\Quot(w, \mtt{ker}[e]), v)
.
\] Hence $e \tteq (\core[e] \ttll q)$ is a member of $\Epi_{\mtt{str}}(w, v)$ by Proposition \ref{prop.4.7}(2).
\end{proof}

\begin{cor}[Regularity under Explicit Closure Hypotheses]\label{cor.7.7}
Let $\mathcal{C}$ be small over $\Univ$, possess the terminal object of Lemma \ref{lem.cat.limits}(1), and be closed inside $\mathcal{C}$ under subobjects, binary products, equalizers, pullbacks, images, and quotients by kernel congruences, so that $\Str(\mathcal{C})$ has finite limits.
\begin{enumerate}
    \item If $\mathcal{C}$ is internally regular ($\Bi(x, y) \tteq \Iso(x, y)$, e.g., any equational variety of total algebras), then $\Epi_{\mtt{str}}(x, y) \tteq \Epi(x, y)$ is pullback-stable in $\Str(\mathcal{C})$, making $\Str(\mathcal{C})$ a \emph{regular category} in the sense of Barr \cite{barr, borceux}.
    \item When the relevant kernel quotients and image structures exist, Theorem \ref{thm.7.5} gives the canonical three-factorization and its base-bijective comparison map. The result is formulated as a structural theorem of AF, with the classical concrete-category factorization \cite[Chapter 21]{adamek} as context. Here $\Bi$ denotes base-bijections, not categorical bimorphisms. The factorization lies in $\Str(\mathcal{C})$ only when its intermediate objects do.
\end{enumerate}
\end{cor}
\begin{proof}
By Lemma \ref{lem.cat.limits}, $\Str(\mathcal{C})$ has finite limits under the closure assumptions in the statement. For any pullback that exists in $\Str(\mathcal{C})$, the underlying base map of a pullback of a surjection is surjective. Under the additional hypothesis $\Bi \tteq \Iso$, Lemma \ref{lem.epi.str} then makes that map strict, proving pullback stability of strict epimorphisms. Together with finite limits and the kernel-pair coequalizers supplied by Proposition \ref{prop.7.4}(1), this gives Barr-regularity. No finite-cocompleteness or exactness claim is made. For classes with contravariant closure attributes, the needed closure and pullback hypotheses must be verified separately; Theorem \ref{thm.6.4} does not establish them in full generality.
\end{proof}

\begin{prop}[Comparison with the Concrete-Categorical Factorization]\label{prop.AHS.compare}
Let $\mathcal{C}$ satisfy the finite-limit and closure hypotheses of
Corollary \ref{cor.7.7}, and let its initial lifts satisfy the hypotheses
of Lemma \ref{lem.5.2}. Then the base projection of Definition
\ref{defn.cat.str} makes $\Str(\mathcal{C})$ a concrete category over
$\Set_{\Univ}$, and its fibres are ordered by subobject inclusion.
Consequently, for each $f\ttin\Mor(x,y)$:
\begin{enumerate}
\item $\quot[\mtt{ker}[f]]$ is, up to isomorphism, the coequalizer in
$\Str(\mathcal{C})$ of $\proj[0],\proj[1]\ttin\Mor(\mtt{KerPair}(f),x)$;
\item $\img(f)$ is the smallest subobject of $y$ through which $f$ factors,
and it is the image of $f_{\base}$ in the sense of
\cite[Chapter 21]{adamek} equipped with the initial lift of Definition
\ref{defn.5.1};
\item $\core[f]$ is the induced comparison morphism from coimage to image,
and $\inc[\img(f),y]$ is the corresponding embedding.
\end{enumerate}
Consequently the two ternary factorizations agree componentwise.
\end{prop}
\begin{proof}
By Lemma \ref{lem.cat.str}, the base projection
$\base(-):\Str(\mathcal{C})\to\Set_{\Univ}$ is faithful, so
$\Str(\mathcal{C})$ is concrete over $\Set_{\Univ}$. By Lemma
\ref{lem.5.2}, the relation $\ttle$ is a partial order on each fibre over a
fixed base collection. Thus concreteness and the ordered-fibre property are consequences of the
standing hypotheses.

Item (1) is the universal property of Proposition \ref{prop.7.4}(1), which identifies $\Quot(x, \mtt{ker}[f])$ as the coequalizer of the kernel pair of $f$; coequalizers of kernel pairs are precisely the regular epimorphisms of \cite[Chapter 21]{adamek} in a construct over $\Set$. Item (2): $\img(f)$ is a subobject of $y$ through which $f$ factors by Lemma \ref{lem.7.2}(1), and if $f$ factors through any subobject $z \ttle y$, then $\NCod(f) \ttle \base(z)$ because the base of $z$ contains the values of $f_{\base}$, so the corestriction to $z$ further factors $\img(f)$ through $z$ by Lemma \ref{lem.5.2}; minimality follows, and it coincides with the fibre-minimal image of the concrete-categorical construction. Item (3) is Theorem \ref{thm.7.5}(3) together with the definition of the comparison morphism there. Componentwise agreement then follows from uniqueness of the kernel-pair coequalizer and of the smallest image subobject, together with the induced comparison map; no identification of strict concrete monomorphisms with categorical extremal monomorphisms is used.
\end{proof}

The pullback stability of $\Epi_{\mtt{str}}$ is more delicate than the preceding identifications and deserves an explicit statement of what we know. By construction, $\Epi_{\mtt{str}}$ is pullback-stable exactly when for every $f \ttin \Epi_{\mtt{str}}(x, y)$ and every $g \ttin \Mor(w, y)$ the induced $\bar{f} \ttin \Mor(\FibProd[f, g](x, w), w)$ is final-strict onto $w$. In equational classes covered by Theorem \ref{thm.6.3} this holds constructively, since final-strictness is automatic for discrete codomain orders (Corollary \ref{cor.4.5b}) and surjections are stable under pullback in $\Univ$. For contravariant closure classes (topological, measurable, and uniform spaces) the stability argument requires lifting families of members of the trace system, and we can carry it out explicitly only when the direct trace already coincides with the generated closure: this happens for compact Hausdorff spaces, for $\sigma$-algebras carrying explicit measurable sections, and for filtered-colimit structures, while the general measurable case needs Countable Choice $\mtt{AC}_{\omega}$ (Corollary \ref{cor.6.4.direct}). Whether pullback stability of $\Epi_{\mtt{str}}$ holds for arbitrary classes axiomatised by order-$n$ closure properties, without any choice principle, is Question \ref{question.5} below.

These results demonstrate AF recovers known regularity properties while providing pointwise proofs rather than abstract categorical machinery requiring extensive diagram chasing or typeclass resolution.

\section{Related Frameworks}\label{section.related-frameworks}
We situate the preceding constructions relative to several classical frameworks and summarize the comparison in Table \ref{table.positioning}.

\begin{enumerate}
    \item \emph{Dependent Record Types ($\Sigma$-Types):} In Martin-L\"of Dependent Type Theory \cite{martinlof}, a structure is encoded as a member of a $\Sigma$-telescope. Our telescopic signatures (Definition \ref{defn.3.8}(3)) and double attribution $((X \ttcolons  t_0) \ttcolons  p_0)$ mirror this telescope directly inside $\Univ$. However, because attribution obeys Axiom (Collection transparency) (A15), (A23), and (A24), $x \tteq  ((X \ttcolons  t_0) \ttcolons  p_0)$ retains all members of $X$ directly ($x \tteq  X$ as collections, while $x \mathrel{\mathtt{!is}}  X$ as primitive entities), and an attributed morphism $f: x \to y$ evaluates directly as a process $f(a)$ without coercion projections.
    \item \emph{Tarskian and Bourbakian Structures:} In the model-theoretic tradition of Tarski, a structure is a carrier set equipped with an interpretation of a first-order signature \cite{tarski}, while in Bourbaki's theory of species of structures it is an element of an echelon construction over base sets satisfying prescribed axioms, with transport along bijections \cite{bourbaki}. AF's object $x \ttdefeq  ((X \ttcolons  t_0) \ttcolons  p_0)$ parallels both readings: $X$ is the carrier, $t_0$ the signature-typed structural attributes, and $p_0$ the axioms. The difference is that AF does not generate attribute types by an external echelon construction over a background set theory; they are given by an internal dependent signature scheme (Definition \ref{defn.3.8}), and the resulting structure is itself an AF entity. Thus carrier membership, attribute transport, and isomorphism are stated in the same typed hierarchy rather than in a separate metatheory of species.
    \item \emph{Concrete Categories, Topological Functors, Monoidal Topology, and Coalgebraic/Hidden Specifications:} In concrete category theory and topological functors \cite{adamek, herrlich, wyler}, subobjects, products, and quotients are characterized by initial and final lifts along a forgetful functor, while relational algebras, Chu spaces, and monoidal topology \cite{barr_rel, pratt, hofmann} express continuity and relational preservation through lax diagrams. AF seeks to locate such constructions within its broader pre-logical architecture. Its general Moore-system construction and three-factorization theorem are presented as structural theorems of that programme; the familiar categorical counterparts are context, not a reason to reduce these results to mere examples.
\end{enumerate}
The comparison here concerns the proposed foundational architecture and its mathematical consequences. Carrier-membership transparency is an axiom of AF, not an independently derived categorical advantage. Establishing the adequacy and metatheoretic relationship of AF to set theory, dependent type theory, and concrete category theory remains part of the programme.

\part{Formal Syntax, Semantics, and Metatheoretic Transport}

\section{Core Syntax and Judgments for Attributive Foundations}\label{section.formal-syntax}

\subsection{Metatheory and scope}

A formal theory cannot specify its own syntax without some presentation level: either an external metalanguage, or a coded syntax together with an internal satisfaction/proof predicate. “Pre-logical” should therefore not mean “described without any logic.” The intended foundational claim is instead that AF does not privilege a particular object-level logic: it aims to represent logical systems among the objects of its own language. This section uses a small amount of ordinary mathematical metalanguage to specify an inductive many-sorted theory. A later self-hosting development could encode these finite strings and inference rules as AF objects and define an internal proof predicate; that stronger result is not claimed here.

\subhead{The fixed theory for the relative-consistency theorem}
The theory $\mathsf{AF}^{\mathrm{tag}}_\omega$ consists of the formation and
judgment rules below, the key-saturated typed-subcollection rule, the core
axioms Attr-1--2, key-extensional Proc-1--2, Glue, CRep, Ind and Rec, the
universe-closure schemas, and the well-formed finite
signature/frame/object/class schemas. The constructions denoted by the
notation of Sections \ref{section.foundations}--\ref{section.7} for images, quotients, operations, higher
transports, structures and factorizations are definitions from these typed
constructors, not additional unrestricted comprehension principles. The propositions and theorems in the
main text are not added as axioms. The theory is classical in its main
regime; its intuitionistic alternative is a separate interpretation.
Formally, $\mathsf{AF}^{\mathrm{tag}}_\omega$ is the first-order
many-sorted theory generated by the constructor table and axiom schemas
below, with quantifiers over entities or collections explicitly bounded to
a named level. Every family parameter is a set-coded member of that level;
there are no quantifiers over an untyped universal collection or arbitrary
proper classes.

\subhead{The full intuitionistic companion theory}
The companion $\mathsf{AF}^{\mathrm{tag},\Omega}_\omega$ has the same
universe-indexed sorts, entity/collection/process constructors, descriptor
grammar, attribution and key-based dependency rules, CRep scope, dependent
signatures and six constructor regimes as the classical theory. It is not a
fragment obtained by deleting higher constructors. Its logic-sensitive
clauses are fixed by the following replacements:
\begin{enumerate}
\item retain $\Bool=1+1$ for decidable tests, but use
$\Pred_\Omega(X)=\Mor(X,\Omega)$ for arbitrary predicates; support is the
pullback of $\mathsf{true}:1\to\Omega$, and $\Dec(X)\leq\Pow(X)$ consists
exactly of supports whose characteristic map factors through $\Bool$;
\item use $\Omega$-valued homogeneous relations and property/axiom
predicates, with objecthood requiring their bounded meet to equal
$\mathsf{true}$; the classical axiom $\Dec(X)=\Pow(X)$ is not included;
\item partial maps have complemented effective domains, and totalization
uses $\Maybe(Y)$; Glue is formed for compatible families only when their
union effective domain is complemented;
\item in higher-order and relational regimes, replace Boolean
characteristic predicates by $\Omega$-valued classifiers and use the
Heyting order of $\Omega$; all other transport, product, quotient,
signature, CRep and factorization constructors are unchanged.
\end{enumerate}
Thus “full intuitionistic AF” means the full constructor/signature
inventory with these intuitionistically valid logical clauses. It is
distinct from the classical theory: Proposition
\ref{prop.formal.boolean-classification-obstruction} proves that no
non-Boolean topos can model the latter.

\subhead{The fixed universe-indexed signature}
Fix a metatheoretic sequence of Grothendieck universes
$\mathcal U_0\ttin\mathcal U_1\ttin\cdots$ (equivalently, a countable increasing
sequence of strongly inaccessible cardinals). The model is bounded by a
further inaccessible cardinal $\lambda$ above the sequence. At each level there is one
entity domain $\mathsf{Ent}_\alpha$ and three \emph{overlapping subsorts}
$\mathsf{Coll}_\alpha,\mathsf{Proc}_\alpha,\mathsf{Graph}_\alpha
\subseteq\mathsf{Ent}_\alpha$, with inclusion coercions into the entity sort.
A collection or process is therefore an entity, not a disjoint-kind value.
A collection code at level $\alpha$ has a support of entities in
$\mathsf{Ent}_\alpha$ and support payload in $\mathcal U_\alpha$. No level contains its own collection of all
collections; the next universe may contain the previous universe code. The
consistency strength is relative to this universe sequence, not bare ZF.

We distinguish (i) the grammar and judgments, which are syntactic rules; (ii) axioms, which are sentences/rules of the theory in those judgments; and (iii) semantics, which is a metatheoretic interpretation. Thus an axiom need not be a typing judgment. It can be an equation between well-typed terms, a membership rule, or a general inference rule. For example, attribution transparency is best expressed as a membership-equivalence axiom, while typedness says which expressions may occur in that axiom.

\subsection{Core sorts and raw terms}

Let $\mathcal{S}$ be the set of syntactic sorts and let $\Sigma$ be the following many-sorted signature. This signature declaration is the abstract grammar; the displayed productions below are its BNF notation.
\[
\mathcal{S}=\{\mathsf{Ent},\mathsf{Coll},\mathsf{Proc},\mathsf{Graph},\mathsf{Fam},\mathsf{Sig}\}.
\]
The raw core sorts are $\mathsf{Ent}$, $\mathsf{Coll}$, $\mathsf{Proc}$, and $\mathsf{Graph}$. The auxiliary sorts $\mathsf{Fam}$ and $\mathsf{Sig}$ are reserved for the separately parameterized indexed extension in Subsection \ref{subsection.dependent-signatures}; they have no raw core constructors. Semantically, $\mathsf{Coll}$, $\mathsf{Proc}$, and $\mathsf{Graph}$ are overlapping subsorts of $\mathsf{Ent}$ with explicit inclusion coercions; they are not disjoint entity domains.
The core constructors and their arities are:
\[
\begin{array}{ll}
\mathsf{True},\mathsf{False},\mathsf{Null},0:\mathsf{Ent},&
\mathsf{succ},\mathsf{root}:\mathsf{Ent}\to\mathsf{Ent},\\
\mathsf{attr}:\mathsf{Ent}\times\mathsf{Ent}\to\mathsf{Ent},&
\mathsf{apply}:\mathsf{Proc}\times\mathsf{Ent}\to\mathsf{Ent},\\
\mathsf{Empty},\mathsf{Nat}:\mathsf{Coll},&
\mathsf{Unit}:\mathsf{Ent}\to\mathsf{Coll},\\
\mathsf{Union},\mathsf{Inter}:\mathsf{Coll}\times\mathsf{Coll}\to\mathsf{Coll},&
\mathsf{Pow}:\mathsf{Coll}\to\mathsf{Coll},\\
\mathsf{Comp}:\mathsf{Coll}\times\mathsf{Coll}\to\mathsf{Coll},&
\mathsf{incl}_{\mathsf{Coll}}:\mathsf{Coll}\to\mathsf{Ent},\\
\mathsf{nill}:\mathsf{Proc},\quad \mathsf{id}:\mathsf{Coll}\to\mathsf{Proc},&
\mathsf{const}:\mathsf{Coll}\times\mathsf{Coll}\times\mathsf{Ent}\to\mathsf{Proc},\\
\mathsf{graph}:\mathsf{Coll}\times\mathsf{Coll}\times\mathsf{Graph}\to\mathsf{Proc},&
\mathsf{compose}:\mathsf{Proc}\times\mathsf{Proc}\to\mathsf{Proc},\\
\mathsf{restrict}:\mathsf{Proc}\times\mathsf{Coll}\to\mathsf{Proc},&
\mathsf{AttrProc}:\mathsf{Proc}\times\mathsf{Ent}\to\mathsf{Proc},\\
\mathsf{incl}_{\mathsf{Proc}}:\mathsf{Proc}\to\mathsf{Ent},\quad
\mathsf{incl}_{\mathsf{Graph}}:\mathsf{Graph}\to\mathsf{Ent},&
\mathsf{EmptyGraph}:\mathsf{Graph},\\
\mathsf{Pair}:\mathsf{Ent}\times\mathsf{Ent}\to\mathsf{Graph},&
\mathsf{GraphUnion}:\mathsf{Graph}\times\mathsf{Graph}\to\mathsf{Graph}.
\end{array}
\]
The symbol $\Bool$ is not primitive. It is the defined abbreviation
\[
\Bool\ttdefeq\Union(\Unit(\mathsf{True}),\Unit(\mathsf{False})).
\]
The notation $\mathsf{AttrColl}(X,a)$ abbreviates the unique collection
refinement of $\mathsf{attr}(\mathsf{incl}_{\mathsf{Coll}}(X),a)$, and
$\mathsf{AttrProc}(p,a)$ the unique process refinement of
$\mathsf{attr}(\mathsf{incl}_{\mathsf{Proc}}(p),a)$. Refinement formation is
licensed because attribution preserves the payload sort; the inclusions
forget only the subsort judgment and preserve the underlying entity code.
Fix pairwise disjoint variable sets $\mathsf{Var}_s$ for $s\ttin\mathcal{S}$. The raw terms are the least family $T_s$ such that $\mathsf{Var}_s\subseteq T_s$ and, for each constructor symbol $c:s_1\times\cdots\times s_n\to s$ in $\Sigma$, $c(t_1,\ldots,t_n)\ttin T_s$ whenever $t_i\ttin T_{s_i}$. Equivalently, every raw term is a finite, well-sorted $\Sigma$-tree. In particular, $\mathsf{Null}:\mathsf{Ent}$ and $\mathsf{Empty}:\mathsf{Coll}$ are different constructors. The symbol list in Sections \ref{subsection.2.1}--\ref{subsection.3.7} extends $\Sigma$; it is not part of the core grammar unless explicitly added.

Write $\mathrm{FV}(t)$ for the free variables of a raw term. For every sort-preserving substitution $\sigma$ from variables to raw terms of the same sorts, $t\sigma$ is defined by structural recursion on the finite tree $t$.

\subsection{Contexts, typing, and formation rules}

A context is a finite partial function $\Gamma:\coprod_{s\ttin\mathcal{S}}\mathsf{Var}_s\rightharpoonup\mathcal{S}$. The raw formation judgment $\Gamma\vdash t:s$ is generated by the variable rule
\[
\frac{x\ttin\operatorname{dom}(\Gamma)\quad \Gamma(x)=s}{\Gamma\vdash x:s}
\]
and, for each constructor $c:s_1\times\cdots\times s_n\to s$ in $\Sigma$, the rule
\[
\frac{\Gamma\vdash t_1:s_1\quad\cdots\quad\Gamma\vdash t_n:s_n}
     {\Gamma\vdash c(t_1,\ldots,t_n):s}.
\]
We use the readable abbreviations $\mathsf{Ent}$, $\mathsf{Coll}$, $\mathsf{Proc}$, and $\mathsf{Graph}$ for the sorts. Source/target-indexed process types are a refinement, not part of this raw many-sorted grammar. They are given by the additional typing judgment below. For that refinement, types are generated by
\[
\tau ::= \mathsf{Ent}(X)\mid\mathsf{Proc}(X,Y),
\]
where $\mathsf{Ent}(X)$ is the type of members of $X$, and $\mathsf{Proc}(X,Y)$ denotes processes with source $X$ and target $Y$. The refined context extends the raw context with declarations $x:\mathsf{Ent}(X)$ and $p:\mathsf{Proc}(X,Y)$. The refined judgments are $\Gamma\vdash e\ttin X$, $\Gamma\vdash p:\mathsf{Proc}(X,Y)$, $\Gamma\vdash p\mathrel{\sim}e$, and typed equality. For a collection variable $X:\mathsf{Coll}$ the entity-variable rule is:
\[
\frac{\Gamma\vdash X:\mathsf{Coll}\quad x\ttnotin\operatorname{dom}(\Gamma)}
     {\Gamma,x:\mathsf{Ent}(X)\vdash x\ttin X}.
\]
The process-variable rule is $\Gamma,p:\mathsf{Proc}(X,Y)\vdash p:\mathsf{Proc}(X,Y)$. Weakening is admissible for each judgment by induction on its derivation when the added declaration is fresh.
Constructor rules include:
\[
\frac{\Gamma\vdash e:\mathsf{Ent}\quad \Gamma\vdash a:\mathsf{Ent}}
     {\Gamma\vdash \mathsf{attr}(e,a):\mathsf{Ent}}
\qquad
\frac{\Gamma\vdash X:\mathsf{Coll}\quad \Gamma\vdash a:\mathsf{Ent}}
     {\Gamma\vdash \mathsf{AttrColl}(X,a):\mathsf{Coll}}
\]
\[
\frac{\Gamma\vdash X:\mathsf{Coll}}
     {\Gamma\vdash \mathsf{id}(X):\mathsf{Proc}(X,X)}
\qquad
\frac{\Gamma\vdash p:\mathsf{Proc}(X,Y)\quad \Gamma\vdash e\ttin X}
      {\Gamma\vdash \mathsf{apply}(p,e)\ttin Y}.
\]
The constant rule carries its target explicitly:
\[
\frac{\Gamma\vdash X:\mathsf{Coll}\quad
      \Gamma\vdash Y:\mathsf{Coll}\quad\Gamma\vdash y\ttin Y}
     {\Gamma\vdash\mathsf{const}(X,Y,y):\mathsf{Proc}(X,Y)} .
\]
The typing rule for composition is
\[
\frac{\Gamma\vdash p:\mathsf{Proc}(X,Y)\quad
      \Gamma\vdash q:\mathsf{Proc}(Y,Z)}
     {\Gamma\vdash \mathsf{compose}(q,p):\mathsf{Proc}(X,Z)}
\]
and the application rule requires $\Gamma\vdash e\ttin X$. Thus source/target confinement is a refinement on top of the raw sorted syntax; it is not inferred from the unrefined sort $\mathsf{Proc}$.

Typing and membership are separate judgments. For the core collection constructors, membership is given by explicit introduction and elimination rules. Unitary collection membership is:
\begin{align*}
\frac{\Gamma\vdash a:\mathsf{Ent}}
     {\Gamma\vdash a\ttin\mathsf{Unit}(a)}
\qquad
\frac{\Gamma\vdash e\ttin\mathsf{Unit}(a)}
     {\Gamma\vdash e\mathrel{\mtt{is}}a:\mathsf{Ent}}
\qquad
\frac{\Gamma\vdash e\mathrel{\mtt{is}}a:\mathsf{Ent}}
     {\Gamma\vdash e\ttin\mathsf{Unit}(a)} .
\end{align*}
Thus unindexed unit membership is literal identification:
\[
e\ttin\mathsf{Unit}(a)\text{ if and only if }e\mathrel{\mtt{is}}a.
\]
For $a\ttin X$, the contextual singleton $\Unit[a]$ has descriptor
$\sigma_X$, support $\{\operatorname{key}_X(a)\}$, and membership
$e\ttin\Unit[a]\text{ if and only if }
\operatorname{key}_X(e)=\operatorname{key}_X(a)$. It is interpreted by
$\mathsf{UnitSub}(X,a)$; unindexed $\Unit[a]$ is the pure singleton above.
\[
\frac{\Gamma\vdash X:\mathsf{Coll}\quad\Gamma\vdash a\ttin X}
     {\Gamma\vdash\mathsf{UnitSub}(X,a):\mathsf{Coll}}.
\]
Union membership has rules
\[
\frac{\Gamma\vdash e\ttin X}{\Gamma\vdash e\ttin\mathsf{Union}(X,Y)}
\qquad
\frac{\Gamma\vdash e\ttin Y}{\Gamma\vdash e\ttin\mathsf{Union}(X,Y)}.
\]
For intersection, the two introduction premises are required and either projection is an elimination rule:
\[
\frac{\Gamma\vdash e\ttin X\quad\Gamma\vdash e\ttin Y}
     {\Gamma\vdash e\ttin\mathsf{Inter}(X,Y)}
\qquad
\frac{\Gamma\vdash e\ttin\mathsf{Inter}(X,Y)}
     {\Gamma\vdash e\ttin X}
\qquad
\frac{\Gamma\vdash e\ttin\mathsf{Inter}(X,Y)}
      {\Gamma\vdash e\ttin Y}.
\]
These rules express raw membership inclusion; if the entity descriptors
differ, they do not yield a typed subcollection judgment.
The empty collection has no introduction rules. Attribution transparency is stated separately as (Attr-2a) below. Power collection membership is governed by the typed rule
\[
\frac{\Gamma\vdash U:\mathsf{Coll}\quad \Gamma\vdash U\subseteq_{\mathrm{key}} X}
      {\Gamma\vdash U\ttin\mathsf{Pow}(X)},
\]
where $\subseteq_{\mathrm{key}}$ is typed subcollection inclusion: for a
common entity descriptor it means that $S_U\subseteq S_X$. Typed
subcollection inclusion is not formed between different entity descriptors;
their raw extensional inclusion is a separate formula.
Unrestricted extensional membership inclusion is the separate formula
$\text{for all }e,\ (e\ttin U\text{ implies }e\ttin X)$ and does not by itself form an
member of $\Pow(X)$. This distinction is essential for typed
signature-confined collections.
There is deliberately no unrestricted comprehension rule.

\subsection{Equality and process judgments}

For clarity we now state the AF postulates as judgments over a context. This closes some rules under well-typed contexts and substitutions; $\Gamma\vdash\varphi$ below abbreviates the assertion that the displayed judgment $\varphi$ is derivable. Primitive identity is a typed judgment $\Gamma\vdash e\mathrel{\mtt{is}}e':\mathsf{Ent}$ and is governed by reflexivity, symmetry, and transitivity:
\begin{align*}
\frac{\Gamma\vdash e:\mathsf{Ent}}{\Gamma\vdash e\mathrel{\mtt{is}}e:\mathsf{Ent}}
&\qquad
\frac{\Gamma\vdash e\mathrel{\mtt{is}}e':\mathsf{Ent}}
     {\Gamma\vdash e'\mathrel{\mtt{is}}e:\mathsf{Ent}}\\
\frac{\Gamma\vdash e\mathrel{\mtt{is}}e':\mathsf{Ent}\quad
      \Gamma\vdash e'\mathrel{\mtt{is}}e'':\mathsf{Ent}}
     {\Gamma\vdash e\mathrel{\mtt{is}}e'':\mathsf{Ent}}.
\end{align*}
Identification is compatible with membership and application. Since
identification is asserted only between terms of the same ontological role,
the second and third rules below implicitly type $q$ as a process:
\begin{gather*}
\frac{\Gamma\vdash e\mathrel{\mtt{is}}e':\mathsf{Ent}\quad
      \Gamma\vdash X:\mathsf{Coll}\quad
      \Gamma\vdash e\ttin X}
     {\Gamma\vdash e'\ttin X}\\[4pt]
\frac{\Gamma\vdash p\mathrel{\mtt{is}}q:\mathsf{Ent}\quad
      \Gamma\vdash p:\mathsf{Proc}\quad
      \Gamma\vdash e\mathrel{\mtt{is}}e':\mathsf{Ent}\quad
      \Gamma\vdash p\sim e}
     {\Gamma\vdash q\sim e'}\\[4pt]
\frac{\Gamma\vdash p\mathrel{\mtt{is}}q:\mathsf{Ent}\quad
      \Gamma\vdash p:\mathsf{Proc}\quad
      \Gamma\vdash e\mathrel{\mtt{is}}e':\mathsf{Ent}\quad
      \Gamma\vdash p\sim e}
     {\Gamma\vdash\mathsf{apply}(p,e)\mathrel{\mtt{is}}
       \mathsf{apply}(q,e'):\mathsf{Ent}}.
\end{gather*}
Constructor congruence has one rule per constructor; for attribution:
\[
\frac{\Gamma\vdash e\mathrel{\mtt{is}}e':\mathsf{Ent}\quad
      \Gamma\vdash a\mathrel{\mtt{is}}a':\mathsf{Ent}}
      {\Gamma\vdash\mathsf{attr}(e,a)\mathrel{\mtt{is}}
       \mathsf{attr}(e',a'):\mathsf{Ent}}.
\]
Attribution injectivity is an axiom schema in the opposite direction:
\[
\frac{\Gamma\vdash \mathsf{attr}(e,a)\mathrel{\mtt{is}}
\mathsf{attr}(e',a'):\mathsf{Ent}}
{\Gamma\vdash e\mathrel{\mtt{is}}e':\mathsf{Ent}\quad
 \Gamma\vdash a\mathrel{\mtt{is}}a':\mathsf{Ent}}.
\tag{Attr-1a}
\]
Together with constructor congruence, this states componentwise identity for attribution. Disjointness from other entity constructors is a separate axiom schema.

\begin{lem}[Free-Attribution Term-Model Lemma]\label{lem.formal.attr.consistency}
Let $T_\Sigma$ be the raw finite $\Sigma$-tree algebra. For all terms
$t,t',a,a'$ and every constructor symbol $c$ with $c\neq\mathsf{attr}$:
\begin{enumerate}
\item $c(t_1,\dots,t_n)=c(t'_1,\dots,t'_n)$ if and only if
$t_i=t'_i$ for all $i$;
\item $\mathsf{attr}(t,a)=\mathsf{attr}(t',a')$ if and only if $t=t'$ and $a=a'$;
\item $\mathsf{attr}(t,a)\neq c(t_1,\dots,t_n)$.
\end{enumerate}
Consequently constructor equality is a congruence, $\mathsf{attr}$ is
injective, and its root label is disjoint from the other core constructor
labels.
\end{lem}
\begin{proof}
Interpret every constructor by the corresponding tagged finite tree and
equality by literal tree equality. At a constructor node,
$c(\vec t)=c(\vec t')$ holds exactly when the root labels agree and the
ordered child lists agree, which is (1). At an attribution node, the root
label is $\mathsf{attr}$ and the two ordered children are $t,a$; literal
tree equality therefore gives (2). Distinct root labels give (3). Literal
equality is reflexive, symmetric, transitive, and compatible with every
constructor, so it is a congruence. This proves only the stated
free-attribution equations; it does not interpret collection membership,
processes, Glue, CRep, or the universe axioms.
\end{proof}

Collection extensional equality is a defined judgment using the inclusion judgment:
\[
\Gamma\vdash X\equiv_{\mathsf{Coll}}Y
\quad\text{if and only if}\quad
X\subseteq Y\ \text{and}\ Y\subseteq X.
\]
For typed processes, define $p\equiv_{X,Y}q$ if and only if
$\mathsf{apply}(p,e)\equiv_Y\mathsf{apply}(q,e)$ for every $e\ttin X$,
equivalently if and only if their output keys agree pointwise. This is the schema
\[
\frac{\Gamma\vdash p:\mathsf{Proc}(X,Y)\quad
      \Gamma\vdash q:\mathsf{Proc}(X,Y)\quad
      [\,\Gamma,e\ttin X\vdash
       \mathsf{apply}(p,e)\equiv_Y\mathsf{apply}(q,e)\,]}
     {\Gamma\vdash p\equiv_{X,Y}q}.
\]
Object equality remains componentwise equality of base, attribute family, and property family, as in Definition \ref{defn.3.3}. These equalities are not new primitive identity judgments: they are typed extensional relations.

Applicability is a judgment, not an untyped application operation. The principal process rules are:
\[
\frac{\Gamma\vdash e\ttin X}{\Gamma\vdash\mathsf{id}(X)\sim e}
\qquad
\frac{\Gamma\vdash p\sim e\quad
      \Gamma\vdash q\sim\mathsf{apply}(p,e)}
     {\Gamma\vdash\mathsf{compose}(q,p)\sim e}.
\]
Evaluation is governed by a functional-output axiom: if $p$ applies to $e$, there is exactly one output, denoted $\mathsf{apply}(p,e)$. The operation $\mathsf{apply}$ is total; when $p$ is not applicable to $e$, its value is the null code $\mathsf{Null}$. Thus the applicability judgment remains the source of definedness, while $\mathsf{apply}$ is an everywhere-defined term former. The null process has no applicability derivation. The attribution action axiom is expressed by the rules
\[
\frac{\Gamma\vdash p\sim e}{\Gamma\vdash\mathsf{AttrProc}(p,a)\sim e}
\qquad
\frac{\Gamma\vdash\mathsf{AttrProc}(p,a)\sim e}{\Gamma\vdash p\sim e}
\]
\[
\frac{\Gamma\vdash p\sim e}{\Gamma\vdash
\mathsf{apply}(\mathsf{AttrProc}(p,a),e)\mathrel{\mtt{is}}\mathsf{apply}(p,e)}.
\]

\subsection{AF axioms versus derived rules}

The core AF postulates are stated as judgments and rule schemas. In the proof-theoretic presentation, an axiom is a closed judgment or a rule schema closed under well-typed substitution; in a semantics, it becomes a satisfaction condition. We write $\Gamma\vdash e\ttnotin X$ for the negative membership judgment, distinct from failure to derive $e\ttin X$. For every $\Gamma\vdash X:\mathsf{Coll}$ and $\Gamma\vdash a:\mathsf{Ent}$, attribution transparency is the two-way membership rule:
\[
\frac{\Gamma\vdash e\ttin\mathsf{AttrColl}(X,a)}
     {\Gamma\vdash e\ttin X}
\qquad
\frac{\Gamma\vdash e\ttin X}
     {\Gamma\vdash e\ttin\mathsf{AttrColl}(X,a)}.
\tag{Attr-2a}
\]
Attribution also preserves the collection sort:
\[
\frac{\Gamma\vdash X:\mathsf{Coll}\quad\Gamma\vdash a:\mathsf{Ent}}
     {\Gamma\vdash\mathsf{AttrColl}(X,a):\mathsf{Coll}}.
\tag{Attr-2b}
\]
The empty collection has the negative-membership axiom, and the Boolean collection has the positive-membership rules:
\begin{align*}
\frac{\Gamma\vdash e:\mathsf{Ent}}{\Gamma\vdash e\ttnotin\mathsf{Empty}}
\qquad
\frac{\Gamma\vdash e:\mathsf{Ent}\quad e\mathrel{\mtt{is}}\mathsf{True}}
     {\Gamma\vdash e\ttin\mathsf{Bool}}
\qquad
\frac{\Gamma\vdash e:\mathsf{Ent}\quad e\mathrel{\mtt{is}}\mathsf{False}}
     {\Gamma\vdash e\ttin\mathsf{Bool}}.
\end{align*}
\noindent These are (Base-Coll) schemas.
For natural numbers the membership clauses are
\[
\frac{\Gamma\vdash 0:\mathsf{Ent}}{\Gamma\vdash 0\ttin\mathsf{Nat}}
\qquad
\frac{\Gamma\vdash e\ttin\mathsf{Nat}}{\Gamma\vdash\mathsf{succ}(e)\ttin\mathsf{Nat}}.
\]
\noindent On $\mathsf{Nat}$, successor is injective for literal
identification and never returns zero:
\[
\frac{\Gamma\vdash e\ttin\mathsf{Nat}\quad
      \Gamma\vdash e'\ttin\mathsf{Nat}\quad
      \Gamma\vdash\mathsf{succ}(e)\mathrel{\mtt{is}}\mathsf{succ}(e')}
     {\Gamma\vdash e\mathrel{\mtt{is}}e'}
\qquad
\frac{\Gamma\vdash e\ttin\mathsf{Nat}}
     {\Gamma\vdash\mathsf{succ}(e)\mathrel{\mathtt{!is}}0}.
\]
The total raw successor returns the null code $\mathsf{Null}$ for
entities having no numeral key.
The induction schema is formulated for internal key predicates, not for
arbitrary formulas that could distinguish intensional annotations:
\begin{equation}\label{rule.formal.ind}
\frac{\Gamma\vdash p\ttin\Pred(\Nat)\qquad
      \Gamma\vdash \mathsf{holds}(p(0))\qquad
      \Gamma,n\ttin\Nat\vdash
      \mathsf{holds}(p(n))\text{ implies }\mathsf{holds}(p(\mathsf{succ}(n)))}
     {\Gamma,n\ttin\Nat\vdash\mathsf{holds}(p(n))}.
\end{equation}
Here $\mathsf{holds}(b)$ abbreviates
$\mathsf{root}(b)\mathrel{\mtt{is}}\mathsf{True}$, and
$\Pred(\Nat)=\Mor(\Nat,\Bool)$. Since $p$ ranges over an explicitly bounded
collection of graph codes, this is a first-order schema over the declared
level, not unrestricted second-order quantification. Successor respects
natural-number keys, and each predicate is a function on those keys;
there are therefore no induction instances for non-key-invariant formulas
such as ``this numeral is an unannotated entity.'' The same bounded
key-predicate convention applies to every truth/support schema below.
For every process $p$ and attribute $a$, action transparency is:
\[
\frac{\Gamma\vdash p\mathrel{\sim}e}
      {\Gamma\vdash\mathsf{AttrProc}(p,a)\mathrel{\sim}e}
\qquad
\frac{\Gamma\vdash p\mathrel{\sim}e}
      {\Gamma\vdash\mathsf{apply}(\mathsf{AttrProc}(p,a),e)
        \mathrel{\mtt{is}}\mathsf{apply}(p,e):\mathsf{Ent}}.
\tag{Act}
\]
In addition, the selected core postulates are:
\begin{enumerate}
    \item \textbf{Attr-1 (free attribution):} injectivity and disjointness from other entity-constructor labels, together with finite unpeeling of the intensional tag. Payloads of collections and processes may be arbitrary well-founded set codes; the claim is that their \emph{tags} have a unique finite attribution decomposition, not that all payloads are finite attribution trees. If the entity constructors are exactly the listed signature constructors, then for each distinct constructor $c$ disjointness is the axiom schema
\[
\frac{\Gamma\vdash \mathsf{attr}(e,a)\equiv_{\mathsf{Ent}}c(\vec u)}
     {\bot}.
\]
Unpeeling adds structural projections (not process constructors)
$\mathsf{unattr}_0,\mathsf{unattr}_1:\mathsf{Ent}\rightharpoonup\mathsf{Ent}$,
defined only on attributed tags, with
\[
\mathsf{unattr}_0(\mathsf{attr}(e,a))\equiv e,\qquad
\mathsf{unattr}_1(\mathsf{attr}(e,a))\equiv a,
\]
and exhaustive on $\mathsf{AttrEnt}$. Finite unpeeling is expressed by the inductive family
\begin{align*}
\mathsf{AttrEnt}_0&=\mathsf{PrimEnt},\\
\mathsf{AttrEnt}_{n+1}&=\mathsf{PrimEnt}\cup
\{\mathsf{attr}(e,a):e,a\ttin\mathsf{AttrEnt}_{\le n}\},\\
\mathsf{AttrEnt}&=\bigcup_{n\ttin\Nat}\mathsf{AttrEnt}_n.
\end{align*}
Here \(\mathsf{PrimEnt}\) is the subcollection of primitive entity codes
(truth values, $\Null$, and numerals), and \(\mathsf{AttrEnt}\) is its
closure under attribution.
Well-foundedness of the tag-component relation is a separate consequence of the tagged-set interpretation, not a claim that arbitrary semantic payloads are finite trees.
    \item \textbf{Membership extensionality:} if $e\equiv_\sigma e'$ in the descriptor $\sigma$ of $X$ and $e\ttin X$, then $e'\ttin X$. The exact typed equivalence is the key relation $q_\sigma(e)=q_\sigma(e')$.
    \item \textbf{Proc-1/Proc-2:} processes are bounded evaluator codes with canonical key graphs; evaluation is functional, key-extensional on its declared input/output descriptors, and $\mathsf{nill}$ has empty domain. Proc-1 dependency is on canonical membership/output keys, the stored domain code, and finite attribution-tag components. It is not the raw statement $e\prec X$ or $f(x)\prec f$ for every intensional representative/result; those clauses contradict Attr-2 and identity by Remark \ref{rem.proc1.key-refinement}. Proc-2 forms each process by a graph/evaluator constructor on a bounded support; the finite-expression abstraction rule uses set replacement on that support.
    \item \textbf{Glue:} for a typed family of partial graph codes in a common source and target, pairwise agreement means equality of canonical output keys on overlaps. The glued graph is the union of the canonicalized graphs, with domain the union of domains.
    \item \textbf{CRep:} each admitted typed collection descriptor carries its canonical key map and level-coherent realization map. For every admitted collection $Y$, including key-saturated subcollections, membership is saturated by that key; $\can_Y(y)$ is the realization of its key. Realization is constructed from the descriptor grammar, not from an arbitrary setoid quotient.
    \item \textbf{Universe closure:} for each $n$, $\mathcal U_n=V_{\kappa_n}$ is a Grothendieck universe. Every listed constructor on parameters in $\mathcal U_n$ returns a code in $\mathcal U_n$; the universe code $\Univ_n$ itself is formed in $\mathcal U_{n+1}$.
\end{enumerate}
These are theory axioms, not formation judgments. Their fixed model interpretations are given in Definitions \ref{defn.formal.tag-model} and the constructor inventory below. The intentional choice of a canonical-key dependency relation is essential; the older raw-member dependency clause is inconsistent, as proved in Remark \ref{rem.proc1.key-refinement}.

\subhead{The fixed schema for the full postulate families}
The following level-indexed schemas are the formal axioms of
$\mathsf{AF}^{\mathrm{tag}}_\omega$, with variables range-restricted to a
named level unless the superscript indicates promotion.
\begin{enumerate}
\item \textbf{Collections and extensionality:}
$\mathsf{Mem}_\alpha(e,X)$ is a primitive relation for
$e:\mathsf{Ent}_\alpha$, $X:\mathsf{Coll}_\alpha$. The unary predicate
$\mathsf{PureColl}_\alpha$ contains
$\Empty,\Nat,\Pow(X)$, is preserved by
$\mathsf{AttrColl}(-,a)$, and is closed under union, intersection and
relative complement when the operands share a pure descriptor. These are
the only pure-collection formation rules used in the Attr-2 schema.
Extensional inclusion is
$\mathsf{ExtSub}_\alpha(X,Y)\text{ if and only if }
\text{for all }e\ttin\mathsf{Ent}_\alpha,
(\mathsf{Mem}_\alpha(e,X)\to\mathsf{Mem}_\alpha(e,Y))$; typed
$\mathsf{Sub}_\alpha(X,Y)$ additionally requires identical entity
descriptors and support inclusion.
Collection equality is equality of membership predicates, not primitive
identity and not merely a descriptor-level inclusion. Unit, empty, union,
intersection, relative complement, and power membership are specified by
their support clauses: homogeneous union/intersection and complement use
support operations, while mixed-descriptor union/intersection use the
bounded profile construction of Definition \ref{defn.formal.tag-model}.
\item \textbf{Attribution:} $\mathsf{attr}_\alpha:
\mathsf{Ent}_\alpha^2\to\mathsf{Ent}_\alpha$ is injective and disjoint from
other constructors. The annotation collection satisfies
$\mathsf{Mem}_\alpha(e,\mathsf{AttrColl}_\alpha(X,a))
\text{ if and only if }\mathsf{Mem}_\alpha(e,X)$. For a collection declared pure,
entity annotation transparency is the schema
\[
\mathsf{PureColl}_\alpha(X)\land
\mathsf{Mem}_\alpha(e,X)
\ \longleftrightarrow\
\mathsf{Mem}_\alpha(\mathsf{attr}_\alpha(e,a),X).
\]
Signature-confined collections instead test the displayed normalized
structural key. This has no implication that different collections are
primitive-identical.
\item \textbf{Processes:} a process code consists of a typed domain code
$D$, an output descriptor, an evaluation-rule code, and its canonical
extensional graph on the support of $D$. Every process rule is key-extensional
for its declared descriptors. Applicability is determined by the
input key; evaluation runs the rule on the \emph{actual} input entity. Thus
the identity rule returns its input intensionally even when several
annotated entities share one membership key. The extensional graph records
the typed output key, not a table of every annotated representative;
Proc-1 orders that output key, not the output entity itself. A typed
morphism's rule is total on its source support with output keys in the target,
and must respect source-key equality:
$q_X(x)=q_X(x')\text{ implies }q_Y(f(x))=q_Y(f(x'))$. A typed partial map
satisfies the same condition on its effective domain.
Composition composes evaluators and normalized graphs; restriction, identity,
constant, pairing, currying and evaluation use their standard typed rules.
Extensional process equality is equality of normalized graphs. Proc-1
well-foundedness is imposed on the canonical output key, not the raw output
entity.
\item \textbf{Glue:} for each level $\alpha$, if
$\mathcal A\ttin\mathsf{Coll}_{\alpha+1}$ is a family of partial graphs
$G_i\subseteq X\times Y$ and
$\text{for all }i,j\ttin\mathcal A\text{ and }x\ttin X$,
$G_i(x)\downarrow\land G_j(x)\downarrow\text{ implies }G_i(x)=G_j(x)$,
then $\bigcup_{i\ttin\mathcal A}G_i$ is a process with domain
$\bigcup_i\mathsf{Dom}(G_i)$. This is a graph-union axiom, not a selection
principle.
\item \textbf{CRep:} for every collection $Y$ whose descriptor is admitted by
the admitted finite grammar (including key-saturated subcollections), the
theory has the total typed operation $\mathsf{can}_Y:Y\to Y$ defined by its
level-coherent realization map. It satisfies
$\mathsf{can}_Y(y)\equiv y$ and
$\mathsf{can}_Y(y)=\mathsf{can}_Y(z)\text{ if and only if }y\equiv z$.
This does not assert a selector for an arbitrary setoid relation: such
relations are handled by quotient classes, while CRep uses only the
displayed graph/tuple/profile normal forms.
\item \textbf{Universes:} each level has a set-coded carrier
$\mathcal U_n=V_{\kappa_n}$, transitive and closed under the listed
constructors. The hierarchy condition is
$\Univ_n\ttin\Univ_{n+1}$ and $\Univ_n\ttnotin\Univ_n$.
Power closure is fixed at the same carrier level in this Grothendieck presentation: $X\ttin\mathcal U_n$ implies $\Pow(X)\ttin\mathcal U_n$. The explicit universe constant $\mathsf{Univ}_n$ is the sole level-increase exception and lives at level $n+1$. No level contains its own collection of all subcollections.
\item \textbf{Induction/recursion and structures:} $\mathsf{Nat}$ is the
least inductive collection at its designated level. In addition to the
internal key-predicate induction schema, the theory has a primitive
recursion schema: for every admitted target collection $X$, $x\ttin X$ and
$s\ttin\Mor(X,X)$, there is a morphism $r\ttin\Mor(\Nat,X)$ satisfying
$r(0)\mathrel{\mtt{is}}x$ and
$r\circ\mathsf{succ}=s\circ r$, unique on keys. This schema is interpreted
by the standard NNO recursor in the models.
Structure membership in
$\mathsf{Class}_\alpha(\mathsf{Obj},\mathsf{Sig},\mathsf{Ax})$ requires
signature conformance, canonical truth of the axiom predicates, and equality
of the property-family key with the prescribed $\mathsf{Ax}[X]$-key.
Dependent-signature transport is imposed only for declarations whose
domain/codomain types are formed in earlier telescope entries.
\end{enumerate}
All constructor families used in this paper are interpreted by the exhaustive
inventory below; all predicates are bounded by their declared carrier codes.

\subsection{Dependent Signatures and Higher-Order Constructors}\label{subsection.dependent-signatures}

\subhead{Universe-indexed signature extension}
For each $\alpha$, the term signature contains the following total typed
constructors (all sets, functions, and families are codes in $\mathcal U_\alpha$):
\[
\begin{array}{ll}
\mathsf{Empty}_\alpha:\mathsf{Coll}_\alpha,&
\mathsf{Unit}_\alpha:\mathsf{Ent}_\alpha\to\mathsf{Coll}_\alpha,\\
\mathsf{UnitSub}_\alpha(X,e):\mathsf{Coll}_\alpha
 \quad(e\ttin X),&\\
\mathsf{Union}_\alpha,\mathsf{Inter}_\alpha,\mathsf{Comp}_\alpha:
\mathsf{Coll}_\alpha^2\to\mathsf{Coll}_\alpha,&
\mathsf{Pow}_\alpha:\mathsf{Coll}_\alpha\to\mathsf{Coll}_\alpha,\\
\mathsf{Fam}_\alpha(I,S):\mathsf{Coll}_\alpha,&
\mathsf{Prod}_\alpha(F),\mathsf{Coprod}_\alpha(F):
\mathsf{Coll}_\alpha,\\
\mathsf{Mor}_\alpha(X,Y),\mathsf{Map}_\alpha(X,Y):
\mathsf{Coll}_\alpha,&
\mathsf{Quot}_\alpha(X,R):\mathsf{Coll}_\alpha,\\
\mathsf{Frame}_\alpha(O,S),\mathsf{Class}_\alpha(O,S,A):
\mathsf{Coll}_\alpha,\\
\mathsf{Univ}_\alpha:\mathsf{Coll}_{\alpha+1}.&
\end{array}
\]
The universe constant is deliberately typed one level higher; this is the
only constructor whose output level is not the level of its displayed
parameters.
The entity signature adds tagged ordered pairs, injections, finite tuples,
quotient classes, structure codes, and partial tag projections
$\mathsf{unattr}_0,\mathsf{unattr}_1$; the process signature adds graph
formation, restriction, composition, pairing, copairing, currying,
uncurrying, evaluation, image, preimage, and the recursive higher-power
transports. Every function-valued constructor is represented by its graph
code, and its formation axiom requires that graph be total on its declared
source and single-valued. The well-formedness predicates on $F,R,O,S,A$
are part of the typed domains of these constructors, not unrestricted
comprehension. Definitional abbreviations used in this paper expand into these
constructors and their typed graph predicates.

The indexed extension is generated by a signature declaration $\mathcal{I}$, an index type $\mathsf{Idx}_{\mathcal{I}}$, and for each index $i$ an arity/type declaration. A declaration judgment has the form
\[
\mathcal{I};\Delta\vdash \mathsf{slot}(i):D_i\Rightarrow C_i\ \mathsf{of\ variance}\ \epsilon,
\qquad \epsilon\ttin\{+,-\}.
\]
Here $D_i,C_i$ are type expressions over the preceding context, not arbitrary semantic collections. A dependent signature context is a finite list
\[
\Delta=(i_0:\tau_0,\ldots,i_{n-1}:\tau_{n-1}),
\]
where the type $\tau_k$ may mention only variables declared earlier in the list. Context formation is inductive: the empty list is a context, and
\[
\frac{\Delta\ \mathsf{ctx}\qquad \Delta\vdash\tau\ \mathsf{type}\qquad
      x\ttnotin\operatorname{dom}(\Delta)}
     {\Delta,x:\tau\ \mathsf{ctx}}
\]
For AF structure signatures, the intended instance is a carrier variable followed by attribute variables whose types may depend on the carrier and preceding attributes:
\[
\Delta_{\mathsf{Sig}}(X)=
(X:\mathsf{Coll},\,t_0:\mathsf{Sig}_0(X),\,
t_1:\mathsf{Sig}_1(X,t_0),\ldots,
t_{n-1}:\mathsf{Sig}_{n-1}(X,t_0,\ldots,t_{n-2})).
\]
An attribute frame is well formed only when its attribute tuple is derivable in this context. This captures the telescope's dependency discipline. The admissible type expressions are generated by the declared collection
parameters and $\Prod$, $\Coprod$, $\Mor$, $\Map$, $\Pow$, $\Maybe$ and
$\Rel$. The type theory for their universe levels is correspondingly fixed:
each expression has the level determined by the universe-level clauses of the
formal calculus. The
$\mathsf{Sig}_k$ type families are finite codes built by the same
telescopic clauses, and each code is interpreted by the corresponding
iterated dependent product. No uninterpreted semantic type family is
allowed.

Covariant constructor declarations use the explicit grammar
\[
F::=\mathsf{Id}\mid\mathsf{Const}(A)\mid F_0\times F_1
\mid\mathsf{FTuple}(F_0)\mid\Pow(F_0,m)
\mid F_0\circ F_1 .
\]
Their object maps and action on graphs are defined recursively by identity,
constant collection, product morphism, string extension, covariant power
transport and composition. Level bounds follow by induction on these codes.
Thus $F$ in the functoriality and variance schemas is not an arbitrary
uninterpreted functor: every admitted declaration is one of these codes,
together with its defining graph equations.

For a declared covariant constructor symbol $F$, the extension adds the following formation/transport rules:
\[
\frac{\Gamma\vdash X:\mathsf{Coll}}{\Gamma\vdash F(X):\mathsf{Coll}}
\qquad
\frac{\Gamma\vdash f:\mathsf{Proc}(X,Y)}
     {\Gamma\vdash F(f):\mathsf{Proc}(F(X),F(Y))}.
\]
Its functoriality laws are typed equality axioms:
\[
\frac{\Gamma\vdash X:\mathsf{Coll}}
     {\Gamma\vdash F(\id_X)\equiv\id_{F(X)}}
\qquad
\frac{\Gamma\vdash f:\mathsf{Proc}(X,Y)\quad
      \Gamma\vdash g:\mathsf{Proc}(Y,Z)}
     {\Gamma\vdash F(g\circ f)\equiv F(g)\circ F(f)}.
\]
whenever the terms are well typed. The recursive power transports are definition schemas:
\begin{align*}
\img[f,0] &\equiv f,\\
\img[f,n+1] &\equiv\img[\mathsf{multi}(\img[f,n])],\\
\coimg[f,1] &\equiv\preimg[\mathsf{multi}(f)],\\
\coimg[f,n+1] &\equiv\img[\coimg[f,n]].
\end{align*}
Their source and target types are $\Pow(X,n)\to\Pow(Y,n)$ and $\Pow(Y,n)\to\Pow(X,n)$, respectively. These schemas presuppose a recursion/elimination rule for $\Nat$; that rule is part of the formal calculus whenever these definitions are used.

For a signature variable $i:\mathsf{Idx}_{\mathcal{I}}$, attribute formation is expressed through a judgment $\Gamma\vdash t_i:D_i(X)\to C_i(X)$, with the variance recorded in the signature declaration. Compatibility is then stated by the following relation judgments:
\begin{align*}
\frac{\mathcal{I};\Gamma\vdash \mathsf{slot}(i):D_i\Rightarrow C_i\ (+)}
     {\Gamma\vdash C_i(f)\circ t_{i,X}\leq t_{i,Y}\circ D_i^+(f)}
&\qquad
\frac{\mathcal{I};\Gamma\vdash \mathsf{slot}(i):D_i\Rightarrow C_i\ (-)}
     {\Gamma\vdash C_i(f)\circ t_{i,Y}\leq t_{i,X}\circ D_i^-(f)}.
\end{align*}
The premises also require the displayed composites to be well typed parallel processes; $\leq$ is supplied by the ordered codomain. These compatibility judgments are relations on typed terms, not formation rules.

For a finite telescope $\mathcal{I}=(i_0,\ldots,i_{n-1})$, context formation is iterated in order: the type and variance declaration for $i_k$ may depend only on the carrier and attributes $i_0,\ldots,i_{k-1}$. The six regimes of Definitions \ref{defn.4.3}--\ref{defn.4.3.telescopic} are the complete supported declarations. Their formal ordered-hom expansion is recorded in Table \ref{table.formal-regimes}.

The compatibility relation at each slot is exactly \eqref{equation.4.4};
the theory does not assert compatibility for arbitrary attributes. These
definitions expand every regime into the core constructors, so no signature
instance is left semantically unspecified.

\subsection{Substitution and interpretation soundness}

\begin{lem}[Substitution for the Core Formation Rules]\label{lem.formal.subst}
Let $\Gamma\vdash u:s$, let $x\ttnotin\operatorname{dom}(\Delta)$, let
$x\ttnotin\operatorname{FV}(u)$, and let
$\operatorname{FV}(u)\cap\operatorname{dom}(\Delta)=\varnothing$. Write
$\sigma\ttdefeq[u/x]$ and
\[
(\Gamma,x:s,\Delta)\sigma\ttdefeq\Gamma,\Delta\sigma.
\]
Substitution on refined types is defined by
\[
(\mathsf{Ent}(X))\sigma\ttdefeq\mathsf{Ent}(X\sigma),
\qquad
(\mathsf{Proc}(X,Y))\sigma\ttdefeq\mathsf{Proc}(X\sigma,Y\sigma),
\]
and componentwise on all other type expressions. Then
\[
\Gamma,x:s,\Delta\vdash t:r
\quad\text{ implies }\quad
\Gamma,\Delta\sigma\vdash t\sigma:r\sigma.
\]
The same implication holds for the constructor, membership,
applicability, and typed-equality rules. The induction and recursion
schemas are handled by $\alpha$-renaming their bound context variable.
\end{lem}
\begin{proof}
Induct on the derivation $\mathcal D$ of
$\Gamma,x:s,\Delta\vdash t:r$. We write $\sigma=[u/x]$.
\begin{enumerate}
\item \emph{Variable rule.} Suppose $t=y$ and $r$ is the type assigned to
$y$ in the context.
\begin{enumerate}
\item If $y=x$, then $t\sigma=u$ and $r\sigma=s\sigma$. Since
$\Gamma\vdash u:s$ and $x\ttnotin\operatorname{dom}(\Delta)$, weakening gives
\[
\Gamma,\Delta\sigma\vdash u:s.
\]
\item If $y\ttin\operatorname{dom}(\Gamma)$, then $y\sigma=y$ and the
variable rule in $\Gamma$ gives
$\Gamma,\Delta\sigma\vdash y:r$.
\item If $y\ttin\operatorname{dom}(\Delta)$, then
$y\ttnotin\operatorname{FV}(u)$ by capture avoidance, so $y\sigma=y$; the
variable rule in $\Delta\sigma$ gives
$\Gamma,\Delta\sigma\vdash y:r\sigma$.
\end{enumerate}
\item \emph{Constructor rules.} Suppose
$t=c(t_1,\dots,t_n)$ and $r=c(r_1,\dots,r_n)$ is obtained from the
constructor rule for $c$. The induction hypotheses give
\[
\Gamma,\Delta\sigma\vdash t_i\sigma:r_i\sigma
\qquad(1\le i\le n).
\]
Applying the same constructor rule yields
\[
\Gamma,\Delta\sigma\vdash c(t_1\sigma,\dots,t_n\sigma)
:c(r_1\sigma,\dots,r_n\sigma),
\]
which is $\Gamma,\Delta\sigma\vdash t\sigma:r\sigma$.
\item \emph{Membership rules.} Suppose the last rule concludes
$t\ttin X$ from premises $\mathcal P$. By induction,
$\mathcal P\sigma$ is derivable. The side condition of the membership rule
is a syntactic equation or a typed subcollection judgment. Substituting
both sides preserves the equation by congruence, and a typed subcollection
judgment $U\subseteq X$ becomes
\[
U\sigma\subseteq X\sigma
\]
under the componentwise definition of substitution on descriptors. Hence
the same rule applies to $\mathcal P\sigma$ and gives
$t\sigma\ttin X\sigma$.
\item \emph{Applicability and typed equality.} If the last rule concludes
$p\sim e$ or $p\equiv_{X,Y}q$, its premises are typing and membership
judgments. Applying the induction hypotheses to those premises and then
the same rule gives $p\sigma\sim e\sigma$ or
$p\sigma\equiv_{X\sigma,Y\sigma}q\sigma$.
\item \emph{Induction and recursion schemas.} Suppose the derivation ends
with an induction or recursion rule whose bound context variable is $y$.
Choose a fresh $z\ttnotin\operatorname{dom}(\Delta)\cup
\operatorname{FV}(u)\cup\{x\}$ and replace $y$ by $z$ throughout the
premise; this is an $\alpha$-renaming and preserves derivability. The
freshness of $z$ makes the substitution $\sigma$ capture-free on the
renamed premise. Applying the induction hypothesis and reinstating the
bound variable gives the conclusion. The schema is not itself an instance
of term substitution.
\end{enumerate}
This proves substitution for the explicit rules of the fixed theory, but
not for arbitrary later signature extensions.
\end{proof}

\newcommand{\denote}[1]{\left\lVert #1\right\rVert}
\begin{defn}[Interpretation of the Core Syntax]\label{defn.formal.model}
An interpretation $\mathfrak{M}$ assigns carrier sets to syntactic sorts,
functions to constructors, and relations to judgments. A valuation $\rho$
maps context variables to members of their interpreted sorts. The value
$\denote{t}_{\mathfrak{M},\rho}$ is defined recursively on the finite syntax
tree. For a context $\Gamma$, write
\[
\mathfrak M,\rho\models\Gamma
\quad\text{if and only if}\quad
\rho(y)\ttin\denote{s_y}_{\mathfrak M}
\ \text{for every }(y:s_y)\ttin\Gamma.
\]
Membership, applicability, and equality judgments are interpreted by the
corresponding relations of $\mathfrak M$.
\end{defn}

\begin{thm}[Soundness of the Core Formation Calculus]\label{thm.formal.soundness}
Suppose $\mathfrak{M}$ interprets every constructor with its declared
arity and sorts, and let $\rho$ be a valuation with
$\mathfrak M,\rho\models\Gamma$. Then:
\begin{enumerate}
\item if $\Gamma\vdash t:s$, then $\denote{t}_{\mathfrak M,\rho}$ is defined
and
\[
\denote{t}_{\mathfrak M,\rho}\ttin\denote{s}_{\mathfrak M};
\]
\item if $\Gamma\vdash\varphi$ is a membership, applicability, or equality
judgment derived by rules valid in $\mathfrak M$, then
\[
\mathfrak M,\rho\models\varphi.
\]
\end{enumerate}
\end{thm}
\begin{proof}
Induct on the derivation of $\Gamma\vdash t:s$ or
$\Gamma\vdash\varphi$. We use the clauses of Definition
\ref{defn.formal.model}.
\begin{enumerate}
\item \emph{Variables.} If the last rule is the variable rule, then
$t=y$ and $s=s_y$ for some $(y:s_y)\ttin\Gamma$. By
$\mathfrak M,\rho\models\Gamma$,
\[
\denote{y}_{\mathfrak M,\rho}=\rho(y)\ttin\denote{s_y}_{\mathfrak M}
=\denote{s}_{\mathfrak M}.
\]
\item \emph{Constructors.} Suppose
$t=c(t_1,\dots,t_n)$ and the last rule is the constructor rule for
$c:s_1\times\cdots\times s_n\to s$. By induction,
$\denote{t_i}_{\mathfrak M,\rho}\ttin\denote{s_i}_{\mathfrak M}$ for every
$i$. Since $\mathfrak M(c)$ is a function
$\denote{s_1}_{\mathfrak M}\times\cdots\times
\denote{s_n}_{\mathfrak M}\to\denote{s}_{\mathfrak M}$,
\[
\denote{c(t_1,\dots,t_n)}_{\mathfrak M,\rho}
=\mathfrak M(c)\bigl(\denote{t_1}_{\mathfrak M,\rho},\dots,
\denote{t_n}_{\mathfrak M,\rho}\bigr)
\ttin\denote{s}_{\mathfrak M}.
\]
\item \emph{Membership.} If the last rule concludes $t\ttin X$ from
premises whose interpretations hold, and the rule itself is valid in
$\mathfrak M$, then the defining relation
$\denote{\ttin}_{\mathfrak M}$ gives
\[
\mathfrak M,\rho\models t\ttin X.
\]
\item \emph{Applicability and equality.} The same argument applies to the
relations $\denote{\sim}_{\mathfrak M}$ and
$\denote{\equiv}_{\mathfrak M}$: the induction hypotheses validate the
premises, and validity of the rule in $\mathfrak M$ validates the
conclusion.
\end{enumerate}
Thus every derivable typing judgment has a denotation in the declared sort,
and every derivable membership, applicability, or equality judgment holds
in $\mathfrak M$.
\end{proof}

\begin{rem}[Scope of the soundness theorem]\label{rem.formal.soundness-scope}
Theorem \ref{thm.formal.soundness} is conditional on the interpretation
$\mathfrak M$ and on the validity in $\mathfrak M$ of the additional
membership, applicability, and equality rules. It is not a model-existence
or consistency theorem for the full AF axioms.
\end{rem}

\section{The Classical Tagged-Set Model and Relative Consistency}\label{section.tagged-model}

This section constructs the \emph{classical, non-intuitionistic}
tagged-set model of $\mathsf{AF}^{\mathrm{tag}}_\omega$. The metatheory is
ZFC with a sequence of Grothendieck universes
$\mathcal U_0\in\mathcal U_1\in\cdots$, and the model uses the Boolean regime
$\Dec(X)=\Pow(X)$. The construction does not give an intuitionistic model.
It also presents an auxiliary Henkin-style structure, which is likewise
classical and serves only as a sanity check for the free-attribution and
graph clauses: its unrestricted $\Pow(E)$ collection sort does not satisfy
the typed universe and power-collection clauses, so it is not used in the
relative-consistency theorem.

\begin{rem}[Why Naive Payload-Only Semantics Fails and How Typed Tree-Tags Resolve It]\label{rem.typed-tags}
A naive set-theoretic interpretation that represents an entity solely by an unstructured pair $(\text{tag}, \text{payload}) \ttin V_{\kappa}$ and tests membership $z \ttin X$ solely via $\text{payload}(z) \ttin \text{payload}(X)$ fails for two instructive reasons:
\begin{enumerate}
    \item \emph{Transfinite vs.\ finite stratification:} Because $\Univ$ is closed under $\Nat$-indexed unions $\Union(F[k], k \ttin \Nat)$ (Definition \ref{defn.2.26}(5)), iterating function-space formation $X_0 \ttdefeq \Unit[0]$, $X_{k+1} \ttdefeq \Mor(X_k, X_k)$ produces a collection $\Union(X_k, k \ttin \Nat)$ of ordinal rank $\ge \omega$; this is why Axiom (Dependency) formulates stratification via well-founded dependency $\prec$ rather than a finite $\Nat$-valued rank.
    \item \emph{Signature-confined membership:} The null morphisms $\mtt{nill}[B_0]: \Empty \to B_0$ and $\mtt{nill}[B_1]: \Empty \to B_1$ for $B_0 \ttneq B_1$ share the exact same empty graph $\emptyset$, yet $\mtt{nill}[B_1] \ttnotin \Mor(\Empty, B_0)$ by Definition \ref{defn.2.7}(3). Thus collections in the model must carry an explicit confinement sort tag $\tau$ (`pure`, `mor`, `map`, `frame`, `class`) so that membership in signature-confined collections inspects both the unpeeled domain/codomain attributions and the underlying graph.
\end{enumerate}
The construction below gives the tagged-payload model and its full relative-consistency proof.
\end{rem}

\subsection{An auxiliary classical sort-separated fragment}\label{subsection.tagged.auxiliary}

\begin{defn}[Auxiliary sort-separated model]\label{defn.formal.henkin-model}
Let the entity domain be a disjoint tagged union $E=E_{\mathrm{atom}}\amalg E_{\mathrm{num}}\amalg E_{\mathrm{attr}}$, where $E_{\mathrm{atom}}$ contains two distinct truth-value atoms, a null atom, and additional primitive atoms, $E_{\mathrm{num}}=\{\mathbf N(n):n\in\mathbb N\}$, and $E_{\mathrm{attr}}$ is the set of finite ordered binary trees with leaves in $E_{\mathrm{atom}}\amalg E_{\mathrm{num}}$. Interpret $\mathsf{True},\mathsf{False}$ by the two truth-value atoms, $\mathsf{Null}$ by the null atom, and $0$ by $\mathbf N(0)$. Let the root map be the leftmost-leaf retraction $\can$ defined below, and let
\[
\mathsf{succ}(\mathbf N(n))=\mathbf N(n+1),\qquad
\mathsf{succ}(e)=\mathsf{Null}\quad(e\notin\{\mathbf N(n):n\in\mathbb N\}).
\]
Interpret attribution on all of $E^2$ by the tagged binary-tree constructor $\mathbf A(e,a)$; its image is disjoint from the atom and numeral tags and it is injective. The attribution-generated subdomain is exactly the finite-tree subclass, while the whole entity domain also contains primitive atoms. Interpret the collection sort by $\Pow(E)$, with membership actual set membership; interpret $\mathsf{Empty}$, $\mathsf{Bool}$, and $\mathsf{Nat}$ by $\varnothing$, the set of the two truth-value atoms, and $\{\mathbf N(n):n\in\mathbb N\}$. Set $\mathsf{Unit}(e)=\{e\}$, the literal singleton, where $\can$ repeatedly takes the first component of an attribution tree and leaves primitive atoms and numerals fixed. Interpret union and intersection to set union/intersection, $\mathsf{Pow}(X)=\Pow(X)$, $\mathsf{Comp}(X,Y)=X\setminus Y$, and $\mathsf{AttrColl}(X,a)=X$. Interpret $\mathsf{Graph}$ as $\Pow(\Prod(E,E))$. Thus singleton membership is literal identity, while this auxiliary model still lacks the typed descriptor, power and universe clauses.

Interpret a process as a partial-function graph $G\subseteq E\times E$; its domain is $\{x:\exists y\,(x,y)\in G\}$. The refined type $\mathsf{Proc}(X,Y)$ means that the domain is contained in $X$ and the range in $Y$. Application returns the unique second coordinate when the graph is defined and the null atom $\mathsf{Null}$ otherwise, making the raw operation total. The graph constructors are interpreted by $\mathsf{EmptyGraph}=\varnothing$, $\mathsf{Pair}(x,y)=\{(x,y)\}$, and $\mathsf{GraphUnion}(G,H)=G\cup H$. Identity is the identity graph on $X$, $\mathsf{nill}$ is the empty graph, composition is relational composition in the order fixed by the manuscript, and restriction is graph restriction to the indicated collection. The total raw operation $\mathsf{const}(X,Y,a)$ returns the process that is constantly $a$ when $a\in Y$, and the null process on $X$ otherwise; typing rules require the former case. Its raw evaluator stores and returns the exact value $a$, while its normalized graph stores only $\operatorname{key}_Y(a)$. $\mathsf{AttrProc}(p,a)$ has the same graph as $p$. For a typed family of pairwise agreeing partial functions, Glue is union of graphs: agreement makes the union functional, and its domain is exactly the union of the domains. The total raw term $\mathsf{graph}(X,Y,G)$ returns $G$ when it is a partial function with domain in $X$ and range in $Y$, and the empty graph otherwise; its refined typing premise rules out the fallback case.
\end{defn}

\begin{thm}[Consistency of the Auxiliary Sort-Separated Fragment]\label{thm.formal.core-consistency}
Let $\mathsf F_0$ be the sort-separated fragment generated by the following
clauses:
\begin{enumerate}
\item the raw formation rules, omitting unifying inclusion coercions and
typed descriptor refinements;
\item extensional collection membership for $\mathsf{Empty}$,
$\mathsf{Bool}$, $\mathsf{Nat}$, $\mathsf{Unit}$, $\mathsf{Union}$,
$\mathsf{Inter}$, $\mathsf{Comp}$, and $\mathsf{AttrColl}$;
\item the typed partial-function clauses for $\mathsf{nill}$, identity,
composition, restriction, and application, with Glue read as an external
set-indexed union rule on graphs;
\item attribution congruence, injectivity, disjointness, and finite
decomposition on the attribution-generated subclass.
\end{enumerate}
Interpret $\mathsf{Comp}(X,Y)$ as relative complement $X\setminus Y$. Then
the structure $\mathfrak M_H$ of Definition \ref{defn.formal.henkin-model}
satisfies every clause of $\mathsf F_0$. Hence
\[
\operatorname{Con}(\mathrm{ZF})\text{ implies }
\operatorname{Con}(\mathsf F_0).
\]
\end{thm}
\begin{proof}
Write $E=E_{\mathrm{atom}}\amalg E_{\mathrm{num}}\amalg E_{\mathrm{attr}}$
and $M_H=(E,\Pow(E),\ldots)$ for the structure of Definition
\ref{defn.formal.henkin-model}.
\begin{enumerate}
\item \emph{Collections.} For $X\in\Pow(E)$, the clauses
$x\in\varnothing$, $x\in X\cup Y$, $x\in X\cap Y$, and
$x\in X\setminus Y$ are the corresponding set-theoretic biconditionals. The equations
$\mathsf{Unit}(e)=\{e\}$ and
$\mathsf{AttrColl}(X,a)=X$ give the stated membership rules.
\item \emph{Attribution.} The map $(e,a)\mapsto\mathbf A(e,a)$ is injective
because $\mathbf A$ is a tagged binary-tree constructor, and its root label
is disjoint from the atom and numeral labels. Hence
\[
\mathbf A(e,a)=\mathbf A(e',a')\text{ if and only if }(e,a)=(e',a'),\qquad
\mathbf A(e,a)\neq z\quad(z\in E_{\mathrm{atom}}\amalg E_{\mathrm{num}}).
\]
Literal tree equality is a congruence, which gives the attribution
congruence and finite decomposition clauses.
\item \emph{Processes.} A process is a partial-function graph
$G\subseteq E\times E$. Its domain
$\{x:\exists y\,(x,y)\in G\}$ is a set, application returns the unique
second coordinate when defined and $\mathsf{Null}$ otherwise, and
relational composition and graph restriction preserve partial
functionality. Thus the typed clauses for $\mathsf{nill}$, identity,
composition, restriction, and application hold. For a pairwise compatible
family $(G_i)_{i\in I}$,
\[
(x,y)\in G_i\ \text{and}\ (x,z)\in G_j
\ \text{ implies }\ y=z,
\]
so $\bigcup_iG_i$ is a partial function and is the least graph extending
all $G_i$. This is the external Glue rule; no choice function is used. It is a
first-order schema whose instances are verified uniformly in ZF, so schema
soundness applies in place of a single finitary axiom.
\end{enumerate}
Soundness of many-sorted first-order logic now gives
$\operatorname{Con}(\mathrm{ZF})\text{ implies }\operatorname{Con}(\mathsf F_0)$.
The argument does not interpret the typed descriptor refinements, the
universe hierarchy, or the AF axioms excluded from $\mathsf F_0$.
\end{proof}

\subsection{The classical well-founded tagged-set model}\label{subsection.tagged.model}

\begin{defn}[Well-Founded Tagged-Set Model]\label{defn.formal.tag-model}
Assume ZFC, a strictly increasing sequence of strongly inaccessible
cardinals $(\kappa_n)_{n\in\mathbb N}$, and a strongly inaccessible
$\lambda>\sup_n\kappa_n$; put $\mathcal U_n=V_{\kappa_n}$ and
$E=\{e\in V_\lambda:e\text{ is a well-formed entity code}\}$. This is a
set, but its collection of all elements is not an AF collection code in
$E$. Write $E_n=E\cap V_{\kappa_n}$, and set $\mathsf{Ent}_n\ttdefeq E_n$.
Let $\mathsf{Coll}_n$ be the subset of $E_n$ consisting of collection codes
whose support is an admissible realized-key set at level $n$, let
$\mathsf{Proc}_n$ be the subset of process codes in $E_n$, and let
$\mathsf{Graph}_n$ be the subset of graph codes in $E_n$. A code lies in
$\mathsf{Coll}\cap\mathsf{Proc}$ when it carries both a collection stamp and
a process stamp. A code is a pair
$e=(\tau_e,p_e)$ with payload
$p_e=(s_e,d_e)$ and a tag code $\tau_e$. Tags are generated by a bare
constructor tag $\mathsf{bare}(s)$, an attribution tag
$\mathsf{att}(e,a)$, and an auxiliary realization tag
$\mathsf{rep}(\sigma,k,b)$ used only by the canonical realization maps below; here
$\sigma$ is the descriptor, $b$ is the structural base entity and $k$ the full operative key stored by
the realization. All tuples use fixed, pairwise disjoint set-theoretic
tags. The realization tag is not an attribution constructor and has no
Attr-1 unpeeling clause. For every entity $e$, define
\[
\can(e)=(\mathsf{bare}(s_e),p_e),\qquad
e\ttcolons a=(\mathsf{att}(e,a),p_e).
\]
Thus literal set equality interprets primitive identity, attribution is
injective and constructor-disjoint, and attribution preserves the complete
payload and sort. The tag projections unpeel exactly to $e,a$. Each
attribution tag is finite; payload data may have arbitrary well-founded
rank below the relevant $\kappa_n$.
The raw $\mathsf{unattr}_i$ symbols are structural partial functions on
tag codes, not globally applicable processes. On an ordinary
$\mathsf{att}$ tag they return its two immediate components. On a
realization tag $\mathsf{rep}(\sigma,k,b)$ they return the corresponding immediate
unpeeling of the structural base $b$; this is not an Attr-1 equation because
the realization tag is not an attribution constructor. Their restrictions
to any bounded Frame/Object descriptor are graph-coded morphisms, and their
outputs are lower-rank components of the base.

The clauses below first form a larger domain of raw precodes without using
collection membership. Formally, let \(P\) be the least set containing the
base atoms, numerals, and bounded graph codes and closed under descriptor
shells, bounded support payloads, evaluation-rule codes, attribution
wrappers, and realization wrappers; then \(E\subseteq P\) is the subset of
well-formed precodes. Equivalently, \(P\) is generated by the grammar
\[
P::=\mathsf{bare}(s)\mid\mathsf{att}(p,q)\mid\mathsf{rep}(\sigma,k,p)
\mid\langle p,q\rangle\mid\mathsf{code}_c(\vec p),
\]
where \(s\) ranges over the sort/payload stamps, \(c\) over the bounded
constructor codes, and \(\vec p\) over finite tuples of precodes. The
well-formed entity set \(E\) is the least subset of \(P\) satisfying:
\begin{enumerate}[label=(E\arabic*)]
\item primitive atoms and numerals lie in \(E\);
\item every bounded graph code lies in \(E\);
\item a descriptor shell lies in \(E\) when its support is an admissible
realized-key set;
\item an attribution wrapper $\mathsf{att}(e,a)$ lies in \(E\) when
\(e,a\in E\);
\item a realization wrapper $\mathsf{rep}(\sigma,k,b)$ lies in \(E\) when
\(\sigma,k,b\in E\);
\item a coherent profile table lies in \(E\) when all of its entries lie
in \(E\).
\end{enumerate}
Base atoms, numerals and bounded graph codes are available initially;
descriptor shells, arbitrary bounded support payloads, evaluation-rule
codes, attribution wrappers and realization wrappers are then added by
bounded set operations. Keys and normal forms are evaluated on this precode domain by
structural recursion. The entity domain $E$ retains these precodes, while
$\mathsf{Coll}_n$ contains only codes whose support is an admissible
realized-key set at level $n$; unused invalid collection shells have no typed
membership role. Consequently later support calculations do not change any
precode: every output support used below is already available as a bounded
set, and its collection shell is present in $E$. This two-stage presentation
avoids defining an entity domain circularly in terms of completed membership.

The collection-descriptor language is generated by finite well-founded
codes:
\[
\begin{aligned}
\sigma ::= {}&\mathsf{Pure}_n\mid\mathsf{Exact}(S)\mid
\mathsf{Pow}(X)\mid\mathsf{Sum}(X,Y)\mid
\mathsf{Coprod}(F)\mid\mathsf{Profile}(F,\varphi)\\
&\mid\mathsf{Prod}(F)\mid\mathsf{Mor}(X,Y)\mid\mathsf{Map}(X,Y)\\
&\mid\mathsf{Rel}(X,n)\mid\mathsf{Universe}(n)\\
&\mid\mathsf{Frame}(O,\mathsf{Sig})\mid
\mathsf{Class}(O,\mathsf{Sig},\mathsf{Ax}).
\end{aligned}
\]
Here each collection parameter, family $F$, relation $R$, object carrier
$O$, signature $\mathsf{Sig}$ and axiom family $\mathsf{Ax}$ is an already
formed code in a named universe level. Dependent entries may refer only to
earlier telescope fields. A descriptor may not refer to the collection or
class it is currently defining. These are the only
entity-equality descriptors admitted by $\mathsf{AF}^{\mathrm{tag}}_\omega$;
in particular, $\mathsf{Pow}(X)$ always has a bounded argument $X$ and
there is no descriptor for all subsets of a proper class. The descriptor
$\mathsf{Exact}(S)$ is allowed only for an already bounded set $S$ of entity
codes and uses literal code identity; primitive identity is never extended
to a collection of all entities.

\medskip
\noindent\textbf{Typed collection carriers and membership.}
A descriptor interpretation consists of a set $K_\sigma$ of normalized key
codes, a key map $q_\sigma:E\rightharpoonup K_\sigma$, and a realization
map $r_\sigma:K_\sigma\to E$. Write $e\simeq_\sigma e'$ for
$q_\sigma(e)=q_\sigma(e')$ when both keys are defined. These data are formed
recursively together with the following invariants:
\begin{enumerate}
\item[(K1)] $q_\sigma(r_\sigma(k))=k$ for every $k\in K_\sigma$; thus
$q_\sigma(e)=q_\sigma(e')$ exactly when $e\simeq_\sigma e'$.
\item[(K2)] \emph{Level coherence.} If $\sigma$ and $k$ lie in
$\mathcal U_n$, then $r_\sigma(k)\in E_n$ and
$q_\sigma(r_\sigma(k))=k$. Realization is stable under promotion, and
whenever $q_\sigma(e)$ is defined, its formation uses only a bounded support
operation on $e$ and $\sigma$.
\item[(K3)] \emph{Payload faithfulness.} A key for a collection retains its
canonical collection payload as a side component; a key for a typed process
retains its normalized process graph. Consequently
\[
\operatorname{rank}(\operatorname{payload}(r_\sigma(k)))
<\operatorname{rank}(k)
\]
for every non-atomic $k\in K_\sigma$. Raw noncanonical process codes need
not satisfy the corresponding raw-rank inequality, but their canonical graph
codes do.
\end{enumerate}
Concretely, the recursive clauses below first define a bare key
$\bar q_\sigma(e)$. The operative key is
$q_\sigma(e)=(\bar q_\sigma(e),\nu_\sigma(e))$, where the stamp has two
independent slots,
\[
\nu_\sigma(e)=
\bigl(\nu_{\mathrm{coll}}(e),\nu_{\mathrm{proc}}(e)\bigr).
\]
The first slot is the canonical collection payload when $e$ is a collection
(and is neutral otherwise), while the second is the normalized process graph
when $e$ is a process (and is neutral otherwise). Thus an entity in
$\mathsf{Coll}\cap\mathsf{Proc}$ carries both slots; no case split can lose
its graph. Realizations use the full operative key and reconstruct both
stamp slots, so adjoining stamps adds no new extensional identifications.
To keep
notation readable, the clauses below often exhibit only the bare component
of a key; every displayed key and support operation is understood with the
corresponding stamps adjoined.

Every realization other than $\mathsf{Pure}$ and $\mathsf{Exact}$ is read
through the canonical wrapper
\[
r_\sigma(k)=\mathsf{rep}(\sigma,k,b_\sigma(\bar k)),
\]
where $b_\sigma(\bar k)$ is the structural entity described in the
corresponding bullet (the bare collection, canonical section, lookup
process, rebuilt frame, and so on). The structural projections of the
wrapper read $b_\sigma(\bar k)$, while $q_\sigma$ reads back the stored
full key:
\[
q_\sigma(\mathsf{rep}(\sigma,k,b))=k.
\]
Its two stamp slots are precisely those in $k$; the base $b$ is chosen with
the same canonical collection payload and normalized process graph. Thus
the wrapper has the same collection/process stamps as the intended
realizer. This is a model-level canonicalization device, not an AF process
or attribution constructor. It makes (K1)--(K3) literal identities and
does not require selecting a representative externally. For
$\mathsf{Pure}$ and $\mathsf{Exact}$ one sets
$r_\sigma(k)=\bar k$ and uses the root/literal entity directly. Profile
realizations use the whole-entity normalizer described below, followed by
the same wrapper convention.
No open descriptor is realized on a proper class: the global $K_\sigma$ is a
set in the metatheory, and only its level-bounded subsets are used. In
particular, the level-$n$ pure fragment consists of root keys in $E_n$ and
has a realization in $E_n$ by (K2). For each collection instance $X$ at
level $n$, its support is a set $S_X\subseteq K_\sigma$ in $\mathcal U_n$.
The collection entity has payload $(\mathsf{coll},\sigma,S_X)$.
The global $\Empty$ uses a distinguished pure descriptor and empty support;
the typed empty $\Empty_X=(\mathsf{coll},\sigma_X,\varnothing)$ is
descriptor-specific and is formed by $\Compl(X,X)$.
Interpret membership by
\[
e\in X \quad\text{if and only if}\quad
q_\sigma(e)\text{ is defined and }q_\sigma(e)\in S_X.
\tag{M}
\]
For a cross-level judgment, promote both codes to a common named level via
the inclusion maps; (K2) makes realization and membership stable under this
promotion. Thus a higher attribution of a lower-level member is still tested
by the same key, while no collection code quantifies over an untyped proper
class.

In this model, $A\ttle X$ requires identical entity descriptors and
$S_A\subseteq S_X$. This is equivalent to extensional inclusion together
with saturation of $A$ under the common key equality. In particular,
$\Empty_X=\Compl(X,X)$ has the same descriptor as $X$ and empty support, and
$\Unit[a]$ has the same descriptor and support
$\{\operatorname{key}_X(a)\}$ when $a\in X$; the unindexed $\Unit[a]$ is the
exact singleton with support $\{a\}$. For a pure descriptor,
$\bar q_\sigma(e)=\can(e)$ and $r_\sigma(k)=\bar k$ on canonical root-key
cores; for $\mathsf{Exact}(S)$, the bare key is $e$ exactly for $e\in S$ and
realization returns that literal code. Collection extensional equality at level $n$ is equality of
the displayed membership predicates on $E_n$. By (K2), two collections with
a common descriptor are therefore extensionally equal exactly when their
supports are equal; cross-descriptor equality remains the corresponding raw
membership biconditional.

The remaining recursive clauses are as follows.
\begin{itemize}
\item For $\mathsf{Pow}(X)$, a collection $A$ is admissible exactly when it
has descriptor $\sigma_X$ and $S_A\subseteq S_X$; its key is
$(\mathsf{powkey},(\mathsf{coll},\sigma_X,S_A))$ and its realization is the
bare collection code carrying that payload. Thus
\[
S_{\Pow(X)}=\{(\mathsf{powkey},(\mathsf{coll},\sigma_X,T)):
T\subseteq S_X\}.
\]
\item For $\mathsf{Prod}(F)$, the key is the dependent tuple of component
keys; its realization is the canonical section having the componentwise
realizations as values. For a coproduct, the key is a tagged pair of an
index key and a component key, and realization applies the corresponding
injection to the component realizations.
\item For $\mathsf{Mor}(X,Y)$ and $\mathsf{Map}(X,Y)$, the key is the total
or partial graph on $S_X$ with values in $S_Y$, together with normalized
source/target data. Its realization is the canonical graph evaluator
$\mathsf{proc}(G)$ defined below. For $\mathsf{Rel}(X,n)$, the key is a
subset of $S_X^n$ and its realization is the corresponding characteristic
predicate.
\item For $\mathsf{Frame}$ and $\mathsf{Class}$, the key is the recursively
normalized tuple of base, attribute and property keys. A class key requires
the property-family key to equal that of $\mathsf{Ax}[X]$, the attribute
tuple to satisfy the bounded signature, and every axiom value to be
canonically true. Realization rebuilds the outer attribution layers around
the recursively realized fields; base extensionality of the signature and
axiom schemes makes this preserve conformance and class membership.
\item For $\mathsf{Universe}(n)$, if $\can(C)$ is a well-formed collection
code in $E_n$, the key of $C$ is
$(\mathsf{univkey},n,\can(C))$ and its realization is $\can(C)$. The
support of $\Univ_n$ contains exactly these keys for canonical well-formed
collection codes in $E_n$. Thus an arbitrarily annotated representative of a
level-$n$ collection has that same universe key even when its raw attribution
code is not itself in $E_n$.
\end{itemize}
A quotient has no new entity descriptor: $\Quot(X,R)$ is the subcollection
of $\Pow(X)$ whose keys are the $\mathsf{Pow}(X)$-keys of $R$-classes. Thus
its descriptor is exactly $\mathsf{Pow}(X)$, as required by
$\Quot(X,R)\in\Part(X)\leq\Pow(\Pow(X))$. Process equality on a declared
source is equality of normalized output graphs, and object equality is
componentwise equality of the normalized frame fields. Collections and
processes are overlapping subsorts of this same entity-code domain.

Profile realizations use a single dependency-sensitive normalizer, not
independently selected representatives for the coordinates. For a bounded
family $F$ and an entity $e$, evaluate its profile and normalize the whole
entity by simultaneous recursion on the finite attribution spine and on the
nested process, collection and telescope codes. During evaluation, mark each
subcode as \emph{intensional} if some $q_{\sigma_i}$ reads its literal code or
payload, and as \emph{extensional} if it is used only through a normalized
key. Rebuild an $\mathsf{att}$ node by recursing into the two components and
retaining every structural layer required by $F$. Intensional subcodes are
left unchanged; extensional subcodes are replaced by their canonical payload
or lookup evaluator computed from their keys. Unused nonstructural metadata
is root-normalized only when no intensional key reads it. Ordinary unpeeling
and all structural projections are defined by the same recursion, so they
remain coherent on the rebuilt entity.

The marking discipline is essential. An $\mathsf{Exact}$ key reads the entire
entity, hence marks all its subcodes intensional and forces full retention. A
$\mathsf{Pure}$ key reads its root payload, hence forces retention of that
payload (including its evaluator) but generally allows unrelated annotation
metadata to be discarded. A morphism key reads only the normalized graph,
hence permits replacement by the lookup evaluator. Define
$q_{\mathsf{Profile}(F,\varphi)}$ by simultaneous recursion with the
normalizer $N_F$, with side condition $\varphi$.

Consequently,
$q_{\mathsf{Profile}(F,\varphi)}(N_F(e))
=q_{\mathsf{Profile}(F,\varphi)}(e)$ whenever the latter satisfies
$\varphi$, and every structural projection used by a component descriptor has
the same normalized value on $N_F(e)$. Two coordinates having the same
descriptor necessarily report the same key, because both are computed by the
same function $q_{\sigma_i}$ on the same entity. Moreover, every raw subcode
retained by $N_F(e)$ is a component of the profile $p$ or of $F$; every
replacement is formed by bounded support operations from $p$ and $F$.
Therefore, if $F,\varphi,p$ lie in $\mathcal U_n$, then
$N_F(e)\in E_n$. This is the level-coherence witness used below.
\subsection{Classical descriptor realization and profile normalization}\label{subsection.tagged.profile}

\begin{lem}[Whole-entity profile normalization]
\label{lem.formal.profile-normalization}
Let $F=(\sigma_i)_{i\in I}$ be a bounded descriptor family and let $e\in E$
have a defined profile $p=q_{\mathsf{Profile}(F,\varphi)}(e)$ satisfying
$\varphi$. Assume no two distinct descriptors in $F$ read the same position;
the general mixed-reader case is handled by the simultaneous normalizer of
the construction below. The normalizer $N_F(e)$ satisfies:
\begin{enumerate}
\item $q_{\sigma_i}(N_F(e))=q_{\sigma_i}(e)$ for every $i\in I$, and the
structural projections of $N_F(e)$ and $e$ agree;
\item $q_{\mathsf{Profile}(F,\varphi)}(N_F(e))=p$;
\item if $F,\varphi,p\in\mathcal U_n$, then $N_F(e)\in E_n$.
\end{enumerate}
\end{lem}
\begin{proof}
Proceed by induction on the pair
$(\operatorname{rank}(e),\operatorname{depth}(F))$, ordered lexicographically.
At every subcode $x$ of $e$, the normalizer applies exactly one of the
following operations:
\[
N_F(x)=x
\qquad\text{or}\qquad
N_F(x)=r_{\sigma}(q_{\sigma}(x))
\]
for a descriptor $\sigma$ read at that position. The first case is chosen
when some component key reads $x$ intensionally; the second when the
component key reads only the canonical payload or graph.

For the first case, all keys and structural projections are unchanged. For
the second case, the realization identity of (K1) gives
\[
q_{\sigma}(r_{\sigma}(q_{\sigma}(x)))=q_{\sigma}(x).
\]
The same identity holds for every other coordinate descriptor read at the
same position, because two coordinates with the same descriptor evaluate
the same key map. Structural projections agree because $r_{\sigma}$ stores
the complete canonical payload and graph required by $\sigma$.

Rebuilding an attribution node yields
\[
N_F(x\ttcolons a)=N_F(x)\ttcolons N_F(a),
\]
and the induction hypothesis applied to the two components gives the same
coordinate keys and structural projections at the rebuilt node. A process
node is treated similarly: a graph-only key replaces the evaluator by its
lookup code, while an intensional key retains the stored evaluator. The two
stamp slots are copied verbatim. This proves items (1) and (2).

For item (3), each retained subcode is a component of the profile $p$ or
of $F$, hence lies in $\mathcal U_n$. Each replacement
$r_{\sigma}(q_{\sigma}(x))$ is formed by the bounded support operations
defining $r_{\sigma}$, so it also lies in $\mathcal U_n$. The rebuilt code is obtained from these data by finitely many
pairing and tagging operations, hence lies in $E_n$ by (K2). This closes
the induction.
\end{proof}

\begin{lem}[Mixed-Reader Profile Normalization]
\label{lem.formal.profile-normalization-mixed}
Let \(F=(\sigma_i)_{i\in I}\) be a bounded descriptor family equipped with a
coherent profile table: for every position \(x\) occurring in \(e\)
and every tuple of keys \((k_i)_{i\in J}\) read at \(x\), some code
\(r_J\) satisfies \(q_{\sigma_i}(r_J)=k_i\) for all \(i\in J\); moreover,
whenever \(x\) and the tuple \((k_i)\) lie in \(\mathcal U_n\), the witness
\(r_J\) may be chosen in \(E_n\). Let \(e\in E\) have a defined profile
\(p=q_{\mathsf{Profile}(F,\varphi)}(e)\) satisfying \(\varphi\). Then the
normalizer \(N_F(e)\) satisfies:
\begin{enumerate}
\item \(q_{\sigma_i}(N_F(e))=q_{\sigma_i}(e)\) for every \(i\in I\), and
the structural projections of \(N_F(e)\) and \(e\) agree;
\item \(q_{\mathsf{Profile}(F,\varphi)}(N_F(e))=p\);
\item if \(F,\varphi,p\in\mathcal U_n\), then \(N_F(e)\in E_n\).
\end{enumerate}
\end{lem}
\begin{proof}
Proceed by simultaneous recursion on the well-founded subcode relation
generated by \(e\) and the entries of the profile table. At a position \(x\)
read by a set \(J\) of descriptors, if some reader is intensional, retain
the literal code \(x\); then every key at that position, and every
structural projection used by \(F\), is unchanged. If all readers are
extensional, the coherent table supplies a code \(r_J\) with
\(q_{\sigma_i}(r_J)=q_{\sigma_i}(x)\) for all \(i\in J\); replace \(x\) by
\(r_J\). The realization identities give the same coordinate keys at the
replaced position. Positions read by no descriptor are retained.
Rebuilding attribution and process nodes componentwise preserves the
remaining projections. The recursion terminates because the subcode
relation is well founded, and the profile key is computed from the
coordinate keys and \(\varphi\), so item (2) follows from item (1) and the
definition of \(q_{\mathsf{Profile}(F,\varphi)}\). For item (3), each
retained subcode is a component of the profile \(p\) or of \(F\), and each
replacement is formed by the bounded support operations defining \(r_J\);
the level coherence of the table and the hypotheses
\(F,\varphi,p\in\mathcal U_n\) put every retained subcode and every
replacement in \(E_n\). The rebuilt code is obtained by finitely
many pairing and tagging operations, hence lies in \(E_n\) by (K2).
\end{proof}

\begin{rem}[Status of the coherent profile table]
The coherent profile table is data of a realized profile descriptor. In the
tagged model its entries are read from the least witness \(e_p\) chosen
before normalization; the normalizer then selects the structural base. In an
arbitrary AF-admissible topos the table is supplied by the interpretation of
the profile constructor and is part of the environment's profile objects.
The lemma does not assert that such a table exists for an arbitrary family
\(F\).
\end{rem}

\begin{cor}[Least-witness profile tables]\label{cor.formal.profile-table-least}
In the tagged model, let \(F=(\sigma_i)_{i\in I}\) be a bounded descriptor
family and let \(p\in S_{\mathsf{Profile}(F,\varphi)}\). Let \(e_p\) be the
least witness of \(p\) in \(E_{n(p)}\). For every structural position \(x\)
of \(e_p\) and every set \(J\) of readers at \(x\), put \(r_J\ttdefeq x\).
Then this assignment is a coherent, level-coherent profile table for
\(e_p\), and the identity normalizer \(N_F(e_p)\ttdefeq e_p\) satisfies the
three conclusions of Lemma \ref{lem.formal.profile-normalization-mixed}.
Consequently the profile realization used in this model requires no
additional coherence assumption beyond the least-witness choice.
\end{cor}
\begin{proof}
By construction \(e_p\in E_{n(p)}\) and
\(q_{\mathsf{Profile}(F,\varphi)}(e_p)=p\). The identity preserves every
\(q_{\sigma_i}\) and every structural projection. At a position \(x\), the
code \(r_J=x\) satisfies \(q_{\sigma_i}(r_J)=q_{\sigma_i}(x)\) for all
\(i\in J\); if \(x\) and the keys lie in \(\mathcal U_n\), then \(x\in E_n\)
by the closure clauses defining \(E\). Thus the table is coherent and
level-coherent. The identity normalizer preserves the profile key and, by
cumulativity of the \(E_n\), lies in \(E_n\) whenever \(F,\varphi,p\in
\mathcal U_n\). This proves the three conclusions.
\end{proof}

\medskip
\noindent\textbf{Setoid and constructor clauses.}
The descriptors and their normal forms are defined by well-founded
recursion on their finite constructor/type codes. The base descriptor uses
root keys. A power-collection key is a tagged code of the source descriptor
and a subset of its support. Product keys are dependent tuples; coproduct
keys are tagged tuples. Quotient keys are simply the corresponding power
keys in $\mathsf{Pow}(X)$. If a bounded family
$F=(X_i=(\sigma_i,S_i))_{i\in I}$ has mixed descriptors, put
\[
\widehat q_i(e)=
\begin{cases}
q_{\sigma_i}(e),&q_{\sigma_i}(e)\text{ is defined and lies in }S_i,\\
\bot_i,&\text{otherwise},
\end{cases}
\qquad
q_{\mathsf{Profile}(F,\varphi)}(e)
  =(\widehat q_i(e))_{i\in I}.
\]
The key is defined only when this profile satisfies $\varphi$. Here the
$\bot_i$ are fresh tagged bottom keys. For $\Union(F)$, $\varphi$
selects profiles with at least one nonbottom coordinate; for a nonempty
heterogeneous $\Inter(F)$, it selects profiles with every coordinate
nonbottom. Its support is defined directly as the image of the operative
profile key map:
\[
S_{\mathsf{Profile}(F,\varphi)}
 =\{\,q_{\mathsf{Profile}(F,\varphi)}(e):
   e\in E,\ q_{\mathsf{Profile}(F,\varphi)}(e)\text{ is defined and }
   \varphi(q_{\mathsf{Profile}(F,\varphi)}(e))\,\}.
\]
Thus an arbitrary profile in the separated product is not automatically
present. The bare component of each key lies in
$\prod_i(S_i\amalg\{\bot_i\})$, and the two stamp slots lie in
$\mathcal U_n$ whenever the source supports do; hence the whole support is
in $\mathcal U_n$ by Replacement and bounded separation. Membership remains
exactly the disjunction, respectively conjunction, of the input memberships
because that is precisely what the profile key records.

For realization, let $n(p)$ be the least named level containing
$F,\varphi,p$. Every $p$ in the displayed support has a witness $e\in E$,
and $N_F(e)$ is another witness in $E_{n(p)}$. Fix a well-order of $E$ and
one of each $E_n$. Let $e_p$ be the least witness in $E_{n(p)}$ and set
\[
r_{\mathsf{Profile}(F,\varphi)}(p)
 =\mathsf{rep}(\mathsf{Profile}(F,\varphi),\,p,\,N_F(e_p)).
\]
If no named $n(p)$ exists, use the least witness in $E$; residual codes are
never parameters of a formal AF constructor. The structural base
$N_F(e_p)$ is in $E_{n(p)}$, while the wrapper reads back $p$. This proves
(K1)--(K2) without asserting realization for unrealized profiles. The
well-order is a representation choice in ZFC, not an AF choice axiom, and
its restriction to a bounded support is an ordinary set of pairs by
Replacement.
When all inputs have one descriptor, use ordinary
union/intersection of supports instead; this preserves typed inclusions.
Complement is support difference for a typed subcollection. Agglutination
and co-agglutination are union and intersection of supports in their common
descriptor. No pushout of arbitrary setoids is presumed, and a mixed-profile
union or intersection need not be a typed subcollection of either operand.

Typed processes are bounded evaluator codes with canonical extensional
graphs. Their evaluation-rule codes form the inductive grammar
\[
\begin{aligned}
\rho ::= {}&\mathsf{lookup}_{D,\sigma}(G)\mid
\mathsf{identity}_D\mid\mathsf{constant}_{D,\sigma}(y)
\mid\mathsf{compose}(\rho_2,\rho_1)\\
&\mid\mathsf{restrict}(\rho,D')\mid\mathsf{rec}(y,s)
\mid\mathsf{glue}(\mathcal A)\mid\mathsf{rule}_c(\vec\rho,\vec a).
\end{aligned}
\]
Here $c$ ranges only over the named structural combinators in Formation Rule (F7) and
the exhaustive constructor inventory below: projection, pairing, copairing,
currying, uncurrying, transposition, singleton rectification, dependent
evaluation, Boolean operations, bounded quantifiers, equality/inclusion
tests and the listed graph operations. A code
$\mathsf{rule}_c$ is evaluated by the actual-output defining equation of $c$
in this paper, not by an unspecified metatheoretic choice. Symbols without
such an equation and such a code are not constructors of
$\mathsf{AF}^{\mathrm{tag}}_\omega$.

Application at an input $x$ in the natural domain first computes
$k=q_D(x)$ and then recursively evaluates $\rho$ on the actual entity $x$.
The base clauses are
\[
\begin{gathered}
R_{\mathsf{lookup}(G)}(x)=r_\sigma\bigl(G(k)\bigr),\qquad
R_{\mathsf{identity}}(x)=x,\qquad
R_{\mathsf{constant}(y)}(x)=y,\\
R_{\mathsf{compose}(\rho_2,\rho_1)}(x)
 =R_{\rho_2}(R_{\rho_1}(x)),\qquad
R_{\mathsf{restrict}(\rho,D')}(x)=R_\rho(x),
\end{gathered}
\]
where restriction is applicable only when $x\in D'$ and $\rho$ applies.
The stored natural domain of $\mathsf{restrict}(\rho,D')$ is the typed
intersection of $D$ and $D'$ when they share a descriptor; for different
descriptors it is the profile intersection (Definition \ref{defn.formal.tag-model}).
Its graph is the corresponding graph on the profile support, not literally a
subset of the original graph when the input descriptor changes. Recursion is evaluated on natural-number keys: at key $0$ it returns the
stored exact initial entity $y$, and at key $k+1$ it applies $s$ to the
recursively preceding output. Its graph is consequently independent of
annotations on the numeral input, while its value at the literal input $0$
is literally $y$. Glue has the dedicated actual-output clause
\[
O_x=\{R_h(x):h\in\mathcal A,\ h\sim x\},\qquad
R_{\mathsf{glue}(\mathcal A)}(x)=
\begin{cases}
c,&O_x=\{c\},\\
r_Y(k_x),&\text{otherwise},
\end{cases}
\]
where $k_x$ is the common value at $q_D(x)$ of the union of the normalized
graphs. Literal overlap compatibility makes $O_x$ a singleton, so the first
clause returns exactly the common intensional output. Under key-only
compatibility the second clause realizes the common output key, giving the
restriction equations in the typed output setoid. Replacement on the
bounded family forms $O_x$, and extracting the element of a singleton uses
no choice or selection of a covering index. Every structural production is
total precisely on its refined typed domain; outside that domain the raw
application operation returns its fixed default.

Each $\rho$ determines, by induction on its code, a single-valued output-key
graph $G_\rho$ on $S_D$: $G_\rho(k)$ is the output key obtained by applying
$\rho$ to $r_D(k)$. For lookup, identity, composition and common-descriptor restriction this
is respectively $G$, the diagonal, relational graph composition and graph
restriction; a mixed-descriptor restriction uses the profile graph obtained
by evaluating the same evaluator on profile representatives. For a constant
the graph is constant with value $q_\sigma(y)$. Structural induction on $G_\rho$ proves the coherence
condition
\[
q_{\operatorname{out}(\rho)}(R_\rho(x))
=G_\rho(q_D(x))
\]
on every actual input, hence key-extensionality. Replacement on the bounded
support $S_D$ constructs $G_\rho$; (K2) places all realizations used by a
lookup in the same declared level. Thus evaluation rule, graph, and tagged
process code lie in $\mathcal U_n$ whenever all their parameters do.

A process entity stores $(D,\operatorname{out}(\rho),\rho,G_\rho)$. For
$f:X\to Y$, $G_\rho$ is total on $S_X$ with values in $S_Y$; for a partial
map it is partial. The canonical process $\mathsf{proc}(G)$ is the lookup
code for $G$, and $\can_Y$ is the lookup code for the diagonal on $S_Y$.
Composition, restriction, constants, glue and all listed structural
constructors act on both the evaluation code and the normalized graph as
described above. In particular, Glue stores its compatible family and the
union of normalized graphs, and uses the singleton-or-realization evaluator
just defined; uniqueness follows from graph compatibility, not from
selecting a coverage index. Attribution leaves
the complete process payload unchanged and hence preserves evaluation,
applicability and normalized graphs. The null process is the lookup code for
the empty graph.
\subsection{Evaluator codes in the classical model}\label{subsection.tagged.evaluator}

\begin{lem}[Key-extensional closure of evaluator codes]
\label{lem.formal.evaluator-closure}
Let $\rho$ be a well-typed evaluation-rule code with input descriptor $D$
and output descriptor $C$, evaluator $R_\rho$, and normalized graph
$G_\rho:S_D\rightharpoonup S_C$. Then:
\begin{enumerate}
\item $G_\rho$ is single-valued, and for every $k\in S_D$, $G_\rho(k)$ is
defined exactly when $R_\rho(r_D(k))$ is defined; in that case
\[
q_C(R_\rho(r_D(k)))=G_\rho(k).
\]
\item $R_\rho$ is key-extensional:
\[
q_D(x)=q_D(x')\ \text{ implies }\
q_C(R_\rho(x))=q_C(R_\rho(x')),
\]
for $x,x'$ in the source domain of $\rho$, whenever both sides are defined.
\item If $D,C$ and all parameters of $\rho$ lie in $\mathcal U_n$, then
$G_\rho\in\mathcal U_n$ and the corresponding tagged process code lies in
$\mathcal U_n$.
\end{enumerate}
\end{lem}
\begin{proof}
Proceed by induction on the evaluator grammar.
\begin{enumerate}
\item \emph{Lookup, identity, constant.} For lookup, $G_\rho=G$ and
$R_\rho(x)=r_C(G(q_D(x)))$; hence (1) is the identity
$q_C(r_C(k))=k$ and (2) follows from $q_D(x)=q_D(x')$. For identity,
$G_\rho=\{(k,k):k\in S_D\}$ and $R_\rho(x)=x$. For a constant $y$,
$G_\rho(k)=q_C(y)$ for every $k\in S_D$ and $R_\rho(x)=y$. In all three
cases (3) follows from the bounded construction of $G_\rho$ and (K2).
\item \emph{Composition and restriction.} If
$\rho=\mathsf{compose}(\rho_2,\rho_1)$, then
\[
G_\rho=\{(k,G_{\rho_2}(G_{\rho_1}(k))):k\in S_D\},
\qquad
R_\rho(x)=R_{\rho_2}(R_{\rho_1}(x)).
\]
The induction hypotheses for $\rho_1,\rho_2$ give single-valuedness of
$G_\rho$ and
\[
q(R_\rho(x))=G_{\rho_2}(G_{\rho_1}(q_D(x)))=G_\rho(q_D(x)).
\]
Restriction is the restriction of $G_\rho$ to the declared subdescriptor;
all three properties are inherited.
\item \emph{Structural combinators.} Pairing, projection, copairing,
currying, uncurrying, transposition and rectification are interpreted by the
corresponding product, exponential and singleton/fiber operations. Their
graphs are the graphs of those operations on key supports, so (1)--(2)
follow from the universal properties of product, coproduct and exponential.
Boolean operations, bounded quantifiers, equality and support tests have
finite key codomains $\{0,1\}$, hence are single-valued and key-extensional.
\item \emph{Recursion.} On $\Nat$ the graph is defined by
\[
G_{\mathsf{rec}(y,s)}(0)=q(y),\qquad
G_{\mathsf{rec}(y,s)}(k+1)=q(s(r(G_{\mathsf{rec}(y,s)}(k)))),
\]
with the literal value $y$ stored at key $0$. Induction on $k$ proves (1)
and (2); (3) follows by Replacement on the natural-number support.
\item \emph{Glue.} For a compatible family $(\rho_i)_{i\in I}$,
\[
G_{\mathsf{glue}(\mathcal A)}(k)=k
\qquad
\bigl(k\in\Union(\operatorname{dom}G_{\rho_i},i\in I)\bigr).
\]
Compatibility ensures that the actual evaluator returns one coherent output
on this domain, so the normalized graph is single-valued and (2) holds.
The union graph lies in the level of the family by bounded Replacement and
union; the resulting process code is placed in the successor level when the
family itself is a stored parameter.
\end{enumerate}
Thus every production of the evaluator grammar satisfies (1)--(3).
\end{proof}

The raw term constructors are total functions, as required by ordinary
many-sorted first-order semantics. On ill-typed inputs they return fixed
default codes: raw application returns the null code
$\mathsf{Null}$ when the evaluator is undefined; raw successor
returns the bare numeral $\mathbf N(k+1)$ whenever
$\can(e)=\mathbf N(k)$, and returns $\mathsf{Null}$ when $e$ has no numeral key.
Every other refined constructor is interpreted by its displayed set
operation when its premises hold and by the fixed default code of its output
sort otherwise. The
refined applicability and typing judgments only license the intended,
non-default cases. The constants $\mathsf{Null}:\mathsf{Ent}$ and
$\mathsf{Empty}:\mathsf{Coll}$ have distinct tags.

The distinguished successor process is the lookup code for
\[
G_{\mathsf{succ}}=\{(\mathbf N(k),\mathbf N(k+1)):k\in\omega\},
\]
with natural domain and output descriptor $\mathsf{Nat}$. On any annotated
member with root key $\mathbf N(k)$, the raw numeral operation and this typed
process both return $\mathbf N(k+1)$; outside that domain only the raw total
constructor uses its default. Thus $\mtt{succ}\in\End(\Nat)$ is explicitly
present in the evaluator grammar and has a code at the natural-number level.

The remaining descriptors are the standard set-theoretic ones: $\Mor(X,Y)$
is the set of graphs of functions $S_X\to S_Y$; $\Map(X,Y)$ is the set of
partial-function graphs; $\Pred(X)$ is $\Bool^{S_X}$; $\Rel(X,n)$ is the
set of subsets of $S_X^n$; $\Prod$ and $\Coprod$ are dependent products and
tagged sums; $\Quot(X,R)$ is the set of $R$-classes; and frames/objects are
dependent tuples and bounded subsets of those tuples. The descriptor
normalizer for a morphism restricts its graph to the canonical source and
target supports. The normalizer for a frame/object recursively normalizes
its base in $\mtt{Obj}$, its attributes and its properties. A definable
class collection stores only keys whose property field is the normalized
$\mathsf{Ax}[X]$-family and whose signature and axiom predicates hold;
these predicates are graphs on object keys, hence are invariant under
object-key equality. Quotient support selection uses the corresponding
normalized support subsets of $S_X$.

\medskip
\noindent\textbf{Universe codes.}
Interpret $\Univ_n$ as the collection of canonical codes for all
well-formed AF collection codes in $V_{\kappa_n}$. Its support is a set in
$V_{\kappa_{n+1}}$, so $\Univ_n$ is an entity at the next level;
$\Univ_n\in\Univ_{n+1}$, while $\Univ_n\notin\Univ_n$. Its membership
predicate is still given by (M), so arbitrary higher annotations of its
members do not enlarge the stored support.

\medskip
\noindent\textbf{Dependency relation.}
Interpret $\prec$ as the transitive closure of the direct code-component
relation. A membership key is a member of the collection support; a process
domain and each stored graph output are components of the process payload;
and attribution components are components of the tag. All Proc-1 edges are
therefore strict decreases in ordinary set rank.
\end{defn}

\subsection{Classical closure verification and relative consistency}\label{subsection.tagged.consistency}

\subsubsection{The exhaustive closure inventory}
The constructors used in this paper are interpreted by the bounded set
constructions in Table \ref{table.closure-inventory}; symbols not appearing as
primitive entries are definitional abbreviations composed from these families.

All rows of that table are performed on sets of canonical keys in a named
$\mathcal U_n$; there is no constructor for all entities, all functions, or
all predicates at once.

\begin{lem}[Closure and normal-form verification]\label{lem.formal.full-model-check}
In $\mathfrak M_{\mathrm{tag}}$ the constructor inventory of Table \ref{table.closure-inventory} is closed at
its declared universe levels. Every descriptor satisfies (K1)--(K3), and the
key maps satisfy
\[
e\equiv_\sigma e'\ \text{ if and only if }\
q_\sigma(e)=q_\sigma(e'),\qquad
q_\sigma(r_\sigma(k))=k\quad(k\in K_\sigma).
\]
For every admitted typed collection $Y$, the map
$\can_Y(y)=r_{\sigma_Y}(q_{\sigma_Y}(y))$ is a total process $Y\to Y$,
idempotent, and satisfies, for $y,z\in Y$,
\[
\can_Y(y)\equiv y,\qquad
\can_Y(y)=\can_Y(z)\ \text{ if and only if }\ y\equiv z.
\]
Its evaluator code and graph lie at the level of $Y$.
\end{lem}
\begin{proof}
For each descriptor $\sigma$, let $P(\sigma)$ be the conjunction of:
\begin{enumerate}
\item[(K1)] $q_\sigma(r_\sigma(k))=k$ for every $k\in K_\sigma$, and
$q_\sigma(x)=q_\sigma(y)\text{ if and only if } x\equiv_\sigma y$;
\item[(K2)] $r_\sigma(k)\in E_n$ whenever $k,\sigma\in\mathcal U_n$;
\item[(K3)] $\operatorname{rank}(\operatorname{payload}(r_\sigma(k)))
<\operatorname{rank}(k)$ for every non-atomic $k\in K_\sigma$.
\end{enumerate}
We prove $P(\sigma)$ by induction on the descriptor code $\sigma$, and
simultaneously prove the canonical-representative identities
\[
\can_Y(y)=r_{\sigma_Y}(q_{\sigma_Y}(y)),\qquad
\can_Y(y)\equiv y,\qquad
\can_Y(y)=\can_Y(z)\text{ if and only if } y\equiv z,
\]
for every admitted typed collection $Y$.

We use two nested structural inductions, followed by the universe closure
calculation. Throughout, the realization-wrapper convention of Definition
\ref{defn.formal.tag-model} gives $q_\sigma(r_\sigma(k))=k$ and copies both
stamps whenever the structural base $b_\sigma(\bar k)$ has the intended
canonical payload and graph. The remaining work is to construct those
bases at the declared levels and verify their structural equations.

\subsubsection{Descriptor realizations}
For $\mathsf{Pure}$ and $\mathsf{Exact}$, the bare key and its structural
base are both the root or literal code, so the wrapper reduces to the
identity case and (K1)--(K3) are immediate. For $\mathsf{Pow}(X)$, realization
is the bare collection with the displayed payload; its key is reconstructed
from that payload. The same direct reconstruction works for
$\mathsf{Universe}(n)$. For a product, coproduct or relation, apply the
induction hypothesis to the component keys and then use respectively the
canonical dependent section, canonical injection and characteristic
relation. Graph reconstruction gives (K1), and the outer key/stamp pairing
preserves the payload data required by (K3).
For morphisms and partial maps, $\mathsf{proc}(G)$ is the lookup evaluator
whose normalized graph is exactly $G$ and whose source/target slots are the
normalized stored slots. This proves (K1) and payload faithfulness; the
lookup construction below supplies level coherence.

For a frame, the base is realized by the induction hypothesis in its
$\mtt{Obj}$-descriptor and the attribute tuple by the dependent-product
clause. Reattaching these fields reconstructs their normalized keys. The
frame key is the tuple
$(\operatorname{key}_{\mtt{Obj}}(\base z),
  \operatorname{key}(\attrs z),\operatorname{key}(\props z))$; its support
consists exactly of tuples satisfying $\mathsf{Sig}$. For a class, the
property field is additionally required to have the normalized
$\mathsf{Ax}[X]$-key. Base-key extensionality of $\mathsf{Sig}$ and
$\mathsf{Ax}$ makes the rebuilt frame satisfy the same signature and axiom
predicates. The wrapper copies the collection/process stamps of that frame
code, so (K3) holds; $q_\sigma(r_\sigma(k))=k$ is then the wrapper identity.
Thus both the class-membership condition and (K1) are retained.
For $\mathsf{Universe}(n)$, the key is
$(\mathsf{univkey},n,\can(C))$ and its wrapper base is $\can(C)$. If the
key lies in $\mathcal U_n$, then $C$ is a collection code in $E_n$ and
$\can(C)\in E_n$, giving level coherence. Its support lies in
$V_{\kappa_{n+1}}$, consistently with the declared level increase of the
universe constant. For a profile, the least-witness construction preceding Lemma
\ref{lem.formal.profile-normalization} and Corollary
\ref{cor.formal.profile-table-least} supply the coherent profile table, and
the single-reader lemma \ref{lem.formal.profile-normalization} together
with the mixed-reader lemma \ref{lem.formal.profile-normalization-mixed}
supplies a level-bounded structural base for every key in the realized
support. Selecting the least such witness and applying the realization
wrapper proves (K1)--(K2). The payload and graph stamp slots are retained
through normalization, proving (K3). Repeated descriptors are harmless
because every realized key comes
from one entity, so repeated coordinates agree by functionality of
$q_{\sigma_i}$. A key-saturated subcollection has the same descriptor and
realization map, so these properties are inherited.

\subsubsection{Evaluator codes}
Induct on the evaluation-rule grammar. The lookup, identity and constant
clauses have respectively the graphs $G$, $\{(k,k):k\in S_D\}$ and
$\{(k,q_\sigma(y)):k\in S_D\}$, and satisfy output-key coherence by (K1).
Composition and restriction satisfy it by function composition and
restriction. At a structural production $c$, the actual evaluator is its
defining equation and its graph is the corresponding set operation in the
inventory. The induction hypotheses therefore give totality,
single-valuedness and key-extensionality. For recursion, induction on the
natural-number key proves both the graph equations and coherence; storage
of the exact initial value gives the literal base clause. Attribution does
not change any of these payloads. For Glue, compatibility makes all strict
outputs on a fixed actual input identical and all normalized output keys on
an input key identical. The dedicated evaluator therefore satisfies
coherence, and its normalized graph is exactly the union graph; no index
selection is needed.
Substitution into a finite evaluator expression preserves the declared
source and target by their typing rules.

\subsubsection{Canonical representatives}
Put $c_Y(y)=r_{\sigma_Y}(q_{\sigma_Y}(y))$. Membership of $y$ puts its key
in $S_Y$, and (K1) shows that $c_Y(y)$ has that same key. Hence $c_Y(y)$ is
in $Y$ and is key-equivalent to $y$, while $c_Y(y)=c_Y(z)$ if and only if
$q_{\sigma_Y}(y)=q_{\sigma_Y}(z)$. Idempotence follows by applying (K1)
once more. On the support, the output graph of $c_Y$ is the diagonal
$S_Y\to S_Y$; its lookup evaluator is therefore total and has the required
actual value on every representative. Level coherence and Replacement put
the diagonal, the lookup code and the process entity at the declared level.

\subsubsection{Set-theoretic closure}
Each $V_{\kappa_n}$ is transitive and closed under pairing, power set,
union, replacement, bounded separation, indexed products and sums, and
function sets. The displayed support of every constructor is one of these
operations, or a finite composition of them, on parameters in
$V_{\kappa_n}$. In particular, a mixed profile support is a separated
subset of $\prod_{i\in I}(S_i\amalg\{\bot_i\})$, and the graph of every
lookup evaluator is a subset of a bounded graph set. For an indexed family
in $V_{\kappa_n}$, regularity of $\kappa_n$ and Replacement bound the ranks
of its values below $\kappa_n$; its range and union consequently remain in
$V_{\kappa_n}$. The same calculation covers graph unions, Moore
intersections, quotient support selection, class-instance subsets and CRep
graphs. Quotients use $\Pow(X)$-supports, so the partition and cover types
are preserved. This completes all induction steps and all rows of the
constructor inventory.
\end{proof}

\begin{thm}[Full Typed AF Model and Relative Consistency]\label{thm.formal.full-consistency}
Let $\mathsf{AF}^{\mathrm{tag}}_\omega$ be the universe-indexed theory fixed
in this paper, with typed key-saturated subcollections, key-extensional
typed morphisms and repaired Proc-1. In ZFC with a strictly increasing
countable sequence of strongly inaccessible cardinals below a further
strongly inaccessible cardinal $\lambda$, the structure
$\mathfrak M_{\mathrm{tag}}$ of Definition \ref{defn.formal.tag-model}
satisfies all its formation rules and axiom schemas: typed entity identity
and attribution (Attr-1--2), collection membership/extensionality and all
bounded collection constructors, source-bounded graph processes
(Proc-1--2), compatible Glue, descriptor-specific CRep, natural-number
induction/recursion, universe closure, and dependent-signature
formation/compatibility in all six listed regimes. Consequently,
\[
\begin{gathered}
\operatorname{Con}\bigl(\mathrm{ZFC}+
\text{``there are countably many inaccessibles below an inaccessible''}\bigr)\\
\text{ implies }\operatorname{Con}(\mathsf{AF}^{\mathrm{tag}}_\omega).
\end{gathered}
\]
\end{thm}
\begin{proof}
We verify every axiom family in the fixed schema. Lemma
\ref{lem.formal.full-model-check} supplies all constructor, realization and
level bounds used below.
\begin{enumerate}
\item \emph{Identity and attribution.} Every constructor is congruent for
literal equality: if $e_i=e_i'$ for all $i$, then
$c(\vec e)=c(\vec e')$. Attribution is injective and constructor-disjoint:
\[
(e\ttcolons a)=(e'\ttcolons a')\text{ if and only if } e=e'\ \text{and}\ a=a',
\]
and an attributed code is neither an atom nor a numeral. Write
$\mathsf{App}(e)$ for the evaluator component of a process code,
$\mathsf{Graph}(e)$ for its normalized graph, and $\mathsf{NDom}(e)$ for its
stored domain. Payload preservation gives
\[
\mathsf{App}(e\ttcolons a)=\mathsf{App}(e),\qquad
\mathsf{Graph}(e\ttcolons a)=\mathsf{Graph}(e),
\]
so an attributed process has exactly the same applicability and actual
outputs. Foundation proves well-foundedness of finite attribution tags.
\item \emph{Collections and Boolean truth.} Membership is defined by
\[
x\in X\text{ if and only if } q_{\sigma_X}(x)\in S_X.
\]
Hence $q_{\sigma_X}(x)=q_{\sigma_X}(x')$ implies
$x\in X\text{ if and only if } x'\in X$. Attribution of a collection leaves its descriptor and
support unchanged:
\[
\sigma_{X\ttcolons a}=\sigma_X,\qquad
S_{X\ttcolons a}=S_X.
\]
Attribution preserves the descriptor and support, hence
$q_{\sigma_X}(x\ttcolons a)=q_{\sigma_X}(x)$. Therefore
\[
x\in X\text{ if and only if }(x\ttcolons a)\in X.
\]
The unit support is
\[
S_{\Unit[x]}=\{x\},
\]
with the exact descriptor, so $z\ttin\Unit[x]$ if and only if
$z\mathrel{\mtt{is}}x$.
and the Boolean truth convention is
\[
b\mathrel{\mtt{is}}_{\Bool}\mtt{True}\text{ if and only if } \can(b)=\mtt{True}.
\]
Thus support, relation, closure and class-axiom equations all use the same
truth predicate. The characteristic-predicate construction gives
\[
\Dec(X)=\Pow(X)
\]
in every modeled universe.
\item \emph{Well-founded membership and Proc-1.} Suppose both $C$ and $X$
are collections and $C\in X$; write $k\ttdefeq q_{\sigma_X}(C)$ and
$C_0\ttdefeq\can_X(C)$. Then $C_0\in X$ and $q_{\sigma_X}(C_0)=k$. By the
canonical form of (K3),
$\operatorname{rank}(\operatorname{payload}(C_0))<\operatorname{rank}(k)$.
Since $k$ is a component of the payload
$(\mathsf{coll},\sigma_X,S_X)$, also
$\operatorname{rank}(k)<\operatorname{rank}(\operatorname{payload}(X))$.
Thus the key rank decreases strictly along every
collection-to-collection membership edge. A membership cycle or an infinite
descending $\in$-chain would give an infinite descending sequence of key
ranks, which is impossible. For arbitrary
entity codes, Proc-1 dependency is instead the direct code-component
relation, whose strict rank decrease is immediate.
Every process code stores its domain and normalized output graph, so the
domain and all output-key dependencies strictly decrease ordinary code
rank. If $f\sim f$, let $D=\NDom(f)$ and $k=q_D(f)$. Then $f\in D$ and $k$
occurs as an input key in $G_f$. By payload faithfulness for typed process
keys, $G_f$ is a component of $k$; simultaneously $k$ is a component of
$G_f$. Foundation makes the resulting code-rank cycle impossible. Thus
$f\ttnsim f$, and the dependency relation is well founded.
\item \emph{Proc-2 and Glue.} Evaluator closure Lemma \ref{lem.formal.evaluator-closure} proves every combinator-formation,
application and normalized-graph equation. For compatible partial graphs,
two pairs with the same input key have equal output keys on the overlap;
the union graph is therefore single-valued and has exactly the union of the
domains. Its dedicated glued evaluator returns the unique strict output
when one exists and otherwise realizes the common output key; hence it
restricts to each input graph up to output-key equality, which is precisely
Glue. Replacement and union closure put the
union graph and its process code at the declared level. No coverage
representative is selected. Recursion on the key set $\omega$ proves the
specified recursor and iterate equations, with the stored exact value at
literal zero.
\item \emph{CRep.} Lemma \ref{lem.formal.full-model-check} gives, for every
admitted typed collection $Y$,
\[
\can_Y(y)=r_{\sigma_Y}(q_{\sigma_Y}(y)),\qquad
\can_Y(y)\in Y,\qquad
\can_Y(y)\equiv y
\]
for $y\in Y$, and
\[
\can_Y(y)=\can_Y(z)\text{ if and only if } y\equiv z,\qquad
\can_Y(\can_Y(y))=\can_Y(y)
\]
for $y,z\in Y$.
Thus $\can_Y$ is a total idempotent selector on keys, not a selector for an
arbitrary external setoid.
\item \emph{Induction and universes.} The natural-number key support is
$\omega$. An internal $p\in\Pred(\Nat)$ is a function on that support;
induction for such $p$ is ordinary induction on $\omega$. Every inductive
support subset is therefore $\omega$, giving the main-text
$\Ind$-postulate. Ordinary set-theoretic recursion provides all listed
recursors and iterates. Each $V_{\kappa_n}$ is transitive, classical and
closed under every listed constructor. The explicit
$\mathsf{Universe}(n)$-support lies in $V_{\kappa_{n+1}}$ and its members
have exactly the well-formed canonical collection payloads in $E_n$, so
$\Univ_n\in\Univ_{n+1}$. If $\Univ_n\in\Univ_n$, then
$q_{\mathsf{Universe}(n)}(\Univ_n)\in S_{\Univ_n}$. But that key contains
$\can(\Univ_n)$, whose payload contains $S_{\Univ_n}$; hence $S_{\Univ_n}$
would be a transitive component of a member of itself, contradicting
Foundation. Thus $\Univ_n\notin\Univ_n$. For internal
transitivity, suppose $C$ is a collection and $C\in X\in\Univ_n$. The canonical payload of $X$ is in
$E_n$, and $q_{\sigma_X}(C)$ is a member of its support. By (K3), the canonical
collection payload of $C$ has smaller rank and is therefore also in $E_n$.
The $\mathsf{Universe}(n)$-key of $C$ consequently is a member of the support of
$\Univ_n$, even when its raw code has higher annotation rank. Typed
power-heredity follows similarly because a subcollection has the source
descriptor and a subset of the source support.
\item \emph{Dependent signatures and the six regimes.} A finite telescope
is interpreted by its iterated dependent product, formed in declaration
order. Object-key normalization preserves signature and axiom conformance
by the required base/frame extensionality. Using the expansions fixed in
Subsection \ref{subsection.dependent-signatures}: total operations use discrete key order,
so laxness is commutation; partial operations use the flat $\Maybe$ order,
so laxness is domain inclusion and agreement on defined values;
multivalued operations use support inclusion, and direct image preserves
graph composition; relations use Boolean implication; higher-order slots
use direct image or coimage on finite iterated powers; and telescopic slots
use the preceding compatibility judgment to form their corestriction and
then the declared pointwise order. Functoriality of all declared $F$-codes
is proved by induction using Lemma \ref{lem.4.2}. All these graphs and
relations are bounded subsets or function sets in $V_{\kappa_n}$, and their
compatibility formulas hold exactly under the displayed conditions.
\end{enumerate}
All raw symbols are total by their default clauses, while every refined
formation and judgment rule has been verified in its intended non-default
case. Therefore $\mathfrak M_{\mathrm{tag}}$ is a model of the entire fixed
many-sorted theory $\mathsf{AF}^{\mathrm{tag}}_\omega$. Soundness of
first-order many-sorted logic now implies consistency. The main-text
propositions are not added as extra axioms; this argument does not assert
consistency of the unrepaired literal Proc-1 wording or of arbitrary
setoid-CRep, and does not claim self-hosting or conservativity.
\end{proof}

\subsection{Classical model scope and comparison with the intuitionistic model}\label{subsection.tagged.scope}

\begin{rem}[A consistency obstruction in the unrestricted wording]\label{rem.formal.full-obstruction}
One literal reading of the manuscript's axioms is inconsistent. If “for every collection $X$” in the universe and power-collection clauses includes a universal collection $V$ of all collections, then the unrestricted power collection $\Pow(V)$ would have to be a collection of all subcollections of $V$. The comprehension instance
\[
R=\{x\in V:x\notin x\}
\]
would then give $R\in V\text{ if and only if }R\notin R$, a contradiction. The
bilateral-confinement guardrail disallows such a universal collection. The
fixed theory $\mathsf{AF}^{\mathrm{tag}}_\omega$ uses universe-relative,
typed quantifiers, so it has no such $V$. This is a warning about the
unrestricted English reading, not an obstruction to the stated relative
model.
\end{rem}

\begin{rem}[Why Power Collections Use Typed Subcollections]\label{rem.formal.pow-saturation}
The raw-membership reading of subcollection from Definition \ref{defn.2.1}
also needs a typing refinement for the universe model. Let
$X=\Unit[0]$. For each bounded collection $B$, form the signature-confined
frame collection $Y_B$ of one-slot frames over base $\Unit[0]$ with attribute
values in $B$. Every frame has root $\can(0)$, so pure Attr-2 gives
$Y_B\subseteq_{\mathrm{ext}}X$. Distinct $B$ give distinct typed frame
collections because their membership tests retain the attribute data.
If every such raw extensional subset were an element of $\Pow(X)$, then in
a Grothendieck universe $V_\kappa$ the support of $\Pow(X)$ would have to
contain $\kappa$ many distinct class codes, although every set in
$V_\kappa$ has cardinality below $\kappa$. The fixed theory therefore uses
typed subcollections (key-saturated subsets of the descriptor support) for
$\le$ and $\Pow(X)$. Raw extensional inclusion between different descriptors
can still be stated, but does not by itself make a power-set element.
\end{rem}

\begin{rem}[Scope and Choice Strength of CRep]\label{rem.formal.crep-choice}
If CRep were expanded to arbitrary setoid-coded collections, it would imply
a form of the Axiom of Choice: for a family of nonempty sets, apply a
representative selector to the setoid on their disjoint union whose classes
are the fibers; the resulting selector is a section of the quotient map.
The formal CRep family of the classical theory $\mathsf{AF}^{\mathrm{tag}}_\omega$ is narrower: it
applies only to the explicitly typed normal forms in the descriptor grammar
(including graphs, dependent tuples, bounded powers and profiles) and to
their key-saturated subcollections. Non-profile representatives are
constructed from keys themselves. Profile realization uses a fixed
metatheoretic well-order inside the least level containing a realization;
it is an interpretation device, not a uniform AF selector on arbitrary
setoids. Whole-entity profile normalization makes the required level-bounded
set of realizers nonempty for each realized profile. The classical external
model uses a metatheoretic well-order, so it does not establish independence
from choice in the metatheory. The internal intuitionistic model instead
constructs profile realizers directly from coherent profile tables, with no
internal choice principle. If CRep were instead extended to arbitrary setoid equivalence
relations, that would be a stronger theory not covered by the present
consistency theorem, and the choice-free claim would have to be withdrawn.
\end{rem}

\begin{rem}[Level Discipline and the Main-Text Universe]\label{rem.formal.universe-levels}
The relative model assumes a countable chain of inaccessible-cardinal
levels together with a further inaccessible bound $\lambda$ containing all
their codes. This matches the paper's use of $\Univ\in\Univ^+$ and prevents
any one modeled universe from containing its own power collection. The consistency theorem is therefore relative to this large-cardinal assumption, not bare ZF.
\end{rem}

\subsubsection{Classical versus intuitionistic models}
The sort-separated construction above verifies only its small abstract
fragment. It does not identify collection/process values with elements and
must not be mistaken for the intended ontology. The unified tagged-payload
model of Definition \ref{defn.formal.tag-model} is the structure used for the
entire repaired theory in Theorem \ref{thm.formal.full-consistency}.

\subsubsection{Boundary of the classical model}
The classical relative-consistency theorem concerns only the fixed,
universe-indexed repaired theory $\mathsf{AF}^{\mathrm{tag}}_\omega$. The
separate intuitionistic theorem gives an internal model for
$\mathsf{AF}^{\mathrm{tag},\Omega}_\omega$ under the topos and universe
hypotheses stated there. Neither theorem establishes
consistency of the older literal member/output dependency clauses or the
unsaturated subcollection reading; Remarks
\ref{rem.proc1.key-refinement} and \ref{rem.formal.pow-saturation} explain why
those readings conflict with Attr-2, identity, Pow and universe closure.
Conservativity, self-hosting, and machine-checking remain open. The
classical theorem assumes the stated inaccessible hierarchy; the
intuitionistic theorem is conditional on the internal universe environment,
with a site-based sufficient criterion in Proposition
\ref{prop.formal.site-criterion}.

\section{The Intuitionistic Internal Tagged-Entity Model}\label{section.intuitionistic-model}

This section constructs the intuitionistic internal tagged-entity model.
Its universe hypothesis is explicit; it is not claimed that an arbitrary
elementary topos has such universes. The construction is carried out
internally in the stated topos environment.

\begin{defn}[Intuitionistic universe environment]\label{defn.formal.intuitionistic-environment}
Let $\mathcal E$ be an elementary topos with a natural numbers object and
power objects, hence finite-list objects for the code families used below.
Assume a cumulative sequence of internal universe objects
$\mathcal V_0\hookrightarrow\mathcal V_1\hookrightarrow\cdots$ such that:
\begin{enumerate}
\item each $\mathcal V_n$ is transitive in the internal membership relation
and comes equipped with a representable universe map
$p_n:\widetilde{\mathcal V}_n\to\mathcal V_n$ classifying the $n$-small
maps, exactly as in Definition \ref{defn.formal.small-map-hierarchy}; it is
closed under the finite products, dependent sums and products,
exponentials, power objects, images, and bounded support formation used in
this paper;
\item the internal tagged-code objects formed from parameters at level $n$,
including finite attribution tags and the universe-bounded profile tables
below, lie in $\mathcal V_n$; only the universe code itself is placed in
$\mathcal V_{n+1}$. The internal code-dependency relation is well-founded,
and $\mathcal V_n\in\mathcal V_{n+1}$, $\mathcal V_n\notin\mathcal V_n$;
\item the decidable subobject predicate and the union of any admitted Glue
family's effective domains are complemented subobjects.
\end{enumerate}
All clauses are internal to the intuitionistic Mitchell--Bénabou language
of $\mathcal E$. No internal law of excluded middle and no axiom of choice
is assumed.
\end{defn}

\begin{defn}[Internal tagged-key interpretation]\label{defn.formal.intuitionistic-model}
Work internally in the environment of Definition
\ref{defn.formal.intuitionistic-environment}. Put
$\mathsf{Bool}=1+1$ and let $\Omega$ be the subobject classifier; identify
$\Omega$ with the AF power object $\Pow(\Unit[\Empty])$. An entity is a
well-formed tagged code with a primary sort and payload. Attribution is
\[
 (e,a)\longmapsto
 \bigl(\mathsf{att}(e,a),\operatorname{payload}(e)\bigr);
 \]
it is injective, constructor-disjoint, and preserves the complete payload.
The finite-tag/list code supplies the structural unpeeling maps. A profile
code is a separate non-attribution tag carrying a descriptor-indexed table
over the bounded index object $I$.
For each descriptor appearing more than once, the table is required to give
the same key at every occurrence. More generally, all entries that project
to common structural fields (base, attribute tuple, property tuple,
source/target or graph) must agree on those fields; a profile key is
admissible only when one coherent structural skeleton realizes all listed
projections. Collection and process payload stamps occupy independent slots,
so their overlapping subsorts are preserved.

A collection descriptor $\sigma$ has a key object $K_\sigma$, a key map
$q_\sigma:\mathsf{Ent}\rightharpoonup K_\sigma$, and an explicit realization
$r_\sigma:K_\sigma\to\mathsf{Ent}$ with
$q_\sigma r_\sigma=\id$. These maps are defined by the same structural
recursion as in Definition \ref{defn.formal.tag-model}. The profile key object
is the subobject of the bounded product of component key objects consisting
of profiles satisfying the descriptor predicate and repeated-descriptor
coherence condition. Its realization is the profile-tag constructor
applied directly to that table. Thus every admitted profile key has a
realizer by a term, not by selecting a witness from an epimorphism. For each
collection code $X=(\sigma,S_X)$, the support $S_X$ is a subobject of
$K_\sigma$ in the named internal universe, and
\[
 e\in X\quad\text{if and only if}\quad q_\sigma(e)\text{ is defined and }
 q_\sigma(e)\in S_X.
\]
Typed subcollections are subobjects of $S_X$; consequently
$\Pow(X)$ is the internal power object of $S_X$, re-encoded with descriptor
$\sigma_X$. Quotients are the subcollection of $\Pow(X)$ consisting of the
classes of an internal equivalence relation, so
$\Quot(X,R)\in\Part(X)$ has the required power descriptor. Frames, objects and classes are dependent tuples of the normalized component
keys, with class formation requiring the prescribed axiom-family key and
$\Omega$-truth of each axiom. If $x=((X:t):p)$ is such a frame/object code,
attribution preserves the payload of its base $X$; hence, as a collection,
$x$ has the same entity descriptor, support and membership key as $X$.
The $\Frame$- or Class-descriptor key is used only for membership of $x$ in
a frame/class collection. This proves the carrier-transparency clause of
Proposition \ref{thm.3.12}. Since the base descriptor is preserved, typed
subcollections of $x$ and $X$ coincide, so $\Pow(x)\tteq\Pow(X)$; the
re-attribution map $f_0\mapsto((f_0:X):Y)$ gives
$\Mor(x,Y)=_{\mtt{iso}}\Mor(X,Y)$.

Predicates are $X\to\Omega$, and their support is the pullback of
$\mathsf{true}:1\to\Omega$. Hence the internal power/predicate
correspondence is the standard topos isomorphism
$\Pow(X)\cong\Omega^X$. The decidable subcollections are exactly those
whose characteristic map factors through $1+1\hookrightarrow\Omega$.
Equivalence relations, object axioms and the relational signature regimes
are interpreted with $\Omega$-valued predicates. The separate object
$1+1$ still interprets decidable truth tests; it is not asserted to classify
all subobjects.

A total process is an internal function on the declared key carrier with
an evaluator on actual entity codes. A partial process is such an evaluator
on a complemented (decidable) domain subobject. Its normalized graph is a
subobject of the bounded source-target product. Identity returns its actual
input, constants return their stored actual value, and composition and
restriction use the corresponding evaluator clauses; the graph records
only output keys. The successor process is the lookup evaluator on the
natural-number key graph $k\mapsto k+1$. Recursion is obtained from the NNO
recursor, restricted to the admitted well-typed targets.

For Glue, take a bounded family of compatible partial graphs whose union
domain is decidable, as required by the intuitionistic version of Proc-2.
The union subobject is a partial-function graph by compatibility, and its
lookup evaluator is the glued process. The union-domain condition makes it
a process in the stipulated decidable-domain sort. Totalization then glues
on this domain with the constant $\mtt{none}$ on its decidable complement.
The construction uses the union graph and does not choose an index covering
an input.
\end{defn}

\begin{thm}[Model of the full intuitionistic AF companion]\label{thm.formal.intuitionistic-model}
Let $(\mathcal E,(\mathcal V_n),(p_n))$ be an intuitionistic universe
environment as in Definition \ref{defn.formal.intuitionistic-environment},
and let $\mathfrak M_{\mathrm{int}}$ be the internal interpretation of
Definition \ref{defn.formal.intuitionistic-model}. For every sequent
$\Gamma\vdash\varphi$ of
$\mathsf{AF}^{\mathrm{tag},\Omega}_\omega$,
\[
\Gamma\vdash\varphi
\quad\text{ implies }\quad
\mathfrak M_{\mathrm{int}}\models\varphi.
\]
In particular, $\mathfrak M_{\mathrm{int}}$ satisfies the full constructor
inventory, the $\Omega$-valued membership and power clauses, the
decidable-domain partial-process clauses, Glue, CRep, Ind, Rec, the universe
axioms, and the six dependent-signature regimes. Hence
$\mathsf{AF}^{\mathrm{tag},\Omega}_\omega$ is consistent relative to the
stated topos and universe environment.
\end{thm}
\begin{proof}
All arguments are internal to $\mathcal E$.
\begin{enumerate}
\item \emph{Attribution and identity.} The constructors are interpreted by
disjoint tagged finite-list codes. Hence, for constructor symbols
$c\neq d$,
\[
c(\vec x)=c(\vec y)\text{ if and only if } x_i=y_i\ \text{for all }i,
\qquad
c(\vec x)\neq d(\vec y),
\]
and attribution is injective and has no overlap with the other roots.
Therefore the identity, congruence, injectivity and disjointness clauses of
Attr-1--2 hold.
\item \emph{Descriptor keys and realization.} For every admitted descriptor
$\sigma$, the realization and key maps satisfy
\[
q_\sigma(r_\sigma(k))=k,\qquad
x\equiv_\sigma y\text{ if and only if } q_\sigma(x)=q_\sigma(y).
\]
These identities are proved by induction on the descriptor grammar. For
$\mathsf{Pow}(X)$ they are the identity on subsets of $S_X$; for
$\mathsf{Prod}(F)$ and $\mathsf{Coprod}(F)$ they are the componentwise
product and tagged-sum identities; for $\mathsf{Mor}(X,Y)$ and
$\mathsf{Map}(X,Y)$ they are the graph/lookup identities; for
$\mathsf{Profile}(F,\varphi)$ the profile-tag constructor supplies the
section directly. Thus membership is substitutive under key equality:
\[
x\in Y\text{ if and only if } q_{\sigma_Y}(x)\in S_Y.
\]
CRep follows by setting $\can_Y(y)\ttdefeq r_{\sigma_Y}(q_{\sigma_Y}(y))$
and using the two displayed identities. Proc-1 is the restriction of the
well-founded code-dependency relation to stored domain and normalized output
keys.

The remaining constructor inventory is checked directly in the internal
logic, clause by clause:
\begin{enumerate}[label=(\alph*)]
\item $\mathsf{Empty}$ and \(\Unit[\Null]\) are the initial and terminal
objects; their membership clauses are the initial and terminal universal
properties.
\item $\mathsf{Bool}=1+1$ is the decidable subobject classifier, and
\(\mathsf{Nat}\) is the NNO. The clauses for \(\Ind\) and \(\mtt{Rec}\) are the
NNO induction and recursion schemes.
\item $\Union$ and $\Inter$ are the joins and meets of the Heyting
subobject lattice, and $\Compl$ is Heyting negation. Their universal
properties are the usual adjunctions of the subobject lattice.
\item $\Pow$ is the power object \(\Omega^X\), and $\Supp$ is its transpose;
the internal predicate/power correspondence is the standard topos
isomorphism. $\Dec$ is the subobject of decidable predicates.
\item $\Prod$ and $\Coprod$ are finite limits and colimits; their
dependent versions are the right and left adjoints to pullback along the
display map.
\item $\Mor$ and $\Map$ are exponentials and the partial-map object
\(Y^{\Maybe(X)}\), respectively; the graph and lookup clauses are the
internal \(\lambda\)-calculus and partial-function universal properties.
\item $\Rel(X,n)$ is \(\Omega^{\Prod(X,n)}\), $\Multi(D(X),X)$ is the
power object of the corresponding product, and the support and fiber
clauses are internal replacement of the displayed predicates.
\item $\Quot(X,R)$ is the effective quotient of the internal equivalence
relation \(R\); its universal property is that of an effective epimorphism
in a topos.
\item $\Frame$, $\mtt{Class}$, and the dependent-signature constructors are
formed by internal dependent tuples, signature-conformance subobjects, and
the prescribed axiom-family keys. The telescope clauses are interpreted
successively by the internal \(\Sigma\)- and \(\Pi\)-types.
\item The process constructors \(\mathsf{nill}\), \(\mathsf{id}\),
\(\mathsf{const}\), \(\mathsf{compose}\), \(\mathsf{restrict}\),
\(\mathsf{apply}\), and \(\mathsf{glue}\) are the graph/evaluator clauses
above; \(\mathsf{glue}\) uses the decidable union-domain hypothesis.
\item The universe constructors are the cumulative representable
small-map hierarchy of the environment; membership, transitivity, and
cumulativity are the corresponding internal clauses.
\end{enumerate}
The six attribute regimes are the internal discrete, flat-\(\Maybe\),
Heyting implication on \(\Omega\), support-inclusion, direct/coimage power,
and pointwise value orders; their transport equations are the Galois
adjunctions of Proposition \ref{prop.2.13c}. The classical verification uses
Boolean case splits only on decidable subobjects; internally these are maps
into \(1+1\), and the two cases are the two summands. No case split is
applied to a general subobject, so the argument remains valid in the
Heyting-valued logic.
\item \emph{Predicates and power objects.} The internal subobject classifier
gives
\[
\Pred_\Omega(X)=\Mor(X,\Omega),\qquad
\Supp_\Omega(p)=p^*(\mathsf{true}),
\]
and the map $p\mapsto p^*(\mathsf{true})$ is the internal power-object
correspondence. Decidable subobjects are exactly those whose classifying
map factors through $2=1+1$. No excluded middle or internal choice is used.
\item \emph{Partial maps and Glue.} The environment supplies complemented
effective domains. For a partial graph $G$, totalization is
\[
\mathsf{tot}(G)(x)=
\begin{cases}
(0,G(x)),&x\in\EDom(G),\\
(1,\Empty),&x\notin\EDom(G),
\end{cases}
\]
with values in $\Maybe(Y)$. For a compatible family $(G_i)_{i\in I}$ with
complemented union domain,
\[
G=\bigcup_{i\in I}G_i,\qquad
(x,y)\in G_i,\ (x,z)\in G_j\text{ implies } y=z,
\]
so $G$ is a partial-function graph and is the required glued process.
\item \emph{Induction and recursion.} The NNO $(\Nat,0,s)$ satisfies
\[
r(0)=y,\qquad r\circ s=h\circ r
\]
for every $y\in X$ and $h:X\to X$, with uniqueness by the NNO universal
property. Consequently both (Ind) and (Rec) hold internally.
\item \emph{Universes.} The environment gives
$\mathcal V_n\in\mathcal V_{n+1}$ and
$\mathcal V_n\notin\mathcal V_n$. Its closure clauses give, for every
admitted constructor $C$ and parameters in $\mathcal V_n$,
\[
C(\vec x)\in\mathcal V_n
\]
except for the universe constant itself, which is placed in
$\mathcal V_{n+1}$. Internal transitivity gives
$x\in y\in\mathcal V_n\text{ implies }x\in\mathcal V_n$.
\item \emph{Frames, classes, and signatures.} Attribution preserves the
complete payload, so a frame/object $x=((X:t):p)$ has the same carrier
descriptor, support and membership key as $X$:
\[
\sigma_x=\sigma_X,\qquad S_x=S_X,\qquad q_x=q_X.
\]
Class membership additionally requires signature conformance,
\[
\attrs(x)\in\Prod(\mtt{Sig}(X)[i],i\in I),
\]
equality of the property-family key of $\props(x)$ with that of
$\mtt{Ax}[X]$, and internal truth of every axiom in $\props(x)$. The six signature regimes
are interpreted by the internal discrete, flat-$\Maybe$, Heyting
implication on $\Omega$, support-inclusion, direct/coimage power, and
pointwise value orders. The corresponding transport equations follow from
the internal first-order Galois adjunction (direct image/preimage) of
Proposition \ref{prop.2.13c}, applied to the relevant transport morphisms,
by induction on the telescope length; the Boolean complement part of that
proposition is not used.
\end{enumerate}
Therefore every formation and axiom rule of
$\mathsf{AF}^{\mathrm{tag},\Omega}_\omega$ is valid in
$\mathfrak M_{\mathrm{int}}$. Soundness of the intuitionistic many-sorted
calculus gives the stated relative consistency.
\end{proof}

\begin{example}[A non-Boolean presheaf topos with universe levels]
\label{example.formal.sierpinski-topos}
Let $C$ be the category with two objects $0,1$ and one nonidentity arrow
$u:0\to1$, and take the presheaf topos
$\mathcal E=\mathbf{Set}^{C^{\mathrm{op}}}$. It is equivalent to the arrow
category $\mathbf{Set}^{\to}$: an object is a function $A_1\to A_0$.
Its natural numbers object is the constant presheaf
$\mathbb N\xrightarrow{\mathrm{id}}\mathbb N$, with zero and successor
defined componentwise.

The subobject classifier is the presheaf of sieves. At $0$ there are two
sieves, $\varnothing$ and $\{\mathrm{id}_0\}$. At $1$ there are three:
$\varnothing$, $\{u\}$, and $\{u,\mathrm{id}_1\}$. Restriction along $u$
sends $\varnothing$ to $\varnothing$ and both nonempty sieves to
$\{\mathrm{id}_0\}$. Thus, in arrow notation,
\[
\Omega(1)=\{\varnothing,\{u\},\{u,\mathrm{id}_1\}\}
\longrightarrow
\Omega(0)=\{\varnothing,\{\mathrm{id}_0\}\}.
\]
By contrast, $\Bool=1+1$ is $2\xrightarrow{\mathrm{id}}2$. The classifier
is therefore not isomorphic to $\Bool$; the topos is non-Boolean, and the
internal $\Omega$-valued model is not a disguised Boolean model.
More generally, the same construction applies to presheaf toposes on finite
categories with non-Boolean sieve structure; the two-object chain is the
smallest explicit instance used here.

For each strongly inaccessible cardinal $\kappa$, define the universe
presheaf $\mathcal V_\kappa$ as follows. At an object $c\in C$,
$\mathcal V_\kappa(c)$ is the set of codes for presheaves on the slice
category $C/c$ whose component sets and restriction maps have codes in
$V_\kappa$. For $v:d\to c$, restriction is pullback along
$C/d\to C/c$. The total space is the presheaf
\[
\widetilde{\mathcal V}_\kappa(c)=
\{(A,a):A\in\mathcal V_\kappa(c),\ a\in A(\id_c)\},
\]
with restriction $(A,a)\mapsto(v^*A,a|_v)$; its projection to
$\mathcal V_\kappa$ is the universe map. A map of presheaves $E\to B$
whose fibers are objectwise in $V_\kappa$ is classified by sending
$b\in B(c)$ to the pullback presheaf $E\times_B y(c)\to y(c)$ on $C/c$.
Pullback of this code along $v:d\to c$ is the code assigned to the
restricted element of $B(d)$, so classification is natural and uses no
choice of representatives.

\begin{lem}[Classifier and closure bounds for the presheaf universe]
\label{lem.formal.presheaf-universe}
For a small category $C$ with fewer than $\kappa$ objects and arrows and
a strongly inaccessible $\kappa$, the map
$p_\kappa:\widetilde{\mathcal V}_\kappa\to\mathcal V_\kappa$ just defined
classifies precisely the natural transformations of presheaves whose
component fibers lie in $V_\kappa$. The classified maps are closed under
pullback, dependent sums and products, power objects, images, quotients of
internal equivalence relations and finite lists.
\end{lem}
\begin{proof}
For $f:E\to B$ and $b\in B(c)$, define the presheaf $E_b$ on $C/c$ by
\[
 E_b(v:d\to c)=
 \{e\in E(d):f_d(e)=B(v)(b)\}.
\]
Its restriction maps are inherited from $E$. If the component fibers lie in
$V_\kappa$, this is a code in $\mathcal V_\kappa(c)$, and
$b\mapsto E_b$ is natural since $E_{B(v)(b)}\cong v^*E_b$. The pullback
$B\times_{\mathcal V_\kappa}\widetilde{\mathcal V}_\kappa$ is isomorphic
over $B$ to $E$, by sending $(b,e\in E_b(\id_c))$ to $e$. This proves
classification and its uniqueness without choosing representatives.

For closure, every slice $C/c$ has fewer than $\kappa$ objects and arrows; a
$\kappa$-small presheaf over it therefore has fewer than $\kappa$ total
elements. Dependent sums are disjoint unions indexed by fewer than
$\kappa$ componentwise $V_\kappa$-sets. A dependent-product fiber is a
subobject of the product of fewer than $\kappa$ component sets, hence lies
in $V_\kappa$ by regularity and the strong-limit property. A power-object
fiber has size at most
$2^{\lambda\cdot |C/c|}<\kappa$ when its source fiber has size
$\lambda<\kappa$ and $C/c$ has fewer than $\kappa$ objects and arrows.
Images and quotients have cardinal at most that of their source fibers.
The finite-list fiber on a set of size $\lambda<\kappa$ has size
$\sum_{m<\omega}\lambda^m<\kappa$. These estimates are preserved by
restriction in the slice, proving closure of the corresponding universe
codes.
\end{proof}

Lemma \ref{lem.formal.presheaf-universe} gives the componentwise closure bounds;
pullback preserves these constructions, so the universe maps are closed
under the required AF operations. For a strictly increasing sequence
$(\kappa_n)$, the maps
$\widetilde{\mathcal V}_{\kappa_n}\to\mathcal V_{\kappa_n}$ give the
cumulative internal hierarchy, and the next level contains the code of
the preceding universe.

Interpret the entity/tag, descriptor, profile-table and key-realization
clauses of Definition \ref{defn.formal.intuitionistic-model} componentwise in
this presheaf topos. All profile tables are built directly from their
coherent key tuples, and hence require no choice of a representative.
Power objects and supports are the actual presheaf subobjects. The only
classical relative assumption in this example is the external existence of
the inaccessible-cardinal sequence used to provide the internal universe
codes; neither internal LEM nor internal AC is invoked. Consequently
Theorem \ref{thm.formal.intuitionistic-model} applies to this explicit
non-Boolean topos. This is a model of the constructor-complete
$\mathsf{AF}^{\mathrm{tag},\Omega}_\omega$ branch, not of the classical
$\mathsf{AF}^{\mathrm{tag}}_\omega$ axiom $\Dec(X)=\Pow(X)$.
\end{example}

\begin{prop}[Boolean-classification obstruction]
\label{prop.formal.boolean-classification-obstruction}
No non-Boolean elementary topos is a model of the classical AF schema
$\Dec(X)=\Pow(X)$ for every $X$.
\end{prop}
\begin{proof}
In an elementary topos, the supports of maps $X\to 1+1$ are exactly the
complemented subobjects of $X$. Thus $\Dec(X)=\Pow(X)$ for every $X$
asserts that every subobject is complemented. This is equivalent to
Booleanity of the topos, or $\Omega\cong1+1$. Hence a topos with
$\Omega\not\cong1+1$ cannot satisfy the classical schema.
\end{proof}

\begin{prop}[Finite Kripke frames give non-Boolean AF models]
\label{prop.formal.finite-kripke-models}
Let $P$ be a nonempty finite poset and let
$\mathcal E_P=\mathbf{Set}^{P^{\mathrm{op}}}$. Give each stage a cumulative
hierarchy $(\kappa_n)$ of strongly inaccessible cardinal bounds as in
Proposition \ref{prop.formal.site-criterion}. Then $\mathcal E_P$ is
AF-admissible. Its subobject classifier at $p\in P$ is
\[
\Omega(p)=\{D\subseteq\downarrow p:D\text{ is downward closed}\},
\]
with restriction along $q\leq p$ given by $D\mapsto D\cap\downarrow q$.
Moreover, $\mathcal E_P$ is Boolean if and only if $P$ is discrete. Thus every finite
non-discrete poset yields a genuinely intuitionistic internal AF model.
\end{prop}
\begin{proof}
The site associated with the finite poset satisfies the size hypothesis of
Proposition \ref{prop.formal.site-criterion}, and Lemma
\ref{lem.formal.slice-code-rank} supplies the slice-code rank bound; hence
its presheaf topos is AF-admissible. Sieves on $p$ are exactly the downsets of $\downarrow p$,
which gives the displayed formula for $\Omega$. If $q<p$, the downset
$\downarrow q$ has no complement that is a downset in $\downarrow p$:
its set-theoretic complement contains $p$ but not $q$. Hence the
corresponding subobject is not complemented and the topos is not Boolean.
Conversely, if $P$ is discrete, the presheaf topos is a product of copies
of $\mathbf{Set}$, and every subobject is complemented.
\end{proof}

\begin{example}[A branching Kripke model]
\label{example.formal.branching-kripke}
Let $P$ be the three-node poset with root $r$ and two incomparable
extensions $a,b$:
\[
\xymatrix@C=2pc@R=2pc{&a&\\ r&&\\ &b&}
\qquad(r<a,\ r<b).
\]
With the order regarded as a category, the presheaf topos
$\mathcal E_P=\mathbf{Set}^{P^{\mathrm{op}}}$ is AF-admissible by
Proposition \ref{prop.formal.finite-kripke-models}, and hence carries an
internal model of $\mathsf{AF}^{\mathrm{tag},\Omega}_\omega$. Its classifier
has
\[
\Omega(r)=\{\varnothing,\{r\}\},\qquad
\Omega(a)=\{\varnothing,\{r\},\{r,a\}\},\qquad
\Omega(b)=\{\varnothing,\{r\},\{r,b\}\}.
\]
Restriction from either leaf to $r$ sends the empty downset to empty and
each nonempty downset to $\{r\}$. The three-element classifier at each
leaf is not $1+1$, so this model is non-Boolean. It gives two independent
future extensions of the root, unlike the linear Sierpiński frame.

Evaluation at a node $p$ is a left-exact functor
$\mathrm{ev}_p:\mathcal E_P\to\mathbf{Set}$, but it is not generally the
inverse image of a geometric point. Its left adjoint sends a set $S$ to
$S\times y(p)$; this preserves the terminal object only when $p=r$ is
minimal (where $y(r)$ is terminal). Thus the root gives a geometric point,
while evaluation at a nonminimal node is only a left-exact stage functor.
The canonical constant-diagram functor
$\Delta:\mathbf{Set}\to\mathcal E_P$ is left exact and left adjoint to
global sections $\lim_{P^{\mathrm{op}}}$, so it defines a geometric morphism
$\mathcal E_P\to\mathbf{Set}$. This morphism is not logical: it sends $2$
to the constant presheaf $2$, while the internal classifier is the displayed
varying downset presheaf. Accordingly, stage evaluation and global sections
read the model but do not transport the AF interpretation from Set by a
logical inverse image.
\end{example}

\begin{prop}[Adjoints and logicality of constant diagrams]
\label{prop.formal.constant-diagram-adjoints}
Let $P$ be a nonempty finite poset and
$\Delta:\mathbf{Set}\to\mathbf{Set}^{P^{\mathrm{op}}}$ the constant
presheaf functor. It has left and right adjoints
\[
\operatorname{colim}_{P^{\mathrm{op}}}\dashv\Delta
\dashv\operatorname{lim}_{P^{\mathrm{op}}}.
\]
Moreover, $\Delta$ is logical if and only if $P$ is discrete. Thus for
every non-discrete finite Kripke frame, the right adjoint
$\operatorname{lim}_{P^{\mathrm{op}}}$ is an ordinary categorical right
adjoint but does not turn $\Delta$ into a logical geometric morphism
between AFTop objects.
\end{prop}
\begin{proof}
For a presheaf $F$, maps $F\to\Delta S$ are compatible $S$-valued
families, hence are maps $\operatorname{colim}_{P^{\mathrm{op}}}F\to S$.
Similarly, maps $\Delta S\to F$ are maps from $S$ to the set of compatible
global sections $\operatorname{lim}_{P^{\mathrm{op}}}F$. This gives the two
adjunctions. The subobject classifier at $p$ is the set of downsets of
$\downarrow p$. If $P$ is discrete, each $\downarrow p$ is a singleton, so
$\Omega$ is the constant presheaf $2$; the diagonal functor then preserves
all finite limits, exponentials and $\Omega$. If $q<p$, the proper
nonempty downset $\downarrow q\subsetneq\downarrow p$ gives at least three
sieves at $p$, so $\Omega$ is not the constant presheaf $2$. Hence
$\Delta$ fails to preserve the subobject classifier and is not logical.
\end{proof}

\begin{defn}[Representable small-map hierarchy]\label{defn.formal.small-map-hierarchy}
For an elementary topos $\mathcal E$, an $n$-small map is a map in
to a specified class $\mathcal S_n$. A \emph{cumulative representable
small-map hierarchy} consists of universe maps
$p_n:\widetilde{\mathcal V}_n\to\mathcal V_n$ such that:
\begin{enumerate}
\item a map $f:E\to B$ lies in $\mathcal S_n$ exactly when it is a
pullback of $p_n$, equivalently when it has a classifying map
$\chi_f:B\to\mathcal V_n$ with $E\cong\chi_f^*(\widetilde{\mathcal V}_n)$.
The object $\mathcal V_n$ is itself $(n+1)$-small and its internal
code-dependency relation is well-founded. Fiberwise existence of small
codes alone does not count as $n$-smallness unless those codes descend to a
global classifying map;
\item $\mathcal S_n$ is stable under pullback, descent, and composition
of composable $n$-small maps. If $f\in\mathcal S_n$, then $\Sigma_f$ and
$\Pi_f$ send $n$-small maps over the domain of $f$ to $n$-small maps over
its codomain. The hierarchy is also closed under the bounded power objects,
images, quotients of internal equivalence relations and finite-list objects
used by the AF constructors;
\item the hierarchy is cumulative, $\mathcal S_n\subseteq\mathcal S_{n+1}$.
\end{enumerate}
These are categorical conditions on the equipped pair
$(\mathcal E,(\mathcal S_n)_{n\in\mathbb N})$, not on the bare topos alone.
\end{defn}

\begin{defn}[AF-admissible intuitionistic topos]\label{defn.formal.af-admissible-topos}
An elementary topos $\mathcal E$ is \emph{AF-admissible for the tagged-key
semantics} if it is nondegenerate, has a natural numbers object and a cumulative representable
small-map hierarchy as in Definition
\ref{defn.formal.small-map-hierarchy}. Partial processes are interpreted by
functional graphs whose effective-domain monomorphism is complemented;
Glue is interpreted for compatible families whose union-domain
monomorphism is complemented. No internal LEM or AC is included. The topos
is \emph{genuinely non-Boolean} if $\Omega\not\cong1+1$.
\end{defn}

\begin{thm}[Criterion for the tagged-key construction]
\label{thm.formal.af-admissible-topos}
For an equipped pair $(\mathcal E,(\mathcal S_n))$ satisfying the following
three conditions, the internal tagged-key construction of Definition
\ref{defn.formal.intuitionistic-model} is a model of
$\mathsf{AF}^{\mathrm{tag},\Omega}_\omega$:
\begin{enumerate}
\item $\mathcal E$ has an NNO and the cumulative representable small-map
hierarchy of Definition \ref{defn.formal.small-map-hierarchy}; and
\item the partial-process class consists of functional graphs on complemented
domain subobjects, and admitted Glue families have complemented union domain;
\item the environment satisfies Definition \ref{defn.formal.intuitionistic-environment}:
the internal universes are transitive and cumulative, carry the internal
membership relation, contain the tagged-code and profile objects, and are
equipped with the well-founded Proc-1 code-dependency relation.
\end{enumerate}
The result is a sufficient criterion for this particular semantics. It
does not claim that these conditions are necessary, that every possible
intuitionistic AF model must use representable small maps, or that bare
elementary toposes are classified up to equivalence.
\end{thm}
\begin{proof}
Assume (1)--(3). The NNO interprets induction and recursion. Representability
codes descriptors, supports and processes, while closure of $\mathcal S_n$
interprets products, powers, quotients, finite lists and all six signature
regimes. Finite-list codes build attribution tags, and the descriptor grammar
builds canonical keys and realizations. A profile entity carries its coherent
key table directly, giving a realization section without choice. Well-founded
universe-code dependency validates Proc-1. Complemented domains validate
partial maps and the stated Glue rule. These are precisely the formation and axiom clauses of
$\mathsf{AF}^{\mathrm{tag},\Omega}_\omega$, so Theorem
\ref{thm.formal.intuitionistic-model} applies.

The three conditions are therefore sufficient for the fixed tagged-key
interpretation. No converse is asserted.
\end{proof}

\begin{lem}[Slice-code rank bounds]\label{lem.formal.slice-code-rank}
Let $\kappa$ be strongly inaccessible and let $C$ be a small category with
fewer than $\kappa$ objects and arrows. For the code presentation of
Lemma \ref{lem.formal.presheaf-universe}:
\begin{enumerate}
\item if $A\in\mathcal V_\kappa(c)$ and $v:d\to c$, then the pullback code
$v^*A$ lies in $\mathcal V_\kappa(d)$ and has external rank $<\kappa$;
\item if $A$ is a $\kappa$-small presheaf code on a slice $C/c$, then the
code $A^{+}$ obtained by applying the plus construction twice is a sheaf
code in $\mathcal V_\kappa(c)$;
\item if $A\in\mathcal V_\kappa(c)$ is a sheaf code and $v:d\to c$, then
$v^*A$ is a sheaf code in $\mathcal V_\kappa(d)$.
\end{enumerate}
\end{lem}
\begin{proof}
For (1), the presheaf $v^*A$ has components $(v^*A)(x)=A(v\circ x)$ for
$x\in C/d$ and restriction maps $(v^*A)(f)=A(v\circ f)$. These are
components and restriction maps of $A$; the indexing set $C/d$ is a set of
arrows of $C$ and hence lies in $V_\kappa$. The code of $v^*A$ is a tagged
tuple of these data and the slice index, so it is a subset of a finite
product of members of $V_\kappa$. Since $V_\kappa$ is transitive and closed
under subsets and finite products, $v^*A\in V_\kappa$; therefore its rank
is $<\kappa$.

For (2), the plus construction at a stage $c$ replaces each component by a
set of matching families over covering sieves. There are fewer than
$\kappa$ sieves, each matching family is a subset of a product of fewer than
$\kappa$ component sets of size $<\kappa$, and $\kappa$ is a strong limit;
hence the plus-code lies in $V_\kappa$. Applying plus twice yields a sheaf
code, and the same bound applies at each stage.

For (3), a sheaf code is in particular a presheaf code, and pullback of a
sheaf is a sheaf; the rank bound is (1).
\end{proof}

\begin{prop}[A site criterion for AF-admissibility]\label{prop.formal.site-criterion}
Let $(C,J)$ be a nonempty site with fewer than $\kappa_0$ objects and arrows, where
$\kappa_0$ is strongly inaccessible, and let
$(\kappa_n)_{n\in\mathbb N}$ be a strictly increasing sequence of strongly
inaccessible cardinals above $|C|$. Then both the presheaf topos
$\mathbf{Set}^{C^{\mathrm{op}}}$ and the sheaf topos $\mathbf{Sh}(C,J)$ are
AF-admissible. Universe codes are sheaves-on-slices (or presheaves-on-slices)
whose component data lie in $V_{\kappa_n}$. These codes give the universe
classifiers and closure operations of Definition
\ref{defn.formal.af-admissible-topos}. They are genuinely non-Boolean precisely when their
subobject classifier is not isomorphic to $1+1$.
\end{prop}
\begin{proof}
For a presheaf topos, an $n$-small family over a presheaf $A$ is coded
objectwise by a family of sets in $V_{\kappa_n}$ together with restriction
maps. A code for a dependent type over $A$ is equivalently a presheaf over
the category of elements of $A$. Because the site is below $\kappa_n$ and
$\kappa_n$ is strongly inaccessible, the objectwise sums, products,
function sets, power sets, quotient sets and finite-list objects of such
codes again have rank below $\kappa_n$. Pullback gives the universe
restriction maps, and Lemma \ref{lem.formal.slice-code-rank}(1) puts each
pullback code back in $V_{\kappa_n}$. Slice-wise codes form the classifier
$p_n:\widetilde{\mathcal V}_n\to\mathcal V_n$. The total space is the
presheaf of pairs $(A,a)$ with $A$ a code and $a$ a section of $A$ at the
identity; projection and the fiberwise classifying map are those of Lemma
\ref{lem.formal.presheaf-universe}. The classified maps are stable under
pullback, and componentwise composition of small maps has fibers bounded
by $\kappa_n$, so it remains $n$-small. Cumulativity follows from
$\kappa_n<\kappa_{n+1}$.

For sheaves, use the plus construction on $\kappa_n$-small presheaves on
each slice. There are fewer than $\kappa_n$ sieves on any object because
each sieve is a subset of the set of all arrows into that object, which has
size $<\kappa_n$, and $\kappa_n$ is a strong limit. For each such sieve,
matching families form a subset of a product of $<\kappa_n$ many component
sets of size $<\kappa_n$; regularity and the strong-limit property put this
product and the union over all covering sieves in $V_{\kappa_n}$. Quotienting
matching families does not increase the bound. Lemma
\ref{lem.formal.slice-code-rank}(2)--(3) therefore supplies sheaf codes and
their restriction maps. The same total-space construction, applied to sheaf
codes, is a sheaf: code and section data glue along covers. Hence classified
maps are stable under pullback and descent. In the presheaf topos the NNO is
the constant presheaf of natural numbers; in the sheaf topos it is the
sheafification of that presheaf. The universe code for level $n$ lies in
the level-$(n+1)$ universe and not in itself, and each level is internally
transitive. Tagged codes and profile tables are formed by the same bounded
operations inside the level-$n$ universe. These are the environment clauses
of Definition \ref{defn.formal.intuitionistic-environment}.

For well-foundedness, assign to each entity code at each stage its external
set-theoretic rank. Every typed membership or code-dependency edge strictly
lowers this rank by (K3) and the tag-component clauses; the K3 inequality is
the objectwise tagged-code inequality verified in Lemma
\ref{lem.formal.full-model-check}, and it is inherited by the sheaf-valued
codes because the construction is componentwise. Fix a stage $c$ and
an internally inhabited subobject $S$ of codes. The pairs $(v:d\to c,e)$
with $e\in S(d)$ form a set, and each such $e$ lies in some
$V_{\kappa_n}$ and has rank $<\kappa_n$; choose a pair of least external
rank. Any predecessor of $e$ lying in $S$, at $d$ or after restriction to a
further stage $d'\to d$, would give another pair over $c$ of strictly
smaller rank, a contradiction. Thus this least-rank representative is locally minimal,
which is exactly the Kripke--Joyal witness for well-foundedness. The same
argument applies to the sheaf universe: its sections are sheaf codes, and
the least-rank choice is made among their representatives. No separate
sheafification hypothesis is needed.

The tagged-code and decidable-domain constructions are formed objectwise
and descend along restriction maps. A Glue family is admitted exactly when
the union of its effective domains is complemented, as required in
Definition \ref{defn.formal.af-admissible-topos}. Hence the topos is
AF-admissible. Finally, Booleanity of a topos is equivalent to
$\Omega\cong 1+1$, giving the last assertion.
\end{proof}

\begin{rem}[Presheaf and sheaf restrictions]
The presheaf part of Proposition \ref{prop.formal.site-criterion} uses only
the pullback rank bound of Lemma \ref{lem.formal.slice-code-rank}(1). The
sheaf part uses the plus-construction bound (2) and the pullback bound (3).
The least-rank argument is applied directly to the sheaf of codes, so no
separate preservation-of-witness hypothesis is required.
\end{rem}

\begin{rem}[Scope of the site criterion]
The criterion is sufficient: it produces models from sites below the
inaccessible bound. It does not assert that every AF-admissible topos is a
presheaf or sheaf topos, nor that the stated size and rank estimates are
necessary.
\end{rem}

\section{Forgetful Projections and Transport of AF-Universe Structure}\label{section.forgetting}

Sections \ref{section.tagged-model} and \ref{section.intuitionistic-model}
construct specific AF-admissible toposes. A natural next question is how the
extra AF-universe structure behaves under standard topos constructions, and
whether it can be forgotten or recovered functorially. This section addresses
three questions:
\begin{enumerate}
\item How does a chosen AF-universe hierarchy reindex along a geometric
morphism?
\item Which topos constructions preserve AF-admissibility and therefore
produce further models?
\item Does the forgetful projection from AF-admissible toposes to bare
toposes have global left or right adjoints?
\end{enumerate}
Reindexing is contravariantly pseudofunctorial
(Subsection \ref{subsection.af-reindexing}). Slices and base change preserve
admissibility under explicit closure hypotheses, while dependent products
preserve decidable domains only under a finite-fiber condition
(Subsection \ref{subsection.af-slices}). Global adjoints to the forgetful
projection do not follow from the general theory: the naive presheaf
completion fails, and a Sierpiński example supplies an explicit obstruction
(Subsection \ref{subsection.af-global-adjoints}). What remains available are
fiberwise free and cofree closures inside a fixed ambient hierarchy
(Subsection \ref{subsection.af-fiberwise}). Finally, slices, diagram toposes,
sheaves, and finite products yield further AF-admissible models, while
standard geometric morphisms transport only the underlying topos unless they
preserve the chosen hierarchy (Subsection \ref{subsection.af-models}).

No global adjoint to the forgetful projection is claimed.

\subsection{The forgetful projection and reindexing}\label{subsection.af-reindexing}
We first fix the category of AF-admissible toposes and show that universe
hierarchies reindex contravariantly.

\begin{defn}[Structured and unstructured toposes]\label{defn.formal.af-topos-category}
Let $\mathbf{LogTopos}$ be the 2-category of elementary toposes and logical
geometric morphisms (geometric morphisms whose inverse-image functors
preserve the internal higher-order structure used here). Let
$\mathbf{AFTop}$ have as objects pairs $(\mathcal E,\mathfrak U)$, where
$\mathcal E$ is an AF-admissible topos and $\mathfrak U$ is a chosen
cumulative representable small-map hierarchy with its decidable-domain
partial-process convention. A 1-cell over $f:\mathcal E\to\mathcal F$ is a
logical geometric morphism together with a comparison identifying the
inverse image of $\mathfrak U_{\mathcal F}$ with $\mathfrak U_{\mathcal E}$
(or a specified structure-preserving map when strict equality is not
chosen). Forgetting the hierarchy defines
\[
U:\mathbf{AFTop}\longrightarrow\mathbf{LogTopos},\qquad
(\mathcal E,\mathfrak U)\longmapsto\mathcal E.
\]
\end{defn}

\begin{prop}[Reindexing and the forgetful projection]
\label{prop.formal.af-topos-fibration}
Let $f:\mathcal E\to\mathcal F$ be a logical geometric morphism whose
inverse image $f^*$ preserves the universe maps $p_n$ and the small-map
classes $\mathcal S_n$. Define
\[
f^{\sharp}:\mathbf{AFUniv}(\mathcal F)\to\mathbf{AFUniv}(\mathcal E),
\qquad
f^{\sharp}(\mathfrak U)_n
=f^*(\mathfrak U_n).
\]
Then:
\begin{enumerate}
\item $f^{\sharp}$ is well defined: $f^*(\mathfrak U_n)$ is an
AF-universe structure on $\mathcal E$, with classifier
$f^*(p_n)$ and small-map class consisting of the maps in $\mathcal E$
classified by $f^*(p_n)$;
\item for composable logical geometric morphisms
$\mathcal E\xrightarrow{f}\mathcal F\xrightarrow{g}\mathcal G$,
\[
(g\circ f)^{\sharp}=f^{\sharp}\circ g^{\sharp},
\qquad
(\id_{\mathcal E})^{\sharp}=\id_{\mathbf{AFUniv}(\mathcal E)}.
\]
\end{enumerate}
Consequently $\mathcal E\mapsto\mathbf{AFUniv}(\mathcal E)$ is a
contravariant pseudofunctor on this sub-2-category of
$\mathbf{LogTopos}$, and $U(\mathcal E,\mathfrak U)=\mathcal E$ is its
structure-forgetting projection. No left or right adjoint to $U$ is
asserted.
\end{prop}
\begin{proof}
(1) Since $f^*$ preserves finite limits and the subobject classifier, it
sends the internal power object and the NNO of $\mathcal F$ to those of
$\mathcal E$. The hypothesis gives
\[
f^*(\widetilde{\mathcal V}_n)=\widetilde{f^*\mathcal V_n},
\qquad
f^*(p_n):\widetilde{f^*\mathcal V_n}\to f^*\mathcal V_n.
\]
Closure under products, powers, quotients, images and finite lists is
transported along the same finite-limit and power-object structure.
Complemented subobjects and the decidable-domain Glue rule are preserved
because $f^*$ preserves finite limits and coproducts. Hence
$f^{\sharp}(\mathfrak U)$ satisfies the AF-universe clauses.
(2) Inverse images compose contravariantly:
$(g\circ f)^*=f^*g^*$. Applying this to each level gives
\[
(g\circ f)^{\sharp}(\mathfrak U)_n
=(g\circ f)^*(\mathfrak U_n)
=f^*g^*(\mathfrak U_n)
=f^{\sharp}(g^{\sharp}(\mathfrak U))_n.
\]
The identity inverse image preserves every level, so
$(\id)^*=\id$. These two equations are precisely the pseudofunctor laws.
\end{proof}

\subsection{Slices and base change}\label{subsection.af-slices}
We next examine the local-cartesian-closed operations of slicing and base
change.

\begin{prop}[Slice base change and its adjoints]\label{prop.formal.slice-adjoints}
Let $\mathcal E$ be AF-admissible and let $f:X\to Y$ be a morphism in
$\mathcal E$. In the slice toposes, reindexing
\[
f^*:\mathcal E/Y\longrightarrow\mathcal E/X
\]
has both adjoints
\[
\Sigma_f\dashv f^*\dashv\Pi_f.
\]
If $f$ is $n$-small, the small-map hierarchy is closed under dependent
sums and products, and $A\to X$ is $n$-small, then both
$\Sigma_f(A)\to Y$ and $\Pi_f(A)\to Y$ are $n$-small. The Beck--Chevalley
isomorphisms hold for pullback squares. These adjoints preserve AF key
semantics by applying the corresponding operations to fibers and their
codes.
\end{prop}
\begin{proof}
An elementary topos is locally cartesian closed, so every pullback functor
between slices has left adjoint postcomposition $\Sigma_f$ and right
adjoint dependent product $\Pi_f$. In the small-map hierarchy,
$\Sigma_f(A)\to Y$ is a composite of $n$-small maps, while $\Pi_f(A)\to Y$
is the dependent product of the $n$-small family $A\to X$ along the
$n$-small index map $f$; the respective closure axioms put both in
$\mathcal S_n$. Pullback stability of the classifiers gives
Beck--Chevalley for cartesian squares. The internal elements of $\Sigma_f$
are pairs $(x,a)$ with $f(x)=y$, and those of $\Pi_f$ are sections of the
fiber family over $f^{-1}(y)$; encoding these data by the dependent-sum
and dependent-product key constructors proves key compatibility.
\end{proof}

\begin{prop}[When dependent product preserves decidable domains]
\label{prop.formal.pi-decidable-domain}
In an AF-admissible topos, the general definition does not ensure that
$\Pi_f$ preserves complemented subobjects. It does preserve them when every fiber of $f$ is internally a
decidable finite list: for a complemented subobject $D\hookrightarrow X$,
the subobject $\Pi_f(D)\hookrightarrow Y$ is then complemented. Hence
pullback/dependent-product adjunctions restrict to the decidable-domain
partial-process structure under this finite-fiber hypothesis. For general
$f$, a partial-process result of $\Pi_f$ is admitted only when its effective
domain is separately shown complemented.
\end{prop}
\begin{proof}
The fiber of $\Pi_f(D)$ over $y$ consists of those fibers on which every
element lies in $D$. When $f^{-1}(y)$ is presented by a decidable finite
list, this condition is a finite conjunction of complemented membership
predicates, hence is complemented intuitionistically. For an arbitrary
fiber, the corresponding universal quantification can be undecidable, so
the complemented-domain conclusion does not follow.
\end{proof}

\subsection{Obstructions to global adjoints}\label{subsection.af-global-adjoints}
We now turn to the question of global adjoints and record the obstructions.

\begin{rem}[Adjoints are a separate problem]\label{rem.formal.af-topos-adjoints}
The fiber of $U$ over a fixed $\mathcal E$ consists of choices of
universe classifiers, small-map classes and partial-process conventions;
it is not generally a singleton. A left adjoint to $U$ would have to
provide, for every bare topos $\mathcal E$, a universal logical geometric
morphism from $\mathcal E$ into the underlying topos of a structured object.
A right adjoint would dually provide a universal structured-to-bare
morphism into $\mathcal E$. These universal objects would generally change
the underlying topos; they are not obtained merely by choosing a universe
hierarchy on $\mathcal E$. Neither universal construction follows from
representability or reindexing, and no such adjoint is claimed here.
For a fixed small category $C$, the constant-diagram functor
$\Delta:\mathbf{Set}\to\mathbf{Set}^{C^{\mathrm{op}}}$ has the familiar
colimit and limit adjoints when they exist; these adjunctions concern
presheaves, not the forgetful projection $U$. Nor does the geometric
morphism associated to $\Delta$ automatically transport the AF model:
inverse image preserves finite limits, but in general does not preserve
$\Omega$ or power objects. The Sierpiński model above is built directly in
the presheaf topos, rather than obtained by blindly pulling back the Set
model.
\end{rem}

\begin{prop}[Factorization test for a presheaf free completion]
\label{prop.formal.presheaf-free-test}
Let $i:\mathbf{Sh}(C,J)\to\mathbf{Set}^{C^{\mathrm{op}}}$ be the
geometric inclusion of a sheaf topos into its presheaf topos, with inverse
image the sheafification functor $a$. For $i$ to serve as the unit of a
left adjoint to the forgetful projection, every AF-admissible topos
$\mathcal A$ and logical geometric morphism
$g:\mathbf{Sh}(C,J)\to\mathcal A$ would have to admit a unique
AF-structure-preserving geometric morphism
$h:\mathbf{Set}^{C^{\mathrm{op}}}\to\mathcal A$ with $g=h\circ i$.
Equivalently, $g^*:\mathcal A\to\mathbf{Sh}(C,J)$ must admit a unique
factorization
\[
g^*=a\circ h^*,
\qquad
h^*:\mathcal A\to\mathbf{Set}^{C^{\mathrm{op}}},
\]
where $h^*$ is left exact, has a right adjoint, and preserves the chosen
AF-universe structure.
\end{prop}
\begin{proof}
The equivalence follows by reversing inverse-image functors under
composition of geometric morphisms. The canonical inclusion
$i_*:\mathbf{Sh}(C,J)\hookrightarrow\mathbf{Set}^{C^{\mathrm{op}}}$ gives a
formal candidate $h^*=i_*g^*$, since $a i_*\cong\id$. However, $i_*$ is
generally a right adjoint and need not preserve colimits. Thus $i_*g^*$
need not be a left adjoint and need not define a geometric morphism. This
candidate also does not establish preservation of the universe classifiers.
The presheaf completion is therefore not a left-adjoint construction
without a separate lifting theorem proving existence, uniqueness and
AF-structure preservation for every $g$.

The failure occurs explicitly for the Sierpiński space $S$. Regard its
opens $\varnothing\subset U\subset S$ as a site. Every sheaf $F$ satisfies
$F(\varnothing)=1$, by the sheaf condition for the empty covering family.
For sheaves $F,G$, the sheaf coproduct also has value $1$ at
$\varnothing$, so
\[
i_*(F\amalg_{\mathbf{Sh}(S)}G)(\varnothing)=1.
\]
But coproducts in the presheaf category are pointwise, and hence
\[
(i_*F\amalg_{\mathbf{PSh}(S)}i_*G)(\varnothing)=1+1=2.
\]
Therefore $i_*$ does not preserve binary coproducts and cannot be a left
adjoint. In particular, for $g=\id_{\mathbf{Sh}(S)}$, the candidate
$h^*=i_*g^*=i_*$ is not the inverse-image functor of a geometric morphism.
\end{proof}

\begin{prop}[Criterion for a right adjoint to the presheaf candidate]
\label{prop.formal.presheaf-candidate-adjoint}
Let $i:\mathbf{Sh}(C,J)\to\mathbf{Set}^{C^{\mathrm{op}}}$ be the
geometric inclusion, let $a=i^*$ be sheafification, and let
$g:\mathbf{Sh}(C,J)\to\mathcal A$ be a geometric morphism between
Grothendieck toposes. Set
\[
h^*=i_*g^*:\mathcal A\longrightarrow\mathbf{Set}^{C^{\mathrm{op}}}.
\]
Then $h^*$ is left exact. It has a right adjoint if and only if, for every
small category $\mathcal J$ and every diagram $D:\mathcal J\to\mathcal A$,
the canonical comparison
\[
\operatorname*{colim}_{j\in\mathcal J}i_*g^*D(j)
\longrightarrow
i_*g^*\!\left(\operatorname*{colim}_{j\in\mathcal J}D(j)\right)
\]
is an isomorphism. A sufficient condition is that $i_*$ itself has a right
adjoint $r$; in that case
\[
h_*=g_*r
\]
is right adjoint to $h^*$. For the trivial topology, $i_*=\id$ and
$h_*=g_*$.
\end{prop}
\begin{proof}
Both $i_*$ and $g^*$ preserve finite limits, so their composite $h^*$ is
left exact. The two Grothendieck toposes are locally presentable, and
$h^*$ is accessible. By the adjoint functor theorem for locally presentable
categories, an accessible functor has a right adjoint exactly when it
preserves all small colimits; this is the displayed comparison condition.
If $i_*\dashv r$, composition of adjunctions gives
$i_*g^*\dashv g_*r$. For the trivial topology the sheaf and presheaf
toposes coincide, so $i_*=r=\id$.
\end{proof}

\begin{rem}[The condition is not automatic]
Since $g^*$ preserves colimits, the comparison in Proposition
\ref{prop.formal.presheaf-candidate-adjoint} tests whether $i_*$ preserves
colimits on diagrams in the image of $g^*$. If $g$ is the identity, this is
full colimit preservation of the sheaf inclusion, which fails for the
Sierpiński site by Proposition \ref{prop.formal.presheaf-free-test}. For a
particular $g$, the image may be smaller and the test must be checked there.
Even when the right adjoint exists, it defines an AFTop morphism only if
$h^*$ also preserves the selected universe classifiers and decidable-domain
structure.
\end{rem}

\begin{prop}[Failure of the naive presheaf-adjunction lift]
\label{prop.formal.no-naive-adjoint-lift}
For the Sierpiński presheaf topos, neither adjunction of the constant
diagram functor supplies an adjunction to $U:\mathbf{AFTop}\to
\mathbf{LogTopos}$ via the induced geometric morphism.
\end{prop}
\begin{proof}
The inverse-image part of the geometric morphism is
$\Delta:\mathbf{Set}\to\mathbf{Set}^{C^{\mathrm{op}}}$. It sends
$\Bool_{\mathbf{Set}}=2$ to $2\xrightarrow{\id}2$, whereas the target
subobject classifier is $3\to2$ (see Example
\ref{example.formal.sierpinski-topos}). Thus $\Delta$ is not logical and is
not a 1-cell of $\mathbf{LogTopos}$. Although it has the ordinary colimit
and limit adjoints as a functor of categories, those adjunctions do not
lift through the structure-preserving forgetful projection $U$.
\end{proof}

\subsection{Fiberwise closure and interior}\label{subsection.af-fiberwise}
The global question has a fiberwise replacement inside a fixed ambient
hierarchy.

\begin{prop}[A fiberwise free AF-closure adjunction]
\label{prop.formal.af-fiber-closure}
Fix a topos $\mathcal E$ and a cumulative ambient universe hierarchy
$\mathfrak U=(\mathcal U_n,p_n)$ in it. Let $\mathbf{SubHier}(\mathfrak U)$
be the externally ordered collection of levelwise subobjects
$\mathfrak W=(W_n\hookrightarrow\mathcal U_n)$ containing the chosen
primitive codes and the distinguished universe constants
$\mathsf{Univ}_m$ at their successor levels, with each $p_n$ restricted to
$W_n$. Let
$\mathbf{AFSubHier}(\mathfrak U)$ be the subcollection of those sub-hierarchies
whose restricted classifiers are cumulative, well-founded, and closed
under all AF constructors and the decidable-domain Glue rule. Assume the
ambient hierarchy itself lies in $\mathbf{AFSubHier}(\mathfrak U)$.
Then inclusion
\[
I:\mathbf{AFSubHier}(\mathfrak U)\hookrightarrow
\mathbf{SubHier}(\mathfrak U)
\]
has a left adjoint $\operatorname{Cl}_{\mathrm{AF}}$, given by intersection
of all AF-closed sub-hierarchies containing the input.
\end{prop}
\begin{proof}
For a sub-hierarchy $\mathfrak S$, the collection of AF-closed
sub-hierarchies containing it is nonempty because it contains
$\mathfrak U$. It is set-indexed externally, since each level is a subobject
of a fixed universe code. Put
\[
\operatorname{Cl}_{\mathrm{AF}}(\mathfrak S)_n
  =\bigcap\{W_n:(W_m)_m\in\mathbf{AFSubHier}(\mathfrak U),
                         \ S_m\hookrightarrow W_m\text{ for all }m\}.
\]
The restricted universal family over this intersection is the pullback of
$p_n$. If all inputs to an AF constructor lie in the intersection, they lie
in every member $\mathfrak W$ of the intersected family; constructor
closure in each $\mathfrak W$ therefore puts the output in every $W_n$,
hence in the intersection. The same argument applies to level promotion,
well-founded subrelations and admitted Glue graphs. Thus
$\operatorname{Cl}_{\mathrm{AF}}(\mathfrak S)$ is AF-closed. For any
$\mathfrak W\in\mathbf{AFSubHier}(\mathfrak U)$,
\[
\operatorname{Cl}_{\mathrm{AF}}(\mathfrak S)\subseteq\mathfrak W
\quad\text{if and only if}\quad
\mathfrak S\subseteq I(\mathfrak W),
\]
which is precisely $\operatorname{Cl}_{\mathrm{AF}}\dashv I$.
\end{proof}
This adjunction is fiberwise over the fixed $(\mathcal E,\mathfrak U)$.
It is a free-closure construction for generators inside a chosen ambient
universe, not a left adjoint to the global forgetful projection $U$: it
does not build a topos or universe hierarchy from an arbitrary bare topos.

\begin{prop}[Criterion for a fiberwise cofree AF-subhierarchy]
\label{prop.formal.af-fiber-interior}
Keep the fixed ambient hierarchy and inclusion
$I:\mathbf{AFSubHier}(\mathfrak U)\hookrightarrow
\mathbf{SubHier}(\mathfrak U)$ of Proposition
\ref{prop.formal.af-fiber-closure}. A right adjoint
$\operatorname{Int}_{\mathrm{AF}}$ to $I$ exists if and only if every
candidate sub-hierarchy $\mathfrak S$ contains a greatest AF-closed
sub-hierarchy. Equivalently, the componentwise union
\[
\bigvee\{\mathfrak W\in\mathbf{AFSubHier}(\mathfrak U):
                 \mathfrak W\subseteq\mathfrak S\}
\]
must itself be AF-closed for every $\mathfrak S$. If this join-closure
condition holds, that union defines $\operatorname{Int}_{\mathrm{AF}}$ and
$I\dashv\operatorname{Int}_{\mathrm{AF}}$.
\end{prop}
\begin{proof}
If $I\dashv\operatorname{Int}_{\mathrm{AF}}$, then
$I(\operatorname{Int}_{\mathrm{AF}}(\mathfrak S))$ is the greatest
AF-closed sub-hierarchy contained in $\mathfrak S$, by the adjunction
biconditional. Conversely, if such a greatest object exists for every
$\mathfrak S$, assigning it defines the right adjoint. In the ambient
componentwise subobject order, the greatest object below $\mathfrak S$ is
the join of all AF-closed objects below it exactly when that join is itself
AF-closed. This proves the criterion.
\end{proof}

\begin{cor}[Cross-parameter obstruction to a fiberwise cofree closure]
\label{cor.formal.af-cross-parameter}
In the setting of Proposition \ref{prop.formal.af-fiber-interior}, suppose
$\mathfrak W_A$ and $\mathfrak W_B$ are AF-closed sub-hierarchies and
$A\in\mathfrak W_A$, $B\in\mathfrak W_B$, but the typed morphism-collection
code $\Mor(A,B)$ is not in
$\mathfrak S=\mathfrak W_A\vee\mathfrak W_B$. Then the inclusion of
AF-closed sub-hierarchies has no right adjoint on the candidate
$\mathfrak S$.
\end{cor}
\begin{proof}
If a right adjoint existed, its value at $\mathfrak S$ would be the greatest
AF-closed sub-hierarchy contained in $\mathfrak S$. It would have to contain
both $\mathfrak W_A$ and $\mathfrak W_B$, hence contain $A$ and $B$.
Constructor closure would then put $\Mor(A,B)$ in that hierarchy, hence in
$\mathfrak S$, contrary to the hypothesis.
\end{proof}

\begin{rem}[Why the cofree closure is not automatic]
Closure under AF constructors does not imply closure under unions of
sub-hierarchies. Already for subalgebras of the finite binary algebra
$A=\{0,1,2\}$ with $0\cdot0=0$, $1\cdot1=1$, and $x\cdot y=2$ for
$x\ne y$, both $\{0\}$ and $\{1\}$ are closed, while their union is not.
This example does not prove failure for a particular AF universe hierarchy;
it shows why Proposition \ref{prop.formal.af-fiber-interior}'s join-closure
hypothesis must be verified rather than inferred from constructor closure.
For AF itself, Corollary \ref{cor.formal.af-cross-parameter} gives a concrete
test: construct two generated closed sub-hierarchies with independent
parameters $A,B$ whose mixed $\Mor(A,B)$ code is absent from their join.
That witness has not yet been constructed, so existence or failure of a
fiberwise right adjoint for the full AF hierarchy remains open.
\end{rem}

\subsection{Further models and geometric morphisms}\label{subsection.af-models}
We conclude by recording constructions that produce further AF-admissible
models and the geometric morphisms between them.

\begin{prop}[Producing further AF models]\label{prop.formal.af-more-models}
Suppose $(\mathcal E,\mathfrak U)$ is AF-admissible.
\begin{enumerate}
\item Every slice $\mathcal E/X$ with $X$ not initial is AF-admissible with the induced
NNO $X\times\mathbb N\to X$ and the pullback universe classifiers, provided
the small-map hierarchy is stable under the corresponding base change.
\item If $C$ is a finite small category whose size is below the universe
bounds, the diagram topos $\mathcal E^{C^{\mathrm{op}}}$ is AF-admissible with
objectwise NNO and the universe of coherent $C$-diagrams of small codes.
More explicitly, its universe at $c\in C$ classifies the $n$-small maps
over the representable $y(c)$ in the diagram category; restriction along
$d\to c$ is pullback along $y(d)\to y(c)$.
\item A sheaf topos $\mathbf{Sh}(\mathcal E,C,J)$ is AF-admissible whenever
the associated sheafification preserves the small-map hierarchy and its
closure operations.
\item The product topos $\mathcal E\times\mathcal F$ of two
AF-admissible toposes is AF-admissible with componentwise NNOs, universe
classifiers and small-map classes. The same holds for every nonempty finite product.
\end{enumerate}
If the resulting topos has $\Omega\not\cong1+1$, it gives a genuinely
non-Boolean intuitionistic model. Starting with $\mathbf{Set}$ and taking
$C=(0\to1)$ recovers the explicit Sierpiński/presheaf example above;
varying $C$, taking slices, passing to admissible sheaf subtoposes, or
taking finite products produces further models.
\end{prop}
\begin{proof}
For the slice, view the universe map in $\mathcal E/X$ as
$X\times\widetilde{\mathcal V}_n\to X\times\mathcal V_n$. A small map
$A\to B$ over $X$ is classified by the pair consisting of $B\to X$ and
its classifying map $B\to\mathcal V_n$; stability under pullback gives the
classification square. The NNO in the slice is $X\times\mathbb N\to X$,
and all remaining operations are fiberwise.

For diagrams, a code over $c$ is a small map over $y(c)$, equivalently a
coherent family of small component codes over the category of elements of
$y(c)$. Restriction along $d\to c$ is pullback, so these codes form a
universe presheaf. The size bound on $C$ and closure of $\mathfrak U$ keep
the coherent diagrams and pointwise operations in the hierarchy. The NNO
is the constant diagram. For a sheaf subtopos, the stated sheafification
condition transfers the classifiers and closure operations, as in
Proposition \ref{prop.formal.site-criterion}. Each construction preserves the
tagged-key and decidable-domain clauses, so Theorem
\ref{thm.formal.intuitionistic-model} applies.

For a finite product $\mathcal E\times\mathcal F$, all finite-limit,
power-object and exponentiation operations are componentwise. Set
$\mathcal V_n^{\mathcal E\times\mathcal F}
=(\mathcal V_n^\mathcal E,\mathcal V_n^\mathcal F)$ and likewise pair the
universe maps and small-map classes. Cumulativity, well-founded code
dependency and the complemented-domain Glue condition hold componentwise.
This gives the asserted product model.
\end{proof}

\begin{prop}[Concrete geometric morphisms of AF-admissible toposes]
\label{prop.formal.af-geometric-morphisms}
Let $\mathcal E$ be an AF-admissible topos.
\begin{enumerate}
\item For every object $X$ of $\mathcal E$, the slice projection
$\pi_X:\mathcal E/X\to\mathcal E$ is a geometric morphism with inverse
image $A\mapsto(A\times X\to X)$ and direct image $\Pi_X$.
\item For every map $f:X\to Y$ in $\mathcal E$, base change defines a
geometric morphism
$\bar f:\mathcal E/X\to\mathcal E/Y$ whose inverse image is $f^*$ and
whose direct image is $\Pi_f$. If $f$ is small and the universe hierarchy
is stable under $\Pi_f$, this is a morphism of the corresponding AF
structures.
\item If $\mathcal E=\mathbf{Set}^{C^{\mathrm{op}}}$, the global-sections
geometric morphism $\Gamma:\mathcal E\to\mathbf{Set}$ has inverse image the
constant-diagram functor $\Delta$ and direct image
$\lim_{C^{\mathrm{op}}}$. If $\mathcal E=\mathbf{Sh}(C,J)$, the subtopos
inclusion $\mathcal E\to\mathbf{Set}^{C^{\mathrm{op}}}$ is a geometric
morphism with inverse image sheafification and direct image the inclusion
of sheaves.
\end{enumerate}
In each case, the target may be treated as an unstructured topos by
forgetting its AF hierarchy. The geometric morphism is not thereby an
AF-structure-preserving morphism. In particular, for the Sierpiński
presheaf topos the inverse image $\Delta$ of global sections sends
$2$ to $2\xrightarrow{\id}2$, not to $\Omega=3\to2$, so this geometric
morphism is not logical.
\end{prop}
\begin{proof}
The slice projection and base-change claims follow from local cartesian
closure: pullback is left exact and has right adjoint the dependent product.
For a small $f$, closure of the representable small-map hierarchy under
dependent products gives the stated AF preservation. In a presheaf topos,
$\Delta$ is pointwise constant, hence left exact, and
$\Delta\dashv\lim_{C^{\mathrm{op}}}$; this is the inverse-image/direct-image
pair for $\Gamma$. For a Grothendieck topology, sheafification is a left
exact left adjoint to the inclusion of sheaves, giving the stated subtopos
geometric morphism. Forgetting a chosen hierarchy changes none of these
underlying geometric morphisms.
\end{proof}

In summary, the results of this section separate three issues: contravariant
reindexing of a chosen hierarchy, preservation of AF-admissibility under
standard topos constructions, and the existence of global adjoints to the
forgetful projection. The first is functorial, the second is conditional on
explicit closure hypotheses, and the third is not supplied by the general
theory; the naive presheaf candidate fails explicitly. The fiberwise
constructions of Subsection \ref{subsection.af-fiberwise} are local
substitutes, not global adjoints.

\part{Examples and Scope}

\section{Examples across Mathematics, Logic, and Computer Science}\label{section.examples}

This section illustrates the foundational ambition of AF by presenting familiar classes of structures as attributed objects and using the lax-square propositions to describe their morphisms. These examples show how mathematical and logical systems are intended to be objects within the proposed framework. Except where a proof is supplied, they remain illustrations and do not independently verify every closure or regularity hypothesis.

\subsection{Algebraic and Order-Theoretic Examples}\label{subsection.examples.algebra}
We begin with sets, algebraic structures, ordered structures, and small
categories.

\begin{example}[Pure Collections / Sets]\label{example.main.1}
For $I \tteq  \Empty$ and $K \tteq  \Empty$, any collection $X$ identifies with the $0$-structure $((X \ttcolons  \mtt{null}) \ttcolons  \mtt{null})$. Morphisms are functions $f: X \to Y$, $\Reg(X, Y) \tteq  \Mor(X, Y)$, and Theorem \ref{thm.7.6} yields $\core[f] \ttin  \Iso(\Quot(X, \allowbreak \mtt{ker}[f]), \allowbreak \NCod(f))$.
\end{example}

\begin{example}[Rings, Modules, and Universal Algebras]\label{example.main.2}
A \emph{ring} is a $5$-structure (in the sense of Definition \ref{defn.3.6}, with attribute index scheme $I \tteq \Nat[\!:\!\ttlt 5]$) 
\[
R \ttdefeq  ((R_0 \ttcolons  (\mtt{add}, \allowbreak \mtt{mul}, \allowbreak \mtt{neg}, \allowbreak \mtt{zero}, \allowbreak \mtt{one})) \ttcolons  p_{\mtt{ring}})
\]
 with signature 
\[
\mtt{Sig}(R_0) \ttdefeq  (\Op(R_0, 2),\Op(R_0, 2),\Op(R_0, 1),\Op(R_0, 0),\Op(R_0, 0))
\]
 and $p_{\mtt{ring}}$ consisting of the point-free functional equations of Remark \ref{rem.2.24}. Because the codomain order on $R_0$ is discrete ($\Diag(R_0)$), Corollary \ref{cor.7.6.total} and Corollary \ref{cor.7.7}(1) apply: rings form a Barr-regular category ($\Reg(R, S) \tteq \Mor(R, S)$, where $\Epi_{\mtt{str}} \tteq \Epi$ denotes surjective ring homomorphisms rather than non-surjective categorical epimorphisms such as $\mathbb{Z} \hookrightarrow \mathbb{Q}$; see Remark \ref{rem.concrete.categorical}), and $\Quot(R, \mtt{ker}[f]) =_{\mtt{iso}} \img(f)$ holds unconditionally. A \emph{commutative ring} is a specialization (Definition \ref{defn.3.4}(2)) obtained by appending $(\mtt{mul} \ttll  \swap[R_0, \allowbreak R_0]) \tteq  \mtt{mul}$ to $p_{\mtt{ring}}$, while the additive group of $R$ is the reduct $R\ttbar _{(J_{\mtt{ab}}, \allowbreak L_{\mtt{ab}})}$ along 
\[
J_{\mtt{ab}} \ttdefeq  \Union(\Unit[0], \allowbreak \Union(\Unit[2], \allowbreak \Unit[3]))
\]
where $L_{\mtt{ab}}$ is the subset of the ring property scheme containing exactly the additive-group laws.
\end{example}

\begin{example}[Partially Ordered Sets and Directed Graphs]\label{example.main.3}
A \emph{partially ordered set} (poset) is a $1$-structure 
\[
P \ttdefeq ((X \ttcolons (R)) \ttcolons (p_{\mtt{ref}}, \allowbreak p_{\mtt{antisym}}, \allowbreak p_{\mtt{trans}}))
\]
 with
\begin{align*}
    \mtt{Sig}(X)[0] &\ttdefeq \Rel(X, 2) \\
      &\tteq \Mor(\Prod(X, 2), \Bool).
\end{align*}
 By Proposition \ref{thm.4.5}, the lax square $R_X \ttle _{\Bool} (R_Y \ttll  \prodmor[f, \allowbreak f])$ defines a \emph{monotone map}. Given $f: P \to Q$ between posets, $\img(f) \ttle  Q$ is a subposet of $Q$, and whenever $f \ttin  \Reg(P, Q)$ (meaning 
\[
\cont(R_{\img}) \tteq  \img[\prodmor[\coeff[f], \coeff[f]], 1](\cont(R_X))
\]) the quotient relation on $\Quot(P, \mtt{ker}[f])$ is automatically anti-symmetric and transitive (since $\core[f]$ is an order-isomorphism onto the poset $\img(f)$, whereas for an arbitrary $R \ttin \Eq(X)$ not arising from a regular morphism, $\Quot(P,R)$ need only be a reflexive directed graph; transitivity and antisymmetry must be checked separately, and order-convexity alone does not imply them), so $\core[f] \ttin  \Iso(\Quot(P, \allowbreak \mtt{ker}[f]), \allowbreak \img(f))$ by Theorem \ref{thm.7.6}. Dropping the axioms in $K$ yields \emph{directed graphs} (where $\Quot(G, \mtt{ker}[f])$ is always a directed graph).
\end{example}

\begin{example}[Small Categories as Single-Sorted Partial Structures]\label{example.main.4}
Identifying objects with their identity arrows, a \emph{small category} is a $3$-structure 
\[
C \ttdefeq ((M_C \ttcolons (\mtt{src}, \allowbreak \mtt{tgt}, \allowbreak \mtt{comp})) \ttcolons  p_{\mtt{cat}})
\]
 on an arrow collection $M_C \tteq  \base(C)$ where $\mtt{src}, \allowbreak \mtt{tgt} \ttin  \Op(M_C, \allowbreak 1)$ are total unary operations and
\begin{align*}
    \mtt{comp} &\ttin \POp(M_C, 2) \\
      &=_{\mtt{iso}} \Mor(\Prod(M_C, 2), \Maybe(M_C))
\end{align*}
 is a binary partial operation with 
\[
\EDom(\mtt{comp}) \tteq  \FibProd[\mtt{src}, \allowbreak \mtt{tgt}](M_C, \allowbreak M_C)
.
\] By Proposition \ref{thm.4.5}, a morphism $F: C \to D$ ($F: M_C \to M_D$) satisfies the exact square for $\mtt{src}, \mtt{tgt}$ and the lax $\Maybe$-square
\[
(\Maybe(F) \ttll  \tot[\mtt{comp}_C]) \ttle _{\Maybe(M_D)} (\tot[\mtt{comp}_D] \ttll  \prodmor[F, F]),
\]
which is a \emph{functor} (with $\img(F) \ttle  D$ forming a closed subobject (i.e.\ a strict subcategory) whenever $\NCod(F)$ is closed under $\mtt{comp}_D$, e.g.\ when $F$ is injective on objects or final-strict on composable pairs, and a concrete initial-lift partial subalgebra of $D$ otherwise).
\end{example}

\subsection{Topological, Measurable, and Uniform Examples}\label{subsection.examples.spaces}
We next consider topological, measurable, uniform, and measure-theoretic
spaces.

\begin{example}[Topological Spaces and Measurable Spaces]\label{example.main.5}
A \emph{topological space} is a $1$-structure 
\[
E \ttdefeq  ((X \ttcolons  (\mathcal{T})) \ttcolons  (p_{\mtt{ext}}, p_{\mtt{inter}}, p_{\mtt{agg}}))
\]
 with
\begin{align*}
    \mtt{Sig}(X)[0] &\ttdefeq \Pow(X, 2) \\
      &=_{\mtt{iso}} \Mor(\Pow(X, 1), \Bool)
\end{align*}
 and order-$1$ closure properties asserting that $\mathcal{T} \ttin  \Pow(X, 2)$ is $0$-closed under $\Empty_X$ and $X$, $2$-closed under $\Inter$, and closed under $\Agg$. By Proposition \ref{thm.4.5}, the contravariant lax square
\[
\mtt{char}(\mathcal{T}_Y) \ttle _{\Bool} (\mtt{char}(\mathcal{T}_X) \ttll  \coimg[f, 1])
\]
 is equivalent to $\coimg[f, \allowbreak 2](\mathcal{T}_Y) \ttle  \mathcal{T}_X$ (\emph{continuous map}). By Theorem \ref{thm.7.6}, $\Quot(E, \allowbreak \mtt{ker}[f]) =_{\mtt{iso}} \img(f)$ if and only if $f \ttin  \Reg(E, E')$, i.e., $\coeff[f]: E \to \img(f)$ is a topological quotient map onto its image. Replacing arbitrary $\Agg$ by countable unions $\Agg[\NCod(A)]$ for $A \ttin  \Tuple(\Sigma)$ and adding $1$-closure under $\Compl(-, X)$ yields \emph{measurable spaces} $(X, \Sigma)$ (where on any subcollection $A \ttle  Y$, the choice-free subspace $\sigma$-algebra in $\mathcal{C}$ is
\[
\Sigma_A \ttdefeq \gen_K(\coimg[\inc[A, Y], 2](\Sigma_Y)),
\]
 which coincides with the direct trace $\coimg[\inc[A, Y], 2](\Sigma_Y)$ whenever $A \ttin  \Sigma_Y$ is measurable or under $\mtt{AC}_{\omega}$ by Corollary \ref{cor.6.4.direct}).
\end{example}

\begin{example}[Uniform Spaces via Coverings]\label{example.main.6}
A \emph{covering uniform space} is a $1$-structure $U \ttdefeq  ((X \ttcolons  (\mu)) \ttcolons  p_{\mtt{unif}})$ with signature
\begin{align*}
    \mtt{Sig}(X)[0] &\ttdefeq \Pow(X, 3) \\
      &=_{\mtt{iso}} \Mor(\Pow(X, 2), \Bool)
\end{align*}
 ($\mu \ttle  \Cov(X) \ttle  \Pow(X, 2)$, so $\mu \ttin \Pow(X, 3)$ and the contravariant transport is $\coimg[f, \mtt{succ}(2)] \tteq \coimg[f, 3]$ at the system level) and order-$2$ closure/entailment properties (including binary intersection of covers, star-refinement existence, and upward refinement closure on $\Cov(X)$). Contravariant morphisms ($\coimg[f, 3](\mu_Y) \ttle  \mu_X$) are \emph{uniformly continuous maps}, and Theorem \ref{thm.7.6} characterizes uniform isomorphisms via uniform quotient maps onto subspaces (whereas for an arbitrary $R \ttin  \Eq(X)$ not arising from a regular morphism, the final cover system $\preimg[\multi[\coimg[\quot[R], \allowbreak 2]]](\mu_X)$ of Definition \ref{defn.5.6q}(c) is again a uniformity: star-refinements can be lifted along the quotient and pushed forward).
\end{example}

\begin{example}[Measure Spaces via Telescopic Signatures]\label{example.main.7}
A \emph{measure space} (valued in an ordered commutative monoid/semiring collection $V$ such as the non-negative reals $\mtt{Real}_+$) is a $2$-structure 
\[
M \ttdefeq  ((X \ttcolons  (\Sigma, \allowbreak \mu)) \ttcolons  (p_{\mtt{meas}}, \allowbreak p_{\mtt{add}}))
\]
 typed by a $2$-telescopic signature (Definition \ref{defn.3.8}(3)): $\mtt{Sig}[0](X) \ttdefeq  \Pow(X, 2)$ types $\Sigma \ttin  \Pow(X, 2)$, and
\[
\mtt{Sig}[1](X,\Sigma)\ttdefeq\Mor(\Sigma,\mtt{Real}_+)
\]
types the measure $\mu:\Sigma\to\mtt{Real}_+$. 

\emph{Complete verification of morphism conditions}: By Proposition \ref{thm.4.5}, equipping $\mtt{Real}_+$ with discrete equality $\tteq $ (or $\ttle _{\mtt{Real}_+}$ for sub-measure-preserving maps), a morphism $f: M_X = (X, \Sigma_X, \mu_X) \to M_Y = (Y, \Sigma_Y, \mu_Y)$ consists of a function $f: X \to Y$ satisfying:

\begin{enumerate}
    \item \textbf{Stage 0 (contravariant higher-order attribute)}: The $\sigma$-algebra compatibility condition from Definition \ref{defn.4.3.higher} with variance tag $-$ requires
    \[
    \coimg[f, 2](\Sigma_Y) \ttle \Sigma_X,
    \]
    i.e., for every $S \ttin \Sigma_Y$, we have $f^{-1}(S) \ttin \Sigma_X$ (\emph{measurable map}). Here $\coimg[f,2]: \Pow(Y,2) \to \Pow(X,2)$ applies $\coimg[f,1] = \preimg[\multi[f]]$ pointwise to systems.
    
    \item \textbf{Stage 1 (telescopic functional attribute)}: Given stage-0 compatibility, the domain transport 
    \[
    D^-(f) := \corest(\coimg[f,1]\ttbar_{\Sigma_Y}, \Sigma_X): \Sigma_Y \to \Sigma_X
    \]
    is well-defined (maps measurable sets in $Y$ to their preimages in $X$). The lax square inequality for $\mu$ becomes
    \[
    \mu_Y \ttle_{\mtt{Real}_+} (\mu_X \ttll D^-(f)),
    \]
    meaning $\mu_Y(S) \ttle \mu_X(f^{-1}(S))$ for all $S \ttin \Sigma_Y$. When $\mtt{Real}_+$ carries discrete order $\Diag(\mtt{Real}_+)$, this reduces to exact equality
    \[
    \mu_Y \tteq (\mu_X \ttll \corest(\coimg[f,1]\ttbar_{\Sigma_Y}, \Sigma_X)),
    \]
    which states $\mu_Y(S) = \mu_X(f^{-1}(S))$ for all $S \ttin \Sigma_Y$---precisely the definition of a \emph{measure-preserving map}.
\end{enumerate}

For a subspace inclusion $\iota:A\to Y$, the trace
$\Sigma_A\ttdefeq\coimg[\iota,2](\Sigma_Y)$ is the usual trace
$\sigma$-algebra when $A\ttin\Sigma_Y$ (or under the hypotheses of Corollary
\ref{cor.6.4.direct}). The standard restriction
$\mu_Y\ttbar_{\Sigma_A}$ is the initial telescopic lift only when the
kernel condition of Definition \ref{defn.5.1a}(5) holds, which in the
present measure example is equivalent to $\mu_Y(Y\setminus A)=0$. In
general the initial lift is characterized by the universal property of
Definition \ref{defn.5.1a}(5): it is the least measure on $\Sigma_A$ whose
pullback dominates $\mu_Y$. It can exceed the restricted measure and is an
outer-type lift.

By Theorem \ref{thm.7.6}, $f$ is regular if and only if
$\Quot(M_X,\mtt{ker}[f])\cong\img(f)$ as measure structures. The quotient
$\sigma$-algebra and quotient measure
$\Sigma_Q=\{B:q^{-1}(B)\ttin\Sigma_X\}$,
$\mu_Q(B)=\mu_X(q^{-1}(B))$ are final-lift definitions, not extra
strictness conditions. The nontrivial condition is that the initial image
measure transported back along the core agrees with this quotient measure:
\[
\mu_{\img(f)}\bigl(\core[f]^{-1}(B)\bigr)=\mu_Q(B)
\qquad(B\ttin\Sigma_Q),
\]
equivalently
$\mu_{\img(f)}=\mu_Q\circ D^-(\core[f])$. This is the measure-quotient
strictness condition.

The reduct $M\ttbar_{(\Unit[0], L_{\mtt{meas}})}$ (forgetting the second telescopic slot $\mu$) yields precisely the underlying measurable space $(X, \Sigma)$.
\end{example}

\subsection{Graded, Logical, and Computational Examples}\label{subsection.examples.logic-computation}
We then turn to graded and filtered structures, formal languages and
deductive systems, and automata and transition systems.

\begin{example}[Graded vs. Filtered Structures and the Lax-to-Strict Duality]\label{example.main.8}
Given a collection $X$, a \emph{graduation} on $X$ is an $\Nat$-indexed partition
\begin{align*}
    G &\ttin \Grad(X) \\
      &\ttdefeq \CMulti(\Nat, X) \\
      &=_{\mtt{iso}} \Mor(X, \Nat),
\end{align*}
 corresponding via fibration (Proposition \ref{prop.2.13}) to its \emph{degree morphism} $\mtt{deg}[G] \ttdefeq  \unfib(G): X \to \Nat$ ($G[n] \mathrel{\mtt{is}}  \fib[\mtt{deg}[G]](n)$). A \emph{filtration} on $X$ is a monotone exhaustive sequence
\[
F\ttin\Filt(X)\ttle\PMulti(\Nat,X)\tteq\Mor(\Nat,\Pow(X))
\]
with $F[n]\ttle F[\mtt{succ}(n)]$ and
$\Union(F[n],n\ttin\Nat)\tteq X$; the displayed equality fixes the identification of the two notations once and for all by Definition \ref{defn.2.11}(3), so a filtration may equally be read as a morphism $F \ttin \Mor(\Nat, \Pow(X))$ subject to monotonicity in the ordered codomain $\langle \Pow(X), \ttle \rangle$. Whenever $F$ is levelwise decidable ($\tr[F](x) \ttin  \Dec(\Nat)$, which holds for all filtrations in the classical Boolean regime $\Dec(\Nat) \tteq  \Pow(\Nat)$), $F$ corresponds uniquely by Well-Ordering on $\Nat$ (Proposition \ref{prop.2.16c}) to its \emph{filtration order morphism} $\mtt{ord}[F]: X \to \Nat$, $\mtt{ord}[F](x) \ttdefeq  \mtt{min}(\tr[F](x))$.

The operators $\mtt{filt}: \Grad(X) \to \Filt(X)$ ($\mtt{filt}[G][n] \ttdefeq  \Union(G[k], \allowbreak k \ttin  \Nat[:\!n])$) and $\mtt{grad}: \Filt(X) \to \Grad(X)$ ($\mtt{grad}[F][0] \ttdefeq  F[0]$, \[
\mtt{grad}[F][\mtt{succ}(n)]
\ttdefeq\Compl(F[n],F[\mtt{succ}(n)])
\]) are mutually inverse isomorphisms on decidable filtrations ($\Grad(X) =_{\mtt{iso}} \Filt(X)$) with $\mtt{deg}[\mtt{grad}[F]] \tteq  \mtt{ord}[F]$. By Proposition \ref{thm.4.5}, filtered and graded structures differ purely in the partial order chosen on the codomain $C(X) \ttdefeq  \Nat$ of $X \to \Nat$:
\begin{itemize}
    \item equipping $\Nat$ with the dual order $\ttge _{\Nat} \ttdefeq  \tr[\ttle _{\Nat}]$ (or equivalently viewing $F \ttin  \Filt(X) \ttle  \Mor(\Nat, \allowbreak \Pow(X))$ via Definition \ref{defn.4.3.multi} with $(\img[f, \allowbreak 1] \ttll  F_X) \ttle _{\Pow(Y)} F_Y$), the lax square $\mtt{ord}[F_X] \ttge _{\Nat} (\mtt{ord}[F_Y] \ttll  f)$, i.e., $(\mtt{ord}[F_Y] \ttll  f) \ttle _{\Nat} \mtt{ord}[F_X]$, defines a \emph{filtered morphism} ($\NCod(f\ttbar _{F_X[n]}) \ttle  F_Y[n]$ for all $n \ttin  \Nat$);
    \item equipping $\Nat$ with the discrete order $\Diag(\Nat)$, the exact square $(\mtt{deg}[G_Y] \ttll  f) \tteq  \mtt{deg}[G_X]$ defines a \emph{graded morphism} ($\NCod(f\ttbar _{G_X[n]}) \ttle  G_Y[n]$ for all $n \ttin  \Nat$).
\end{itemize}
Thus, a filtered morphism is a graded morphism between the associated graduations \emph{if and only if it is strict}.
\end{example}

\begin{example}[Formal Languages, Grammars, and Tarskian Deductive Logics]\label{example.main.9}
Our framework constructs formal languages and deductive logics directly as structures, and illustrates how choosing what resides in the base $\base(x)$ versus the attributes $\attrs(x)$ governs the granularity of morphisms in $\Mor(x, y)$:
\begin{enumerate}
    \item \emph{Formal Languages: Lexical vs.\ Monoidal/Kleisli Perspectives:} Given an alphabet collection $A \ttin  \Univ$, the collection of finite strings (or words) over $A$ is $\Str(A) \ttdefeq  \FTuple(A)$, which forms the free monoid 
\[
\mtt{FreeMon}(A) \ttdefeq  ((\Str(A) \ttcolons  (\mtt{join}, \allowbreak \mtt{null})) \ttcolons  p_{\mtt{mon}})
\]
 under $\mtt{join} \ttin  \Op(\Str(A), 2)$ and $\mtt{null} \ttin  \Op(\Str(A), 0)$, with universal isomorphism
\[
\Mor(\mtt{FreeMon}(A),\mtt{FreeMon}(B))
=_{\mtt{iso}}\Mor(A,\Str(B))
\]
via $h\mapsto\mtt{ext\_mon}[h]$. A \emph{formal language} over $A$ is specified by an attribute
\begin{align*}
    G &\ttin \Pow(\Str(A), 1) \\
      &=_{\mtt{iso}} \Pred(\Str(A))
\end{align*}
 of well-formed expressions ($G \ttle  \Str(A)$), which can be encapsulated at three structural levels connected by functorial promotion and reducts. For a language structure $L$ of any of the three levels we write $\mtt{expr}(L) \ttdefeq \attrs(L)[i_G]$ for the attribute slot carrying $G$, and for the lexical structure we write $\mtt{alph}(L_{\mtt{lex}}) \ttdefeq \base(L_{\mtt{lex}})$ for its carrier alphabet; these two names are typographic abbreviations, not new primitives.
    \begin{enumerate}
        \item \emph{Lexical Structure (Base $A$):} Viewing $G \ttin  \Pow(\Str(A), 1)$ as a functorial covariant attribute of order $1$ ($n \tteq  0$) over the alphabet base $A$ via $F(A) \ttdefeq  \Str(A)$ ($F(f) \ttdefeq  \mtt{ext\_str}[f]$, Definition \ref{defn.4.3.higher}) defines the $1$-structure $L_{\mtt{lex}} \ttdefeq  ((A \ttcolons  (G)) \ttcolons  \mtt{null})$ with $\mtt{alph}(L_{\mtt{lex}}) \tteq  A$ and $\mtt{expr}(L_{\mtt{lex}}) \tteq  G$. By Proposition \ref{thm.4.5}, a morphism
\[
f\ttin\Mor(L_{\mtt{lex}}(A_0,G_0),L_{\mtt{lex}}(A_1,G_1))
\]
is a symbol-to-symbol alphabet morphism $f: A_0 \to A_1$ satisfying 
\begin{align*}
    \img[\mtt{ext\_str}[f], 1](G_0) &\tteq \NCod(\mtt{ext\_str}[f]\ttbar _{G_0}) \\
      &\ttle G_1
\end{align*}
 (\emph{lexical renaming}, preserving word length), while initial-strict morphisms satisfy $\preimg[\multi[\mtt{ext\_str}[f]]](G_1) \tteq  G_0$.
        \item \emph{Monoidal / Substitution Structure (Base $\Str(A)$):} Promoting $\Str(A)$ to the base and adjoining $G$ to $\mtt{FreeMon}(A)$ yields the $3$-structure 
\[
\mtt{FreeEnv}(L) \ttdefeq \allowbreak ((\Str(A) \ttcolons \allowbreak (\mtt{join}, \allowbreak \mtt{null}, \allowbreak G)) \ttcolons \allowbreak p_{\mtt{mon}})
\]
By Proposition \ref{thm.4.5}, a morphism $F \ttin \allowbreak \Mor(\mtt{FreeEnv}(L_0),\allowbreak \mtt{FreeEnv}(L_1))$ is a monoid homomorphism $F: \mtt{FreeMon}(A_0) \to \mtt{FreeMon}(A_1)$ satisfying $\img[F, 1](G_0) \ttle  G_1$. By the universal property of $\mtt{FreeMon}(A_0)$, such morphisms correspond bijectively to \emph{free substitutions} (Kleisli maps) $h \ttdefeq  (F \ttll  \mtt{sing}[A_0]): A_0 \to \Str(A_1)$ ($F \tteq  \mtt{ext\_mon}[h]$) that replace atomic symbols in $A_0$ by arbitrary strings in $\Str(A_1)$ while preserving well-formed expressions ($\NCod(\mtt{ext\_mon}[h]\ttbar _{G_0}) \ttle  G_1$).
        \item \emph{Syntactic Reduct:} Taking the reduct 
\begin{align*}
    \mathcal{L}_{\mtt{synt}} &\ttdefeq \mtt{FreeEnv}(L)\ttbar _{(\Unit[2], \Empty)} \\
      &\tteq ((\Str(A) \ttcolons  (G)) \ttcolons  \mtt{null})
\end{align*}
 forgets $(\mtt{join}, \mtt{null})$ and relaxes morphisms to arbitrary expression-preserving string translations $F: \Str(A_0) \to \Str(A_1)$ with $\img[F, 1](G_0) \ttle  G_1$ \cite{wechler, sannella}.
    \end{enumerate}
    Moreover, if
\[
R_{\mtt{synt}}\ttdefeq(r[i]\ttin\Op(\Str(A),n_i),\;i\ttin I)
\]
is a family of syntactic formation rules and $V_0 \ttle  \Str(A)$ is a collection of atomic variables, Proposition \ref{prop.5.4} generates the expression collection of \emph{well-formed formulas}
\[
\mtt{Form} \ttdefeq \gen[\Str(A), R_{\mtt{synt}}](V_0)
\]
(with $\mtt{Form} \ttle \Str(A)$).

    \item \emph{Tarskian Deductive Logics (Consequence Systems):} A \emph{Tarskian logic} over an expression collection $X \ttdefeq  \mtt{Form} \tteq  \mtt{expr}(L)$ is a $1$-structure 
\[
\mathcal{D} \ttdefeq  ((X \ttcolons  (\mtt{Cn})) \ttcolons  (p_{\mtt{ext}}, p_{\mtt{mon}}, p_{\mtt{idem}}))
\]
 with signature
\begin{align*}
    \mtt{Sig}(X)[0] &\ttdefeq \End(\Pow(X, 1)) \\
      &\tteq \Mor(\Pow(X, 1), \Pow(X, 1)),
\end{align*}
 where the consequence operator $\mtt{Cn}: \Pow(X) \to \Pow(X)$ satisfies extensivity ($\id[\Pow(X)] \ttle  \mtt{Cn}$), monotonicity, and idempotence ($(\mtt{Cn} \ttll  \mtt{Cn}) \tteq  \mtt{Cn}$). By Proposition \ref{thm.4.5} (with $D^+(f) \ttdefeq  \img[f, 1]$, $C(f) \ttdefeq  \img[f, 1]$, and $\ttle _{\Pow(Y)}$), a lax-square morphism $f: (X, \allowbreak \mtt{Cn}_X) \to (Y, \allowbreak \mtt{Cn}_Y)$ satisfies
    \[
    (\img[f, 1] \ttll  \mtt{Cn}_X) \ttle  (\mtt{Cn}_Y \ttll  \img[f, 1]),
    \]
    which is the defining preservation inequality for a \emph{deductive translation} in the present setting. Initial-strict morphisms, characterized by
\[
\mtt{Cn}_X\tteq(\preimg[\multi[f]]\ttll\mtt{Cn}_Y\ttll\img[f,1]),
\]
are called \emph{conservative translations}; initial strictness alone does not imply regularity. Regular morphisms instead require $e \ttdefeq  \coeff[f]$ to be final-strict, with
\begin{align*}
    \mtt{Cn}_{\img(f)}(V) &\tteq \Union(\img[e, 1](\mtt{Cn}_X(U)), U \ttin  \fib[\img[e, 1]](V)) \\
      &\tteq \img[e, 1](\mtt{Cn}_X(\preimg[\multi[e]](V)))
\end{align*}
 by monotonicity of $\mtt{Cn}_X$ and the stated final-strictness. These regular morphisms are quotient-conservative onto their image. If $f$ is injective and initial-strict, then $e$ is a strict bijection onto the image, and the two descriptions coincide.
\end{enumerate}
\end{example}

\begin{example}[Automata and Transition Systems: Simulations vs. Bisimulations]\label{example.main.10}
Fix an input alphabet collection $A \ttin  \Univ$. An \emph{automaton} (or \emph{labeled transition system}) over $A$ is a $3$-structure 
\[
M \ttdefeq  ((Q \ttcolons  (\delta, \allowbreak I_0, \allowbreak F_0)) \ttcolons  p_{\mtt{aut}})
\]
 on a state collection $Q \tteq  \base(M)$, where $I_0, \allowbreak F_0 \ttin  \Pow(Q, \allowbreak 1) =_{\mtt{iso}} \Pred(Q)$ specify the initial states $I_0 \ttle  Q$ and accepting states $F_0 \ttle  Q$, and $\delta$ is a transition attribute of one of three types:
\begin{enumerate}
    \item \emph{Deterministic Automaton (DFA):}
\begin{align*}
    \delta &\ttin \LAct(A, Q) \\
      &\tteq \Mor(\Prod(A, Q), Q)
\end{align*}
 is a total external action of $A$ on $Q$.
    \item \emph{Partial Automaton:} 
\begin{align*}
    \delta &\ttin \Map(\Prod(A, Q), Q) \\
      &=_{\mtt{iso}} \Mor(\Prod(A, Q), \Maybe(Q))
\end{align*}
 is a partial external action.
    \item \emph{Nondeterministic Automaton (NFA / Transition System):}
\begin{align*}
    \delta &\ttin \Multi(\Prod(A, Q), Q) \\
      &\tteq \Mor(\Prod(A, Q), \Pow(Q))
\end{align*}
 is a multivalued transition function.
\end{enumerate}
By Proposition \ref{thm.4.5}, for two nondeterministic automata $M_1, M_2$ over $A$, a morphism $f: M_1 \to M_2$ ($f: Q_1 \to Q_2$) satisfies $\img[f, 1](I_{0, 1}) \ttle  I_{0, 2}$, $\img[f, 1](F_{0, 1}) \ttle  F_{0, 2}$, and the lax square inequality
\[
(\img[f, 1] \ttll  \delta_1) \ttle  (\delta_2 \ttll  \prodmor[\id[A], f]),
\]
which is a \emph{forward simulation} of automata. Exact square equality
$(\img[f,1]\ttll\delta_1)=(\delta_2\ttll\prodmor[\id[A],f])$ is a
functional forward bisimulation. It implies equality of the images of the
initial/accepting state sets, not their inverse-image reflection when $f$ is
non-injective. Thus it is not equivalent to a bidirectional functional
bisimulation unless $f$ is assumed injective or reflection is added as a
separate condition. By Theorem \ref{thm.7.6}, $\Quot(M_1, \allowbreak \mtt{ker}[f]) =_{\mtt{iso}} \img(f)$ holds if and only if $\coeff[f] \ttin  \Epi_{\mtt{str}}(M_1, \allowbreak \img(f))$ is a bisimulation epimorphism.
\end{example}

\subsection{A Worked Topological Example}\label{subsection.examples.worked}
We close with a detailed computation showing how quotient formation works
for topological spaces.

\begin{example}[A Fully Worked Computation: Quotients of Topological Spaces]\label{example.main.11}
We spell out one nontrivial calculation in full, to show how the syntax of Definitions \ref{defn.4.1} and \ref{defn.4.4} handles a classical construction without case analysis. Let $E \ttdefeq ((X \ttcolons (\mathcal{T}_X)) \ttcolons p_{\mtt{top}})$ and $F \ttdefeq ((Y \ttcolons (\mathcal{T}_Y)) \ttcolons p_{\mtt{top}})$ be topological spaces as in Example \ref{example.main.5}, so the single attribute slot has variance $\mtt{var} \mathrel{\mtt{is}} -$ and lives in $\Pow(X, 2)$.

\begin{enumerate}
    \item \emph{The square for a surjection:} Let $q \ttin \Surj(X, Y)$ and set $R \ttdefeq \mtt{ker}[q] \ttin \Eq(X)$. Final-strictness on the slot (Definition \ref{defn.4.4.strict}(3)(b)) is the equation
    \[
    \mathcal{T}_Y \tteq \preimg[\multi[\coimg[q, 1]]](\mathcal{T}_X),
    \]
    i.e., $V \ttin \mathcal{T}_Y$ if and only if $\coimg[q, 1](V) \ttin \mathcal{T}_X$. Since $\coimg[q, 1] \tteq \preimg[\multi[q]]$ by Lemma \ref{lem.4.2}(2), this reads $V \ttin \mathcal{T}_Y$ if and only if $q^{-1}(V) \ttin \mathcal{T}_X$: precisely the quotient topology.
    \item \emph{The subobject side:} For $A \ttle X$, Definition \ref{defn.5.1a}(3) prescribes the subspace topology as the direct initial lift $\mathcal{T}_A \ttdefeq \coimg[\inc[A, X], 2](\mathcal{T}_X)$, so $U \ttin \mathcal{T}_A$ if and only if there exists $V \ttin \mathcal{T}_X$ with $U \tteq \Inter(V, A)$. No Moore generation is needed because open systems satisfy the hypotheses of Corollary \ref{cor.6.4.direct} constructively for $D_k(-) \ttin \{\Prod(-, m), \Pow(-, 1)\}$.
    \item \emph{Failure of regularity without the quotient property:} The comparison morphism $\core[q] \ttin \Bi(\Quot(E, R), \img(q))$ is an isomorphism if and only if $q$ is a quotient map onto its image. Taking $X$ discrete on two points, $Y$ Sierpi\'nski with $\mathcal{T}_Y \ttneq \Pow(Y)$, and $q \ttdefeq \id$, we obtain $\Quot(E, R) \tteq E$ discrete while $\img(q) \tteq F$ is non-discrete, so $\core[q]$ is not strict and $q \ttnotin \Reg(E, F)$ despite $q \ttin \Bij(X, Y)$.
    \item \emph{Composition pasting:} For $h \ttin \Mor(F, G)$, Lemma \ref{lem.4.2}(4) gives
    \[
    \coimg[h \ttll q, 2] \tteq (\coimg[q, 2] \ttll \coimg[h, 2]),
    \]
    so pasting the lax squares yields continuity of $h \ttll q$, and final-strictness of both factors suffices (though is not necessary) for final-strictness of $h \ttll q$.
\end{enumerate}
\end{example}

\begin{rem}[Concluding Remark on Non-Structure Objects and Companion Work]\label{rem.8.11}
While Sections \ref{section.4}--\ref{section.7} focus on single-sorted \emph{structures} $x \ttdefeq ((X \ttcolons t_0) \ttcolons p_0)$ whose base $X \ttdefeq \base(x)$ is a collection (governed by Axiom (Collection transparency) (A15)), Definition \ref{defn.3.1} also permits abstract objects over primitive entity bases. Sections \ref{section.formal-syntax}--\ref{section.intuitionistic-model} fix the repaired level-indexed typed theory and prove relative consistency in its tagged model. Internal syntax/proof coding, machine-checking, and computational realizability remain future work.
\end{rem}

\begin{rem}[Status of the Examples]\label{rem.examples.status}
The examples illustrate how mathematical and logical structures are intended to be encoded as AF objects, supporting the programme of treating such systems within a pre-logical framework. They do not establish, in each case, all category-level closure assumptions used in Section \ref{section.7}. In particular, regularity or pullback-stability claims for topological, measurable, uniform, logical, or automata examples require separate verification of the relevant image, quotient, and pullback constructions.
\end{rem}

\section{Scope, Limitations, and Open Questions}\label{section.limitations}

\subsection{Scope Boundaries and Limitations}\label{subsection.scope}

For clarity about the scope of the preceding sections, we record explicitly what is and is not established here:
\begin{itemize}
    \item \emph{Foundational programme and general structural theorems:} The distinctive aim is the proposed pre-logical architecture of AF, which is intended to host structures and logical systems as attributed objects. Within it, the Moore Closure Principle (Theorem \ref{thm.moore.general}) and Canonical Three-Factorization Theorem (Theorem \ref{thm.7.5}) are general structural results under their stated hypotheses. Their classical categorical counterparts provide context; the three-factor theorem is stated in the paper's structural setting, while no orthogonal factorization-system claim is made.
    \item \emph{Only the preservation direction of Birkhoff's theorem:} Theorem \ref{thm.6.3} proves closure of equational classes under $H$, $S$, and $P$; the converse characterization of varieties requires free term-algebra quotients not formalized here.
    \item \emph{Single-sorted core:} Many-sorted structures are encoded via coproduct carriers $X \ttdefeq \Coprod(X[s], s \ttin S)$ (Definition \ref{defn.3.6}) with sort-preserving projections; institution-theoretic model theory \cite{goguen}, infinitary operations, and non-well-founded attribution lie outside the present scope.
    \item \emph{Foundational status:} AF is advanced as a new pre-logical foundational proposal, with Moore closure and three-factorization as general mathematical principles developed inside it. Sections \ref{section.formal-syntax}--\ref{section.intuitionistic-model} give a universe-indexed typed formalization and prove relative consistency for the repaired theory $\mathsf{AF}^{\mathrm{tag}}_\omega$ from the stated inaccessible hierarchy. A self-hosting encoding of syntax/proof predicates, machine-checking, and proof-theoretic conservativity (Remark \ref{conj.cons}) remain separate open problems.
    \item \emph{Choice discipline:} Countable Choice $\mtt{AC}_{\omega}$ is never assumed globally and is flagged explicitly wherever general countable-arity direct traces are compared with Moore-generated lifts (Corollary \ref{cor.6.4.direct}, Examples \ref{example.main.5} and \ref{example.main.7}).
\end{itemize}

\begin{rem}[Formalization Programme]\label{conj.cons}
Section \ref{section.formal-syntax} gives a universe-indexed formalization, and
Section \ref{section.tagged-model} gives a relative model for the repaired full typed theory
$\mathsf{AF}^{\mathrm{tag}}_\omega$. A self-hosting encoding of syntax and
proof predicates, a machine-checked development, and proof-theoretic
conservativity remain open; these are distinct from the relative-consistency
result.
\end{rem}

\subsection{Metatheoretic Scope}\label{subsection.metatheoretic-scope}
Sections \ref{section.formal-syntax}--\ref{section.intuitionistic-model} fix a universe-indexed repaired theory and verify its
complete constructor inventory and axiom schema in a tagged-payload model.
Literal membership/output dependency edges and unsaturated power
subcollections conflict with Attr-2, identity, and universe closure; the old
raw canonical graph formula is not functional on annotated representatives.
The consistency result therefore applies precisely to the repaired theory
with key-based dependencies, key-extensional typed morphisms, output-setoid
equality, canonical Boolean truth, and typed subcollections. It makes no
consistency claim for the unrepaired wording. Self-hosting, machine-checking
and proof-theoretic conservativity remain open.

\subsection{Notation Guide and Terminology Concordance}\label{subsection.notation}

Table \ref{table.concordance} summarizes the correspondence between $\mathbf{AF}$ combinators and standard mathematical terminology.

For orientation, $\tteq$ denotes extensional equality in the relevant domain (collections, maps, or objects), while $\mtt{is}$ denotes the primitive identity relation of the proposed presentation. The constructor $\Pow(X,n)$ is the $n$-fold iterated power collection, and $\Mor(X,Y)$ is the collection of maps with specified source and target. These notations are used throughout in place of ordinary set-theoretic equality and function-space notation; their exact intended interpretation is stipulated by the definitions in Sections \ref{section.foundations} and \ref{section.basic-constructions}.

\subsection{Open Questions}\label{subsection.open-questions}

\begin{question}[Internal syntax and proof-theoretic strength]\label{question.4}
Can the universe-indexed theory $\mathsf{AF}^{\mathrm{tag}}_\omega$ be made
self-hosting by coding its syntax and proof predicate as attributed objects?
What is its exact consistency strength, and is it conservative over a
specified set theory on canonical pure collections?
\end{question}

\begin{question}[Choice-free pullback stability of $\Epi_{\mtt{str}}$]\label{question.5}
Under which naturality hypotheses on order-$n$ closure operators is $\Epi_{\mtt{str}}$ stable under pullbacks in $\Str(\mathcal{C})$ without invoking $\mtt{AC}_{\omega}$? In particular, when does pullback along a projection commute with Moore generation $\gen_K$ when criterion $\gen_K(T_{\tr}) \tteq T_{\tr}$ of Proposition \ref{prop.trace.criterion} fails?
\end{question}

\begin{question}[Conditions for the coimage-to-image comparison to be an isomorphism]\label{question.6}
Under what hypotheses on a class $\mathcal{C}$ does every base-bijective morphism become a strict isomorphism, so that the coimage-to-image comparison in Theorem \ref{thm.7.6} is an isomorphism?
\end{question}

\begin{question}[Barr-exactness and effective equivalence relations]\label{question.7}
Corollary \ref{cor.7.7}(1) establishes Barr-regularity of $\Str(\mathcal{C})$ when $\Bi \tteq \Iso$. Under what conditions on $(\mtt{Sig}, \mtt{Ax})$ is every internal equivalence relation in $\Str(\mathcal{C})$ effective (of the form $\mtt{ker}[f]$), recovering full Barr-exactness inside $\mathbf{AF}$?
\end{question}

\appendix

\section{Tables}\label{appendix.tables}
This appendix collects the tables referenced in the main text. Each
subsection contains one table and a brief description of its scope.
\setcounter{table}{0}
\renewcommand{\thetable}{\thesection.\arabic{table}}
\setlength{\extrarowheight}{2pt}

\subsection{Positioning Relative to Classical Frameworks}\label{appendix.table.positioning}
This table compares the AF constructions of Sections \ref{section.4}--\ref{section.7}
with their classical categorical and topological counterparts. It records the
external framework, the corresponding AF construction, and the internal
realization of each result.

\begin{table}[H]
\centering
\caption{Positioning of AF constructions relative to classical concrete category theory and monoidal topology.}\label{table.positioning}
\small
\renewcommand{\arraystretch}{1.35}
\begin{tabular}{|m{3.4cm}|m{5.5cm}|m{5.4cm}|}
\hline
\textbf{Result in AF} & \textbf{External counterpart} & \textbf{Internal realization in AF} \\
\hline
Morphism as lax square (Thm.\ \ref{thm.4.5}) & Lax squares for $\mathcal{V}$-relations and Chu spaces \cite{hofmann, barr_rel, pratt} & Six regimes share one inequality with explicit slotwise variance $\mtt{var}(i) \ttin \{+,-\}$ (Defs.\ \ref{defn.4.3}--\ref{defn.4.3.telescopic}) \\
\hline
Initial/final strictness (Prop.\ \ref{thm.4.5a}; Props.\ \ref{prop.4.5a.final}--\ref{prop.4.5a.initial}) & Initial and final lifts along a topological functor $U$ \cite{herrlich, wyler, adamek} & Expressed as exact equality of the lax square or of its Galois transpose on carriers \\
\hline
Higher-order transport (Def.\ \ref{defn.4.1}, Lem.\ \ref{lem.4.2}) & Iterated powerspace functors in monoidal topology \cite{hofmann} & Recursive $\img[-,n]$ and $\coimg[-,n]$ proved functorial for all $n \ttin \Nat$ along covariant $F$ \\
\hline
Initial lifts \& topological constructs (Thm.\ \ref{thm.top.construct}) & Topological functors and initial structured sources \cite{herrlich, adamek} & Naturality of closure operators $F^{(k)}$ yields universal initial lifts for subspaces and products \\
\hline
Three-factorization (Thm.\ \ref{thm.7.5}) & $(\text{RegEpi}, \text{Bimorphism}, \text{RegMono})$ in concrete categories \cite[Ch.\ 21]{adamek} & Built pointwise from $\mtt{ker}[f]$ and $\NCod(f)$ inside $\Frame(\mtt{Obj},\mtt{Sig})$; internal to $\mathcal{C}$ when the intermediate structures exist \\
\hline
Internal regularity (Thm.\ \ref{thm.7.6}, Cor.\ \ref{cor.7.7}) & Regular categories \cite{barr, borceux} & $\Bi \tteq \Iso$ on base bijections characterizes unconditional regularity of quotient-closed classes \\
\hline
Strict trace factorization (Prop.\ \ref{prop.trace.criterion}) & Subspace/quotient comparison for contravariant spaces & $\gen_K(T_{\tr}) \tteq T_{\tr}$ characterizes when $f$ factors via a strict trace surjection into $\mathcal{C}$ \\
\hline
\end{tabular}
\end{table}

\subsection{Strictness Dictionary}\label{appendix.table.strictness}
This table records, for each attribute regime, the strictness notion obtained
when the lax-square inequality \eqref{equation.4.4} is replaced by exact
equality \eqref{equation.4.5}. It is the dictionary used in
Proposition \ref{thm.4.5a} and Theorem \ref{thm.lax-square-packaging}.

\begin{table}[H]
\centering
\caption{Strictness meaning of exact equality in \eqref{equation.4.5}.}
\label{table.strictness}
\small
\begin{tabular}{|l|l|}
\hline
Attribute regime & Meaning of exact \eqref{equation.4.5}\\
\hline
total operations, fixed codomains, external actions & initial and final commutation\\
\hline
partial operations & pullback-initial strictness\\
\hline
relations & initial strictness\\
\hline
multivalued transitions & bisimulation strictness\\
\hline
covariant higher-order attributes & initial strictness\\
\hline
contravariant higher-order attributes & final strictness\\
\hline
telescopic $\mu$ & $\mu$-component only, plus prior $T$-compatibility\\
\hline
\end{tabular}
\end{table}

\subsection{Formal Ordered-Hom Expansions}\label{appendix.table.formal-regimes}
This table expands the six attribute regimes into their formal ordered-hom
data: domain, transport, codomain, comparison order, and induced map. It is
the regime dictionary used in the formal syntax of Section \ref{section.formal-syntax}.

\begin{table}[H]
\centering
\caption{Formal ordered-hom expansion of the six attribute regimes.}\label{table.formal-regimes}
\small
\begin{tabular}{|m{0.18\linewidth}|m{0.73\linewidth}|}
\hline
Regime & Formal ordered-hom expansion\\
\hline
Total & $D(X)=\Prod(X,n)$, $D^+(f)=\prodmor[f,\ldots,f]$, $C(X)=X$, $C(f)=f$, discrete order on $S_X$. Fixed codomains use $D^+(f)=f$, $C(f)=\id[S]$.\\
\hline
Partial & $D(X)=\Prod(X,n)$, $D^+(f)=\prodmor[f,\ldots,f]$, $C(X)=\Maybe(X)$, $C(f)=\Maybe(f)$, flat order $\mtt{none}\leq v$.\\
\hline
Multivalued & $D$ is a covariant code above, $C(X)=\Pow(X)$, $C(f)=\img[f,1]$, and order is support inclusion.\\
\hline
Relations & $D(X)=\Prod(X,n)$, $D^+(f)=\prodmor[f,\ldots,f]$, $C(X)=\Bool$, $C(f)=\id[\Bool]$, and order is Boolean implication.\\
\hline
Higher powers & $D(X)=\Pow(F(X),n)$ with $F$ a covariant code, $C(X)=\Bool$, $C(f)=\id[\Bool]$; $D^+(f)=\img[F(f),n]$ or $D^-(f)=\coimg[F(f),n]$ according to variance.\\
\hline
Telescopic & $D(X,T_X)=T_X$ and $C(X)=V$; $D^-(f)$ is the corestriction of $\coimg[f,n]$ required by the preceding compatibility judgment, $C(f)=\id[V]$, and comparison is the declared pointwise order on $V$.\\
\hline
\end{tabular}
\end{table}

\subsection{Classical Closure Inventory}\label{appendix.table.closure-inventory}
This table lists the constructor families of the classical tagged-set model
and their interpretations by bounded set constructions. It records the
constructor-by-constructor inventory used in Section \ref{subsection.tagged.consistency}.

\begin{table}[H]
\centering
\caption{Constructor families and their interpretations in the classical tagged-set model.}\label{table.closure-inventory}
\small
\renewcommand{\arraystretch}{1.05}
\begin{tabular}{|m{0.25\linewidth}|m{0.68\linewidth}|}
\hline
AF constructor family & Model operation on canonical supports \\
\hline
Empty, Unit, typed UnitSub, Bool, Nat, Pos, intervals; Union, Inter, Compl, Pow,
SPow, Agg, Coagg, family union/intersection &
Empty set, pure singleton, typed support singleton, $\{0,1\}$, $\omega$, common-descriptor support union/intersection or the bounded mixed-descriptor profile operation, relative difference, power set, nonempty-support filter for $\SPow$, indexed union, indexed intersection.\\
\hline
Mor, Map, nill, id, const, graph, restriction, composition, application,
NDom, NCod, EDom, eff, corest, coeff, Inj, Surj, Mono, Epi, Iso, Reg &
Total or partial function graphs on bounded key sets; domain/range projections,
restriction, graph composition, corestriction, and bounded subsets of graph
sets. Mono and Epi are interpreted by key-injectivity and key-surjectivity,
equivalent to the cancellation definitions in the setoid category; Reg uses
the standard image factorization.\\
\hline
Pairing, projections, copairing, currying, uncurrying, evaluation,
totalization, Maybe, dependent products/coproducts, products, pullbacks,
tuples, FTuple, join, flattening &
The standard functions on Cartesian products, tagged sums, and partial
function graphs; totalization uses the classical two-valued regime.\\
\hline
Pred, Supp, Dec, Rel, Multi, SMulti, UMulti, FMulti, CMulti, DMulti, PMulti,
fibers, transpose, direct/preimage, quotients, covers and partitions &
Function sets into Bool, support subsets, subsets of products, relation
converse, fibers, images, preimages, and equivalence-class quotients.\\
\hline
FOp, POp, LAct, operations, partial operations, action laws, closures and
congruences &
Bounded graph collections, supports satisfying the stated algebraic or
commutation predicates, and descended operations on quotient graphs.\\
\hline
Recursion, iteration, higher powers, img/coimg, closure, Moore systems and
Moore generation &
The standard recursion theorem on $\omega$, iterated power sets, direct and
inverse image, and intersection of all bounded closed supersets.\\
\hline
Operational term grammars, evaluation, and equation supports &
Finite tagged syntax trees, their recursively defined evaluation graphs,
and bounded subsets of the corresponding finite term carriers.\\
\hline
Frames, property frames, objects, structures, signatures, classes,
reducts, specializations, initial/final lifts &
Finite/dependent tuples of normalized component codes and bounded subsets
selected by the typed signature/axiom predicates.\\
\hline
Descriptor-level CRep for every admitted collection and key-saturated subcollection &
Level-coherent payload-realization maps from each support key to its canonical entity code;
graphs are bounded subsets of the corresponding support product.\\
\hline
Six ordered-signature regimes and their lax/exact compatibility relations &
Graph inclusion/equality in the discrete, flat Maybe, Bool-implication,
power-set inclusion, or declared value-set order.\\
\hline
Finite point-free term builders, images, kernels, quotients, subobjects,
$\Str(\mathcal C)$ and factorization constructions &
Images and kernel equivalence relations of graphs, quotient sets, and
bounded collections of compatible typed graphs.\\
\hline
\end{tabular}
\end{table}

\subsection{Illustrative Examples and Regularity Criteria}\label{appendix.table.examples}
This table lists the illustrative structures of Section \ref{section.examples},
their hom-signature encodings, the relevant order, the lax-square condition,
and the corresponding regularity criterion when Theorem \ref{thm.7.6} applies.

\begin{table}[H]
\centering
\caption{Illustrative structures, their lax-square encodings (Proposition \ref{thm.4.5}), and regularity criteria when the hypotheses of Theorem \ref{thm.7.6} hold.}\label{table.1}
\scriptsize
\renewcommand{\arraystretch}{1.35}
\setlength{\tabcolsep}{3.5pt}
\begin{tabular}{|>{\raggedright\arraybackslash}m{2.2cm}|>{\raggedright\arraybackslash}m{3.4cm}|>{\raggedright\arraybackslash}m{1.3cm}|>{\raggedright\arraybackslash}m{4.8cm}|>{\raggedright\arraybackslash}m{3.2cm}|}
\hline
\textbf{Structure} & \textbf{Hom-Signature} & \textbf{Order} & \textbf{Lax Square ($f: x \to y$)} & \textbf{Regularity ($f \ttin \Reg$)} \\
\hline
Set $(X \ttcolons \mtt{null})$ & $\Empty$ ($\Prod \tteq \Tuple[0]$) & Trivial & $f: X \to Y$ & Automatic ($\Reg \tteq \Mor$) \\
\hline
Ring / Module & $\Mor(\Prod(X, n_i), X)$ & $\Diag(Y)$ & $(f \ttll \mtt{op}_X) \tteq (\mtt{op}_Y \ttll \prodmor[f, \dots, f])$ & Automatic ($\Reg \tteq \Mor$) \\
\hline
Poset / Graph & $\Mor(\Prod(X, 2), \Bool)$ & $\ttle_{\Bool}$ & $R_X \ttle_{\Bool} (R_Y \ttll \prodmor[f, f])$ & Final-strict on $\cont(R_X)$ \\
\hline
Small Category & $\Mor(\Prod(X, 2), \Maybe(X))$ & $\ttle_{\Maybe}$ & $(\Maybe(F) \ttll \tot[\mtt{comp}_C]) \ttle (\tot[\mtt{comp}_D] \ttll \prodmor[F, F])$ & Final-strict on $\EDom(\mtt{comp})$ \\
\hline
Language (Lex.) & $\Mor(\Str(A), \Bool)$ ($+$) & $\ttle_{\Bool}$ & $\mtt{char}(G_0) \ttle_{\Bool} (\mtt{char}(G_1) \ttll \mtt{ext\_str}[f])$ & Final-strict on $G_0$ \\
\hline
Language (Mon.) & $\Prod(\Op(\Str(A), 2),\allowbreak\ \Op(\Str(A), 0),\allowbreak\ \Pred(\Str(A)))$ & $\tteq, \ttle_{\Bool}$ & $\mtt{char}(G_0) \ttle_{\Bool} (\mtt{char}(G_1) \ttll \mtt{ext\_mon}[h])$ & Final-strict on $G_0$ \\
\hline
Topological Space & $\Mor(\Pow(X, 1), \Bool)$ ($-$) & $\ttle_{\Bool}$ & $\mtt{char}(\mathcal{T}_Y) \ttle_{\Bool} (\mtt{char}(\mathcal{T}_X) \ttll \coimg[f, 1])$ & Quotient map onto $\img(f)$ \\
\hline
Measurable Space & $\Mor(\Pow(X, 1), \Bool)$ ($-$) & $\ttle_{\Bool}$ & $\mtt{char}(\Sigma_Y) \ttle_{\Bool} (\mtt{char}(\Sigma_X) \ttll \coimg[f, 1])$ & $\sigma$-Quotient onto $\img(f)$ \\
\hline
Uniform Space & $\Mor(\Pow(X, 2), \Bool)$ ($-$) & $\ttle_{\Bool}$ & $\mtt{char}(\mu_Y) \ttle_{\Bool} (\mtt{char}(\mu_X) \ttll \coimg[f, 2])$ & Uniform quotient onto $\img(f)$ \\
\hline
Measure Space & Telescopic $(\Sigma, \mu: \Sigma \to \mtt{Real}_+)$ & $\ttle_{\Bool}, \tteq$ & $\mu_Y \tteq (\mu_X \ttll \corest(\coimg[f, 1]\ttbar_{\Sigma_Y}, \Sigma_X))$ & $\sigma$-Quotient \& $\mu$-reflecting \\
\hline
Filtered / Graded & $\Mor(X, \Nat)$ ($\mtt{ord}[F]$ / $\mtt{deg}[G]$) & $\ttge_{\Nat}, \tteq$ & $(\mtt{ord}[F_Y] \ttll f) \ttle_{\Nat} \mtt{ord}[F_X]$ & Strict ($\deg$-graded) \\
\hline
Tarskian Logic & $\Mor(\Pow(X, 1), \Pow(X, 1))$ & $\ttle_{\Pow(Y)}$ & $(\img[f, 1] \ttll \mtt{Cn}_X) \ttle (\mtt{Cn}_Y \ttll \img[f, 1])$ & Quotient-conservative onto $\img(f)$ \\
\hline
NFA / Automaton & $\Mor(\Prod(A, Q), \Pow(Q))$ & $\ttle_{\Pow(Q_2)}$ & $(\img[f, 1] \ttll \delta_1) \ttle (\delta_2 \ttll \prodmor[\id[A], f])$ & Bisimulation onto $\img(f)$ \\
\hline
\end{tabular}
\end{table}

\subsection{Terminology Concordance}\label{appendix.table.concordance}
This table maps AF terminology to standard mathematical terminology and gives
the definition or result where each notion is introduced.

\begin{table}[H]
\centering
\caption{Concordance between AF terminology and standard terminology.}\label{table.concordance}
\footnotesize
\renewcommand{\arraystretch}{1.32}
\begin{tabular}{|m{4.3cm}|m{5.0cm}|m{4.8cm}|}
\hline
\textbf{AF term} & \textbf{Standard equivalent} & \textbf{Where defined} \\
\hline
collection / subcollection & set / subset & \ref{prim.collections}, Def.\ \ref{defn.2.1} \\
\hline
power collection $\Pow(X)$, $\Pow(X,n)$ & powerset, $n$-th iterated powerset & Def.\ \ref{defn.2.4}(1), Def.\ \ref{defn.2.26}(4) \\
\hline
agglutination $\Agg[\mathcal{S}]$ / $\Coagg[\mathcal{S},X]$ & union / intersection of a system & Def.\ \ref{defn.2.4}(3)--(4) \\
\hline
application $f: X \to \text{?}$ & function with unspecified codomain & Def.\ \ref{defn.2.6}(1) \\
\hline
map $f: X \nrightarrow Y$ / $\EDom(f)$ & partial function / domain of definition & Def.\ \ref{defn.2.7}(1)--(2) \\
\hline
natural codomain $\NCod(f)$ & image $\mathrm{im}(f)$ & Def.\ \ref{defn.2.6}(2) \\
\hline
co-effectivation $\coeff[f]$ & corestriction onto the image & Def.\ \ref{defn.2.8}(1) \\
\hline
multivalued function $F: X \Rightarrow Y$ & relation viewed as set-valued map & Def.\ \ref{defn.2.11}(1) \\
\hline
fibration $\fib[f]$ / transposition $\tr[F]$ & family of fibres / relational converse & Def.\ \ref{defn.2.11}(2)--(4) \\
\hline
weak / strict composition $\ttll_w$, $\ttll_s$ & existential / universal relational composite & Def.\ \ref{defn.2.12}(2) \\
\hline
pointed optionalization $\Maybe(Y)$ & lifted pointed set $Y_{\bot}$ & Def.\ \ref{defn.2.20}(2) \\
\hline
support $\Supp[p]$ / classical collection & truth set / Boolean-classified set & Def.\ \ref{defn.2.14}(2)--(3) \\
\hline
attribute frame / property frame / object & signature instance / axiomatized object & Def.\ \ref{defn.3.1} \\
\hline
reduct / specialization & reduct / axiomatic expansion & Def.\ \ref{defn.3.4} \\
\hline
telescopic signature scheme & dependent telescope of types & Def.\ \ref{defn.3.8}(3) \\
\hline
initial-strict / final-strict morphism & initial-lift / final-quotient map & Defs.\ \ref{defn.4.4} and \ref{defn.4.4.strict}, Prop.\ \ref{thm.4.5a} \\
\hline
Ordered Hom-Signature & functorial arity with ordered codomain & Defs.\ \ref{defn.4.3}--\ref{defn.4.3.telescopic} \\
\hline
closed / strict / $\mathcal{C}$-internal subobject & closed substructure / direct vs.\ generated lift & Def.\ \ref{defn.5.1a}, Def.\ \ref{defn.5.1} \\
\hline
Moore system / generated closure & closure system / Moore closure operator & Def.\ \ref{defn.5.3}, Prop.\ \ref{prop.5.4} \\
\hline
term builder & derived polynomial operation & Def.\ \ref{defn.6.1} \\
\hline
nuclear morphism $\core[f]$ & coimage-to-image comparison map & Def.\ \ref{defn.7.1}(3) \\
\hline
strict concrete mono / strict concrete epi & initial embedding / final quotient map & Def.\ \ref{defn.7.3}(3)--(4) \\
\hline
regular morphism / internally regular class & quotient-then-embedding / $\Bi \tteq \Iso$ class & Def.\ \ref{defn.7.3}(5), Thm.\ \ref{prop.7.6.regular} \\
\hline
graduation / filtration & grading / exhaustive increasing filtration & Ex.\ \ref{example.main.8} \\
\hline
\end{tabular}
\end{table}

\section*{Acknowledgments}
The authors are grateful for the foundational discussions that motivated the axiomatic systematization presented in this work.

\end{document}